\documentclass[10pt]{amsart}
\usepackage{fix-cm}
\usepackage{anyfontsize}
\pdfoutput=1
\usepackage[text={420pt,660pt},centering]{geometry}
\usepackage{amssymb,mathtools,microtype,mathrsfs,graphicx}
\newif\ifcompiletikz
\compiletikztrue
\ifcompiletikz
  \usepackage{tikz}
  \usetikzlibrary{arrows.meta,decorations.markings}
\fi
\newcommand{\tikzplaceholder}[2]{% width and height in the full build
  \leavevmode\vbox to #2{\vfil
    \hbox to #1{\hfil\normalfont\footnotesize[Figure omitted]\hfil}\vfil}}
\usepackage{xcolor,etoolbox}

\DeclareRobustCommand{\ssquare}{\mathord{\mathpalette\smallsquare{}}}
\newcommand{\smallsquare}[2]{\vcenter{\hbox{\scalebox{0.8}{$\mathsurround=0pt #1\square$}}}}
\DeclareRobustCommand{\tsquare}{\mathord{\mathpalette\turnedsquare{}}}
\newcommand{\turnedsquare}[2]{\vcenter{\hbox{\rotatebox[origin=c]{45}{$\mathsurround=0pt #1\square$}}}}
\DeclareRobustCommand{\tssquare}{\mathord{\mathpalette\smallturnedsquare{}}}
\newcommand{\smallturnedsquare}[2]{\vcenter{\hbox{\scalebox{0.8}{\rotatebox[origin=c]{45}{$\mathsurround=0pt #1\square$}}}}}
\usepackage[colorlinks=true,linkcolor=blue,citecolor=blue,urlcolor=blue]{hyperref}
\makeatletter
\renewcommand{\section}{%
 \@startsection{section}{1}{\z@}{.7\linespacing\@plus\linespacing}{.5\linespacing}%
 {\normalfont\large\bfseries\centering}}
\makeatother
\newtheorem{theorem}{Theorem}[section]
\newtheorem{proposition}[theorem]{Proposition}
\newtheorem{lemma}[theorem]{Lemma}
\newtheorem{corollary}[theorem]{Corollary}
\theoremstyle{definition}
\newtheorem{remark}[theorem]{Remark}
\theoremstyle{remark}
\newtheorem{definition}[theorem]{Definition}
\numberwithin{equation}{section}
\newcommand{\R}{\mathbb R}
\newcommand{\C}{\mathbb C}
\newcommand{\Z}{\mathbb Z}
\newcommand{\N}{\mathbb N}
\newcommand{\E}{\mathbb E}
\newcommand{\1}{\mathbf 1}
\newcommand{\dd}{\mathrm d}
\newcommand{\ii}{\mathrm i}
\newcommand{\wickord}[1]{\mathopen{:}#1\mathclose{:}}
\newcommand{\loc}{\mathrm{loc}}
\renewcommand{\bar}{\overline}
\renewcommand{\le}{\leqslant}
\renewcommand{\leq}{\leqslant}
\renewcommand{\ge}{\geqslant}
\renewcommand{\geq}{\geqslant}
\DeclareMathOperator{\supp}{supp}
\DeclareMathOperator{\diam}{diam}
\DeclareMathOperator{\Var}{Var}
\DeclareMathOperator{\Cov}{Cov}
\DeclareMathOperator{\dist}{dist}
\DeclareMathOperator{\CR}{CR}
\usepackage{xcolor}
\providecommand{\eps}{\varepsilon}
\newcommand{\hbccomment}[1]{\marginpar{\raggedright\fontsize{6}{7}\selectfont\textcolor{cyan}{#1}}}
\newcommand{\hbc}[1]{{\color{cyan}{#1}}}
\newcommand{\rvcomment}[1]{\marginpar{\raggedright\normalfont\fontsize{7}{8}\selectfont\color{red}#1}}
\DeclareRobustCommand{\rv}[1]{\textcolor{red}{\hypersetup{allcolors=red}#1}}
\title[The Ashkin--Teller polarization field at the parafermionic point]{The Ashkin--Teller polarization field\\ at the parafermionic point}
\hypersetup{pdftitle={The Ashkin--Teller polarization field at the parafermionic point}}

\author[H.-B.\ Chen]{Hong-Bin Chen}
\address[Hong-Bin Chen]{NYU-ECNU Institute of Mathematical Sciences, NYU Shanghai, China}
\email{\href{mailto:hongbin.chen@nyu.edu}{hongbin.chen@nyu.edu}}

\author[F.\ Kong]{Fanhao Kong}
\address[Fanhao Kong]{NYU-ECNU Institute of Mathematical Sciences, NYU Shanghai, China}
\email{\href{mailto:fk2601@nyu.edu}{fk2601@nyu.edu}}

\begin{document}
\begin{abstract}
We prove that the scaling limit of the full-plane Ashkin--Teller polarization field at the parafermionic point is the Wick cosine $\wickord{\cos(\Theta+\pi h)}$. Here $h$ is the whole-plane Gaussian free field modulo constants with covariance kernel $-(3\pi^2)^{-1}\log|x-y|$, and $\Theta$ is an independent uniform angle. Using the coupling between the Ashkin--Teller and six-vertex models, we write the lattice polarization as $\cos(\pi H_\delta)$, where the increments of $2H_\delta$ have the same law as those of the six-vertex height function. The Baxter--Kelland--Wu representation then expresses the polarization two-point function in terms of critical FK--Ising interface loops. We use convergence of the chordal interface to $\mathrm{SLE}_{16/3}$ to compute the limiting two-point function and convergence of the loop ensemble to $\mathrm{CLE}_{16/3}$ to estimate loop nesting. We also sketch proofs of the convergence of the full-plane complex polarization field to the imaginary Gaussian multiplicative chaos $\wickord{e^{\ii(\Theta+\pi h)}}$ and of the corresponding results in bounded simply connected domains.
\end{abstract}
\maketitle

\setcounter{tocdepth}{1}
\tableofcontents

\section{Introduction}
\label{sec:main}

On the critical Ashkin--Teller line, conformal field theory predicts a compactified free boson $\boldsymbol{\phi}$ of radius $\sqrt{\mathsf g}$ with the identification $\boldsymbol{\phi}\sim-\boldsymbol{\phi}$ \cite[Section~2]{PiccoSantachiara2010}. The product of the two Ising spins corresponds to $\cos(\boldsymbol{\phi}/\sqrt{\mathsf g})$ \cite[Sections~2.3 and~3.1]{DFSZ1987}. Either spin has predicted scaling dimension $1/8$, and their product has predicted dimension $1/(2\mathsf g)$ in the parametrization of \cite[(1.12)--(1.13)]{AHL2026}. At $\mathsf g=3$, this gives the polarization two-point exponent $1/3$. 

We prove that at this point the rescaled polarization on the square lattice converges in the full plane to the Wick cosine of a Gaussian free field with an independent uniform phase.

\subsection{Model and main result}

We study the symmetric Ashkin--Teller (AT) model on the square lattice $\delta\Z^2$. Its two spin configurations are $\sigma_\delta,\widetilde\sigma_\delta:\delta\Z^2\to\{-1,1\}$. Given the spins outside a finite set $\Lambda\subset\delta\Z^2$, the conditional law of the spins in $\Lambda$ is proportional to 
\begin{equation}
 \exp\sum_{\substack{uv:\,|u-v|=\delta\\\{u,v\}\cap\Lambda\ne\varnothing}}
 \big(\mathsf{J}(\sigma_\delta(u)\sigma_\delta(v)
 +\widetilde\sigma_\delta(u)\widetilde\sigma_\delta(v))
 +\mathsf{U}\sigma_\delta(u)\sigma_\delta(v)
 \widetilde\sigma_\delta(u)\widetilde\sigma_\delta(v)\big),
 \label{eq:AT-conditional-law}
\end{equation}
where each unoriented edge occurs once. 
On the self-dual line with $0<\mathsf J<\mathsf U$, D'Alimonte \cite[Theorem~4]{DAlimonte2026} proved the Barber--Baxter formula \cite{BarberBaxter1973,Baxter1976} for the spontaneous polarization.

For $\mathsf J\ge\mathsf U>0$, the critical line is given by the self-duality relation \cite[Theorem~3]{ADG2024}
\begin{equation}
 \sinh(2\mathsf J)=e^{-2\mathsf U}.
 \label{eq:AT-sinh}
\end{equation}
On the branch $\mathsf J\ge\mathsf U$, the parameter $\mathsf g$ is determined by $e^{4\mathsf U}=1-2\cos(\pi\mathsf g/4)$, with $4/3<\mathsf g\le4$ \cite[(1.13)]{AHL2026}. The segment $\mathsf U>0$ corresponds to $2<\mathsf g\le4$. We work at the Fateev--Zamolodchikov point \cite{FZ1982}, where
\begin{equation}
 \mathsf U:=\frac14\log(1+\sqrt2)\quad\text{and}\quad \mathsf J:=\frac12\operatorname{arsinh}(e^{-2\mathsf U}).
 \label{eq:AT-parameters}
\end{equation}
These couplings give $\mathsf g=3$. This point is also called \emph{parafermionic}, since the model is predicted to be described by the $\mathbb Z_4$ parafermionic conformal field theory~\cite[Section~II]{PiccoSantachiara2010}.

The polarization is the product $\tau_\delta(u):=\sigma_\delta(u)\widetilde\sigma_\delta(u)$. We take the full-plane AT spin law to be the spin marginal of the joint law $\mathbb P_\delta$ constructed in Lemma~\ref{lem:state-construction}. We write $\E_\delta$ for expectation under $\mathbb P_\delta$. For $u\in\delta\Z^2$, put $\square_\delta(u):=u+[0,\delta)^2$. For $z\in\R^2$, let $z^\delta$ be the unique vertex with $z\in\square_\delta(z^\delta)$. With $e_1=(1,0)$, set 
\begin{equation}
 \mathsf a_\delta:=\bigl(2\E_{\delta}[\tau_\delta(0)\tau_\delta(e_1^\delta)]\bigr)^{-1/2}.
 \label{eq:normalization}
\end{equation}

To describe the limit, let $\mathcal D_0:=\{f\in C_{\mathrm c}^\infty(\R^2;\R):\int f=0\}$. The centered whole-plane Gaussian free field (GFF) $h$ modulo constants is characterized by
\begin{equation}
 \E[\langle h,f\rangle\langle h,g\rangle]=\frac1{3\pi^2}\iint-\log|z-w|f(z)g(w)\dd z\dd w,
 \qquad f,g\in\mathcal D_0.
 \label{eq:GFF-covariance}
\end{equation}
Choose $\chi\in C_{\mathrm c}^\infty(\R^2;\R)$ with $\int\chi=1$ to fix a representative of $h$. Let $\Theta$ be uniform on $\mathbb T:=\R/(2\pi\Z)$ and independent of $h$. For the regularization, fix a nonnegative radial $\varphi\in C_{\mathrm c}^\infty(B_1(0))$ with $\int\varphi=1$, where $B_r(x)$ denotes the open disk of radius $r$ centered at $x$. Put
\begin{equation}
 \varphi_{\eps,x}:=\eps^{-2}\varphi((\cdot-x)/\eps),\quad
 S_\varphi:=\iint-\log|z-w|\varphi(z)\varphi(w)\dd z\dd w,\quad \mathsf r_\eps:=e^{\frac{1}{6} S_\varphi}\eps^{-1/6}.
 \label{eq:mollifier}
\end{equation}
The Wick cosine $\wickord{\cos(\Theta+\pi h)}$, denoted by $\Psi$, is the limit of the smooth fields
\begin{equation}
 \Psi_\eps(x):=\mathsf r_\eps\cos(\Theta+\pi \langle h,\varphi_{\eps,x}-\chi\rangle),
 \label{eq:continuum-regularization}
\end{equation}
in the sense that
\begin{equation}
 \lim_{\eps\to0}\E\|\zeta(\Psi_\eps-\Psi)\|_{\mathrm H^{-s}(\R^2)}^2=0,
 \qquad s>1/6,\quad \zeta\in C_{\mathrm c}^\infty(\R^2;\R).
 \label{eq:continuum-construction}
\end{equation}
Lemma~\ref{lem:continuum} proves existence and gives the covariance of $\Psi$. We use the Sobolev norm $\|v\|_{\mathrm H^{-s}}^2=\int_{\R^2}(1+|\xi|^2)^{-s}|\widehat v(\xi)|^2\dd\xi$, with $\widehat v(\xi)=(2\pi)^{-1}\int_{\R^2}e^{-\ii x\cdot\xi}v(x)\dd x$ on Schwartz functions. The seminorms $v\mapsto\|\zeta v\|_{\mathrm H^{-s}}$, for $\zeta\in C_{\mathrm c}^\infty(\R^2)$, define the topology of $\mathrm H^{-s}_{\loc}(\R^2)$. We write $\mathcal D'(\R^2)$ for the space of distributions, the continuous dual of $C_{\mathrm c}^\infty(\R^2)$. 

\begin{theorem}\label{thm:main}
As $\delta\to0$, the rescaled AT polarization field
\begin{equation}\label{e.AT_p_field}
 \mathsf a_\delta\delta^2\sum_{u\in\delta\Z^2}\tau_\delta(u)\boldsymbol{\delta}_u
\end{equation}
converges in law to $\Psi$ in $\mathcal D'(\R^2)$, where $\boldsymbol{\delta}_u$ is the Dirac mass at $u$. The corresponding piecewise-constant field $\Phi_\delta(z):=\mathsf a_\delta\tau_\delta(z^\delta)$ converges in law to $\Psi$ in $\mathrm H^{-s}_{\loc}(\R^2)$ for every $s>1/6$.
\end{theorem}

With the normalization \eqref{eq:normalization}, Theorem~\ref{thm:main} gives the full-plane counterpart of the polarization limit predicted in \cite[Conjecture~1.1]{AHL2026} at $\mathsf g=3$. In a Jordan domain, the conjecture predicts a Wick cosine for $+/+$ boundary conditions and a Wick sine for free/free boundary conditions, both of charge $1/\sqrt{\mathsf g}$ for a GFF with unit logarithmic covariance coefficient. Remark~\ref{rem:bounded-polarization} gives both limits at $\mathsf g=3$ on even approximations and their duals. To replace $\mathsf a_\delta$ by a constant times $\delta^{-1/6}$ as in \cite[(1.14)]{AHL2026}, one would also need $\lim_{\delta\to0}\delta^{1/6}\mathsf a_\delta\in(0,\infty)$. At $\mathsf g=2$, the polarization is the XOR of two independent Ising spins. The cosine limit follows from \cite{JSW}, and \cite[Theorem~8.1]{ASXOR2026} gives both limits. At $\mathsf g=4$, Potts color symmetry gives the polarization the law of a single spin. Its full-plane even multipoint functions are explicit, and its scaling limit has the law of a constant times a Wick cosine of charge $1/2$ \cite[Theorems~2.2 and~2.3]{CXPotts2026}. 

The proof starts with a coupling of the AT spins, their polarization, and a dual polarization, as in \cite[Sections~1.3 and~2.3]{AHL2026}. The two polarizations determine a height $H_\delta$. Its increments have the law of one half of the six-vertex height increments, so the convergence theorem of \cite[Theorem~2.8]{DCKLM} identifies its limit modulo constants as the GFF $h$. On primal vertices, $\tau_\delta=\cos(\pi H_\delta)$. This identity suggests the Wick cosine as the limit of the rescaled polarization. We now describe the coupling and state the joint convergence of the polarization, height, and phase in Theorem~\ref{thm:field}, from which Theorem~\ref{thm:main} follows.

\subsection{The height coupling and joint convergence}

\begin{figure}[htbp]
\centering
\ifcompiletikz%
\begin{tikzpicture}[x=1.15cm,y=1.15cm,font=\small,line cap=round,line join=round]
\definecolor{latprimal}{RGB}{0,92,158}
\definecolor{latdual}{RGB}{195,91,0}
\definecolor{latinc}{RGB}{0,115,91}
\begin{scope}[shift={(0,0)}]
\node at (1,2.7) {\textup{(a)} Primal and dual lattices};
\begin{scope}
\clip (-.25,-.25) rectangle (2.25,2.25);
\draw[latprimal!65,line width=.55pt] (0,-.25)--(0,2.25);
\draw[latprimal!65,line width=.55pt] (-.25,0)--(2.25,0);
\draw[latprimal!65,line width=.55pt] (1,-.25)--(1,2.25);
\draw[latprimal!65,line width=.55pt] (-.25,1)--(2.25,1);
\draw[latprimal!65,line width=.55pt] (2,-.25)--(2,2.25);
\draw[latprimal!65,line width=.55pt] (-.25,2)--(2.25,2);
\draw[latdual!80,dash pattern=on 2pt off 1.5pt,line width=.55pt] (0.5,-.25)--(0.5,2.25);
\draw[latdual!80,dash pattern=on 2pt off 1.5pt,line width=.55pt] (-.25,0.5)--(2.25,0.5);
\draw[latdual!80,dash pattern=on 2pt off 1.5pt,line width=.55pt] (1.5,-.25)--(1.5,2.25);
\draw[latdual!80,dash pattern=on 2pt off 1.5pt,line width=.55pt] (-.25,1.5)--(2.25,1.5);
\end{scope}
\fill[latprimal] (0,0) circle (1.9pt);
\fill[latprimal] (0,1) circle (1.9pt);
\fill[latprimal] (0,2) circle (1.9pt);
\fill[latprimal] (1,0) circle (1.9pt);
\fill[latprimal] (1,1) circle (1.9pt);
\fill[latprimal] (1,2) circle (1.9pt);
\fill[latprimal] (2,0) circle (1.9pt);
\fill[latprimal] (2,1) circle (1.9pt);
\fill[latprimal] (2,2) circle (1.9pt);
\draw[latdual,fill=white,line width=.9pt] (0.5,0.5) circle (2pt);
\draw[latdual,fill=white,line width=.9pt] (0.5,1.5) circle (2pt);
\draw[latdual,fill=white,line width=.9pt] (1.5,0.5) circle (2pt);
\draw[latdual,fill=white,line width=.9pt] (1.5,1.5) circle (2pt);
\fill[black] (1.5,1) circle (1.5pt);
\node[latprimal,anchor=east,inner sep=1pt] at (.90,1) {$u$};
\node[latdual,anchor=south,inner sep=1pt] at (1.5,1.61) {$v$};
\node[anchor=north,inner sep=1pt] at (1.5,.90) {$z$};
\end{scope}
\begin{scope}[shift={(3.8,0)}]
\node at (1,2.7) {\textup{(b)} Medial lattice};
\begin{scope}
\clip (-.25,-.25) rectangle (2.25,2.25);
\fill[latprimal!12] (.5,1)--(1,1.5)--(1.5,1)--(1,.5)--cycle;
\fill[latdual!13] (1,1.5)--(1.5,2)--(2,1.5)--(1.5,1)--cycle;
\draw[black!70,line width=.6pt] (-1,-0.5)--(-0.5,0);
\draw[black!70,line width=.6pt] (-1,-0.5)--(-0.5,-1);
\draw[black!70,line width=.6pt] (-1,0.5)--(-0.5,1);
\draw[black!70,line width=.6pt] (-1,0.5)--(-0.5,0);
\draw[black!70,line width=.6pt] (-1,1.5)--(-0.5,2);
\draw[black!70,line width=.6pt] (-1,1.5)--(-0.5,1);
\draw[black!70,line width=.6pt] (-1,2.5)--(-0.5,3);
\draw[black!70,line width=.6pt] (-1,2.5)--(-0.5,2);
\draw[black!70,line width=.6pt] (-1,3.5)--(-0.5,3);
\draw[black!70,line width=.6pt] (-0.5,-1)--(0,-0.5);
\draw[black!70,line width=.6pt] (-0.5,0)--(0,0.5);
\draw[black!70,line width=.6pt] (-0.5,0)--(0,-0.5);
\draw[black!70,line width=.6pt] (-0.5,1)--(0,1.5);
\draw[black!70,line width=.6pt] (-0.5,1)--(0,0.5);
\draw[black!70,line width=.6pt] (-0.5,2)--(0,2.5);
\draw[black!70,line width=.6pt] (-0.5,2)--(0,1.5);
\draw[black!70,line width=.6pt] (-0.5,3)--(0,3.5);
\draw[black!70,line width=.6pt] (-0.5,3)--(0,2.5);
\draw[black!70,line width=.6pt] (0,-0.5)--(0.5,0);
\draw[black!70,line width=.6pt] (0,-0.5)--(0.5,-1);
\draw[black!70,line width=.6pt] (0,0.5)--(0.5,1);
\draw[black!70,line width=.6pt] (0,0.5)--(0.5,0);
\draw[black!70,line width=.6pt] (0,1.5)--(0.5,2);
\draw[black!70,line width=.6pt] (0,1.5)--(0.5,1);
\draw[black!70,line width=.6pt] (0,2.5)--(0.5,3);
\draw[black!70,line width=.6pt] (0,2.5)--(0.5,2);
\draw[black!70,line width=.6pt] (0,3.5)--(0.5,3);
\draw[black!70,line width=.6pt] (0.5,-1)--(1,-0.5);
\draw[black!70,line width=.6pt] (0.5,0)--(1,0.5);
\draw[black!70,line width=.6pt] (0.5,0)--(1,-0.5);
\draw[black!70,line width=.6pt] (0.5,1)--(1,1.5);
\draw[black!70,line width=.6pt] (0.5,1)--(1,0.5);
\draw[black!70,line width=.6pt] (0.5,2)--(1,2.5);
\draw[black!70,line width=.6pt] (0.5,2)--(1,1.5);
\draw[black!70,line width=.6pt] (0.5,3)--(1,3.5);
\draw[black!70,line width=.6pt] (0.5,3)--(1,2.5);
\draw[black!70,line width=.6pt] (1,-0.5)--(1.5,0);
\draw[black!70,line width=.6pt] (1,-0.5)--(1.5,-1);
\draw[black!70,line width=.6pt] (1,0.5)--(1.5,1);
\draw[black!70,line width=.6pt] (1,0.5)--(1.5,0);
\draw[black!70,line width=.6pt] (1,1.5)--(1.5,2);
\draw[black!70,line width=.6pt] (1,1.5)--(1.5,1);
\draw[black!70,line width=.6pt] (1,2.5)--(1.5,3);
\draw[black!70,line width=.6pt] (1,2.5)--(1.5,2);
\draw[black!70,line width=.6pt] (1,3.5)--(1.5,3);
\draw[black!70,line width=.6pt] (1.5,-1)--(2,-0.5);
\draw[black!70,line width=.6pt] (1.5,0)--(2,0.5);
\draw[black!70,line width=.6pt] (1.5,0)--(2,-0.5);
\draw[black!70,line width=.6pt] (1.5,1)--(2,1.5);
\draw[black!70,line width=.6pt] (1.5,1)--(2,0.5);
\draw[black!70,line width=.6pt] (1.5,2)--(2,2.5);
\draw[black!70,line width=.6pt] (1.5,2)--(2,1.5);
\draw[black!70,line width=.6pt] (1.5,3)--(2,3.5);
\draw[black!70,line width=.6pt] (1.5,3)--(2,2.5);
\draw[black!70,line width=.6pt] (2,-0.5)--(2.5,0);
\draw[black!70,line width=.6pt] (2,-0.5)--(2.5,-1);
\draw[black!70,line width=.6pt] (2,0.5)--(2.5,1);
\draw[black!70,line width=.6pt] (2,0.5)--(2.5,0);
\draw[black!70,line width=.6pt] (2,1.5)--(2.5,2);
\draw[black!70,line width=.6pt] (2,1.5)--(2.5,1);
\draw[black!70,line width=.6pt] (2,2.5)--(2.5,3);
\draw[black!70,line width=.6pt] (2,2.5)--(2.5,2);
\draw[black!70,line width=.6pt] (2,3.5)--(2.5,3);
\draw[black!70,line width=.6pt] (2.5,-1)--(3,-0.5);
\draw[black!70,line width=.6pt] (2.5,0)--(3,0.5);
\draw[black!70,line width=.6pt] (2.5,0)--(3,-0.5);
\draw[black!70,line width=.6pt] (2.5,1)--(3,1.5);
\draw[black!70,line width=.6pt] (2.5,1)--(3,0.5);
\draw[black!70,line width=.6pt] (2.5,2)--(3,2.5);
\draw[black!70,line width=.6pt] (2.5,2)--(3,1.5);
\draw[black!70,line width=.6pt] (2.5,3)--(3,3.5);
\draw[black!70,line width=.6pt] (2.5,3)--(3,2.5);
\draw[black!70,line width=.6pt] (3,-0.5)--(3.5,0);
\draw[black!70,line width=.6pt] (3,-0.5)--(3.5,-1);
\draw[black!70,line width=.6pt] (3,0.5)--(3.5,1);
\draw[black!70,line width=.6pt] (3,0.5)--(3.5,0);
\draw[black!70,line width=.6pt] (3,1.5)--(3.5,2);
\draw[black!70,line width=.6pt] (3,1.5)--(3.5,1);
\draw[black!70,line width=.6pt] (3,2.5)--(3.5,3);
\draw[black!70,line width=.6pt] (3,2.5)--(3.5,2);
\draw[black!70,line width=.6pt] (3,3.5)--(3.5,3);
\end{scope}
\fill[latprimal] (0,0) circle (1.9pt);
\fill[latprimal] (0,1) circle (1.9pt);
\fill[latprimal] (0,2) circle (1.9pt);
\fill[latprimal] (1,0) circle (1.9pt);
\fill[latprimal] (1,1) circle (1.9pt);
\fill[latprimal] (1,2) circle (1.9pt);
\fill[latprimal] (2,0) circle (1.9pt);
\fill[latprimal] (2,1) circle (1.9pt);
\fill[latprimal] (2,2) circle (1.9pt);
\draw[latdual,fill=white,line width=.9pt] (0.5,0.5) circle (2pt);
\draw[latdual,fill=white,line width=.9pt] (0.5,1.5) circle (2pt);
\draw[latdual,fill=white,line width=.9pt] (1.5,0.5) circle (2pt);
\draw[latdual,fill=white,line width=.9pt] (1.5,1.5) circle (2pt);
\fill[black] (0,0.5) circle (1.35pt);
\fill[black] (0,1.5) circle (1.35pt);
\fill[black] (0.5,0) circle (1.35pt);
\fill[black] (0.5,1) circle (1.35pt);
\fill[black] (0.5,2) circle (1.35pt);
\fill[black] (1,0.5) circle (1.35pt);
\fill[black] (1,1.5) circle (1.35pt);
\fill[black] (1.5,0) circle (1.35pt);
\fill[black] (1.5,1) circle (1.35pt);
\fill[black] (1.5,2) circle (1.35pt);
\fill[black] (2,0.5) circle (1.35pt);
\fill[black] (2,1.5) circle (1.35pt);
\node[latprimal,anchor=east,inner sep=1pt] at (.90,1) {$u$};
\node[latdual,anchor=south,inner sep=1pt] at (1.5,1.61) {$v$};
\node[anchor=north,inner sep=1pt] at (1.5,.90) {$z$};
\end{scope}
\begin{scope}[shift={(7.6,0)}]
\node at (1,2.7) {\textup{(c)} Incidence lattice};
\begin{scope}
\clip (-.25,-.25) rectangle (2.25,2.25);
\fill[latinc!12] (1,1)--(1.5,1.5)--(2,1)--(1.5,.5)--cycle;
\draw[black!35,line width=.5pt] (-1,-1)--(-1.5,-1.5);
\draw[black!35,line width=.5pt] (-1,-1)--(-1.5,-0.5);
\draw[black!35,line width=.5pt] (-1,-1)--(-0.5,-1.5);
\draw[black!35,line width=.5pt] (-1,-1)--(-0.5,-0.5);
\draw[black!35,line width=.5pt] (-1,0)--(-1.5,-0.5);
\draw[black!35,line width=.5pt] (-1,0)--(-1.5,0.5);
\draw[black!35,line width=.5pt] (-1,0)--(-0.5,-0.5);
\draw[black!35,line width=.5pt] (-1,0)--(-0.5,0.5);
\draw[black!35,line width=.5pt] (-1,1)--(-1.5,0.5);
\draw[black!35,line width=.5pt] (-1,1)--(-1.5,1.5);
\draw[black!35,line width=.5pt] (-1,1)--(-0.5,0.5);
\draw[black!35,line width=.5pt] (-1,1)--(-0.5,1.5);
\draw[black!35,line width=.5pt] (-1,2)--(-1.5,1.5);
\draw[black!35,line width=.5pt] (-1,2)--(-1.5,2.5);
\draw[black!35,line width=.5pt] (-1,2)--(-0.5,1.5);
\draw[black!35,line width=.5pt] (-1,2)--(-0.5,2.5);
\draw[black!35,line width=.5pt] (-1,3)--(-1.5,2.5);
\draw[black!35,line width=.5pt] (-1,3)--(-1.5,3.5);
\draw[black!35,line width=.5pt] (-1,3)--(-0.5,2.5);
\draw[black!35,line width=.5pt] (-1,3)--(-0.5,3.5);
\draw[black!35,line width=.5pt] (0,-1)--(-0.5,-1.5);
\draw[black!35,line width=.5pt] (0,-1)--(-0.5,-0.5);
\draw[black!35,line width=.5pt] (0,-1)--(0.5,-1.5);
\draw[black!35,line width=.5pt] (0,-1)--(0.5,-0.5);
\draw[black!35,line width=.5pt] (0,0)--(-0.5,-0.5);
\draw[black!35,line width=.5pt] (0,0)--(-0.5,0.5);
\draw[black!35,line width=.5pt] (0,0)--(0.5,-0.5);
\draw[black!35,line width=.5pt] (0,0)--(0.5,0.5);
\draw[black!35,line width=.5pt] (0,1)--(-0.5,0.5);
\draw[black!35,line width=.5pt] (0,1)--(-0.5,1.5);
\draw[black!35,line width=.5pt] (0,1)--(0.5,0.5);
\draw[black!35,line width=.5pt] (0,1)--(0.5,1.5);
\draw[black!35,line width=.5pt] (0,2)--(-0.5,1.5);
\draw[black!35,line width=.5pt] (0,2)--(-0.5,2.5);
\draw[black!35,line width=.5pt] (0,2)--(0.5,1.5);
\draw[black!35,line width=.5pt] (0,2)--(0.5,2.5);
\draw[black!35,line width=.5pt] (0,3)--(-0.5,2.5);
\draw[black!35,line width=.5pt] (0,3)--(-0.5,3.5);
\draw[black!35,line width=.5pt] (0,3)--(0.5,2.5);
\draw[black!35,line width=.5pt] (0,3)--(0.5,3.5);
\draw[black!35,line width=.5pt] (1,-1)--(0.5,-1.5);
\draw[black!35,line width=.5pt] (1,-1)--(0.5,-0.5);
\draw[black!35,line width=.5pt] (1,-1)--(1.5,-1.5);
\draw[black!35,line width=.5pt] (1,-1)--(1.5,-0.5);
\draw[black!35,line width=.5pt] (1,0)--(0.5,-0.5);
\draw[black!35,line width=.5pt] (1,0)--(0.5,0.5);
\draw[black!35,line width=.5pt] (1,0)--(1.5,-0.5);
\draw[black!35,line width=.5pt] (1,0)--(1.5,0.5);
\draw[black!35,line width=.5pt] (1,1)--(0.5,0.5);
\draw[black!35,line width=.5pt] (1,1)--(0.5,1.5);
\draw[black!35,line width=.5pt] (1,1)--(1.5,0.5);
\draw[black!35,line width=.5pt] (1,1)--(1.5,1.5);
\draw[black!35,line width=.5pt] (1,2)--(0.5,1.5);
\draw[black!35,line width=.5pt] (1,2)--(0.5,2.5);
\draw[black!35,line width=.5pt] (1,2)--(1.5,1.5);
\draw[black!35,line width=.5pt] (1,2)--(1.5,2.5);
\draw[black!35,line width=.5pt] (1,3)--(0.5,2.5);
\draw[black!35,line width=.5pt] (1,3)--(0.5,3.5);
\draw[black!35,line width=.5pt] (1,3)--(1.5,2.5);
\draw[black!35,line width=.5pt] (1,3)--(1.5,3.5);
\draw[black!35,line width=.5pt] (2,-1)--(1.5,-1.5);
\draw[black!35,line width=.5pt] (2,-1)--(1.5,-0.5);
\draw[black!35,line width=.5pt] (2,-1)--(2.5,-1.5);
\draw[black!35,line width=.5pt] (2,-1)--(2.5,-0.5);
\draw[black!35,line width=.5pt] (2,0)--(1.5,-0.5);
\draw[black!35,line width=.5pt] (2,0)--(1.5,0.5);
\draw[black!35,line width=.5pt] (2,0)--(2.5,-0.5);
\draw[black!35,line width=.5pt] (2,0)--(2.5,0.5);
\draw[black!35,line width=.5pt] (2,1)--(1.5,0.5);
\draw[black!35,line width=.5pt] (2,1)--(1.5,1.5);
\draw[black!35,line width=.5pt] (2,1)--(2.5,0.5);
\draw[black!35,line width=.5pt] (2,1)--(2.5,1.5);
\draw[black!35,line width=.5pt] (2,2)--(1.5,1.5);
\draw[black!35,line width=.5pt] (2,2)--(1.5,2.5);
\draw[black!35,line width=.5pt] (2,2)--(2.5,1.5);
\draw[black!35,line width=.5pt] (2,2)--(2.5,2.5);
\draw[black!35,line width=.5pt] (2,3)--(1.5,2.5);
\draw[black!35,line width=.5pt] (2,3)--(1.5,3.5);
\draw[black!35,line width=.5pt] (2,3)--(2.5,2.5);
\draw[black!35,line width=.5pt] (2,3)--(2.5,3.5);
\draw[black!35,line width=.5pt] (3,-1)--(2.5,-1.5);
\draw[black!35,line width=.5pt] (3,-1)--(2.5,-0.5);
\draw[black!35,line width=.5pt] (3,-1)--(3.5,-1.5);
\draw[black!35,line width=.5pt] (3,-1)--(3.5,-0.5);
\draw[black!35,line width=.5pt] (3,0)--(2.5,-0.5);
\draw[black!35,line width=.5pt] (3,0)--(2.5,0.5);
\draw[black!35,line width=.5pt] (3,0)--(3.5,-0.5);
\draw[black!35,line width=.5pt] (3,0)--(3.5,0.5);
\draw[black!35,line width=.5pt] (3,1)--(2.5,0.5);
\draw[black!35,line width=.5pt] (3,1)--(2.5,1.5);
\draw[black!35,line width=.5pt] (3,1)--(3.5,0.5);
\draw[black!35,line width=.5pt] (3,1)--(3.5,1.5);
\draw[black!35,line width=.5pt] (3,2)--(2.5,1.5);
\draw[black!35,line width=.5pt] (3,2)--(2.5,2.5);
\draw[black!35,line width=.5pt] (3,2)--(3.5,1.5);
\draw[black!35,line width=.5pt] (3,2)--(3.5,2.5);
\draw[black!35,line width=.5pt] (3,3)--(2.5,2.5);
\draw[black!35,line width=.5pt] (3,3)--(2.5,3.5);
\draw[black!35,line width=.5pt] (3,3)--(3.5,2.5);
\draw[black!35,line width=.5pt] (3,3)--(3.5,3.5);
\draw[latinc,line width=1pt] (1,1)--(1.5,1.5)--(2,1)--(1.5,.5)--cycle;
\end{scope}
\fill[latprimal] (0,0) circle (1.9pt);
\fill[latprimal] (0,1) circle (1.9pt);
\fill[latprimal] (0,2) circle (1.9pt);
\fill[latprimal] (1,0) circle (1.9pt);
\fill[latprimal] (1,1) circle (1.9pt);
\fill[latprimal] (1,2) circle (1.9pt);
\fill[latprimal] (2,0) circle (1.9pt);
\fill[latprimal] (2,1) circle (1.9pt);
\fill[latprimal] (2,2) circle (1.9pt);
\draw[latdual,fill=white,line width=.9pt] (0.5,0.5) circle (2pt);
\draw[latdual,fill=white,line width=.9pt] (0.5,1.5) circle (2pt);
\draw[latdual,fill=white,line width=.9pt] (1.5,0.5) circle (2pt);
\draw[latdual,fill=white,line width=.9pt] (1.5,1.5) circle (2pt);
\fill[black] (1.5,1) circle (1.5pt);
\node[latprimal,anchor=east,inner sep=1pt] at (.90,1) {$u$};
\node[latdual,anchor=south,inner sep=1pt] at (1.5,1.61) {$v$};
\node[anchor=north,inner sep=1pt] at (1.5,.90) {$z$};
\end{scope}
\node at (1,-.7) {\textcolor{latprimal}{$\delta\Z^2$}\quad\textcolor{latdual}{$\delta\Z^{2,*}$}};
\node at (4.8,-.7) {$\delta\Z^{2,\times}$};
\node at (8.6,-.7) {$\delta\Z^{2,\tssquare}$};
\end{tikzpicture}%
\else%
\tikzplaceholder{349.8919pt}{126.46597pt}%
\fi
\caption{The same lattice region in three representations. Blue filled vertices are primal, orange open vertices are dual, and black vertices are medial. %\textup{(a)} Primal edges and dashed dual edges cross at medial vertices. \textup{(b)} The medial lattice has faces centered at primal or dual vertices, with the faces of $u$ and $v$ shaded. \textup{(c)} The incidence lattice joins primal and dual vertices across shared medial edges. Its shaded elementary square is centered at the medial vertex $z$.
}
\label{fig:lattice-conventions}
\end{figure}
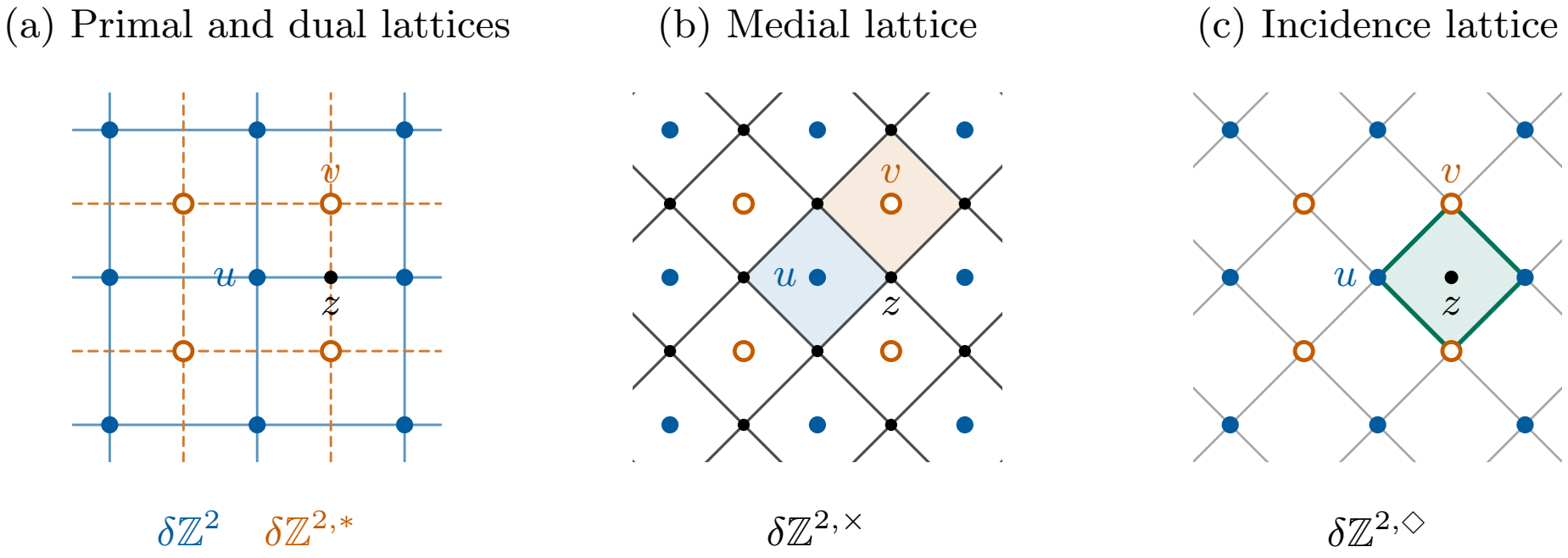

The dual, medial, and incidence lattices associated with the primal lattice $\Z^2$ have respective vertex sets 
\begin{equation}
 \Z^{2,*}:=\Z^2+(1/2,1/2),\qquad\Z^{2,\times}:=\bigl(\Z^2+(1/2,0)\bigr)\cup\bigl(\Z^2+(0,1/2)\bigr),\qquad \Z^{2,\tssquare}:=\Z^2\cup\Z^{2,*}.
 \label{eq:medial-lattice}
\end{equation}
We identify each medial face with its center in $\Z^{2,\tssquare}$. The incidence lattice joins the centers of faces sharing a medial edge, as in Figure~\ref{fig:lattice-conventions}.

\smallskip\textbf{The primal and dual polarizations.}
Let $\partial D$ be a finite simple circuit in the square lattice $\delta\Z^2$, and denote by $D$ the closed bounded region it encloses. An \textbf{even domain} consists of this circuit together with the primal graph $(V_D,E_D)$ and the dual graph $(V_D^*,E_D^*)$, each containing precisely the vertices and edges of its respective lattice that lie entirely in $D$ (as in \cite[Definition~14.2]{DCKLM}). A primal edge $uv\in E_D$ and a dual edge $u^* v^*\in E_D^*$ form a \textbf{crossing pair} if their straight line segments intersect at their common midpoint. For $\tau:V_D\to\{-1,1\}$ and $\tau^*:V_D^*\to\{-1,1\}$, write $\tau\perp\tau^*$ when
\begin{equation}
 (\tau(u)-\tau(v))(\tau^*(u^*)-\tau^*(v^*))=0
 \quad\text{for every crossing pair }uv\in E_D,\ u^* v^*\in E_D^*.
 \label{eq:spin-compatibility}
\end{equation}
For a finite edge set $E$ and a spin configuration $\tau$, write $N_E(\tau):=\#\{uv\in E:\tau(u)\ne\tau(v)\}$. Define
\begin{equation}
 \mu_D^+(\tau,\tau^*):=\frac{\1_{\{\tau|_{\partial D}=+1,\,\tau\perp\tau^*\}}}{Z_D^+}\,\mathsf c^{-N_{E_D}(\tau)-N_{E_D^*}(\tau^*)}, \qquad\text{with}\quad \mathsf c:=\sqrt{2+\sqrt2},
 \label{eq:finite-spin-law}
\end{equation}
where $Z_D^+$ is the normalizing constant. This is the spin marginal in \cite[(236)]{DCKLM}, written in terms of disagreements. For any sequence of even domains $(D_n)$ eventually containing every fixed disk, \cite[Theorem~17.1, (306)]{DCKLM} gives the local weak limit
\begin{equation}
 \mu_\delta:=\lim_{n\to\infty}\mu_{D_n}^+
 \label{eq:full-plane-spin-law}
\end{equation}
independently of the exhaustion, so $\mu_\delta$ is stationary under $\delta\Z^2$ translations. Each finite law is invariant under a global dual-spin flip. A global primal-spin flip changes the boundary value from $+1$ to $-1$, and the same theorem identifies the full-plane limits for the two boundary signs. Thus $\mu_\delta$ is invariant under either global spin flip.

\smallskip\textbf{The height function from the polarizations.}
Let $\tau_\delta:\delta\Z^2\to\{-1,1\}$ and $\tau_\delta^*:\delta\Z^{2,*}\to\{-1,1\}$ satisfy $\tau_\delta\perp\tau_\delta^*$.
Fix $u_0\in\delta\Z^2$ and set $H_\delta(u_0):=(1-\tau_\delta(u_0))/2$. We construct $H_\delta$ by summing increments along paths in the incidence lattice from $u_0$. Following \cite[Section~1.2, (1.5)]{LisSpins} with heights divided by two, set
\begin{equation}
 H_\delta(v^*)-H_\delta(u):=\frac12\tau_\delta(u)\tau_\delta^*(v^*)
 \quad\text{whenever }u\in\delta\Z^2\text{ is incident to }v^*\in\delta\Z^{2,*}.
 \label{eq:height-incidence-increment}
\end{equation}
Around each elementary square $(u,v^*,v,u^*)$, the increments sum to $\tfrac12(\tau_\delta(u)-\tau_\delta(v))(\tau_\delta^*(v^*)-\tau_\delta^*(u^*))=0$ because $\tau_\delta\perp\tau_\delta^*$. Since the elementary squares generate all finite cycles, the sum is independent of the path. 
The increments give integer heights on $\delta\Z^2$ and half-integer heights on $\delta\Z^{2,*}$. The initial value satisfies $\cos(\pi H_\delta(u_0))=\tau_\delta(u_0)$. On each incident pair, \eqref{eq:height-incidence-increment} gives
\begin{equation*}
 \sin(\pi H_\delta(v^*))=\cos(\pi H_\delta(u))\,\tau_\delta(u)\tau_\delta^*(v^*),\qquad
 \cos(\pi H_\delta(u))=\sin(\pi H_\delta(v^*))\,\tau_\delta(u)\tau_\delta^*(v^*).
\end{equation*}
Starting at $u_0$, these identities prove by induction (see Step~2 of Appendix~\ref{s.appendix}) along any incidence path that
\begin{equation}
 \tau_\delta(u)=\cos(\pi H_\delta(u))\quad\text{and}\quad\tau_\delta^*(v^*)=\sin(\pi H_\delta(v^*)),
 \qquad u\in\delta\Z^2,\quad v^*\in\delta\Z^{2,*}.
 \label{eq:spin-height}
\end{equation}
Changing $u_0$ adds a constant in $2\Z$ by \eqref{eq:spin-height}. Under $\mu_\delta$, the resulting height modulo $2\Z$ is stationary under $\delta\Z^2$ translations.

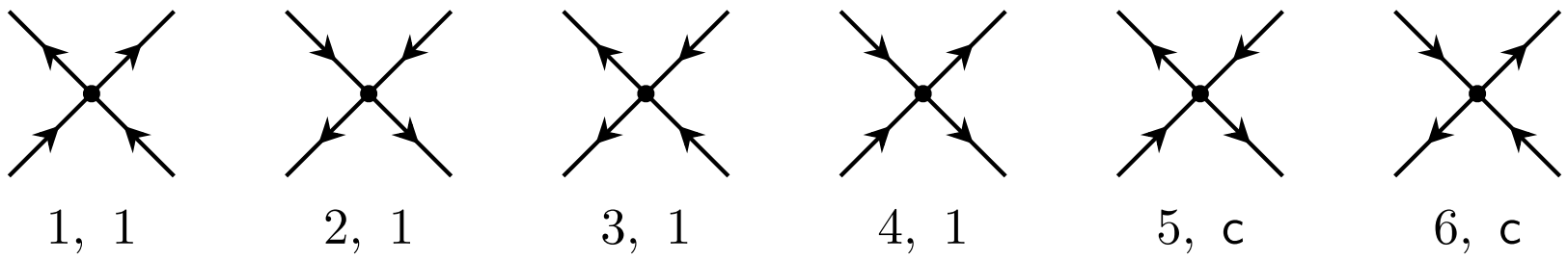
\begin{figure}[htbp]
\centering
\ifcompiletikz%
\begin{tikzpicture}[
  sixv edge/.style={
    line width=.8pt,
    postaction={decorate},
    decoration={markings,mark=at position .5 with {\pgftransformxshift{2.5pt}\arrow{Stealth[length=5pt,width=5pt]}}}
  }]
% DCKLM Figure 1, in the order east/north/west/south.
% A value 1 denotes an incoming arrow before the 45-degree rotation.
\foreach \type/\east/\north/\west/\south/\weight in {
  1/0/0/1/1/1,
  2/1/1/0/0/1,
  3/1/0/0/1/1,
  4/0/1/1/0/1,
  5/1/0/1/0/\mathsf c,
  6/0/1/0/1/\mathsf c
}{
  \begin{scope}[shift={({(\type-1)*1.9},0)}]
    \begin{scope}[rotate=45]
      \foreach \angle/\incoming in {0/\east,90/\north,180/\west,270/\south}{
        \ifnum\incoming=1
          \draw[sixv edge] (\angle:.8)--(0,0);
        \else
          \draw[sixv edge] (0,0)--(\angle:.8);
        \fi
      }
      \fill (0,0) circle[radius=1.7pt];
    \end{scope}
    \node at (0,-.95) {$\type,\ \weight$};
  \end{scope}
}
\end{tikzpicture}%
\else%
\tikzplaceholder{303.29091pt}{51.0528pt}%
\fi
\caption{The six local configurations, labelled by their type and weight.}
\label{fig:six-vertex-types}
\end{figure}

\smallskip\textbf{The six-vertex model.}
A six-vertex configuration $\omega^{\mathrm{6V}}$ assigns an orientation to each medial edge and satisfies the \textbf{ice rule}, meaning that every vertex has exactly two incoming and two outgoing edges, as in Figure~\ref{fig:six-vertex-types}. For $\mathsf c$ in~\eqref{eq:finite-spin-law}, the weight at each $z\in\delta\Z^{2,\times}$ is
\begin{equation}
 \mathsf w_z(\omega^{\mathrm{6V}}):=\begin{cases}\mathsf c,&\text{the two incoming edges at $z$ are opposite},\\1,&\text{the two incoming edges at $z$ are adjacent}.\end{cases}
 \label{eq:six-vertex-weights}
\end{equation}

On a finite periodic square grid, the probability of $\omega^{\mathrm{6V}}$ is proportional to $\prod_z \mathsf w_z(\omega^{\mathrm{6V}})$, among configurations satisfying the ice rule. Let $\nu_\delta^{\mathrm{6V}}$ be the local weak limit, as $n\to\infty$, of these laws on the $(2n)\times(2n)$ periodic quotients of $\delta\Z^{2,\times}$. Since $\sqrt3\le\mathsf c\le2$, \cite[Theorem~1.1]{LisDeloc} gives this limit on periodic squares. The limiting law is ergodic and invariant under arrow reversal, so its mean height increment in each lattice direction is zero.

\smallskip\textbf{The six-vertex height function.}
Write $x\sim x'$ for $x,x'\in\delta\Z^{2,\tssquare}$ when $xx'$ is an edge of the incidence lattice. For $f:\delta\Z^{2,\tssquare}\to\R$, define its \textbf{discrete gradient} on ordered adjacent pairs by
\begin{equation}
 \nabla f(x,x'):=f(x')-f(x),\qquad x,x'\in\delta\Z^{2,\tssquare},\quad x\sim x'.
 \label{eq:discrete-height-gradient}
\end{equation}
For each arrow, let $x_L$ and $x_R$ be the adjacent faces on its left and right. A full-plane arrow configuration $\omega^{\mathrm{6V}}$ determines an integer height $\mathsf H^{\mathrm{6V}}:\delta\Z^{2,\tssquare}\to\Z$ by the convention 
\begin{equation}
 \mathsf H^{\mathrm{6V}}(x_L)-\mathsf H^{\mathrm{6V}}(x_R)=1.
 \label{eq:six-vertex-height}
\end{equation}
The ice rule makes these increments sum to zero around every medial vertex, so they integrate to a height on the plane. We choose $\mathsf H^{\mathrm{6V}}$ even on $\delta\Z^2$ and odd on $\delta\Z^{2,*}$. It is then determined up to an additive element of $2\Z$. Conversely, its gradient determines the arrows through \eqref{eq:six-vertex-height}. This is the convention of \cite[Definition~2.3]{DCKLM}. Under $\nu_\delta^{\mathrm{6V}}$, $\mathsf H^{\mathrm{6V}}$ denotes the corresponding random height.

The next lemma constructs the full-plane AT spin law used in Theorem~\ref{thm:main} and identifies the increments of twice the polarization height with those of the six-vertex height.

\begin{lemma}\label{lem:state-construction}
There exists a translation-invariant joint law $\mathbb P_\delta$ of $(\sigma_\delta,\widetilde\sigma_\delta,\tau_\delta,\tau_\delta^*)$ with the following properties. 
\begin{enumerate}
\renewcommand{\theenumi}{\roman{enumi}}
\renewcommand{\labelenumi}{(\theenumi)}
\item\label{item:state-pair} The pair $(\tau_\delta,\tau_\delta^*)$ has law $\mu_\delta$ as in~\eqref{eq:full-plane-spin-law}, and $\sigma_\delta\widetilde\sigma_\delta=\tau_\delta$ almost surely.
\item\label{item:state-AT} The marginal law of $(\sigma_\delta,\widetilde\sigma_\delta)$ satisfies \eqref{eq:AT-conditional-law} and is invariant under a global sign change of either spin configuration.

\item\label{item:state-six-vertex} For every fixed $x_0\in\delta\Z^{2,\tssquare}$, the following random vectors, indexed by $x\in\delta\Z^{2,\tssquare}$, have the same law under $\mathbb P_\delta$ and $\nu_\delta^{\mathrm{6V}}$, respectively,
\begin{equation}
 \bigl(2H_\delta(x)-2H_\delta(x_0)\bigr)_x\stackrel{\mathrm d}{=}\bigl(\mathsf H^{\mathrm{6V}}(x)-\mathsf H^{\mathrm{6V}}(x_0)\bigr)_x.
 \label{eq:anchored-height-law}
\end{equation}
The law of $\nabla H_\delta$ is invariant under all translations by $b\in\delta\Z^{2,\tssquare}$.
For every incident $u\in\delta\Z^2$ and $v^*\in\delta\Z^{2,*}$, we have $\nabla(2H_\delta)(u,v^*)=\tau_\delta(u)\tau_\delta^*(v^*)\in\{-1,1\}$ almost surely under $\mathbb P_\delta$. 
\end{enumerate}
\end{lemma}

Equation~(1.5) of \cite{LisSpins} gives the height increments from the two polarizations. For parts \textup{(\ref{item:state-pair})} and \textup{(\ref{item:state-AT})}, we identify the primal marginal of \eqref{eq:finite-spin-law} with the AT polarization law before passing to the full plane. For part \textup{(\ref{item:state-six-vertex})}, we check the vertex weights and apply \cite[Lemma~18.7(iii)]{DCKLM} to identify the full-plane arrow law. The proof of this lemma is in Appendix~\ref{s.appendix}.

Choose a representative of $H_\delta$ modulo $2\Z$. For each $x\in\delta\Z^{2,\tssquare}$ set 
\begin{align}\label{e.tsquare_delta(x)=}
    \tsquare_\delta(x):=\{x+z:-\delta/2\le z_1+z_2<\delta/2,\ -\delta/2\le z_1-z_2<\delta/2\}.
\end{align}
Namely, $\tsquare_\delta(x)$ is the half-open medial face with center $x$.
For each $z\in\R^2$, let $z^{\tssquare,\delta}$ be the unique point of $\delta\Z^{2,\tssquare}$ satisfying $z \in \tsquare_\delta(z^{\tssquare,\delta})$.
Recall $z^\delta$ above~\eqref{eq:normalization}.
Under $\mathbb P_\delta$ of Lemma~\ref{lem:state-construction}, define the piecewise constant height function $H_\delta^{\tssquare}:\R^2\to\frac{1}{2}\Z$, the polarization field $\Phi_\delta:\R^2\to\R$, and the $\mathbb T$-valued phase $\Theta_\delta$ by
\begin{equation}
 H_\delta^{\tssquare}(z) := H_\delta(z^{\tssquare,\delta}),\qquad\Phi_\delta(z):=\mathsf a_\delta\tau_\delta(z^\delta),\qquad\text{and}\qquad\Theta_\delta:=\pi\langle H_\delta^{\tssquare},\chi\rangle\quad (\bmod 2\pi).
 \label{eq:lattice-phase}
\end{equation}
Since $\int\chi=1$, the phase $\Theta_\delta$ is independent of the chosen representative. For the height coordinate we take the class modulo real constants, represented by $H_\delta^{\tssquare}-\langle H_\delta^{\tssquare},\chi\rangle$.

\begin{theorem}[Joint convergence of the polarization, height and phase]\label{thm:field}
For every $s>1/6$ and $t>0$, the following convergence holds in $\mathrm H^{-s}_{\loc}(\R^2)\times\bigl(\mathrm H^{-t}_{\loc}(\R^2)/\R\bigr)\times\mathbb T$.
\begin{equation}
 (\Phi_\delta,H_\delta^{\tssquare},\Theta_\delta)\ \xrightarrow[\delta\to0]{\mathrm{law}}\ (\Psi,h,\Theta).
 \label{eq:field}
\end{equation}
Replacing $\Phi_\delta$ by~\eqref{e.AT_p_field} gives the same joint limit with the first coordinate in $\mathcal D'(\R^2)$.
\end{theorem}

The six-vertex convergence theorem \cite[Theorem~2.8]{DCKLM} and tightness (Section~\ref{sec:closure}) give
\begin{align}\label{e.intro_GFF}
    H_\delta^{\tssquare}\ \xrightarrow[\delta\to0]{\mathrm{law}}\ h,\qquad \text{in}\quad \mathrm H^{-t}_{\loc}(\R^2)/\R\quad(t>0).
\end{align}
By \eqref{eq:spin-height} and~\eqref{eq:lattice-phase}, $\Phi_\delta(u)=\mathsf a_\delta\cos(\pi H_\delta(u))$ on $\delta\Z^2$. Passing to the limit in this identity requires care because $h$ is a random distribution, so its cosine cannot be taken pointwise. To identify its distributional limit with the Wick cosine, we compare it with the cosine of the smoothed height, renormalized by $\mathsf r_\eps$ as in \eqref{eq:mollifier}. 

In the ensuing Sections~\ref{sec:intro-fk} and~\ref{s.outline}, we sketch the outline of the proof of Theorem~\ref{thm:field}.
The first step is to bound the two-point function of $\Phi_\delta$ and compute its limit. For this we use another coupling. Lemma~\ref{lem:state-construction}\textup{(\ref{item:state-six-vertex})} and \eqref{eq:spin-height} express the polarization correlation in terms of six-vertex height differences. At the parameters \eqref{eq:AT-parameters}, the Baxter--Kelland--Wu (BKW) coupling expresses this correlation in terms of critical FK--Ising interface loops.

\subsection{The BKW coupling and the two-point function}\label{sec:intro-fk}

For a finite subgraph $G=(V,E)$ of $\delta\Z^2$, an edge configuration is $\omega\in\{0,1\}^E$, with $|\omega|:=\sum_{e\in E}\omega_e$ and $k(\omega)$ the number of connected components of its open subgraph (including isolated vertices). Its \textbf{critical FK--Ising law} with free boundary conditions is
\begin{equation}
\phi_G^0(\{\omega\}):=\frac1{Z_G^0}\Big(\frac {p_\mathrm{c}}{1-p_\mathrm{c}}\Big)^{|\omega|}2^{k(\omega)},\qquad\text{with}\quad p_\mathrm{c}:=\sqrt2/(1+\sqrt2) .
 \label{eq:FK-finite-law}
\end{equation}
Let $G_n$ be the subgraph induced by $\delta\Z^2\cap[-n\delta,n\delta]^2$. The full-plane law is the weak limit 
\begin{align}\label{e.phi_delta}
    \phi_\delta:=\lim_{n\to\infty}\phi_{G_n}^0.
\end{align}
Let $\mathcal L_\delta$ denote the collection of disjoint \textbf{FK interface loops} separating primal and dual open clusters. For $\ell\in \mathcal L_\delta$, let $\operatorname{int}\ell$ denote its bounded interior. For a finite subcollection $\mathcal L\subset\mathcal L_\delta$ and a finitely supported charge $F:\delta\Z^{2,\tssquare}\to\R$, define
\begin{equation}
 \mathcal A_F(\mathcal L):=\prod_{\ell\in\mathcal L}\frac{\cos\left(\frac\pi4+\sum_{x\in\operatorname{int}\ell}F(x)\right)}{\cos(\frac{\pi}{4})}.
 \label{eq:loop-observable}
\end{equation}

For functions $f,g$ on $\delta\Z^{2,\tssquare}$, at least one of which has finite support, we use the counting measure pairing
\begin{equation}
 \langle f,g\rangle_{\tssquare}:=\sum_{x\in\delta\Z^{2,\tssquare}}f(x)g(x).
 \label{eq:face-pairing}
\end{equation}
The angle in \eqref{eq:loop-observable} is thus $\frac\pi4+\langle F,\1_{\operatorname{int}\ell}\rangle_{\tssquare}$.

For a finitely supported $f:\delta\Z^{2,\tssquare}\to\R$ with $\sum_xf(x)=0$, the product $\mathcal A_{\frac\pi2 f}(\mathcal L_\delta)$ has only finitely many factors different from one, since only loops separating points of $\operatorname{supp}f$ can contribute. In the BKW coupling at $q=2$, the two orientations of a loop have unnormalized weights $e^{\ii\pi/4}$ and $e^{-\ii\pi/4}$. Their contributions to $\mathsf H^{\mathrm{6V}}$ are $\pm\1_{\operatorname{int}\ell}$. Hence their contributions to $\exp(\frac{\ii\pi}{2}\langle f,\mathsf H^{\mathrm{6V}}\rangle_{\tssquare})$ are $e^{\pm\ii t}$, where $t=\frac\pi2\sum_{x\in\operatorname{int}\ell}f(x)$. Multiplying by the orientation weights, summing and normalizing gives the factor in \eqref{eq:loop-observable} through the identity
\begin{equation*}
 \frac{e^{\ii\pi/4}e^{\ii t}+e^{-\ii\pi/4}e^{-\ii t}}{e^{\ii\pi/4}+e^{-\ii\pi/4}}
 =\frac{\cos(\pi/4+t)}{\cos(\pi/4)}.
\end{equation*}
The FK expectation of the product of these factors is the characteristic function of the six-vertex height $\mathsf H^{\mathrm{6V}}$ \cite[(18)]{DCKLM}.
Since $\sum_x f(x)=0$, the pairing depends only on height differences. Lemma~\ref{lem:state-construction}\textup{(\ref{item:state-six-vertex})} therefore gives $\sum_x f(x)\mathsf H^{\mathrm{6V}}(x)\stackrel{\mathrm d}{=}2\sum_x f(x)H_\delta(x)$. Applying BKW with charge $\frac\pi2 f$ gives\footnote{The AT couplings $(\mathsf J,\mathsf U)$ in \eqref{eq:AT-parameters} give $\mathsf c=1/\tanh(2\mathsf J)=\sqrt{1+e^{4\mathsf U}}=\sqrt{2+\sqrt2}$ by \eqref{eq:AT-c-coefficients}. In the notation of \cite[(17) and Corollary~3.2]{DCKLM}, $\Delta=1-\mathsf c^2/2=-\sqrt q/2$, so $q=2$. The shift in \cite[(18)]{DCKLM} is $2\pi\mu=\arccos(\sqrt q/2)=\pi/4$, so $\mu=1/8$.} 
\begin{equation}
 \phi_\delta[\mathcal A_{\frac\pi2 f}(\mathcal L_\delta)]=\E_{\delta}\exp\!\left(\ii\pi\langle f,H_\delta\rangle_{\tssquare}\right)=\E_{\delta}\cos\!\left(\pi\langle f,H_\delta\rangle_{\tssquare}\right).
 \label{eq:BKW-zero-charge}
\end{equation}
The loop product is real, so taking real parts in the first equality gives the second.
For further details on this identity, see also~\cite{ACDHKMX}.

Lis \cite[Corollary~3.3 and (3.16)]{LisDeloc} derived the FK loop representation of six-vertex spin correlations. At $q=2$, his two-point formula reads $\E_\delta[\tau_\delta(u)\tau_\delta(v)]=\phi_\delta[(-1)^{N(u,v)}]$ for primal vertices $u,v$, where $N(u,v)$ counts the loops enclosing $u$ but not $v$. Using this formula, Lis \cite[Theorem~3.4]{LisDeloc} proved that the correlation decays at least polynomially.

We combine the BKW identity and a variant of Lis's cancellation argument with the RSW and arm estimates for FK--Ising \cite[Theorems~1.1 and~1.3]{CDH} and convergence of the chordal interface to $\mathrm{SLE}_{16/3}$ \cite[Theorem~2]{cdhks} to prove the following theorem. %Convergence of the loop ensemble to $\mathrm{CLE}_{16/3}$ \cite[Theorem~A.1]{CJN2020} enters later, in the estimate of nested loops for the mixed covariance.

\begin{theorem}[Polarization two-point function]\label{thm:intro-two-point}
For every compact $K\subset\R^2$ and $\eta\in(0,5/3)$, there are $C_{K,\eta}<\infty$ and $\delta_0>0$ such that 
\begin{equation*}
 0\le\E_{\delta}[\Phi_\delta(x)\Phi_\delta(y)]\le C_{K,\eta}(|x-y|+\delta)^{-1/3-\eta},\qquad x,y\in K,\quad 0<\delta<\delta_0.
\end{equation*}
Moreover, for each $r>0$, uniformly over $x,y\in K$ with $|x-y|\ge r$, we have
\begin{align*}
    \E_{\delta}[\Phi_\delta(x)\Phi_\delta(y)]\to\tfrac12|x-y|^{-1/3}\qquad\text{as}\quad\delta\to0.
\end{align*}
\end{theorem}
Propositions~\ref{prop:arms-B} and~\ref{prop:kernel-T} prove the bound and the limit, respectively.

\begin{proof}[Sketch of proof of Theorem~\ref{thm:intro-two-point}]
Fix a primal vertex $u$ and an incident dual vertex $u^*$. Let $\ell$ be the FK interface loop crossing $[u,u^*]$. Their two faces share the medial edge traversed by $\ell$ (Figure~\ref{fig:lattice-conventions}\textup{(b,c)}). For a primal vertex $v$, compare the loop products $\mathcal A_{\frac\pi2 f}(\mathcal L_\delta)$ for the two charges $f=\boldsymbol{\delta}_u-\boldsymbol{\delta}_v$ and $f=\boldsymbol{\delta}_{u^*}-\boldsymbol{\delta}_v$. Moving the positive charge across the shared edge changes the enclosed charge only for $\ell$. 
If $v$ is outside $\ell$, the two factors for $\ell$ are $1$ and $-1$, so the products cancel. If $v$ is inside $\ell$, both factors are $1$. Every other loop enclosing either $u$ or $u^*$ then surrounds $\ell$ and hence $v$, so both products equal $1$. Thus, we have
\begin{align}\label{e.A+A=21}
    \mathcal A_{\frac\pi2 (\boldsymbol{\delta}_u-\boldsymbol{\delta}_v)}(\mathcal L_\delta) + \mathcal A_{\frac\pi2 (\boldsymbol{\delta}_{u^*}-\boldsymbol{\delta}_v)}(\mathcal L_\delta) = 2\mathbf{1}_{v\in \operatorname{int}\ell}.
\end{align}
On the height side, \eqref{eq:spin-height} and $H_\delta(u^*)-H_\delta(v)\in\Z+\tfrac12$ give 
\begin{equation*}
 \cos\bigl(\pi(H_\delta(u)-H_\delta(v))\bigr)=\tau_\delta(u)\tau_\delta(v)
 \qquad \text{and}\qquad\cos\bigl(\pi(H_\delta(u^*)-H_\delta(v))\bigr)=0.
\end{equation*}
Taking FK expectations of the sum of the two loop products and applying \eqref{eq:BKW-zero-charge} yields
\begin{equation}
 \E_\delta[\tau_\delta(u)\tau_\delta(v)]=2\phi_\delta(v\in\operatorname{int}\ell).
 \label{eq:intro-spin-enclosure}
\end{equation}
The idea of averaging over adjacent faces to cancel the signs is due to Lis \cite[(3.18) and the paragraph that follows]{LisDeloc}, who obtained a closely related form of \eqref{eq:intro-spin-enclosure}. Lis translates both marked faces by one lattice step. In \eqref{e.A+A=21} we move $u$ to $u^*$ and keep $v$ fixed, so only the factor for $\ell$ changes.

Now take $u=0$ and $u^*=(\delta/2,\delta/2)$. In both probabilities below, $\ell$ is the loop through the medial edge joining $(0,\delta/2)$ to $(\delta/2,0)$. By \eqref{eq:normalization} and \eqref{eq:lattice-phase}, \eqref{eq:intro-spin-enclosure} gives 
\begin{equation}\label{e.E[PhiPhi]=phi/phi}
 \E_{\delta}[\Phi_\delta(0)\Phi_\delta(v)]=\frac{\phi_\delta(v\in\operatorname{int}\ell)}{2\phi_\delta(e_1^\delta\in\operatorname{int}\ell)}.
\end{equation}
For the upper bound, enclosure requires a primal and a dual arm from the two faces incident to the chosen medial edge out to distance comparable to $|v|$.
At unit distance, RSW gives the reverse comparison up to a constant by extending the arms around $e_1^\delta$ \textup{(Figure~\ref{fig:arms-enclosure} and Proposition~\ref{prop:arms-enclosure})}. Quasi-multiplicativity and the uniform two-arm lower bound in \eqref{eq:arms-FA-uniform} then bound the ratio, including at lattice distances.

For the limit, divide both enclosure probabilities by $\phi_\delta(\diam\ell>1)$. Figure~\ref{fig:kernel-loop-exploration}\textup{(b)} shows the domain left after an initial segment of the loop is explored. In the limit the remaining arc is chordal $\mathrm{SLE}_{16/3}$ from the tip back to $0$ by \eqref{eq:sle-future}. This identifies the limiting measure, up to a constant, as Zhan's $\mathrm{SLE}_{16/3}$ loop measure $\mu_0^1$ at $0$ \cite[Theorem~4.1]{zhan}. For $v_\delta\to v\ne0$, the limiting trace almost surely misses $v$, so enclosure passes to the limit in \eqref{eq:loop-limit}. Rotation and scaling in \eqref{eq:wind-mass} then give 
\begin{equation*}
 \lim_{\delta\to0}\frac{\phi_\delta(v_\delta\in\operatorname{int}\ell)}{\phi_\delta(e_1^\delta\in\operatorname{int}\ell)}
 =\frac{\mu_0^1(v\in\operatorname{int}\gamma)}{\mu_0^1(e_1\in\operatorname{int}\gamma)}=|v|^{-1/3}.
\end{equation*}
This together with~\eqref{e.E[PhiPhi]=phi/phi} gives the desired limit.
\end{proof}

\subsection{Outline of the remaining proof}\label{s.outline}
Now, let us sketch the remainder of the proof of Theorem~\ref{thm:field}. Let us focus on the convergence of $\Phi_\delta$, since upgrading it to the joint one is not difficult in this case.

For fixed $\eps>0$, define the smoothed field by 
\begin{equation}
 \Psi_{\delta,\eps}(x):=\mathsf r_\eps\cos\bigl(\pi\langle H_\delta^{\tssquare},\varphi_{\eps,x}\rangle\bigr)\stackrel{\eqref{eq:face-pairing},\eqref{eq:face-weights}}{=}\mathsf r_\eps\cos\bigl(\pi\langle H_\delta,\varphi_{\delta,\eps,x}^{\tssquare}\rangle_{\tssquare}\bigr),
 \label{eq:lattice-regularization}
\end{equation}
where we have set $\varphi_{\delta,\eps,x}^{\tssquare}:\delta \Z^{2,\tssquare}\to\R$ by
\begin{align}
    \label{eq:face-weights}\varphi_{\delta,\eps,x}^{\tssquare}(z)=\int_{\tsquare_\delta(z)}\varphi_{\eps,x}(z')\dd z',\qquad z \in \delta \Z^{2,\tssquare}.
\end{align}
By \eqref{eq:lattice-phase}, we can write
\begin{equation*}
 \Psi_{\delta,\eps}(x)=\mathsf r_\eps\cos\bigl(\Theta_\delta+\pi\langle H_\delta^{\tssquare},\varphi_{\eps,x}-\chi\rangle\bigr).
\end{equation*}
Lemma~\ref{prop:height-phase} identifies the joint limit of this height pairing and $\Theta_\delta$, so $\Psi_{\delta,\eps}(x)$ converges in law to $\Psi_\eps(x)$ for fixed $\eps$ and $x$. For $a,b\in\R$, the uniform angle satisfies $\E[\cos(\Theta+a)\cos(\Theta+b)]=\tfrac12\cos(a-b)$. This identity, the Gaussian characteristic function and the mean-value property of the logarithm give, for $|x-y|>2\eps$,
\begin{equation}\label{e.intro-Psi_eps_2pt}
 \E[\Psi_\eps(x)\Psi_\eps(y)]=\tfrac12\mathsf r_\eps^2\exp\!\left(-\tfrac{\pi^2}{2}\E\left[\langle h,\varphi_{\eps,x}-\varphi_{\eps,y}\rangle^2\right]\right)=\tfrac12|x-y|^{-1/3}.
\end{equation}

It remains to compare $\Phi_\delta$ and $\Psi_{\delta,\eps}$. Fix $1/6<s<1$. For a real cutoff $\zeta\in C_{\mathrm c}^\infty(\R^2)$, expand the square in the $\mathrm H^{-s}$ inner product. The fields are real, so the two cross terms agree and we obtain
\begin{equation}
 \E_\delta\|\zeta(\Phi_\delta-\Psi_{\delta,\eps})\|_{\mathrm H^{-s}}^2
 =\E_\delta\|\zeta\Phi_\delta\|_{\mathrm H^{-s}}^2+\E_\delta\|\zeta\Psi_{\delta,\eps}\|_{\mathrm H^{-s}}^2-2\E_\delta\langle\zeta\Phi_\delta,\zeta\Psi_{\delta,\eps}\rangle_{\mathrm H^{-s}}.
 \label{eq:intro-sobolev-square}
\end{equation}
Let $J_s$ be the convolution kernel of $(1-\Delta)^{-s}$. From Theorem~\ref{thm:intro-two-point} and \eqref{e.intro-Psi_eps_2pt}, we can compute 
\begin{equation}\label{e.1/2iint}
 \lim_{\delta\to0}\E_\delta\|\zeta\Phi_\delta\|_{\mathrm H^{-s}}^2
 =\lim_{\eps\to0}\lim_{\delta\to0}\E_\delta\|\zeta\Psi_{\delta,\eps}\|_{\mathrm H^{-s}}^2
 =\frac12\iint \frac{\zeta(x)\zeta(y)J_s(x-y)}{|x-y|^{1/3}}\dd x\dd y.
\end{equation}
\begin{proposition}\label{prop:intro-moments}
For every compact $K\subset\R^2$ and $r>0$, we have
\begin{align}\label{e.intro-PhiPsi}
    \lim_{\eps\to0}\limsup_{\delta\to0}\sup_{\substack{x,y\in K\\|x-y|\ge r}}
    \left|\E_\delta[\Phi_\delta(x^\delta)\Psi_{\delta,\eps}(y^\delta)]-\tfrac12|x-y|^{-1/3}\right|=0.
\end{align}
\end{proposition}

The full proof is completed in Section~\ref{sec:calibrate}, using Lemma~\ref{prop:mixed-shape} and Proposition~\ref{prop:calibration}.

One can then integrate \eqref{e.intro-PhiPsi} to see that, up to some negligible error, $\E_\delta\langle\zeta\Phi_\delta,\zeta\Psi_{\delta,\eps}\rangle_{\mathrm H^{-s}}$ in ~\eqref{eq:intro-sobolev-square} equals the right-hand side in~\eqref{e.1/2iint} in the limit. Therefore, we deduce  
\begin{equation}
 \lim_{\eps\to0}\limsup_{\delta\to0}\E_{\delta}\|\zeta(\Phi_\delta-\Psi_{\delta,\eps})\|_{\mathrm H^{-s}}^2=0.
 \label{eq:intro-sobolev-replacement}
\end{equation}
Combining \eqref{eq:intro-sobolev-replacement} with the joint convergence of $(\Psi_{\delta,\eps},H_\delta^{\tssquare},\Theta_\delta)$ for each fixed $\eps>0$ and the continuum limit \eqref{eq:continuum-construction} proves Theorem~\ref{thm:field}.

Before giving a sketch of the proof, we introduce the following notation used throughout.
For nonnegative quantities $a$ and $b$, we write $a\lesssim b$, or equivalently $b\gtrsim a$, if $a\le Cb$ for some constant $C$ independent of the parameters that vary in the estimate. We write $a\asymp b$ if both $a\lesssim b$ and $b\lesssim a$. A subscript, as in $a\lesssim_d b$, indicates that the constant may depend on $d$.

\begin{proof}[Sketch of proof of Proposition~\ref{prop:intro-moments}]

\smallskip
\emph{Step 1. Average over the two faces adjacent to the medial edge.}
Fix distinct primal vertices $u,y$. Let $u^*$ be a dual vertex incident to $u$ and let $\ell(u,u^*)$ be the unique FK loop crossing $[u,u^*]$. Write $f:=\varphi_{\delta,\eps,y}^{\tssquare}$ for the face weights of the mollifier. 
Since $H_\delta(u)\in\Z$, we may use $\cos(\pi a)\cos(\pi b)=\cos(\pi(b-a))$ for $a\in\R$ and $b\in\Z$. With \eqref{eq:spin-height}, \eqref{eq:lattice-phase}, and \eqref{eq:lattice-regularization}, this gives
\begin{equation}
 \begin{aligned}
 \frac{\E_\delta[\Phi_\delta(u)\Psi_{\delta,\eps}(y)]}{\mathsf a_\delta\mathsf r_\eps}
 =\E_\delta\cos\bigl(\pi(H_\delta(u)-\langle H_\delta^{\tssquare},\varphi_{\eps,y}\rangle)\bigr)\stackrel{\eqref{eq:BKW-zero-charge}}{=}\phi_\delta\!\left[\mathcal A_{\frac\pi2(\boldsymbol{\delta}_u-f)}(\mathcal L_\delta)\right].
 \end{aligned}
 \label{eq:intro-mixed-bkw}
\end{equation}
The calculation leading to \eqref{e.A+A=21} also applies with $f$ in place of $\boldsymbol{\delta}_v$. Write $\ell=\ell(u,u^*)$ and $p=\sum_{x\in\operatorname{int}\ell}f(x)$. For each FK configuration, the arithmetic mean of the products with charges $\frac\pi2(\boldsymbol{\delta}_u-f)$ and $\frac\pi2(\boldsymbol{\delta}_{u^*}-f)$ satisfies 
\begin{equation}\label{e.A=A_R}
 \frac12\sum_{z\in\{u,u^*\}}\mathcal A_{\frac\pi2(\boldsymbol{\delta}_z-f)}(\mathcal L_\delta)=\mathcal A_{-\frac\pi2 f}(\mathcal L_\delta)\1_{\{p=1\}}+R_f,\qquad \text{with}\quad |R_f|\le\mathcal A_{-\frac\pi2 f}(\mathcal L_\delta)\1_{\{0<p<1\}}.
\end{equation}
To verify \eqref{e.A=A_R}, observe that $\ell$ is the only loop whose factor changes when $\boldsymbol{\delta}_u$ is replaced by $\boldsymbol{\delta}_{u^*}$. It encloses exactly one of $u,u^*$, so the average of its two factors is
\begin{equation*}
 \frac{\cos(\pi/4-\pi p/2)+\cos(3\pi/4-\pi p/2)}{2\cos(\pi/4)}=\sin(\pi p/2).
\end{equation*}
When $p=0$, the products cancel. When $p=1$, the averaged factor is $1$, and every other loop enclosing $u$ also encloses $u^*$, so it surrounds $\ell$ and contains all the mass of $f$. Its factor is then $1$ whether the point charge is present or absent. When $0<p<1$, a loop enclosing $f$-mass $q\in[0,1]$ contributes $\cos(\pi q/2)+\sin(\pi q/2)$ without the point charge. If it also encloses the point charge, its factor becomes $\sin(\pi q/2)-\cos(\pi q/2)$, and $|\sin(\pi q/2)-\cos(\pi q/2)|\le\cos(\pi q/2)+\sin(\pi q/2)$. This proves the bound on $R_f$.

Changing $u$ on the right-hand side of~\eqref{eq:intro-mixed-bkw} to $u^*$ yields an error $O_\eps(\delta)$. Hence, taking expectations in~\eqref{e.A=A_R} and using~\eqref{eq:intro-mixed-bkw} gives
\begin{equation}\label{e.E[PhiPhi]=phi}
 \frac{\E_\delta[\Phi_\delta(u)\Psi_{\delta,\eps}(y)]}{\mathsf a_\delta\mathsf r_\eps}=\phi_\delta\!\left[\mathcal A_{-\frac\pi2 f}(\mathcal L_\delta)\1_{\{p=1\}}\right]+\phi_\delta[R_f]+O_\eps(\delta).
\end{equation}
At fixed $\eps$, the translation error vanishes after multiplication by $\mathsf a_\delta\mathsf r_\eps$ because $\delta\mathsf a_\delta\to0$. When $0<p<1$, the loop $\ell$ must meet $B_{\eps+\delta}(y)$. The weighted hitting estimate therefore gives $\limsup_{\delta\to0}\mathsf a_\delta\mathsf r_\eps\,\phi_\delta[|R_f|]=O_r(\eps^\beta)$ for some $\beta>0$, uniformly on compact sets with $|u-y|\ge r>0$.

\smallskip
\emph{Step 2. Separate the enclosure probability from the weight near $y$.}
Here $\approx$ denotes equality up to an additive error that vanishes as $\delta\to0$ and then $\eps\to0$, locally uniformly for $u\ne y$. Then, we have
\begin{align}
 \E_\delta[\Phi_\delta(u)\Psi_{\delta,\eps}(y)]
 &\stackrel{\eqref{e.E[PhiPhi]=phi}}{\approx} \mathsf a_\delta\mathsf r_\eps\,\phi_\delta\!\Big[\mathcal A_{-\frac{\pi}{2}\varphi_{\delta,\eps,y}^{\tssquare}}(\mathcal L_\delta)\,
 \1_{\{\supp\varphi_{\delta,\eps,y}^{\tssquare}\subset\operatorname{int}\ell(u,u^*)\}}\Big]\notag\\
 &\approx \mathsf a_\delta\mathsf r_\eps\,\phi_\delta\!\Big[\mathcal A_{-\frac{\pi}{2}\varphi_{\delta,\eps,y}^{\tssquare}}(\mathcal L_\delta)\Big]\phi_\delta(y\in\operatorname{int}\ell(u,u^*)). \label{e.=arphiphi}
\end{align}
To justify~\eqref{e.=arphiphi}, take $R=\sqrt{\eps|u-y|}$. Unless $\ell(u,u^*)$ enters $B_R(y)$, enclosing $y$ and enclosing $\supp\varphi_{\delta,\eps,y}^{\tssquare}$ are the same event, determined outside $B_{R/2}(y)$. To see why the weight depends mainly on loops near $y$, consider first a loop of diameter much smaller than $\eps$. Its enclosed mass $p$ is small and its log weight satisfies
\begin{equation*}
 \log\frac{\cos(\pi/4-\pi p/2)}{\cos(\pi/4)}=\frac{\pi}{2}p-\frac{\pi^2}{4}p^2+O(p^3).
\end{equation*}
Summing the linear term counts small loops around each face, averaged with the mollifier masses. The small-loop estimates control this average and the sum of the $p^2$ errors. A loop reaching far from $y$ can change the weight only if it splits the support, so it must cross an annulus around $y$. The FK crossing estimate bounds this contribution, and FK mixing separates the remaining weight near $y$ from the exterior enclosure event. These estimates will allow us to obtain~\eqref{e.=arphiphi}.

By \eqref{eq:intro-spin-enclosure} and \eqref{eq:lattice-phase}, we have $2\mathsf a_\delta^2\phi_\delta(y\in\operatorname{int}\ell(u,u^*))=\E_\delta[\Phi_\delta(u)\Phi_\delta(y)]$. Inserting this into~\eqref{e.=arphiphi} yields
\begin{equation}
 \E_\delta[\Phi_\delta(u)\Psi_{\delta,\eps}(y)]\approx\mathbf c_{\delta,\eps}\E_\delta[\Phi_\delta(u)\Phi_\delta(y)],\qquad\text{with}\quad
 \mathbf c_{\delta,\eps}:=\frac{\mathsf r_\eps}{2\mathsf a_\delta}\,\phi_\delta\!\Big[\mathcal A_{-\frac{\pi}{2}\varphi_{\delta,\eps,y}^{\tssquare}}(\mathcal L_\delta)\Big].
 \label{eq:intro-mixed-shape}
\end{equation}
\smallskip
\emph{Step 3. Determine $\mathbf c_{\delta,\eps}$ at unit separation.}
Localization and mixing in \eqref{e.E[PhiPhi]=phi} give, for fixed $\eps$, $|u-y|\ge c\eps$ and sufficiently small $\delta$,
\begin{equation*}
 \E_\delta[\Phi_\delta(u)\Psi_{\delta,\eps}(y)]\ge\bigl(c_0-c_1(\eps/|u-y|)^\beta\bigr)\mathbf c_{\delta,\eps}|u-y|^{-1/3}+o_{\delta\to0}(1),
\end{equation*}
where $c_0,c_1>0$ are fixed and the error is locally uniform in $u$. The negative term bounds the contribution of $R_f$ from below. Take $x=y+2c\eps e_1$, with $c$ large enough that $c_1c^{-\beta}\le c_0/2$. Averaging this bound in $u$ against $\varphi_{\eps,x}$ and applying the Cauchy--Schwarz inequality, we obtain
\begin{equation*}
\begin{split}
 \eps^{-1/3}\limsup_{\delta\to0}\mathbf c_{\delta,\eps}
 \lesssim\limsup_{\delta\to0}\E_\delta[\langle\Phi_\delta,\varphi_{\eps,x}\rangle\Psi_{\delta,\eps}(y)]\le\mathsf r_\eps\lim_{\delta\to0}\E_\delta[\langle\Phi_\delta,\varphi_{\eps,x}\rangle^2]^{1/2}\lesssim_\varphi\eps^{-1/3}.
\end{split}
\end{equation*}
Here $|\Psi_{\delta,\eps}(y)|\le\mathsf r_\eps\asymp\eps^{-1/6}$, and Theorem~\ref{thm:intro-two-point} gives a limiting second moment of $O_\varphi(\eps^{-1/3})$. Hence $\limsup_{\delta\to0}\mathbf c_{\delta,\eps}\lesssim_\varphi1$.

To find the coefficient, fix $0<\eta<\eps$ with $\eta+\eps<1$. Using~\eqref{eq:mollifier} and~\eqref{e.intro_GFF}, we can compute
\begin{equation}
 \lim_{\delta\to0}\mathsf r_\eta\mathsf r_\eps\,\E_{\delta}\cos\!\left(\pi\langle H_\delta^{\tssquare},\varphi_{\eps,e_1}-\varphi_{\eta,0}\rangle\right)
 =|e_1|^{-1/3}=1.
 \label{eq:intro-two-radii}
\end{equation}
Take $u=0$, $y=e_1^\delta$ in \eqref{eq:intro-mixed-bkw} and replace $\boldsymbol{\delta}_u$ by $\varphi_{\delta,\eta,0}^{\tssquare}$. 
By \eqref{eq:BKW-zero-charge}, the expected cosine in \eqref{eq:intro-two-radii} is then $\phi_\delta\Big[\mathcal A_{\frac\pi2(\varphi_{\delta,\eps,e_1^\delta}^{\tssquare}-\varphi_{\delta,\eta,0}^{\tssquare})}\Big]$ up to $O_\eps(\delta)$ for the shift from $e_1$ to $e_1^\delta$. 
Outside $B_{2\eta}(0)$, loops enclose the same mass of $\varphi_{\delta,\eta,0}^{\tssquare}$ as of $\boldsymbol{\delta}_0$. Loops meeting this ball enclose no mass of $\varphi_{\delta,\eps,e_1^\delta}^{\tssquare}$ unless they reach outside $B_{\sqrt\eta}(0)$. Controlling these crossings and applying FK mixing gives
\begin{align*}
 \mathsf r_\eta\mathsf r_\eps\,\phi_\delta\Big[\mathcal A_{\frac\pi2(\varphi_{\delta,\eps,e_1^\delta}^{\tssquare}-\varphi_{\delta,\eta,0}^{\tssquare})}\Big]
 &=\mathsf r_\eta\mathsf r_\eps\,\phi_\delta\Big[\mathcal A_{-\frac\pi2\varphi_{\delta,\eta,0}^{\tssquare}}\Big]\,\phi_\delta\Big[\mathcal A_{\frac\pi2(\varphi_{\delta,\eps,e_1^\delta}^{\tssquare}-\boldsymbol{\delta}_0)}\Big] + E_{\delta,\eta,\eps}
 \\
 &\stackrel{\eqref{eq:intro-mixed-shape}, \eqref{eq:intro-mixed-bkw}}{=}2\mathbf c_{\delta,\eta}\,\E_\delta\left[\Phi_\delta(0)\Psi_{\delta,\eps}(e_1^\delta)\right]+ E_{\delta,\eta,\eps}
\end{align*}
for some error $E_{\delta,\eta,\eps}$ that can be bounded roughly as follows. The last equality uses the evenness of the expected height cosine in \eqref{eq:intro-mixed-bkw}.

The crossing and mixing estimates give a factor $\eta^\beta$ for some $\beta>0$. For $0<c<1/(3\pi)$, $\mathrm{CLE}_{16/3}$ nesting (see \cite[Corollary~3.2, (3.8)]{MWW} and \cite[Theorem~1, (2)]{SSW}), together with FK loop convergence \cite[Theorem~A.1]{CJN2020}, gives at least $c\log(\eps/\eta)$ surrounding loops in expectation in the mesh limit for small $\eta/\eps$, hence a factor $(\eta/\eps)^{\pi c/2}$. Choose $c$ so that $\beta+\pi c/2>1/6$. For fixed small $\eps$ we then have 
\begin{equation*}
 \limsup_{\delta\to0}|E_{\delta,\eta,\eps}|\lesssim_\eps\eta^\beta\mathsf r_\eta(\eta/\eps)^{\pi c/2}\lesssim_\eps\eta^{\beta+\pi c/2-1/6}\longrightarrow0\qquad(\eta\to0).
\end{equation*}
The left-hand side of the factorization tends to $1$ by \eqref{eq:intro-two-radii}. Since $2\E_\delta[\Phi_\delta(0)\Phi_\delta(e_1^\delta)]=1$ by \eqref{eq:normalization} and \eqref{eq:lattice-phase}, we can deduce from \eqref{eq:intro-mixed-shape} and the uniform bound on $\mathbf c_{\delta,\eta}$ that
\begin{equation*}
 \lim_{\eps\to0}\limsup_{\eta\to0}\limsup_{\delta\to0}|1-\mathbf c_{\delta,\eps}\mathbf c_{\delta,\eta}|=0.
\end{equation*}
Choose successively smaller radii $\eps>\eta>\xi$ so that all three pairwise products are close to $1$ for sufficiently small $\delta$. To determine a single coefficient, use the identity
\begin{equation*}
 \mathbf c_{\delta,\eps}^{\,2}
 =\frac{(\mathbf c_{\delta,\eps}\mathbf c_{\delta,\eta})(\mathbf c_{\delta,\eps}\mathbf c_{\delta,\xi})}{\mathbf c_{\delta,\eta}\mathbf c_{\delta,\xi}},
 \qquad \mathbf c_{\delta,\eps}\ge0.
\end{equation*}
The quotient above is then close to $1$. Since the loop weights defining $\mathbf c_{\delta,\eps}$ are positive, $\lim_{\eps\to0}\limsup_{\delta\to0}|\mathbf c_{\delta,\eps}-1|=0$, and \eqref{eq:intro-mixed-shape} together with Theorem~\ref{thm:intro-two-point} gives \eqref{e.intro-PhiPsi}.
\end{proof}

\subsection{Further remarks}

\begin{remark}[Multipoint functions]\label{cor:polarization-multipoint}
For every $n\in\N$ and distinct $x_1,\ldots,x_n\in\R^2$, we have
\begin{equation}
 \lim_{\delta\to0}\E_\delta\prod_{j=1}^n\Phi_\delta(x_j)
 =\mathbf K_n(x_1,\ldots,x_n)
 :=2^{-n}\!\sum_{\substack{\boldsymbol{\epsilon}\in\{-1,1\}^n\\ \sum_j\boldsymbol{\epsilon}_j=0}}
 \prod_{i<j}|x_i-x_j|^{\boldsymbol{\epsilon}_i\boldsymbol{\epsilon}_j/3},
 \label{eq:polarization-multipoint}
\end{equation}
extending Theorem~\ref{thm:intro-two-point}.
The convergence is uniform on compact sets of pairwise distinct points. For odd $n$ the correlation is zero at every mesh by global spin-flip symmetry in either AT layer. For $f_1,\ldots,f_n\in C_{\mathrm c}^{\infty}(\R^2;\R)$, the tested moments satisfy
\begin{equation}\label{e.multipoint_f}
 \lim_{\delta\to0}\E_\delta\prod_{j=1}^n\langle\Phi_\delta,f_j\rangle
 =\E\prod_{j=1}^n\langle\Psi,f_j\rangle
 =\int_{(\R^2)^n}\mathbf K_n(x_1,\ldots,x_n)\prod_{j=1}^nf_j(x_j)\,\dd x_1\cdots\dd x_n.
\end{equation}
The continuum kernel in \eqref{eq:polarization-multipoint} follows by writing each regularized cosine as the sum of two exponentials. For $\boldsymbol{\epsilon}\in\{-1,1\}^n$, uniformity of $\Theta$ gives
\begin{equation*}
 \E\exp\bigl(\ii\Theta\textstyle\sum_j\boldsymbol{\epsilon}_j\bigr)=\1_{\{\sum_j\boldsymbol{\epsilon}_j=0\}}.
\end{equation*}
For $n\ge2$, $2\eps<\min_{i\ne j}|x_i-x_j|$, and signs with $\sum_j\boldsymbol{\epsilon}_j=0$, the Gaussian characteristic function and \eqref{eq:GFF-covariance} give
\begin{equation*}
 \mathsf r_\eps^n\E\exp\bigl(\ii\pi\langle h,\sum_j\boldsymbol{\epsilon}_j\varphi_{\eps,x_j}\rangle\bigr)
 =\exp\bigl(\tfrac13\sum_{i<j}\boldsymbol{\epsilon}_i\boldsymbol{\epsilon}_j\log|x_i-x_j|\bigr)
 =\prod_{i<j}|x_i-x_j|^{\boldsymbol{\epsilon}_i\boldsymbol{\epsilon}_j/3}.
\end{equation*}
Here the diagonal covariance terms cancel against $\mathsf r_\eps^n$ by \eqref{eq:mollifier}, and radial averaging of the logarithmic kernel gives the cross terms. Summing over the signs, with the factor $2^{-n}$ from the cosines, yields $\mathbf K_n$.

For the first equality in \eqref{e.multipoint_f}, Theorem~\ref{thm:main} gives convergence in law of the tested fields. The cancellation between adjacent faces in the FK representation \eqref{eq:BKW-zero-charge}, together with the two-arm estimates \eqref{eq:arms-AB-polynomial-lower} and \eqref{eq:arms-AB-separated-comparison}, gives an integrable bound near the diagonals at every even order, hence uniform integrability. Away from the diagonals, the same loop comparison and RSW give asymptotic equicontinuity as one marked point moves. Taking the $f_j$ to approximate point masses at the $x_j$ then gives \eqref{eq:polarization-multipoint}. We omit the details.
\end{remark}

\begin{remark}[The complex polarization field]\label{rem:complex-polarization}
The primal and dual polarizations converge jointly to the real and imaginary parts of the whole-plane imaginary Gaussian multiplicative chaos with uniform phase. To state this, let $\iota_\delta=(\delta/2,\delta/2)$ and set
\begin{equation*}
 \Phi_\delta^{\mathbb C}(z)
 :=\mathsf a_\delta\bigl(\tau_\delta(z^\delta)+\ii\tau_\delta^*(z^\delta+\iota_\delta)\bigr).
\end{equation*}
In the normalization of \eqref{eq:mollifier}, we define the Wick exponential $\wickord{e^{\ii(\Theta+\pi h)}}$ as
\begin{equation*}
 \Psi^{\mathbb C}:=\lim_{\eps\to0}\mathsf r_\eps
 \exp\bigl(\ii\Theta+\ii\pi \langle h,\varphi_{\eps,\cdot}-\chi\rangle\bigr).
\end{equation*}
After multiplication by any $\zeta\in C_{\mathrm c}^\infty(\R^2)$, this limit holds in $\mathrm L^2(\Omega;\mathrm H^{-s}(\R^2;\mathbb C))$ for $s>1/6$. Indeed, \eqref{eq:continuum-construction} gives the limit of the real part, and the same estimate applies to the imaginary part since $\Theta-\pi/2$ is also uniform and independent of $h$. In particular, $\operatorname{Re}\Psi^{\mathbb C}=\Psi$. Then, the complex version of Theorem~\ref{thm:field} can be stated as follows. For every $s>1/6$ and $t>0$, we have
\begin{equation*}
 \bigl(\Phi_\delta^{\mathbb C},H_\delta^{\tssquare},\Theta_\delta\bigr)
 \xrightarrow[\delta\to0]{\mathrm{law}}
 \bigl(\Psi^{\mathbb C},h,\Theta\bigr)
\end{equation*}
in $\mathrm H^{-s}_{\loc}(\R^2;\mathbb C)\times
(\mathrm H^{-t}_{\loc}(\R^2)/\R)\times\mathbb T$.

To obtain the sine estimate from the cosine estimate \eqref{eq:intro-sobolev-replacement}, set $\widehat H_\delta(v)=H_\delta(v+\iota_\delta)-1/2$. On primal vertices $u$, \eqref{eq:spin-height} gives $\cos(\pi\widehat H_\delta(u))=\tau_\delta^*(u+\iota_\delta)$. By Lemma~\ref{lem:state-construction}\textup{(\ref{item:state-six-vertex})}, $\widehat H_\delta$ and $H_\delta$ have the same gradient law. Both are integer-valued at the origin, and adding an integer to either height multiplies both cosines in the replacement error by the same sign. Thus \eqref{eq:intro-sobolev-replacement} applies to $\widehat H_\delta$ as well. We obtain the sine approximation $\mathsf r_\eps\sin\bigl(\pi\langle H_\delta^{\tssquare},\varphi_{\eps,z+\iota_\delta}\rangle\bigr)$ for the imaginary part of $\Phi_\delta^{\mathbb C}(z)$. At fixed $\eps$, \eqref{eq:arms-circle-translation} gives $\E_\delta|\langle H_\delta^{\tssquare},\varphi_{\eps,z+\iota_\delta}-\varphi_{\eps,z}\rangle|^2\lesssim_\eps\delta^2$ uniformly in $z$, so both approximations converge jointly with the height and phase to the cosine and sine of the same angle $\Theta+\pi \langle h,\varphi_{\eps,z}-\chi\rangle$, each multiplied by $\mathsf r_\eps$. Sending $\eps\to0$ as in the proof of Theorem~\ref{thm:field} gives the asserted joint convergence.
\end{remark}

\begin{remark}[Bounded domains]\label{rem:bounded-polarization}
At $\Delta=-1/\sqrt2$, \cite[Theorem~1.4]{ADHLM} gives height convergence in a bounded simply connected domain $D$ for piecewise even/odd approximations converging in the marked Carath\'eodory sense (see Definition~\ref{def:kernel-marked-convergence}, with convergence at every marked prime end). Let $b$ denote the integer boundary values of the six-vertex height, constant or piecewise constant with jumps $\pm1$ at the marked points. The limit $h_D$ of this height divided by two has mean given by the bounded harmonic extension of $b/2$ to $D$ and covariance $-\tfrac1{3\pi^2}\log|x-y|+R_D(x,y)$, where $R_D$ is smooth in $D\times D$. Using \eqref{eq:mollifier}, set $\Psi_\eps(x):=\mathsf r_\eps\cos(\pi\langle h_D,\varphi_{\eps,x}\rangle)$ for $B_\eps(x)\Subset D$, and let $\Psi=\lim_{\eps\to0}\Psi_\eps$ in the sense of \eqref{eq:continuum-construction}. For AT boundary conditions inducing this height law, with $2H_\delta\equiv b\pmod4$ at one boundary face, we have the counterpart of Theorem~\ref{thm:main} on $D$:
\begin{equation}\label{e.Phi_delta_cvg}
 \Phi_\delta\ \xrightarrow[\delta\to0]{\rm law}\ \Psi \quad\text{in }\mathrm H^{-s}_{\loc}(D),\qquad s>1/6.
\end{equation}

We deduce \eqref{e.Phi_delta_cvg} by transferring the full-plane estimate \eqref{eq:intro-sobolev-replacement} to $D$. Write $\mathbb P_{\R^2,\delta}$ and $\mathbb P_{D,\delta}$ for the full-plane and bounded-domain laws, respectively. Fix a square $Q$ such that the closure of the concentric square of twice its side length is contained in $D$, and take $\zeta\in C_{\mathrm c}^\infty(Q)$. By \eqref{eq:intro-sobolev-replacement} and Chebyshev's inequality, we have
\begin{equation*}
 \lim_{\eps\to0}\limsup_{\delta\to0}\mathbb P_{\R^2,\delta}(\|\zeta(\Phi_\delta-\Psi_{\delta,\eps})\|_{\mathrm H^{-s}}>a)=0,\qquad a>0.
\end{equation*}
For small $\eps,\delta$, this event is determined by $2H_\delta\bmod4$ in $Q$. By \cite[Lemma~4.7, (78)]{ADHLM}, for every $\eta>0$ there is $c>0$ such that any event determined by these residues with full-plane probability at most $c$ has probability at most $\eta$ in $D$, uniformly for small $\delta$. Applying the comparison to this event gives
\begin{equation*}
 \lim_{\eps\to0}\limsup_{\delta\to0}\mathbb P_{D,\delta}(\|\zeta(\Phi_\delta-\Psi_{\delta,\eps})\|_{\mathrm H^{-s}}>a)=0,\qquad a>0.
\end{equation*}
At fixed $\eps$, bounded-domain height convergence gives $\zeta\Psi_{\delta,\eps}\xrightarrow[\delta\to0]{\mathrm{law}}\zeta\Psi_\eps$ in $\mathrm H^{-s}$. The Gaussian second-moment calculation in Lemma~\ref{lem:continuum}, with the smooth remainder $R_D$, gives $\zeta\Psi_\eps\to\zeta\Psi$ in $\mathrm L^2(\Omega;\mathrm H^{-s})$ as $\eps\to0$. Hence $\zeta\Phi_\delta\xrightarrow[\delta\to0]{\mathrm{law}}\zeta\Psi$. Applying the same comparison to each cutoff in a finite partition of unity gives the claim in $\mathrm H^{-s}_{\loc}(D)$.

On even domains, \eqref{eq:finite-spin-law} couples the $+/+$ primal and free/free dual polarizations with zero boundary height (Appendix~\ref{s.appendix} and \cite[(247)--(248)]{DCKLM}). Translating the dual lattice by $(\delta/2,\delta/2)$ preserves the full-plane gradient law by Lemma~\ref{lem:state-construction}\textup{(\ref{item:state-six-vertex})}. Since $\cos(\tfrac\pi2(2H_\delta-1))=\sin(\pi H_\delta)$, the same replacement gives the Wick sine of $\pi h_D$ for the dual polarization in \eqref{eq:spin-height}. With the normalization \eqref{eq:normalization}, these are the two polarization limits predicted in \cite[Conjecture~1.1]{AHL2026} at $\mathsf g=3$. Indeed, $\pi\sqrt3\,h_D$ is the zero-boundary GFF in their normalization, so the charge is $1/\sqrt3$.

For the complex polarization field $\Phi_\delta^{\mathbb C}$ of Remark~\ref{rem:complex-polarization}, we apply \cite[Lemma~4.7, (78)]{ADHLM} to both the cosine and sine replacement errors. At fixed $\eps$, height convergence and the vanishing dual shift $(\delta/2,\delta/2)$ give joint convergence of the two approximations to the real and imaginary parts of $\mathsf r_\eps\exp(\ii\pi\langle h_D,\varphi_{\eps,\cdot}\rangle)$. Letting $\eps\to0$, we obtain convergence to the imaginary Gaussian multiplicative chaos
\begin{equation*}
 \Phi_\delta^{\mathbb C}\ \xrightarrow[\delta\to0]{\mathrm{law}}\ \wickord{e^{\ii\pi h_D}} \qquad\text{in }\mathrm H^{-s}_{\loc}(D;\mathbb C),\qquad s>1/6.
\end{equation*}
\end{remark}

\begin{remark}[Other points on the critical line]
For $1\le q\le4$, the BKW formula \cite[(18)]{DCKLM} has angle $\theta=\arccos(\sqrt q/2)$ in place of $\pi/4$ in \eqref{eq:loop-observable}. Here $\theta=\pi(1-\mathsf g/4)$ and $8/3\le\mathsf g\le4$. Let $p$ be the mass enclosed by the marked loop. The display following \eqref{e.A=A_R} becomes
\begin{equation*}
 \frac{\cos(\theta-\pi p/2)+\cos(\theta+\pi/2-\pi p/2)}{2\cos\theta}=\frac{1-\tan\theta}{2}\cos(\pi p/2)+\frac{1+\tan\theta}{2}\sin(\pi p/2).
\end{equation*}
For a point mass at $v$, the two cases are $p=0$ when the marked loop excludes $v$ and $p=1$ when it encloses $v$. At $q=2$, we have $\theta=\pi/4$ and $\tan\theta=1$, so the averaged factor is zero in the first case and one in the second. On the enclosure event all other factors also equal one, which gives \eqref{e.A+A=21}. For $q\ne2$, the averaged factor at $p=0$ is $(1-\tan\theta)/2\ne0$. The value $\tan\theta=0$ occurs at $q=4$. Thus, at $q=2$, averaging reduces the signed loop product to a positive enclosure event for one marked loop. Its limiting ratio of enclosure probabilities is determined by the rooted $\mathrm{SLE}_{16/3}$ loop measure, as in \eqref{eq:wind-mass}. For $q\ne2$, this adjacent-face cancellation fails. 

If $N_u$ counts loops enclosing $u$ but not $v$, and $N_v$ is defined by exchanging $u$ and $v$, the two-point function is the FK expectation of $(-\tan\theta)^{N_u}(\tan\theta)^{N_v}$. At $q=2$, the product is $(-1)^{N_u}$. The dual insertion has zero expectation, so the adjacent-face average gives $\phi_\delta[(-1)^{N_u}]=2\phi_\delta(v\in\operatorname{int}\ell(u,u^*))$, as in \eqref{eq:intro-spin-enclosure}. At $q=4$ this is the probability that no loop separates the two points, which is the case considered in~\cite{CXPotts2026}. For $2<q<4$, absolute values yield a polynomial upper bound with an unspecified exponent \cite[(3.16) and Theorem~3.4 of the arXiv version]{LisDeloc}. For $1\le q<2$, even the absolute weight grows with $N_u+N_v$. To recover the predicted two-point ratio $|x-y|^{-1/\mathsf g}$ and identify the field by this method, one would need sharp estimates for the signed expectation and its mollified analogue in \eqref{eq:intro-mixed-bkw}. 
\end{remark}

\begin{remark}[OpenAI's result on the current-cluster limit]
For each $4/3<\mathsf g\le4$, the October~6 preprint \cite[Theorem~2.3]{OpenAIAT2026} states joint convergence of the height and the primal and dual current-cluster supports for admissible approximations of bounded Jordan domains with wired primal and free dual boundary conditions. It constructs the limiting supports from two-valued local sets of the GFF, as predicted in \cite[Conjecture~1.2]{AHL2026}. The theorem leaves convergence of the cluster area measures open, so it does not by itself identify the polarization field in \cite[Conjecture~1.1]{AHL2026}. At $\mathsf g=3$, Proposition~\ref{prop:intro-moments} gives the mixed covariance used here to identify that field in the full plane.
Our proofs do not use the results released by OpenAI.
\end{remark}

\smallskip
\noindent\textbf{Organization of the paper.}
Section~\ref{sec:height-phase} proves joint convergence of the height $H^{\tssquare}_\delta$ and the phase $\Theta_\delta$. Section~\ref{sec:height} constructs the continuum Wick cosine $\Psi$ and computes the limiting covariance of its lattice regularization $\Psi_{\delta,\eps}$. Section~\ref{sec:two-point-bounds} gives a uniform bound on the polarization two-point function of $\Phi_\delta$, and Section~\ref{sec:compactness} identifies its limit away from the diagonal. Section~\ref{sec:mixed-covariance} computes the mixed covariance of $\Phi_\delta$ and $\Psi_{\delta,\eps}$. Section~\ref{sec:closure} combines these estimates to prove Theorem~\ref{thm:field}. Appendix~\ref{s.appendix} constructs the coupling of the AT spins, the dual polarization, and the height used in Lemma~\ref{lem:state-construction}.

\smallskip\noindent\textbf{Acknowledgment.}
We thank Marcin Lis for drawing our attention to his earlier work on the two-point function \cite{LisDeloc}. HBC acknowledges funding from the NYU Shanghai Start-Up Fund and support from the NYU--ECNU Institute of Mathematical Sciences at NYU Shanghai. 

\smallskip\noindent\textbf{AI usage.}
The proof of the main result was obtained through a series of exchanges with ChatGPT (GPT-5.6 and GPT-6) in late August and September 2026. From October through early December 2026, ChatGPT (GPT-6 and GPT-6.2) was also used to draft and revise the manuscript and to check and refine parts of the proof.

\section{Convergence of the \texorpdfstring{height $H_\delta$}{height} and \texorpdfstring{phase $\Theta_\delta$}{phase}}
\label{sec:height-phase}

\subsection{A translation estimate for the height}
For $f:\R^2\to\R$ and $b\in\R^2$, define
\begin{equation}
 (T_bf)(x):=f(x-b),\qquad x\in\R^2.
 \label{eq:translation}
\end{equation}
For a function on $\delta\Z^{2,\tssquare}$, we use the same definition of $T_b$ when $b\in\delta\Z^{2,\tssquare}$.

\begin{lemma}
\label{lem:arms-circle-translation}
For $R>0$ and $f\in C_{\mathrm c}^1(B_R(0);\R)$, we have
\begin{equation}
 \E_{\delta}|\langle H_\delta^{\tssquare},T_{x+b}f-T_xf\rangle|^2\lesssim_R\|\nabla f\|_{\mathrm L^\infty}^2\delta^2
 \label{eq:arms-circle-translation}
\end{equation}
uniformly in $x,b\in\R^2$ and $\delta\le1$ with $|b|\le2\delta$.
\end{lemma}

\begin{proof}
For $u_1,v_1,u_2,v_2\in\delta\Z^{2,\tssquare}$ with $u_i\ne v_i$, put
\begin{equation*}
 d:=\min\{|u_1-v_1|,|u_2-v_2|\}\quad\text{and}\quad r:=\dist(\{u_1,v_1\},\{u_2,v_2\}).
\end{equation*}
The $k=2$ case of \cite[Theorem~4.5, equations~(28)--(30)]{DCKLM} (with face mesh $\delta/\sqrt2$ and height $2H_\delta$), together with Lemma~\ref{lem:state-construction}\textup{(\ref{item:state-six-vertex})}, gives
\begin{equation}
 \bigl|\E_{\delta}((H_\delta(u_1)-H_\delta(v_1))(H_\delta(u_2)-H_\delta(v_2)))\bigr|
 \lesssim1\vee\log\frac{d}{(\delta/\sqrt2)\vee r}.
 \label{eq:height-increment-regularity}
\end{equation}
The difference $T_bf-f$ has integral zero and is supported in $B_{R+2}(0)$. When expanding the square in \eqref{eq:arms-circle-translation}, we may subtract $H_\delta^{\tssquare}(x+4(R+2)e_1)$ and $H_\delta^{\tssquare}(x-4(R+2)e_1)$ from the first and second height factors, respectively. These two points are separated from $x+B_{R+2}(0)$ and from each other. By \eqref{eq:height-increment-regularity} and $\|T_bf-f\|_{\mathrm L^\infty}\lesssim\delta\|\nabla f\|_{\mathrm L^\infty}$, we obtain
\begin{equation*}
 \E_{\delta}|\langle H_\delta^{\tssquare},T_{x+b}f-T_xf\rangle|^2\lesssim_R\delta^2\|\nabla f\|_{\mathrm L^\infty}^2\int_{|z|\le4(R+2)}\bigl(1\vee\log(4(R+2)/|z|)\bigr)\dd z\lesssim_R\delta^2\|\nabla f\|_{\mathrm L^\infty}^2.
\end{equation*}
\end{proof}

\subsection{Convergence of height pairings and the phase}
The six-vertex convergence theorem identifies the limiting height modulo constants. To recover the joint law with $\Theta_\delta$, we also need the Fourier coefficients of the phase.
Recall $h$ from \eqref{eq:GFF-covariance}. For a compactly supported signed measure $\nu$ of mass zero and finite logarithmic energy (see \cite[Definition~2.5]{DCKLM}), Lemma~\ref{lem:state-construction}\textup{(\ref{item:state-six-vertex})} allows us to apply \cite[Definition~2.7(ii) and Theorem~2.8]{DCKLM}, which give
\begin{equation}
 \lim_{\delta\to0}\operatorname{Law}\bigl(\langle H_\delta^{\tssquare},\nu\rangle\bigr)=\operatorname{Law}\bigl(\langle h,\nu\rangle\bigr),
 \label{eq:arms-generalized-height}
\end{equation}
with weak convergence of the joint laws for every fixed finite collection of such measures.\footnote{The height in \cite[Definition~2.5]{DCKLM} is $2H_\delta$. At $\mathsf c=\sqrt{2+\sqrt2}$, its variance factor is $\sigma^2=8/(3\pi)$ by \cite[Theorem~2.8, equation~(17)]{DCKLM}, and its GFF kernel is $-(2\pi)^{-1}\log|z-w|$ by \cite[equation~(12)]{DCKLM}. Thus the kernel for $H_\delta$ has coefficient $(1/2)^2[8/(3\pi)]/(2\pi)=1/(3\pi^2)$, as in \eqref{eq:GFF-covariance}. The fixed rotation and change of mesh leave logarithmic energy unchanged on measures of mass zero.}

\begin{lemma}
\label{lem:arms-charged-circle}
Let $F\in C_{\mathrm c}^\infty(\R^2;\R)$ satisfy $\int F=m\pi$ with $m\in\Z\setminus\{0\}$. Then we have 
\begin{equation}
 \lim_{\delta\to0}
 \E_{\delta}\exp(\ii\langle H_\delta^{\tssquare},F\rangle)=0.
 \label{eq:arms-charged-circle}
\end{equation}
\end{lemma}

\begin{proof}
The exponential is well-defined modulo a common height shift by $2\Z$ because $\int F\in\pi\Z$. Recall the translation operator $T_b$ from \eqref{eq:translation}. For every $N\in\N$ and $R>0$, set $z_{j,\delta}:=\delta\lfloor jR/\delta\rfloor e_1\in\delta\Z^2$ for $j\in\{1,\ldots,N\}$. Then $|z_{j,\delta}-jRe_1|<\delta$.
The law of $H_\delta$ modulo $2\Z$ is invariant under translations by vectors in $\delta\Z^2$, so the Cauchy--Schwarz inequality gives
\begin{equation}
 \bigl|\E_{\delta} e^{\ii\langle H_\delta^{\tssquare},F\rangle}\bigr|^2 \leq\E_{\delta}\Bigl|\frac1N\sum_{j=1}^N e^{\ii\langle H_\delta^{\tssquare},T_{z_{j,\delta}}F\rangle}\Bigr|^2 =\frac1{N^2}\sum_{j,k=1}^N \E_{\delta} e^{\ii\langle H_\delta^{\tssquare}, T_{z_{j,\delta}}F-T_{z_{k,\delta}}F\rangle}. \label{eq:arms-circle-phase-average}
\end{equation}
Applying Lemma~\ref{lem:arms-circle-translation} with $f=F$, $x=jRe_1$ and $b=z_{j,\delta}-jRe_1$ gives
\begin{equation*}
 \E_{\delta}|\langle H_\delta^{\tssquare},T_{z_{j,\delta}}F-T_{jRe_1}F\rangle|^2\lesssim\delta^2.
\end{equation*}
Using $|e^{\ii a}-e^{\ii b}|\le|a-b|$ and this estimate for $j$ and $k$, we can replace $T_{z_{j,\delta}}F-T_{z_{k,\delta}}F$ by $T_{jRe_1}F-T_{kRe_1}F$ in each expectation in \eqref{eq:arms-circle-phase-average} with error $\lesssim\delta$. By \eqref{eq:arms-generalized-height}, we obtain
\begin{equation*}
 \lim_{\delta\to0}\E_{\delta} e^{\ii\langle H_\delta^{\tssquare},T_{z_{j,\delta}}F-T_{z_{k,\delta}}F\rangle}=\exp\bigl(-\frac12\E[\langle h,T_{jRe_1}F-T_{kRe_1}F\rangle^2]\bigr).
\end{equation*}
For $j\ne k$ and $R>2\diam(\supp F)$, \eqref{eq:GFF-covariance} and $\int F=m\pi$ give
\begin{equation*}
\begin{split}
 \E[\langle h,T_{jRe_1}F-T_{kRe_1}F\rangle^2] &=\frac2{3\pi^2}\iint F(z)F(w)\log\frac{|(j-k)Re_1+z-w|}{|z-w|}\dd z\dd w\\
 &=\frac23m^2\log(|j-k|R)+O(1).
\end{split}
\end{equation*}
The limit of each term with $j\ne k$ in \eqref{eq:arms-circle-phase-average} is thus $\lesssim(|j-k|R)^{-m^2/3}$, whereas each term with $j=k$ equals $1$. Substituting these bounds into \eqref{eq:arms-circle-phase-average}, we obtain
\begin{equation*}
 \limsup_{\delta\to0}
 \bigl|\E_{\delta} e^{\ii\langle H_\delta^{\tssquare},F\rangle}\bigr|^2
 \lesssim\frac1N+R^{-m^2/3}.
\end{equation*}
Sending $R\to\infty$ and then $N\to\infty$ proves \eqref{eq:arms-charged-circle}.
\end{proof}

Recall that $\mathcal D_0$ is defined immediately before \eqref{eq:GFF-covariance}. For $f\in\mathcal D_0$, \eqref{eq:GFF-covariance} and \eqref{eq:arms-generalized-height} give
\begin{equation}
 \lim_{\delta\to0}\E_{\delta} e^{\ii\pi\langle H_\delta^{\tssquare},f\rangle}
 =\exp\Big(-\frac16\iint-\log|z-w|f(z)f(w)\dd z\dd w\Big).
 \label{eq:height-characteristic}
\end{equation}
Recall the lattice phase $\Theta_\delta$ from \eqref{eq:lattice-phase}.
\begin{lemma}\label{prop:height-phase} 
For $m\in\N$ and $f_1,\ldots,f_m\in\mathcal D_0$, we have the weak limit on $\R^m\times\mathbb T$
\begin{equation}
 \lim_{\delta\to0}\operatorname{Law}\bigl((\langle H_\delta^{\tssquare},f_j\rangle)_{j=1}^m,\Theta_\delta\bigr)
 =\operatorname{Law}\bigl((\langle h,f_j\rangle)_{j=1}^m,\Theta\bigr).
 \label{eq:height-phase}
\end{equation}
\end{lemma}
\begin{proof}
Fix $t_1,\ldots,t_m\in\R$ and $n\in\Z$. The characteristic function of the lattice law in \eqref{eq:height-phase}, evaluated at $(t_1,\ldots,t_m,n)$, is $\E_{\delta}\exp(\ii\langle H_\delta^{\tssquare},\sum_{j=1}^m t_jf_j+n\pi\chi\rangle)$.
Equation~\eqref{eq:arms-generalized-height} and Lemma~\ref{lem:arms-charged-circle} give
\begin{equation*}
 \lim_{\delta\to0}\E_{\delta}\exp\bigg(\ii\bigg\langle H_\delta^{\tssquare},\sum_{j=1}^m t_jf_j+n\pi\chi\bigg\rangle\bigg)
 =\1_{\{n=0\}}\exp\bigg(-\frac12\E\bigg[\bigg\langle h,\sum_{j=1}^m t_jf_j\bigg\rangle^2\bigg]\bigg).
\end{equation*}
The right-hand side is the characteristic function of $((\langle h,f_j\rangle)_{j=1}^m,\Theta)$, so the continuity theorem gives \eqref{eq:height-phase}.
\end{proof}

\section{The covariance of the \texorpdfstring{regularized height cosine $\Psi_{\delta,\eps}$}{regularized height cosine}}
\label{sec:height}

The field $\Psi_{\delta,\eps}$ in \eqref{eq:lattice-regularization} is the lattice counterpart of the regularized Wick cosine $\Psi_\eps$ in \eqref{eq:continuum-regularization}. 
Adding an even integer to the height leaves $\Psi_{\delta,\eps}$ unchanged. We first compute the covariance of the continuum field and then use Lemma~\ref{prop:height-phase} to obtain the lattice limit.

\subsection{The continuum Wick cosine}
\label{sec:gaussian-covariance}
For $\eps,\eta>0$, define $G_{\eps,\eta}:\R^2\times\R^2\to\R$ by
\begin{equation}
 G_{\eps,\eta}(x,y):=\iint-\log|z-w|\varphi_{\eps,x}(z)\varphi_{\eta,y}(w)\dd z\dd w.
 \label{eq:regularized-log-kernel}
\end{equation}
For the Sobolev norm below, we use the function $J_s:\R^2\setminus\{0\}\to(0,\infty)$ given, for $s>0$, by
\begin{equation}
 J_s(z):=\frac1{4\pi\Gamma(s)}\int_0^\infty t^{s-2}\exp\left(-t-\frac{1}{4t}|z|^2\right)\dd t,
 \label{eq:sobolev-kernel}
\end{equation}
where $\Gamma(s):=\int_0^\infty t^{s-1}e^{-t}\dd t$. 
We use the Fourier convention following \eqref{eq:continuum-construction}. For $s>0$, the space $\mathrm H^{-s}(\R^2)$ consists of tempered distributions $v$ for which $(1+|\xi|^2)^{-s/2}\widehat v(\xi)$ belongs to $\mathrm L^2(\R^2)$. For $v\in C_{\mathrm c}^\infty(\R^2;\C)$, the norm and its integral representation are
\begin{align}
 \|v\|_{\mathrm H^{-s}}^2
 &:=\int_{\R^2}(1+|\xi|^2)^{-s}|\widehat v(\xi)|^2\dd\xi=\frac1{\Gamma(s)}\int_0^\infty e^{-t}t^{s-1}\int_{\R^2}e^{-t|\xi|^2}|\widehat v(\xi)|^2\dd\xi\dd t\nonumber\\
 &=\iint_{\R^2\times\R^2}J_s(x-y)v(x)\overline{v(y)}\dd x\dd y.
 \label{eq:sobolev-integral}
\end{align}
The second equality uses $(1+|\xi|^2)^{-s}=\Gamma(s)^{-1}\int_0^\infty e^{-t(1+|\xi|^2)}t^{s-1}\dd t$. The last equality follows by Fourier inversion of the Gaussian $e^{-t|\xi|^2}$, whose convolution kernel is $(4\pi t)^{-1}e^{-\frac{1}{4t}|x-y|^2}$. Since $J_s\ge0$ and $\int J_s=1$, approximation in $\mathrm L^2$ extends \eqref{eq:sobolev-integral} to compactly supported $v\in \mathrm L^2(\R^2;\C)$.

For bounded compactly supported Borel functions $f,g:\R^2\to\R$, set
\begin{equation}
 \mathfrak C(f,g):=\frac12\iint f(x)g(y)|x-y|^{-1/3}\dd x\dd y.
 \label{eq:C-bilinear}
\end{equation}
\begin{lemma}\label{lem:continuum}
For every $s>1/6$, the limit \eqref{eq:continuum-construction} exists in $\mathrm L^2(\Omega;\mathrm H^{-s}_{\loc}(\R^2))$, and we have 
\begin{equation}
 \E[\langle \Psi,f\rangle\langle \Psi,g\rangle]=\mathfrak C(f,g),
 \qquad f,g\in C_{\mathrm c}^\infty(\R^2;\R).
 \label{eq:continuum-covariance}
\end{equation}
\end{lemma}

\begin{proof}
\smallskip
\emph{Step 1. The regularized covariance.}
By the definitions of $G_{\eps,\eta}$ and $\mathsf r_\eps$ in \eqref{eq:regularized-log-kernel} and \eqref{eq:mollifier}, respectively, we have $G_{\eps,\eps}(x,x)=-\log\eps+S_\varphi=6\log \mathsf r_\eps$. Averaging over $\Theta$ and using \eqref{eq:GFF-covariance}, we obtain
\begin{equation}
 \E[\Psi_\eps(x)\Psi_\eta(y)]=\frac{\mathsf r_\eps \mathsf r_\eta}{2}\exp\bigl(-\frac{\pi^2}{2}\E[\langle h,\varphi_{\eps,x}-\varphi_{\eta,y}\rangle^2]\bigr)=\frac12\exp\bigl(\frac{1}{3} G_{\eps,\eta}(x,y)\bigr).
 \label{eq:continuum-two-scale}
\end{equation}
Since $-\log|\cdot|$ is continuous away from zero and $\int\varphi=1$, we have $G_{\eps,\eta}(x,y)\to-\log|x-y|$ as $\eps,\eta\to0$ for $x\ne y$.

Since $-\log|\cdot|$ is superharmonic on $\R^2$, averaging against the two radial mollifiers gives $G_{\eps,\eta}(x,y)\le-\log|x-y|$. By \eqref{eq:continuum-two-scale}, we have
\begin{equation}
 0\le\E[\Psi_\eps(x)\Psi_\eta(y)]\le\frac12|x-y|^{-1/3}
 \label{eq:continuum-majorant}
\end{equation}
uniformly in $x\ne y$ and $\eps,\eta\in(0,1]$.

\smallskip
\emph{Step 2. Construction in the local Sobolev spaces.} 
Fix $s\in(1/6,1)$ and $\zeta\in C_{\mathrm c}^\infty(\R^2;\R)$. Dropping $e^{-t}$ in \eqref{eq:sobolev-kernel} and substituting $u=|z|^2/(4t)$ gives
\begin{equation}
 J_s(z)\lesssim_s |z|^{2s-2},\qquad z\ne0.
 \label{eq:sobolev-kernel-bound}
\end{equation}

By \eqref{eq:sobolev-integral} and \eqref{eq:continuum-two-scale}, we have
\begin{equation*}
\begin{split}
 \E\|\zeta(\Psi_\eps-\Psi_\eta)\|_{\mathrm H^{-s}}^2 &=\frac12\iint J_s(x-y)\zeta(x)\zeta(y)\bigl(e^{\frac{1}{3} G_{\eps,\eps}(x,y)}+e^{\frac{1}{3} G_{\eta,\eta}(x,y)}-2e^{\frac{1}{3} G_{\eps,\eta}(x,y)}\bigr)\dd x\dd y\\
 &\lesssim\iint|\zeta(x)\zeta(y)|\,|x-y|^{2s-2-1/3}\dd x\dd y<\infty,
\end{split}
\end{equation*}
where we used the pointwise bounds \eqref{eq:continuum-majorant} and \eqref{eq:sobolev-kernel-bound} and $2s-2-1/3>-2$. Since $G_{\eps,\eta}(x,y)\to-\log|x-y|$ for $x\ne y$, dominated convergence gives
\begin{equation}
 \lim_{\eps,\eta\to0}\E\|\zeta(\Psi_\eps-\Psi_\eta)\|_{\mathrm H^{-s}}^2=0.
 \label{eq:continuum-cauchy}
\end{equation}
Completeness gives \eqref{eq:continuum-construction} for $1/6<s<1$, and continuous inclusion gives it for $s\ge1$.

Finally, dominated convergence using \eqref{eq:continuum-majorant} gives
\begin{equation*}
 \E[\langle \Psi,f\rangle\langle \Psi,g\rangle]=\lim_{\eps,\eta\to0}\E[\langle \Psi_\eps,f\rangle\langle \Psi_\eta,g\rangle]=\mathfrak C(f,g).
\end{equation*}
This proves \eqref{eq:continuum-covariance}.
\end{proof}

\subsection{The lattice covariance at fixed smoothing radii}
\begin{lemma}\label{lem:regularized-second}
For every $\eps,\eta>0$ and $x,y\in\R^2$, we have 
\begin{equation}
 \lim_{\delta\to0}\E_{\delta}[\Psi_{\delta,\eps}(x)\Psi_{\delta,\eta}(y)]
 =\frac12\exp\bigl(\frac{1}{3} G_{\eps,\eta}(x,y)\bigr).
 \label{eq:regularized-covariance-limit}
\end{equation}
As a consequence of \eqref{eq:regularized-covariance-limit} and \eqref{eq:continuum-majorant}, for every bounded compactly supported Borel function $f:\R^2\to\R$, we have
\begin{equation}
 \lim_{\eps\to0}\lim_{\delta\to0}
 \E_{\delta}[\langle \Psi_{\delta,\eps},f\rangle^2]=\mathfrak C(f,f).
 \label{eq:meso-second}
\end{equation}
\end{lemma}

\begin{proof}
By \eqref{eq:lattice-regularization}, we have $|\Psi_{\delta,\eps}(x)\Psi_{\delta,\eta}(y)|\le \mathsf r_\eps \mathsf r_\eta$ and $\Psi_{\delta,\eps}(x)=\mathsf r_\eps\cos(\Theta_\delta+\pi\langle H_\delta^{\tssquare},\varphi_{\eps,x}-\chi\rangle)$. By Lemma~\ref{prop:height-phase} and \eqref{eq:continuum-two-scale}, we obtain \eqref{eq:regularized-covariance-limit}. Equations \eqref{eq:regularized-covariance-limit} and \eqref{eq:continuum-majorant} give
\begin{equation*}
 \lim_{\eps\to0}\lim_{\delta\to0}\E_\delta[\langle\Psi_{\delta,\eps},f\rangle^2]=\lim_{\eps\to0}\frac12\iint f(x)f(y)e^{G_{\eps,\eps}(x,y)/3}\,dx\,dy=\mathfrak C(f,f).
\end{equation*}
\end{proof}

\section{The uniform bound on \texorpdfstring{the polarization covariance $\E_{\delta}[\Phi_\delta(x)\Phi_\delta(y)]$}{the polarization covariance}}
\label{sec:two-point-bounds}

We prove the bound \eqref{eq:B} for the field $\Phi_\delta$ in \eqref{eq:lattice-phase} with normalization \eqref{eq:normalization}, including points in the same lattice cell. First, we express the polarization correlation as twice the probability that an FK loop through a prescribed medial edge encloses a given primal face. We then compare this enclosure probability with the two-arm probability. A lower bound for two arms across an annulus controls the ratio of correlations at different distances and yields Proposition~\ref{prop:arms-B}. The loop cancellation also gives \eqref{eq:loop-positive-mixed-reduction}, which we use in Section~\ref{sec:mixed-covariance}.

\subsection{FK identities for the polarization covariance}
\label{sec:loop-identities}

Recall the FK law $\phi_\delta$ in \eqref{e.phi_delta}, the loops $\mathcal L_\delta$, and the product \eqref{eq:loop-observable} from Section~\ref{sec:intro-fk}. For finitely supported $F$ with $\sum_xF(x)\in\{0,-\pi/2\}$, the same formula defines $\mathcal A_F(\mathcal L)$ for every subcollection $\mathcal L\subset\mathcal L_\delta$, since all but finitely many factors equal one. For a finitely supported probability weight $f$, each factor of $\mathcal A_{-\frac\pi2f}(\mathcal L)$ lies in $[1,\sqrt2]$.

The face weights $\varphi_{\delta,\eps,y}^{\tssquare}$ in \eqref{eq:face-weights} are supported in $B_{\eps+\delta}(y)$ and satisfy
\begin{equation*}
 \langle \varphi_{\delta,\eps,y}^{\tssquare},H_\delta\rangle_{\tssquare}=\langle H_\delta^{\tssquare},\varphi_{\eps,y}\rangle.
\end{equation*}
Translation invariance makes $\phi_\delta[\mathcal A_{-\frac{\pi}{2} \varphi_{\delta,\eps,y}^{\tssquare}}(\mathcal L_\delta)]$ independent of $y\in\delta\Z^2$. 

For a finitely supported probability weight $f$ on $\delta\Z^{2,\tssquare}$, define $M_\delta(\cdot;f):\delta\Z^{2,\tssquare}\to[-1,1]$ by
\begin{equation}
 M_\delta(z;f):=\E_{\delta}\cos\bigl(\pi(H_\delta(z)-\langle f,H_\delta\rangle_{\tssquare})\bigr).
 \label{eq:M-definition}
\end{equation}
For a primal vertex $u$, \eqref{eq:spin-height} and \eqref{eq:lattice-phase} give
\begin{equation}
 M_\delta(u;f) = \E_{\delta}[\tau_\delta(u)\cos(\pi\langle f,H_\delta\rangle_{\tssquare})]
 = \mathsf a_\delta^{-1} \E_{\delta}[\Phi_\delta(u)\cos(\pi\langle f,H_\delta\rangle_{\tssquare})].
 \label{eq:M-mixed}
\end{equation}
For a face $x$, let $\boldsymbol{\delta}_x$ denote the unit mass at $x$. For primal vertices $u,x$, taking $f=\boldsymbol{\delta}_x$ gives
\begin{equation}
 M_\delta(u;\boldsymbol{\delta}_x)=\E_{\delta}[\tau_\delta(u)\tau_\delta(x)]=\mathsf a_\delta^{-2}\E_{\delta}[\Phi_\delta(u)\Phi_\delta(x)].
 \label{eq:M-primal}
\end{equation}

\begin{lemma}\label{lem:BKW}
For finitely supported probability weights $f,g$ on $\delta\Z^{2,\tssquare}$ and $x\in\delta\Z^2$, we have  
\begin{equation}
 \phi_\delta[\mathcal A_{\frac{\pi}{2} (f-g)}(\mathcal L_\delta)]=\E_{\delta} e^{\ii\pi\langle f-g,H_\delta\rangle_{\tssquare}}\quad\text{and}\quad\phi_\delta[\mathcal A_{\frac{\pi}{2} (f-\boldsymbol{\delta}_x)}(\mathcal L_\delta)]=M_\delta(x;f).
 \label{eq:BKW-products}
\end{equation}
\end{lemma}

\begin{proof}
In \eqref{eq:BKW-zero-charge}, using the charge $f-g$ gives the first identity in \eqref{eq:BKW-products}; using the charge $f-\boldsymbol{\delta}_x$ and using \eqref{eq:M-definition} gives the second.
\end{proof}

\subsubsection{Cancellation for adjacent primal and dual faces}
\label{sec:adjacent-face-cancellation}

We extend Lis's cancellation argument \cite[(3.18)]{LisDeloc} from a point mass $\boldsymbol{\delta}_x$ to a finitely supported probability weight $f$. Fix an incident primal--dual pair $(u,u^*)\in\delta\Z^2\times\delta\Z^{2,*}$, and denote the loop through the intervening medial edge by 
\begin{equation}
 \ell(u,u^*):=\text{the unique loop in $\mathcal L_\delta$ crossing $[u,u^*]$}.
 \label{eq:incident-edge-loop}
\end{equation}
Exactly one of $u,u^*$ lies in $\operatorname{int}\ell(u,u^*)$. For a finitely supported probability weight $f$, put $p_\ell=\sum_{x'\in\operatorname{int}\ell}f(x')$ for $\ell\in\mathcal L_\delta$, and define $D(t)=\cos(\pi t/2)+\sin(\pi t/2)$ for $t\in\R$. Define the events
\begin{equation}
 E_f:=\{p_{\ell(u,u^*)}=1\}\quad\text{and}\quad E_f^{\rm part}:=\{0<p_{\ell(u,u^*)}<1\}.
 \label{eq:loop-enclosure-events}
\end{equation}
Thus $E_f$ requires $\ell(u,u^*)$ to enclose the whole support of $f$, whereas $E_f^{\rm part}$ requires positive $f$-mass both inside and outside $\ell(u,u^*)$. In \eqref{eq:loop-observable}, a loop $\ell$ contributes $D(p_\ell)$ for the charge $-\frac\pi2f$ and $D(p_\ell-\1_{\{z\in\operatorname{int}\ell\}})$ for $\frac\pi2(\boldsymbol\delta_z-f)$, where $z$ is a face.

\begin{lemma}\label{lem:loop-rooted-cancellation}
For every finitely supported probability weight $f$, we have
\begin{equation}
 \left|\frac{M_\delta(u;f)+M_\delta(u^*;f)}2
           -\phi_\delta[\mathcal A_{-\frac{\pi}{2} f}(\mathcal L_\delta) \1_{E_f}]\right|
 \le\phi_\delta[\mathcal A_{-\frac{\pi}{2} f}(\mathcal L_\delta) \1_{E_f^{\rm part}}].
 \label{eq:loop-B-root-bounds}
\end{equation}
\end{lemma}

\begin{proof}
For $z=u,u^*$, the factors $D(p_\ell-\1_{\{z\in\operatorname{int}\ell\}})$ coincide except at $\ell(u,u^*)$, which encloses exactly one of the two vertices. Since $(D(a-1)+D(a))/2=\sin(\pi a/2)$, averaging over $z$ gives
\begin{equation}
 \frac{\sum_{z\in\{u,u^*\}}\mathcal A_{\frac\pi2(\boldsymbol\delta_z-f)}(\mathcal L_\delta)}
 {2\mathcal A_{-\frac\pi2 f}(\mathcal L_\delta)}
 =\frac{\sin(\pi p_{\ell(u,u^*)}/2)}{D(p_{\ell(u,u^*)})}
 \prod_{\ell\ne\ell(u,u^*)}\frac{D(p_{\ell}-\1_{\{u\in\operatorname{int}\ell\}})}{D(p_{\ell})}.
 \label{eq:loop-cancellation-ratio}
\end{equation}
For $0\le a\le1$, we have $D(a)\ge1$, $|D(a-1)|\le D(a)$ and $0\le\sin(\pi a/2)\le D(a)$. Taking absolute values in \eqref{eq:loop-cancellation-ratio} gives
\begin{equation}
 \bigg|\tfrac12\sum_{z\in\{u,u^*\}}\mathcal A_{\frac\pi2(\boldsymbol\delta_z-f)}(\mathcal L_\delta)\bigg|
 \le \mathcal A_{-\frac\pi2 f}(\mathcal L_\delta).
 \label{eq:loop-cancellation-bound}
\end{equation}
If $p_{\ell(u,u^*)}=0$, the sine in \eqref{eq:loop-cancellation-ratio} vanishes. If $p_{\ell(u,u^*)}=1$, every $\ell\ne\ell(u,u^*)$ enclosing $u$ also encloses $u^*$ and $\ell(u,u^*)$, so $p_{\ell}=1$ and its ratio is $D(0)/D(1)=1$. A loop excluding $u$ also contributes $1$. Thus the quotient in \eqref{eq:loop-cancellation-ratio} is $0$ on $(E_f\cup E_f^{\rm part})^c$ and $1$ on $E_f$. On $E_f^{\rm part}$ we use \eqref{eq:loop-cancellation-bound}. Taking FK expectations and applying the first identity in Lemma~\ref{lem:BKW} to the weights $\boldsymbol\delta_z,f$, we obtain \eqref{eq:loop-B-root-bounds} by taking real parts and using \eqref{eq:M-definition}.
\end{proof}

\begin{corollary}\label{cor:loop-single-root}
For primal vertices $u,x$ and any dual face $u^*$ incident to $u$, we have
\begin{equation}
 \E_{\delta}[\tau_\delta(u)\tau_\delta(x)]
 =2\phi_\delta(x\in\operatorname{int}\ell(u,u^*)).
 \label{eq:loop-single-root-two-point}
\end{equation}
\end{corollary}

\begin{proof}
For $f=\boldsymbol{\delta}_x$, we have $\mathcal A_{-\frac{\pi}{2} f}(\mathcal L_\delta)=1$ and $E_f^{\rm part}=\varnothing$, since every enclosed mass is zero or one. The cosine in \eqref{eq:M-definition} vanishes at $z=u^*$, since $H_\delta(u^*)-H_\delta(x)\in\Z+1/2$. Substituting \eqref{eq:M-primal} into \eqref{eq:loop-B-root-bounds} gives \eqref{eq:loop-single-root-two-point}.
\end{proof}

Define $P_\delta:(\delta\Z^2)^2\to[0,1/2]$ by
\begin{equation}
 P_\delta(u,x):=\phi_\delta(x\in\operatorname{int}\ell(u,u^*)).
 \label{eq:enclosure-probability}
\end{equation}
Corollary~\ref{cor:loop-single-root} shows that this probability does not depend on the dual face $u^*$ incident to $u$. Recall the cell vertex $x^\delta$ defined before \eqref{eq:normalization}. Equations~\eqref{eq:normalization}, \eqref{eq:lattice-phase}, \eqref{eq:M-primal} and \eqref{eq:loop-single-root-two-point} give
\begin{equation}
 \E_{\delta}[\Phi_\delta(x)\Phi_\delta(y)]
 =\frac{P_\delta(x^\delta,y^\delta)}{2P_\delta(0,e_1^\delta)}.
 \label{eq:root-covariance-ratio}
\end{equation}

\subsubsection{The adjacent-face error for smooth weights}

For the face weights $\varphi_{\delta,\eps,y}^{\tssquare}$ in \eqref{eq:face-weights}, write $E_\varphi$ and $E_\varphi^{\rm part}$ for the events in \eqref{eq:loop-enclosure-events} that the marked loop encloses all or only part of their mass.

\begin{lemma}\label{lem:loop-positive-mixed-reduction}
For each $\eps>0$ there are $C_\eps,\delta_\eps>0$ such that, for $\delta<\delta_\eps$, $y\in\R^2$ and any incident primal--dual pair $(u,u^*)$,
\begin{equation}
 \bigl|M_\delta(u;\varphi_{\delta,\eps,y}^{\tssquare})-\phi_\delta[\mathcal A_{-\frac\pi2\varphi_{\delta,\eps,y}^{\tssquare}}(\mathcal L_\delta)\1_{E_\varphi}]\bigr|
 \le C_\eps\delta+\phi_\delta[\mathcal A_{-\frac\pi2\varphi_{\delta,\eps,y}^{\tssquare}}(\mathcal L_\delta)\1_{E_\varphi^{\rm part}}].
 \label{eq:loop-positive-mixed-reduction}
\end{equation}
\end{lemma}

\begin{proof}
Put $b=u^*-u$. Translating the face weights translates their center, so \eqref{eq:face-weights} and \eqref{eq:translation} give
\begin{equation}
 \langle \varphi_{\delta,\eps,y+b}^{\tssquare}-\varphi_{\delta,\eps,y}^{\tssquare},H_\delta\rangle_{\tssquare}
 =\langle H_\delta^{\tssquare},T_b\varphi_{\eps,y}-\varphi_{\eps,y}\rangle.
 \label{eq:loop-translation-pairing}
\end{equation}
Since $|b|=\delta/\sqrt2$, Lemma~\ref{lem:arms-circle-translation} applied to $\varphi_{\eps,0}$ at $y$ gives
\begin{equation}
 \E_{\delta}|\langle H_\delta^{\tssquare},T_b\varphi_{\eps,y}-\varphi_{\eps,y}\rangle|^2\lesssim_\eps\delta^2.
 \label{eq:loop-smooth-translation}
\end{equation}
Stationarity of the gradient law in Lemma~\ref{lem:state-construction}\textup{(\ref{item:state-six-vertex})} gives
\begin{equation}
 M_\delta(u;\varphi_{\delta,\eps,y}^{\tssquare})=M_\delta(u^*;\varphi_{\delta,\eps,y+b}^{\tssquare}).
 \label{eq:loop-M-translation}
\end{equation}
Using $|\cos a-\cos a'|\le|a-a'|$, Cauchy--Schwarz and \eqref{eq:loop-translation-pairing}--\eqref{eq:loop-M-translation}, we obtain
\begin{equation}
 |M_\delta(u;\varphi_{\delta,\eps,y}^{\tssquare})-M_\delta(u^*;\varphi_{\delta,\eps,y}^{\tssquare})|\lesssim_\eps\delta.
 \label{eq:loop-adjacent-source-error}
\end{equation}
Thus replacing the average of the two terms in \eqref{eq:loop-B-root-bounds} by its primal term costs at most $C_\eps\delta$. This gives \eqref{eq:loop-positive-mixed-reduction}.
\end{proof}

We use Lemma~\ref{lem:loop-positive-mixed-reduction} in Section~\ref{sec:mixed-covariance}. The remainder of the present section uses \eqref{eq:loop-single-root-two-point} to bound $\E_{\delta}[\tau_\delta(u)\tau_\delta(x)]$. 

\subsubsection{Loop radius and bounded shifts of the correlation}

We work on the lattice $\Z^2$ with the FK--Ising law $\phi_1$ in \eqref{e.phi_delta}.

For $R>0$ and $x\in\R^2$, set $\Lambda_R(x):=x+[-R,R]^2$ and $\Lambda_R:=\Lambda_R(0)$. We use the polygonal embeddings of lattice paths and truncate their crossings at the geometric box boundaries, for both primal and dual paths. For $j\in2\N$ and $r,R\in\N$ with $1\le r<R$, let $\mathcal A_j(r,R)$ be the event that $j$ disjoint arms, alternating between primal-open and dual-open, cross $\Lambda_R\setminus\Lambda_r$. Define
\begin{equation}
 \pi_j(r,R):=\phi_1(\mathcal A_j(r,R)),\qquad j\in2\N,\quad 1\le r<R.
 \label{eq:arm-probabilities}
\end{equation}

For a finite lattice domain $D$ and a partition $\xi$ of its boundary vertices, let $\phi_D^\xi$ denote the FK--Ising law in \eqref{eq:FK-finite-law}, with vertices in each block of $\xi$ identified when counting clusters. 
For an axis-aligned rectangle $Q$ with vertices in $\Z^2$, let $\mathscr C(Q)$ be the event of a horizontal primal-open crossing of $Q$. 
The \textbf{Russo--Seymour--Welsh (RSW) inequality} \cite[Theorem~1.1]{CDH}, together with duality, gives, for every $\rho\ge1$, a constant $c_\rho>0$ such that 
\begin{equation}
 \phi_D^\xi(\mathscr C(Q))\ge c_\rho,
 \label{eq:arms-rectangle-crossing}
\end{equation}
whenever $Q\subset D$ and the ratio of its horizontal to vertical side lengths lies in $[\rho^{-1},\rho]$, uniformly in $D,Q,\xi$. The same bound holds for dual-open crossings and, by rotation, for vertical crossings. The \textbf{quasi-multiplicativity} of two-arm probabilities \cite[Theorem~1.3]{CDH} gives $C_{\rm qm}\ge1$ such that
\begin{equation}
 C_{\rm qm}^{-1}\pi_2(r,s)\pi_2(s,R)\le\pi_2(r,R)\le C_{\rm qm}\pi_2(r,s)\pi_2(s,R),\qquad 1\le r<s<R.
 \label{eq:arms-quasi-multiplicativity}
\end{equation}
%In particular, changing either radius by a fixed factor changes the probability by at most a constant, provided the resulting annulus is nonempty and its inner radius is at least $r_*$. These constants may depend on the fixed factors.

Recall from the paragraph following \eqref{eq:medial-lattice} that primal vertices are the centers of primal faces of the medial lattice $\Z^{2,\times}$. Fix the medial edge $e_0^\times:=[(0,1/2),(1/2,0)]$ on the boundary of the face centered at $0\in\Z^2$.
For each medial edge $e$, let $\ell(e)$ be the FK interface containing $e$. 

Since each interface separates a primal-open cluster from a dual-open cluster, the standard RSW toolbox gives almost-sure finiteness of all $\ell(e)$ and constants $c,C>0$ and $R_*\in\N$ such that
\begin{equation}
 c\pi_2(1,R)\le\phi_1(\ell(e_0^\times)\not\subset\Lambda_R)\le C\pi_2(1,R),\qquad R\in\N,\quad R\ge R_*.
 \label{eq:loop-radius}
\end{equation}

Define $\boldsymbol{\tau}:\Z^2\to[0,1]$ by 
\begin{equation}
 \boldsymbol{\tau}(z):=\E_{1}[\tau_1(0)\tau_1(z)],\qquad z\in\Z^2.
 \label{eq:q-definition}
\end{equation}

\begin{lemma}
\label{lem:root-GKS-shifts}
For every $x,y\in\Z^2$, we have $\boldsymbol{\tau}(x)>0$ and
\begin{equation*}
 \boldsymbol{\tau}(x+y)\ge \boldsymbol{\tau}(x)\boldsymbol{\tau}(y).
\end{equation*}
\end{lemma}

\begin{proof}
For an AT model on a finite graph $G=(V,E)$ with nonnegative interaction coefficients and both spin configurations fixed to $+1$ on the boundary, write $\E_G$ for expectation. For $A,B\subset V$, put $\sigma_A:=\prod_{u\in A}\sigma(u)$ and $\widetilde\sigma_B:=\prod_{u\in B}\widetilde\sigma(u)$. The GKS inequality \cite[p.~466]{KellySherman1968}, stated for the AT model in \cite[Section~1, (GKS)]{ADG2024}, gives 
\begin{equation}
 \E_G[\sigma_A\widetilde\sigma_B\sigma_C\widetilde\sigma_D]\ge\E_G[\sigma_A\widetilde\sigma_B]\E_G[\sigma_C\widetilde\sigma_D],\qquad A,B,C,D\subset V.
 \label{eq:root-GKS-finite}
\end{equation}
If $K\ge0$ is the coefficient of an interaction monomial $M$ in the Gibbs exponent (as in \eqref{eq:AT-conditional-law}), differentiation and \eqref{eq:root-GKS-finite} give
\begin{equation}
 \partial_K\E_G[\sigma_A\widetilde\sigma_B]=\E_G[\sigma_A\widetilde\sigma_B M]-\E_G[\sigma_A\widetilde\sigma_B]\E_G[ M]\ge0.
 \label{eq:root-GKS-monotonicity}
\end{equation}
Here $M$ is one of $\sigma(u)\sigma(v)$, $\widetilde\sigma(u)\widetilde\sigma(v)$, and $\sigma(u)\widetilde\sigma(u)\sigma(v)\widetilde\sigma(v)$, for $uv\in E$.

For the polarization marginal in the proof of Lemma~\ref{lem:state-construction}, we may assume $\sigma(\partial)=\widetilde\sigma(\partial)=+1$, since a simultaneous flip of both spin configurations leaves $\tau=\sigma\widetilde\sigma$ unchanged. Applying \eqref{eq:root-GKS-finite} to $\tau(0)\tau(x)$ and $\tau(x)\tau(x+y)$, passing to the limit in \eqref{eq:full-plane-spin-law} and using translation invariance, we obtain
\begin{equation}
 \boldsymbol{\tau}(x+y)=\E_{1}[(\tau_1(0)\tau_1(x))(\tau_1(x)\tau_1(x+y))]\ge\E_{1}[\tau_1(0)\tau_1(x)]\E_{1}[\tau_1(x)\tau_1(x+y)]=\boldsymbol{\tau}(x)\boldsymbol{\tau}(y).
 \label{eq:root-supermultiplicativity}
\end{equation}
This proves \eqref{eq:root-supermultiplicativity}. 

We now prove that $\boldsymbol{\tau}(x)>0$. For $x\in\Z^2$ with $|x|_1=1$, take a finite domain $G$ containing $0$ and $x$ in its interior and decrease all interaction coefficients to zero except the $\mathsf U$ coefficient on the edge $0x$. In the resulting model, the expectation of $\tau(0)\tau(x)$ is $\tanh \mathsf U$. By \eqref{eq:root-GKS-monotonicity} and \eqref{eq:full-plane-spin-law}, we obtain $\boldsymbol{\tau}(x)\ge\tanh \mathsf U>0$. For a general $x\in\Z^2$, iterating \eqref{eq:root-supermultiplicativity} along a shortest nearest-neighbor path $0=v_0,\ldots,v_k=x$ gives
\begin{equation*}
 \boldsymbol{\tau}(x)\ge\prod_{i=1}^k\boldsymbol{\tau}(v_i-v_{i-1})\ge(\tanh \mathsf U)^{|x|_1}>0
\end{equation*}
as desired.
\end{proof}

\subsection{A lower bound for two-arm probabilities}
\label{sec:arms-FA-proof}

Recall $\pi_2(r,R)=\phi_1(\mathcal A_2(r,R))$ from \eqref{eq:arm-probabilities}. The two-arm exponent $1/3$ is known \cite[Theorems~3--4, equation~(8)]{Wu2018}. For the covariance bound \eqref{eq:B}, we need a lower bound uniform in both radii. We first prove Proposition~\ref{prop:arms-FA-block} and then use quasi-multiplicativity \eqref{eq:arms-quasi-multiplicativity} to obtain \eqref{eq:arms-FA-uniform}.

To prove Proposition~\ref{prop:arms-FA-block}, we compare a finite-domain interface with the full-plane two-arm event. Recall the finite FK law $\phi_D^\xi$ from the paragraph preceding \eqref{eq:arms-rectangle-crossing}. The domain Markov property and the boundary-condition comparison stated before \cite[equation~(5.1)]{CDH} give a constant $C_{\rm mix}<\infty$ such that
\begin{equation}
 \phi_D^\xi(A)\le C_{\rm mix}\phi_1(A)
 \label{eq:arms-FA-mixing}
\end{equation}
for every $N\in\N$, finite lattice domain $D\supset\Lambda_{2N}$, boundary condition $\xi$ on $\partial D$, and event $A$ determined by the edges in $\Lambda_N$.

\begin{proposition}
\label{prop:arms-FA-block}
There is $c>0$ such that, for every $L\in\N$ with $L\ge2$,
\begin{equation}
 \liminf_{m\to\infty}\pi_2(m,Lm)\ge cL^{-1/3}.
 \label{eq:arms-FA-liminf}
\end{equation}
\end{proposition}

\begin{proof}
\smallskip
\emph{Step 1. Comparison with an FK interface.}
Fix $L\in\N$ with $L\ge2$. In $\Lambda_{3Lm}$, impose Dobrushin boundary conditions between the boundary points nearest to $(-3Lm,0)$ and $(3Lm,0)$. Thus one boundary arc is primal wired and the complementary arc is dual wired. Write $\xi$ for this boundary condition and $\gamma_{Lm}$ for the interface between the two boundary clusters.
If $\gamma_{Lm}$ enters $B_{m/2}(0)$, the primal and dual boundary clusters along its two sides provide opposite-color arms across $\Lambda_{Lm}\setminus\Lambda_m$. Thus, for all sufficiently large $m$, inclusion of events and \eqref{eq:arms-FA-mixing} give
\begin{equation}
 \phi_{\Lambda_{3Lm}}^\xi(\gamma_{Lm}\cap B_{m/2}(0)\ne\varnothing)\le\phi_{\Lambda_{3Lm}}^\xi(\mathcal A_2(m,Lm))\le C_{\rm mix}\pi_2(m,Lm).
 \label{eq:arms-interface-reduction}
\end{equation}

\smallskip
\emph{Step 2. The limit as $m\to\infty$ with $L$ fixed.}
Let $D:=(-3,3)^2$, $a:=(-3,0)$, and $b:=(3,0)$. The convergence theorem \cite[Theorem~2]{cdhks} states that
\begin{equation*}
 \lim_{m\to\infty}\operatorname{Law}\bigl((Lm)^{-1}\gamma_{Lm}\bigr)=\operatorname{Law}(\gamma),\qquad L\text{ fixed},
\end{equation*}
where $\gamma$ is chordal $\mathrm{SLE}_{16/3}$ in $D$ from $a$ to $b$. Denote its law by $\mathbb P_{\mathrm{SLE}_{16/3}}$. 
This is weak convergence for the uniform metric on curves modulo increasing reparametrizations. Since the event that a curve intersects $B_{1/(2L)}(0)$ is open in this metric, the convergence in law and \eqref{eq:arms-interface-reduction} give
\begin{equation}
 \liminf_{m\to\infty}\pi_2(m,Lm)\ge C_{\rm mix}^{-1}\mathbb P_{\mathrm{SLE}_{16/3}}(\gamma\cap B_{1/(2L)}(0)\ne\varnothing).
 \label{eq:arms-SLE-liminf}
\end{equation}

\smallskip
\emph{Step 3. A bound uniform in $L$.}
For $\kappa\in(0,8)$, let $\gamma_{\mathbb H}$ be chordal $\mathrm{SLE}_\kappa$ in $\mathbb H$ from $0$ to $\infty$, with law $\mathbb P_{\mathrm{SLE}_\kappa}$. By \cite[Proposition~4]{beffara}, for fixed $w\in\mathbb H$ and all sufficiently small $t>0$, we have
\begin{equation}
 \mathbb P_{\mathrm{SLE}_\kappa}(\gamma_{\mathbb H}\cap B_t(w)\ne\varnothing)\asymp\left(\frac{t}{\operatorname{Im}w}\right)^{1-\kappa/8}(\sin\arg w)^{8/\kappa-1},\qquad 0<\kappa<8.
 \label{eq:arms-SLE-disk}
\end{equation}
Here $\asymp$ means that the ratio of the two sides is bounded above and below by positive constants independent of $t$ for fixed $\kappa,w$. 

Choose a conformal map $f:D\to\mathbb H$ with $f(a)=0$ and $f(b)=\infty$. Since $f'(0)\ne0$, we can choose $c_1>0$ so that $B_{c_1\eps}(f(0))\subset f(B_\eps(0))$ and \eqref{eq:arms-SLE-disk} applies with $w=f(0)$ and $t=c_1\eps$ for every $0<\eps\le1/4$. Conformal invariance with $\kappa=16/3$ gives
\begin{equation*}
 \mathbb P_{\mathrm{SLE}_{16/3}}(\gamma\cap B_\eps(0)\ne\varnothing)\ge\mathbb P_{\mathrm{SLE}_{16/3}}(\gamma_{\mathbb H}\cap B_{c_1\eps}(f(0))\ne\varnothing)\ge c_0\eps^{1/3},\qquad 0<\eps\le1/4,
\end{equation*}
where $1-\kappa/8=1/3$ and $c_0>0$ is independent of $\eps$. Taking $\eps=1/(2L)$ and using \eqref{eq:arms-SLE-liminf} proves \eqref{eq:arms-FA-liminf}, with $c:=C_{\rm mix}^{-1}c_0 2^{-1/3}$ independent of $L$.
\end{proof}

\begin{corollary}
\label{cor:arms-FA}
For every $\eta>0$, we have
\begin{equation}
 (r/R)^{1/3+\eta}\lesssim\pi_2(r,R)
 \label{eq:arms-FA-uniform}
\end{equation}
uniformly in $r,R\in\N$ with $1\le r<R$.
\end{corollary}

\begin{proof}
By Proposition~\ref{prop:arms-FA-block}, choose a sufficiently large integer $L\ge2$ and then an integer $m_\eta\ge2$ such that $C_{\rm qm}^{-1}\pi_2(m,Lm)\ge L^{-1/3-\eta/2}$ for every $m\ge m_\eta$, where $C_{\rm qm}$ is from \eqref{eq:arms-quasi-multiplicativity}.

For $m_\eta\le r<R$, choose $k\in\N$ so that $L^{k-1}r<R\le L^kr$. By monotonicity in the outer radius and \eqref{eq:arms-quasi-multiplicativity}, we have
\begin{equation*}
 \pi_2(r,R)\ge\pi_2(r,L^kr)\ge C_{\rm qm}^{-(k-1)}\prod_{j=0}^{k-1}\pi_2(L^jr,L^{j+1}r)\ge L^{-k(1/3+\eta/2)}\ge L^{-(1/3+\eta/2)}(r/R)^{1/3+\eta}.
\end{equation*}

If $r<m_\eta<R$, \eqref{eq:arms-quasi-multiplicativity} and the preceding estimate for $\pi_2(m_\eta,R)$ give
\begin{equation*}
 \pi_2(r,R)\ge C_{\rm qm}^{-1}\pi_2(r,m_\eta)\pi_2(m_\eta,R)\ge c_\eta\pi_2(r,m_\eta)(m_\eta/r)^{1/3+\eta}(r/R)^{1/3+\eta}.
\end{equation*}
The factors $\pi_2(r,m_\eta)(m_\eta/r)^{1/3+\eta}$ have a positive minimum over $r\in\{1,\ldots,m_\eta-1\}$. The remaining pairs satisfy $1\le r<R\le m_\eta$. There are finitely many such pairs, and each two-arm event has positive probability, so the ratios $\pi_2(r,R)/(r/R)^{1/3+\eta}$ also have a positive minimum. These two minima complete the proof of \eqref{eq:arms-FA-uniform}.
\end{proof}

\subsection{From two arms to enclosure of a prescribed face}
\label{sec:arms-RG}

In this section, we prove Proposition~\ref{prop:arms-enclosure}, which compares $\phi_1(z_N\in\operatorname{int}\ell(e_0^\times))$ with $\pi_2(1,N)$ for primal vertices $z_N$ at bounded distance from $Ne_1$. Here $e_0^\times$ and $\ell(e_0^\times)$ are as defined before \eqref{eq:loop-radius}. The upper bound follows from \eqref{eq:loop-radius}.

For the lower bound, we extend a primal arm and a dual arm from a fixed box around $0$ to circuits of their respective colors, both surrounding $z_N$, as in Figure~\ref{fig:arms-enclosure}(a). We then fill the box to connect the faces adjacent to $e_0^\times$ to the respective arms, as in panel~\textup{(b)}. On this exterior event, the conditional probability of the required filling is bounded below by a positive constant, uniformly in the exterior configuration.

For these extensions, we first separate the outer endpoints of the two arms and construct a fence at each endpoint. We measure distances in this section in the $\ell^\infty$ norm. For $y\in\partial\Lambda_R$, a \textbf{fence} of a given color is a path of that color starting at $y$, contained in $\Lambda_{aR}(y)$, and reaching a point at distance at least $bR$ from $\Lambda_R$, where $0<b<a$.

\begin{lemma}\label{lem:arms-outer-fences}
There are $g_0\in(0,1)$, $0<b<a<g_0/100$, and $R_*<\infty$ such that, for $r,R\in\N$ with $r\ge 1$ and $R\ge(16r)\vee R_*$, the following event has probability at least $\frac12\pi_2(r,R)$. There are a primal-open arm and a dual-open arm across $\Lambda_R\setminus\Lambda_r$, with respective outer endpoints $y,y^*\in\partial\Lambda_R$ satisfying 
\begin{equation*}
 \|y-y^*\|_\infty\ge g_0R\quad\text{and}\quad\min_{z\in\{-R,R\}^2}\min\{\|y-z\|_\infty,\|y^*-z\|_\infty\}\ge g_0R.
\end{equation*}
The minimum over $z$ runs over the four corners of $\Lambda_R$. Each endpoint has a fence of its arm's color with parameters $a,b$.
\end{lemma}

\begin{proof}
For every $\eps>0$, the proof of \cite[Lemma~5.9]{CDH}, applied to the outer endpoints in $\Lambda_R\setminus\Lambda_{R/2}$, gives parameters $g_0,a,b$ and an event $\mathcal B_R$, determined outside $\Lambda_{R/4}$, with $\phi_1(\mathcal B_R)\le\eps$. On $\mathcal A_2(r,R)\cap \mathcal B_R^c$, the two arms can be chosen within their original clusters, preserving their connections to $\partial\Lambda_r$, to have the endpoints and fences in the statement. The small parameter $\theta$ in that proof gives $g_0\asymp\theta^3$, $a\asymp\theta^4$ and $b\asymp\theta^m$, with corner distances at least $\theta R/4$. Choosing $\theta$ sufficiently small and then $m\in\N$ and $R_*$ sufficiently large gives $0<b<a<g_0/100$ and the required geometric conditions on the lattice. 

It remains to bound $\phi_1(\mathcal A_2(r,R)\cap \mathcal B_R^c)$ from below. By \eqref{eq:arms-rectangle-crossing}, $\pi_2(\lfloor R/8\rfloor,R)\gtrsim1$, so \eqref{eq:arms-quasi-multiplicativity} gives $\pi_2(r,R)\ge c_0\pi_2(r,\lfloor R/8\rfloor)$ with $c_0>0$ independent of $\eps$. Since $\mathcal A_2(r,R)\subset\mathcal A_2(r,\lfloor R/8\rfloor)$, conditioning outside $\Lambda_{R/4}$ and applying \eqref{eq:arms-FA-mixing} gives
\begin{equation*}
 \phi_1(\mathcal A_2(r,R)\cap \mathcal B_R)\le C_{\rm mix}\pi_2(r,\lfloor R/8\rfloor)\phi_1(\mathcal B_R)\le (C_{\rm mix}\eps/c_0)\pi_2(r,R).
\end{equation*}
Choosing $\eps\le c_0/(2C_{\rm mix})$ and subtracting this bound from $\pi_2(r,R)$ proves the lemma.
\end{proof}

The primal and dual crossing events have opposite monotonicities. We impose them on disjoint sets of edges and apply FKG conditionally, using the following lemma.

\begin{lemma}\label{lem:arms-conditional-FKG}
Let $S_1,S_0$ be disjoint deterministic finite sets of primal edges. Let $E$ be increasing in the variables on $S_1$ and decreasing in those on $S_0$, with the complementary variables fixed. Let $C_1$ be an increasing event determined by $S_1$, and let $C_0$ be a decreasing event determined by $S_0$. If, for some $\eta>0$, we have almost surely
\begin{equation}
 \phi_1(C_i\mid\omega_{S_i^c})\ge\eta,\qquad i\in\{0,1\},
 \label{eq:arms-conditional-template}
\end{equation}
then we have
\begin{equation}
 \phi_1(E\cap C_1\cap C_0)\ge\eta^2\phi_1(E).
 \label{eq:arms-conditional-FKG}
\end{equation}
\end{lemma}

\begin{proof}
Conditionally on $\omega_{S_1^c}$, the remaining FK measure has induced boundary conditions and both $E$ and $C_1$ are increasing in its edge variables, so the FKG inequality gives
\begin{equation*}
 \phi_1(E\cap C_1\mid\omega_{S_1^c})\ge\phi_1(E\mid\omega_{S_1^c})\phi_1(C_1\mid\omega_{S_1^c})\ge\eta\phi_1(E\mid\omega_{S_1^c}).
\end{equation*}
Taking expectations yields $\phi_1(E\cap C_1)\ge\eta\phi_1(E)$. Since $S_0\cap S_1=\varnothing$, the indicator of $C_1$ is fixed when conditioning on $\omega_{S_0^c}$. Hence $E\cap C_1$ and $C_0$ are both decreasing in the remaining variables, and conditional FKG gives
\begin{equation*}
 \phi_1(E\cap C_1\cap C_0\mid\omega_{S_0^c})\ge\phi_1(E\cap C_1\mid\omega_{S_0^c})\phi_1(C_0\mid\omega_{S_0^c})\ge\eta\phi_1(E\cap C_1\mid\omega_{S_0^c}).
\end{equation*}
After taking expectations once more, we obtain $\phi_1(E\cap C_1\cap C_0)\ge\eta\phi_1(E\cap C_1)\ge\eta^2\phi_1(E)$, which proves \eqref{eq:arms-conditional-FKG}.
\end{proof}

\begin{proposition}\label{prop:arms-enclosure}
For every fixed $C_0<\infty$, there are $c,C>0$ and $N_0\in\N$ such that
\begin{equation}
 c\pi_2(1,N)\le\phi_1(z_N\in\operatorname{int}\ell(e_0^\times))\le C\pi_2(1,N)
 \label{eq:arms-enclosure}
\end{equation}
for all $N\in\N$ with $N\ge N_0$ and $z_N\in\Z^2$ with $\|z_N-Ne_1\|_\infty\le C_0$.
\end{proposition}

\begin{proof}
If $\ell(e_0^\times)\subset\Lambda_{N/2}$, then its bounded interior is contained in $\Lambda_{N/2}$, which excludes $z_N$ for all sufficiently large $N$. Thus we have 
\begin{equation*}
 \phi_1(z_N\in\operatorname{int}\ell(e_0^\times))\le\phi_1(\ell(e_0^\times)\not\subset\Lambda_{N/2})\stackrel{\eqref{eq:loop-radius}}{\le}C\pi_2(1,\lfloor N/2\rfloor)\stackrel{\eqref{eq:arms-quasi-multiplicativity},\,\eqref{eq:arms-rectangle-crossing}}{\le}C'\pi_2(1,N).
\end{equation*}
For the lower bound, fix $r\in\N$ and put $R:=\lfloor N/20\rfloor$. The two arms first cross $\Lambda_R\setminus\Lambda_r$ and are then extended from $\partial\Lambda_R$ to the circuits. Let $F_N$ be the event outside $\Lambda_r$ depicted in Figure~\ref{fig:arms-enclosure}(a). It requires primal and dual arms from $\partial\Lambda_r$ connected respectively to circuits of their colors in
\begin{equation}
 A_1:=\Lambda_{3N/20}(z_N)\setminus\Lambda_{N/10}(z_N)\quad\text{and}\quad A_0:=\Lambda_{4N/5}(z_N/2)\setminus\Lambda_{7N/10}(z_N/2).
 \label{eq:arms-circuit-annuli}
\end{equation}
Both circuits must surround $z_N$.

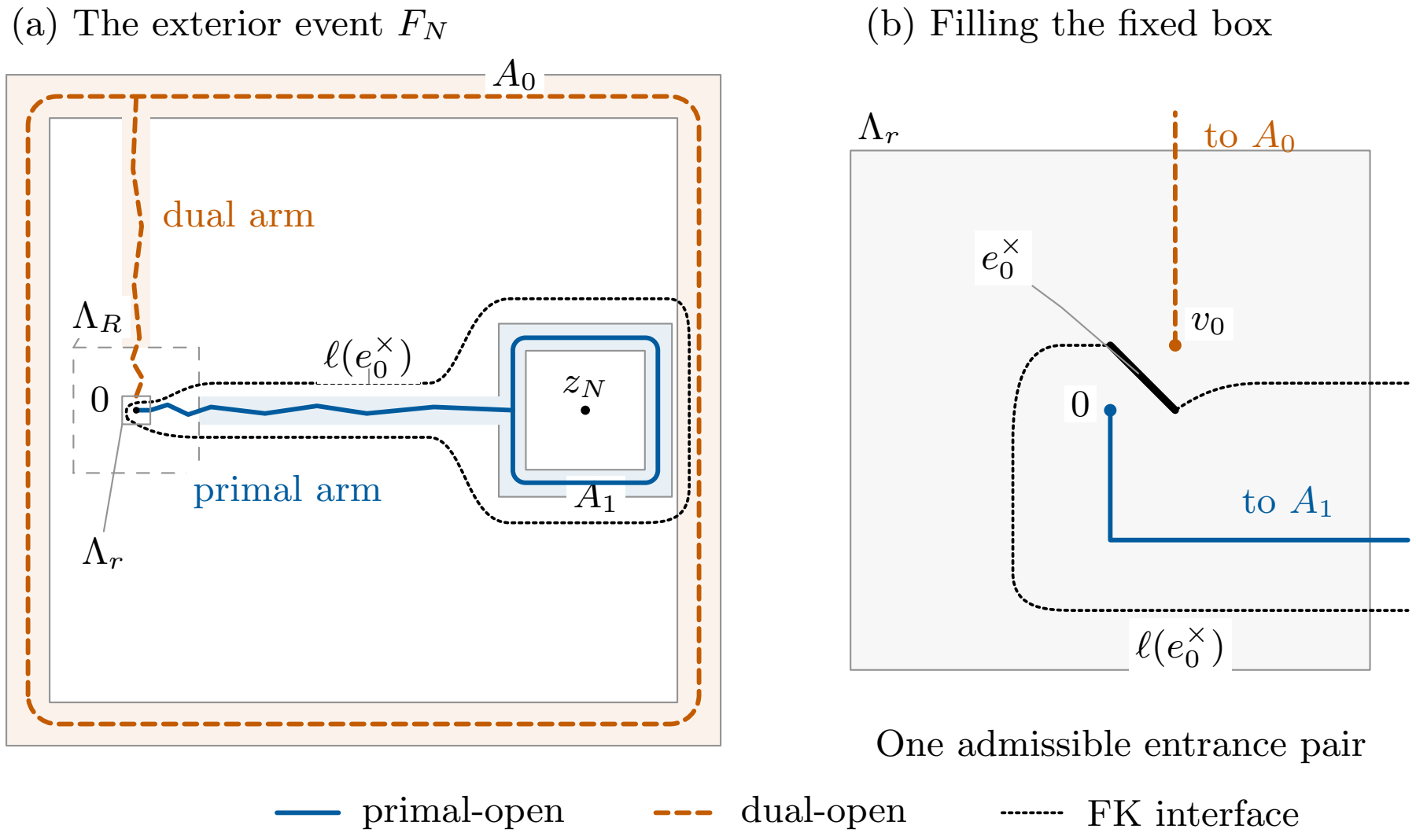
\begin{figure}[htbp]
\centering
\ifcompiletikz%
\begin{tikzpicture}[x=0.91cm,y=0.91cm,font=\small,line cap=round,line join=round]
\definecolor{enclosureprimal}{RGB}{0,92,158}
\definecolor{enclosuredual}{RGB}{195,91,0}
\tikzset{primal/.style={draw=enclosureprimal,line width=1.1pt},dual/.style={draw=enclosuredual,line width=1.1pt,dash pattern=on 3pt off 2pt},guide/.style={draw=black!42,line width=0.4pt},interface/.style={draw=black,line width=0.7pt,densely dotted},lab/.style={fill=white,inner sep=1.5pt}}
% (a) The annuli and the disjoint extension regions.
\begin{scope}
\node[anchor=west] at (-1.3,3.55) {\textup{(a)} The exterior event $F_N$};
\path[fill=enclosuredual!8,even odd rule] (-1.2,-3.1) rectangle (5.4,3.1) (-0.8,-2.7) rectangle (5.0,2.7);
\draw[guide] (-1.2,-3.1) rectangle (5.4,3.1);
\draw[guide] (-0.8,-2.7) rectangle (5.0,2.7);
\node[lab] at (3.5,3.1) {$A_0$};
\path[fill=enclosureprimal!9,even odd rule] (3.35,-0.8) rectangle (4.95,0.8) (3.6,-0.55) rectangle (4.7,0.55);
\draw[guide] (3.35,-0.8) rectangle (4.95,0.8);
\draw[guide] (3.6,-0.55) rectangle (4.7,0.55);
\node[lab] at (4.25,-0.8) {$A_1$};
\path[fill=enclosureprimal!9] (0.58,-0.13) rectangle (3.55,0.13);
\path[fill=enclosuredual!8] (-0.13,0.58) rectangle (0.13,2.95);
% The outer boundary of the initial two-arm annulus.
\draw[guide,dashed] (-0.58,-0.58) rectangle (0.58,0.58);
\draw[guide] (-0.48,0.75) -- (-0.58,0.58);
\node[lab,anchor=west] at (-0.66,0.86) {$\Lambda_R$};
% Crossing paths and their circuits.
\draw[dual,rounded corners=7pt] (-1.0,-2.9) rectangle (5.2,2.9);
\draw[dual] (0.00,0.13) -- (0.06,0.29) -- (-0.04,0.46) -- (0.03,0.67) -- (-0.02,1.15) -- (0.05,1.70) -- (-0.03,2.23) -- (0.00,2.90);
\draw[primal,rounded corners=3pt] (3.48,-0.67) rectangle (4.82,0.67);
\draw[primal] (0,0) -- (0.13,0) -- (0.29,0.05) -- (0.48,-0.04) -- (0.69,0.03) -- (1.19,-0.03) -- (1.67,0.04) -- (2.13,-0.03) -- (2.75,0.03) -- (3.48,0);
% A separating interface, schematic, meeting a fixed neighborhood of 0.
\draw[interface] (-0.08,-0.08) .. controls (-0.12,0.04) and (-0.06,0.075) .. (0.10,0.075) .. controls (0.32,0.075) and (0.40,0.25) .. (0.75,0.25) -- (2.70,0.25) .. controls (3.01,0.25) and (3.04,1.03) .. (3.45,1.03) -- (4.91,1.03) .. controls (5.12,1.03) and (5.11,0.78) .. (5.11,0.50) -- (5.11,-0.70) .. controls (5.11,-1.02) and (4.91,-1.04) .. (4.65,-1.04) -- (3.45,-1.04) .. controls (3.04,-1.04) and (3.04,-0.25) .. (2.70,-0.25) -- (0.58,-0.25) .. controls (0.23,-0.25) and (0.08,-0.18) .. cycle;
\node[lab] at (2.15,0.50) {$\ell(e_0^\times)$};
\draw[guide] (2.15,0.38) -- (2.15,0.25);
% The initial box and the two small landing intervals.
\draw[guide] (-0.13,-0.13) rectangle (0.13,0.13);
\draw[guide] (-0.30,-1.12) -- (-0.13,-0.13);
\node[lab,anchor=north] at (-0.30,-1.12) {$\Lambda_r$};
\fill (0,0) circle (0.8pt);
\node[lab,anchor=east] at (-0.18,0.10) {$0$};
\fill (4.15,0) circle (1.1pt);
\node[anchor=south,inner sep=3pt] at (4.15,0) {$z_N$};
\node[enclosureprimal,lab] at (1.40,-0.75) {primal arm};
\node[enclosuredual,lab,anchor=west] at (0.18,1.82) {dual arm};
\end{scope}
% (b) One admissible filling of the fixed box.
\begin{scope}[shift={(9.0,0)}]
\node[anchor=west] at (-2.4,3.55) {\textup{(b)} Filling the fixed box};
\path[fill=black!3] (-2.4,-2.4) rectangle (2.4,2.4);
\draw[guide] (-2.4,-2.4) rectangle (2.4,2.4);
\node[lab,anchor=south west] at (-2.4,2.4) {$\Lambda_r$};
% The two local paths join the selected exterior entrances.
\draw[primal] (0,0) -- (0,-1.2) -- (2.75,-1.2);
\draw[dual] (0.6,0.6) -- (0.6,2.75);
\fill[enclosureprimal] (0,0) circle (1.5pt);
\fill[enclosuredual] (0.6,0.6) circle (1.5pt);
\node[lab,anchor=east] at (-0.12,0.06) {$0$};
\node[lab,anchor=south west] at (0.68,0.64) {$v_0$};
\node[enclosureprimal,anchor=south] at (1.65,-1.12) {to $A_1$};
\node[enclosuredual,anchor=west] at (0.73,2.53) {to $A_0$};
% The interface separates the adjacent primal and dual faces.
\draw[interface] (2.75,0.25) -- (1.40,0.25) .. controls (1.03,0.25) and (0.83,0.15) .. (0.60,0.00) -- (0.00,0.60) -- (-0.45,0.60) .. controls (-0.80,0.60) and (-0.90,0.20) .. (-0.90,-0.30) -- (-0.90,-1.50) .. controls (-0.90,-1.85) and (-0.57,-1.85) .. (-0.30,-1.85) -- (2.75,-1.85);
\draw[black,line width=1.8pt] (0.00,0.60) -- (0.60,0.00);
\draw[guide] (-0.72,1.15) -- (-0.45,0.95) -- (0.26,0.34);
\node[lab,anchor=south east] at (-0.72,1.15) {$e_0^\times$};
\node[lab,anchor=north] at (0.65,-1.92) {$\ell(e_0^\times)$};
\node[anchor=north] at (0.1,-2.76) {\strut One admissible entrance pair};
\end{scope}
% Common legend.
\draw[primal] (1.30,-3.72) -- (1.87,-3.72);
\node[anchor=west] at (1.95,-3.72) {primal-open};
\draw[dual] (4.80,-3.72) -- (5.37,-3.72);
\node[anchor=west] at (5.45,-3.72) {dual-open};
\draw[interface] (8.00,-3.72) -- (8.57,-3.72);
\node[anchor=west] at (8.65,-3.72) {FK interface};
\end{tikzpicture}%
\else%
\tikzplaceholder{338.24203pt}{203.40164pt}%
\fi
\caption{Construction for the lower bound in Proposition~\ref{prop:arms-enclosure}. The dashed square in \textup{(a)} is $\Lambda_R$; the arms first cross the unshaded annulus $\Lambda_R\setminus\Lambda_r$ and then follow the shaded corridors. The event $F_N$ in \textup{(a)} requires exterior primal and dual paths from $\partial\Lambda_r$ to circuits of their respective colors in $A_1,A_0$. Both circuits surround $z_N$. Panel \textup{(b)} shows a filling of the fixed box that connects the primal face $0$ and the adjacent dual face $v_0$ to these paths. The interface through their common medial edge $e_0^\times$ then encloses $z_N$, as illustrated by the dotted loop. Only one entrance pair is shown, and the diagram is not to scale.}
\label{fig:arms-enclosure}
\end{figure}

We claim that
\begin{equation}
 \phi_1(F_N)\ge c\pi_2(r,R)\ge c\pi_2(1,N),
 \label{eq:arms-two-circuit-arms}
\end{equation}
with $c>0$ uniform in $N,z_N$. Lemma~\ref{lem:arms-outer-fences} gives separated endpoints with fences at radius $R$. Partitioning $\partial\Lambda_R$ into intervals of length comparable to $bR$ leaves a bounded number of landing pairs, one of which carries a fixed fraction of the two-arm probability. Extend this pair through the disjoint corridors in Figure~\ref{fig:arms-enclosure}(a), avoiding the opposite-color fences. Each extension uses a bounded number of rectangles of bounded aspect ratio, with transverse crossings joining the fences and consecutive rectangles. Opening primal-extension edges preserves the dual fence and the inner arms, and closing dual-extension edges preserves the primal fence and the inner arms. Thus \eqref{eq:arms-rectangle-crossing}, FKG within each color, and Lemma~\ref{lem:arms-conditional-FKG} give the first inequality in \eqref{eq:arms-two-circuit-arms}. The second follows by restricting arms from scales $1,N$ to $r,R$.

On $F_N$, choose one entrance of each color into $\Lambda_r$. Open a simple primal path from $0$ to its entrance, meeting $\partial\Lambda_r$ only along its terminal portion and avoiding the dual entrance edge, and close the other edges in $\Lambda_r$. The dual face adjacent to $e_0^\times$ then connects to its entrance through the complement, as in Figure~\ref{fig:arms-enclosure}(b). Since $\Lambda_r$ contains finitely many edges, \eqref{eq:FK-finite-law} gives this completion conditional probability at least $c_r>0$ uniformly in the exterior configuration. The loop $\ell(e_0^\times)$ then separates the two clusters containing the circuits. The circuit on its bounded side surrounds $z_N$, so $z_N\in\operatorname{int}\ell(e_0^\times)$. Consequently, we have
\begin{equation*}
 \phi_1(z_N\in\operatorname{int}\ell(e_0^\times))\ge c_r\phi_1(F_N)\stackrel{\eqref{eq:arms-two-circuit-arms}}{\ge}c_rc\pi_2(1,N),
\end{equation*}
which proves the lower bound since $r$ is fixed independently of $N$.
\end{proof}

\subsection{Proof of the uniform covariance bound}
\label{sec:arms-majorant}

\begin{proposition}\label{prop:arms-B}
For every compact $K\subset\R^2$ and $\eta\in(0,5/3)$, there exist $C_{K,\eta}<\infty$ and $\delta_0>0$ such that
\begin{equation}
 0\le\E_{\delta}[\Phi_\delta(x)\Phi_\delta(y)]\le C_{K,\eta}(|x-y|+\delta)^{-1/3-\eta},\qquad x,y\in K,\quad \delta<\delta_0.
 \label{eq:B}
\end{equation}
\end{proposition}

\begin{proof}
We first take $x,y\in\delta\Z^2$ and use translation invariance to set $x=0$. Put $n:=\lfloor\delta^{-1}\rfloor$. By \eqref{eq:normalization}, \eqref{eq:lattice-phase}, and \eqref{eq:q-definition}, we have 
\begin{equation*}
 0\le\E_{\delta}[\Phi_\delta(0)\Phi_\delta(y)]=\frac{\boldsymbol{\tau}(y/\delta)}{2\boldsymbol{\tau}(e_1^\delta/\delta)}.
\end{equation*}
Since $e_1^\delta/\delta=ne_1$, Corollary~\ref{cor:loop-single-root} and Proposition~\ref{prop:arms-enclosure} give, for sufficiently small $\delta$,
\begin{equation}
 \boldsymbol{\tau}(e_1^\delta/\delta)\gtrsim\pi_2(1,n).
 \label{eq:arms-reference-rounding}
\end{equation}
Take $R_*\ge2$ as in \eqref{eq:loop-radius}. For $\|y\|_\infty\ge\delta R_*$, \eqref{eq:loop-single-root-two-point} and \eqref{eq:loop-radius} give
\begin{equation}
 \boldsymbol{\tau}(y/\delta)=2\phi_1(y/\delta\in\operatorname{int}\ell(e_0^\times))\le2\phi_1(\ell(e_0^\times)\not\subset\Lambda_{\|y\|_\infty/\delta})\lesssim\pi_2(1,\|y\|_\infty/\delta).
 \label{eq:arms-correlation-comparison}
\end{equation}
By \eqref{eq:arms-quasi-multiplicativity}, \eqref{eq:arms-FA-uniform}, the bound $\boldsymbol{\tau}\le1$, and monotonicity in the outer radius, we obtain, for $|y|\le\diam K+1$,
\begin{equation}
 \E_{\delta}[\Phi_\delta(0)\Phi_\delta(y)]\lesssim_{K,\eta}\bigl((\|y\|_\infty+\delta)/(n\delta)\bigr)^{-1/3-\eta}\lesssim(|y|+\delta)^{-1/3-\eta}.
 \label{eq:arms-coordinate-comparison}
\end{equation}

For arbitrary $x,y\in K$, translation invariance and the preceding bound give
\begin{equation*}
 \E_{\delta}[\Phi_\delta(x)\Phi_\delta(y)]=\E_{\delta}[\Phi_\delta(0)\Phi_\delta(y^\delta-x^\delta)]\lesssim(|x-y|+\delta)^{-1/3-\eta}.
\end{equation*}
This proves \eqref{eq:B}.
\end{proof}

\section{The limit of \texorpdfstring{the polarization covariance $\E_{\delta}[\Phi_\delta(x)\Phi_\delta(y)]$}{the polarization covariance}}
\label{sec:compactness}

Proposition~\ref{prop:kernel-T} identifies the scaling limit of the loop rooted near the origin and uses its enclosure probabilities to prove that the polarization covariance tends to $\tfrac12|x-y|^{-1/3}$ away from the diagonal. 

At mesh $\delta$, use the scaled version of the medial edge fixed before \eqref{eq:loop-radius}, and write
\begin{equation}
 e_0^\times:=\bigl[(0,\delta/2),(\delta/2,0)\bigr]\quad\text{and}\quad m_\delta:=\tfrac\delta4(1,1).
 \label{eq:kernel-start}
\end{equation}
Let $\gamma_\delta:=\ell(e_0^\times)$, parametrized from the midpoint $m_\delta$ in the initial direction $(1,-1)$. Thus $\gamma_\delta(0)=\gamma_\delta(1)=m_\delta$ and $\lim_{\delta\to0}m_\delta=0$. 

For physical radii $\delta\le r<R$, let $\mathcal A_j^\delta(z;r,R)$ denote the event of $j$ alternating primal-open and dual-open arms across $\Lambda_R(z)\setminus\Lambda_r(z)$, where $j\in2\N$. Put $\pi_j^\delta(r,R):=\phi_\delta(\mathcal A_j^\delta(0;r,R))$. These are the events in \eqref{eq:arm-probabilities} after rescaling.

\subsection{Mixing estimates and repeated visits near $0$}
\label{sec:kernel-mixing}

For a fixed primal edge $e$ of $\Z^2$ incident to $0$, define, as in \cite[Definition~1.5]{dcm},
\begin{equation*}
 \Delta(R):=\phi^1_{\Lambda_R}(\omega_e)-\phi^0_{\Lambda_R}(\omega_e)\quad\text{and}\quad\Delta(r,R):=\phi^1_{\Lambda_R}(\mathscr C(\Lambda_r))-\phi^0_{\Lambda_R}(\mathscr C(\Lambda_r)),
\end{equation*}
where $\omega_e$ is the indicator that $e$ is open, $1,0$ denote wired and free boundary conditions and $\mathscr C$ is defined before \eqref{eq:arms-rectangle-crossing}.

\begin{lemma}
\label{lem:mixing-mixing-energy}
For $r,R\in\N$ with $1\le r<R$, we have
\begin{equation}
 \Delta(R)\asymp R^{-1},\qquad \Delta(r,R)\asymp r/R,\qquad \pi_4(r,R)\lesssim r/R.
 \label{eq:mixing-mixing-energy}
\end{equation}
Consequently, for every $\eta\in(0,2/3)$, we have
\begin{equation}
 \frac{\pi_4(r,R)}{\pi_2(r,R)}\lesssim_\eta(r/R)^{2/3-\eta}.
 \label{eq:mixing-relative-four}
\end{equation}
For events $A$ determined by edges in $\Lambda_r$ and $B$ determined by edges outside $\Lambda_R$, with $2r\le R$ and $\phi_1(A)\phi_1(B)>0$, we also have
\begin{equation}
 \biggl|\frac{\phi_1(A\cap B)}{\phi_1(A)\phi_1(B)}-1\biggr|\lesssim r/R.
 \label{eq:mixing-ratio-mixing}
\end{equation}
\end{lemma}

\begin{proof}
Let $D_R$ be the subgraph induced by $B_R(0)\cap\Z^2$. The Edwards--Sokal coupling and \cite[Theorem~1.1]{hs}, applied to the unit disk, give\footnote{For the plus-boundary formula, translate the dual lattice by $(-1/2,-1/2)$ and rotate by $\frac{\pi}{2}$. The resulting boundary domains lie between disk approximations of radii $R\pm O(1)$. Comparing the wired and free edge probabilities with those in these two disk approximations gives the same leading term.} as $R\to\infty$
\begin{equation*}
 \phi^1_{D_R}(\omega_e)-\phi^0_{D_R}(\omega_e)=\frac{p_\mathrm c}{\pi R}+o(R^{-1}).
\end{equation*}
Since $D_{R/2}\subset\Lambda_R\subset D_{2R}$, comparison with wired and free boundary conditions gives
\begin{equation*}
 \phi^1_{D_{2R}}(\omega_e)\le\phi^1_{\Lambda_R}(\omega_e)\le\phi^1_{D_{R/2}}(\omega_e)\qquad\text{and}\qquad
 \phi^0_{D_{2R}}(\omega_e)\ge\phi^0_{\Lambda_R}(\omega_e)\ge\phi^0_{D_{R/2}}(\omega_e).
\end{equation*}
Subtracting these inequalities, we obtain
\begin{equation*}
 R^{-1}\asymp\phi^1_{D_{2R}}(\omega_e)-\phi^0_{D_{2R}}(\omega_e)\le\Delta(R)\le\phi^1_{D_{R/2}}(\omega_e)-\phi^0_{D_{R/2}}(\omega_e)\asymp R^{-1}.
\end{equation*}

By \cite[Theorem~1.6(ii) and Remark~4.13]{dcm}, we have
\begin{equation*}
 \Delta(r,R)\asymp\frac{\Delta(R)}{\Delta(r)}\asymp\frac rR,\qquad \pi_4(r,R)\lesssim\Delta(r,R)\lesssim\frac rR.
\end{equation*}
This proves \eqref{eq:mixing-mixing-energy}. Dividing the four-arm bound by \eqref{eq:arms-FA-uniform} proves \eqref{eq:mixing-relative-four}. For the events in the statement, \cite[Theorem~1.6(v)]{dcm} gives
\begin{equation*}
 \biggl|\frac{\phi_1(A\cap B)}{\phi_1(A)\phi_1(B)}-1\biggr|\lesssim\Delta(r,R)\asymp r/R,
\end{equation*}
which proves \eqref{eq:mixing-ratio-mixing}.
\end{proof}

We now return to mesh $\delta$. We regard continuous oriented loops as curves modulo increasing reparametrizations fixing the endpoints, with the topology of uniform convergence modulo these reparametrizations.

\begin{proposition}
\label{prop:mixing-returns}
For every fixed $L>0$, let $\gamma:[0,1]\to\R^2$ have a subsequential limit law of $\operatorname{Law}(\gamma_\delta\mid\gamma_\delta\not\subset\Lambda_L)$ as $\delta\to0$. Then, almost surely, we have
\begin{equation}
 \gamma(t_1)\ne0,\ \gamma(t_3)\ne0\quad\Longrightarrow\quad\gamma(t_2)\ne0,\qquad 0<t_1<t_2<t_3<1.
 \label{eq:kernel-no-return}
\end{equation}
\end{proposition}

\begin{proof}
Let $\mathsf V_\delta(r,R)$ be the event that $\gamma_\delta$ has at least four disjoint subarcs crossing $\Lambda_R\setminus\Lambda_r$, where $0<C\delta\le r\le R/16$ and $R\le L/8$. On $\{\gamma_\delta\not\subset\Lambda_L\}\cap\mathsf V_\delta(r,R)$, the two clusters adjacent to $e_0^\times$ give two arms to radius $r/2$ and two arms between $2R$ and $L/2$. The four crossing subarcs give four alternating arms between $2r$ and $R/2$.
%Indeed, the subarcs divide this smaller annulus into regions with alternating primal and dual cluster boundaries. Following these boundaries gives the four arms. Each passage follows the pairing defining $\ell(e_0^\times)$, including when the medial drawing visits the same vertex twice.

Conditioning successively outside the squares containing the inner and middle arm events and using \eqref{eq:arms-FA-mixing}, \eqref{eq:loop-radius} and \eqref{eq:arms-quasi-multiplicativity}, we obtain
\begin{equation}
 \phi_\delta\bigl(\mathsf V_\delta(r,R)\mid\gamma_\delta\not\subset\Lambda_L\bigr)\lesssim\frac{\pi_2^\delta(\delta,r)\pi_4^\delta(r,R)\pi_2^\delta(R,L)}{\pi_2^\delta(\delta,L)}\asymp\frac{\pi_4^\delta(r,R)}{\pi_2^\delta(r,R)}\lesssim(r/R)^{1/2},
 \label{eq:mixing-root-returns}
\end{equation}
where the last inequality follows from \eqref{eq:mixing-relative-four} with $\eta=1/6$.

To prove \eqref{eq:kernel-no-return}, couple a convergent subsequence and choose parametrizations for which $\gamma_\delta$ converges uniformly to $\gamma$ almost surely. Write $\mathbb P$ for this coupled law. For $R\in(0,L/8)$, define
\begin{equation*}
 E_R:=\bigl\{\exists\,0<t_1<t_2<t_3<1:\ \gamma(t_2)=0,\ \min_{i\in\{1,3\}}\|\gamma(t_i)\|_\infty>2R\bigr\}.
\end{equation*}
On $E_R$, choose such $t_1,t_2,t_3$. For every $r\in(0,R/16)$, uniform convergence and $m_\delta\to0$ give
\begin{equation*}
 \gamma_\delta(0),\gamma_\delta(t_2),\gamma_\delta(1)\in\Lambda_r,\qquad\gamma_\delta(t_1),\gamma_\delta(t_3)\notin\Lambda_R
\end{equation*}
for all sufficiently small $\delta$. Each of $[0,t_1]$, $[t_1,t_2]$, $[t_2,t_3]$ and $[t_3,1]$ contains a crossing of $\Lambda_R\setminus\Lambda_r$, so we have
\begin{equation*}
 \1_{E_R}\le\liminf_{\delta\to0}\1_{\mathsf V_\delta(r,R)}.
\end{equation*}
By Fatou's lemma and \eqref{eq:mixing-root-returns}, we have
\begin{equation*}
 \mathbb P(E_R)\le\liminf_{\delta\to0}\phi_\delta\bigl(\mathsf V_\delta(r,R)\mid\gamma_\delta\not\subset\Lambda_L\bigr)\lesssim(r/R)^{1/2}.
\end{equation*}
Letting $r\to0$ and taking a countable union over rational $R\in(0,L/8)$ proves \eqref{eq:kernel-no-return}.
\end{proof}

\subsection{Tightness of the loop through \texorpdfstring{$e_0^\times$}{the fixed medial edge}}
\label{sec:arms-relative-AB}

We prove tightness of $\gamma_\delta$ conditional on $\gamma_\delta\not\subset\Lambda_L$. After rescaling, \eqref{eq:loop-radius} gives
\begin{equation}
 \phi_\delta(\gamma_\delta\not\subset\Lambda_L)\asymp\pi_2^\delta(\delta,L)
 \label{eq:arms-AB-reach-comparison}
\end{equation}
uniformly in $L\ge C\delta$. For every $a>1/3$, rescaling \eqref{eq:arms-FA-uniform} with $\eta=a-1/3$ gives
\begin{equation}
 (r/R)^a\lesssim_a\pi_2^\delta(r,R)
 \label{eq:arms-AB-polynomial-lower}
\end{equation}
uniformly in $\delta\le r<R$. If $A$ is determined by edges in $\Lambda_t(w)$ and $B$ by edges outside $\Lambda_{2t}(w)$, then conditioning on the exterior edges and using \eqref{eq:arms-FA-mixing} gives
\begin{equation}
 \phi_\delta(A\cap B)\lesssim\phi_\delta(A)\phi_\delta(B)
 \label{eq:arms-AB-separated-comparison}
\end{equation}
uniformly in $t\ge\delta$ and $w\in\R^2$.
%The bound applies to arbitrary events $A,B$, including arm events, and its constant is independent of $t,w,\delta$.

\begin{proposition}
\label{prop:arms-relative-high-arms}
For each fixed $L>0$, there are $k_0\in\N$ and constants $C_k<\infty$, $b_k>0$ for $k\in\N$, $k\ge k_0$, with $\lim_{k\to\infty}b_k=\infty$, such that
\begin{equation}
   \phi_\delta\bigl(\mathcal A_{2k}^\delta(z;r,R)\mid \gamma_\delta\not\subset\Lambda_L\bigr) \leq C_k(r/R)^{b_k}
 \label{eq:arms-AB-relative-arms}
\end{equation}
for $\delta\leq r<R\leq L/1000$ and all lattice translates $z$.
\end{proposition}

\begin{proof}
\smallskip
\emph{Step 1. Unconditional arm bounds.}
The input from \cite[Lemma~5.7]{CDH} gives a decreasing sequence $\eps_k>0$ with $\eps_k\to0$ such that, for every $t\ge\delta$ and every boundary condition on both components of $\Lambda_{2t}(z)\setminus\Lambda_t(z)$, the probability of $2k$ disjoint arms is at most $\eps_k$. The colors need not alternate. We take the annuli
\begin{equation*}
 \Lambda_{2\cdot4^j r}(z)\setminus\Lambda_{4^j r}(z),\qquad j\in\Z_{\ge0},\quad 2\cdot4^j r\le R.
\end{equation*}
There are at least $\log_4(R/r)-1$ such annuli. For all sufficiently large $k$, we have $\eps_k<1/4$, so conditioning successively on their complements gives
\begin{equation}
 \phi_\delta(\mathcal A_{2k}^\delta(z;r,R))\le\eps_k^{\log_4(R/r)-1}=\eps_k^{-1}(r/R)^{\lambda_k},
 \label{eq:arms-AB-unconditional-high-arms}
\end{equation}
where $\lambda_k:=\log(1/\eps_k)/\log4>1$ and $\lambda_k\to\infty$ as $k\to\infty$.

We first assume $r\ge M\delta$, where $M$ is a fixed constant large enough that every inner radius below exceeds $\delta$. Put $A:=\mathcal A_{2k}^\delta(z;r,R)$. Figure~\ref{fig:arms-relative-cases} specifies the arm events used in the three cases below. The event $\{\gamma_\delta\not\subset\Lambda_L\}$ implies both two-arm events $I,O$ in each panel. The gaps between the indicated regions permit successive applications of \eqref{eq:arms-AB-separated-comparison}.

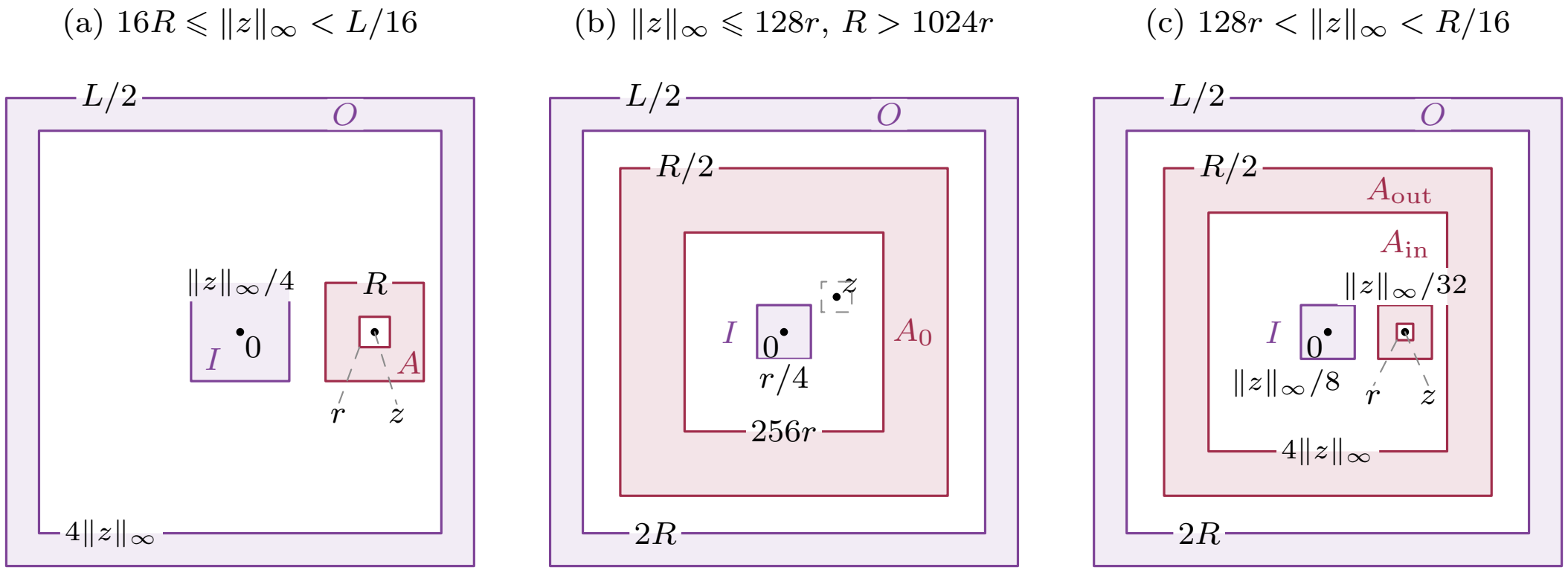
\begin{figure}[htbp]
\centering
\ifcompiletikz%
\begin{tikzpicture}[x=1.04cm,y=1.04cm,font=\footnotesize,line cap=round,line join=round]
\definecolor{armtwo}{RGB}{126,67,151}
\definecolor{armmany}{RGB}{160,45,75}
\tikzset{two/.style={draw=armtwo,line width=0.6pt},many/.style={draw=armmany,line width=0.6pt},guide/.style={draw=black!45,dashed,line width=0.4pt},lab/.style={fill=none,inner sep=1pt}}
% (a) An annulus separated from 0.
\begin{scope}
\path[fill=armtwo!10,even odd rule] (-2,-2) rectangle (2,2) (-1.72,-1.72) rectangle (1.72,1.72);
\path[fill=armtwo!10] (-0.42,-0.42) rectangle (0.42,0.42);
\fill (0,0) circle (1pt);
\path[fill=armmany!13,even odd rule] (0.73,-0.42) rectangle (1.57,0.42) (1.02,-0.13) rectangle (1.28,0.13);
\fill (1.15,0) circle (1pt);
\node at (0,2.63) {\textup{(a)} $16R\le \|z\|_\infty<L/16$};
\node[lab] (arms-a-1) at (-1.12,2) {$L/2$};
\node[font=\scriptsize,lab] (arms-a-2) at (-1.10,-1.72) {$4\|z\|_\infty$};
\node[armtwo,lab] (arms-a-3) at (0.90,1.86) {$O$};
\node[font=\scriptsize,lab] (arms-a-4) at (0,0.42) {$\|z\|_\infty/4$};
\node[armtwo] at (-0.23,-0.23) {$I$};
\node[anchor=north west,inner sep=1pt] at (0,0) {$0$};
\node[lab] (arms-a-5) at (1.15,0.42) {$R$};
\node[lab,anchor=north] (arms-a-6) at (0.84,-0.62) {$r$};
\node[armmany] at (1.44,-0.26) {$A$};
\node[lab,anchor=north] (arms-a-7) at (1.34,-0.62) {$z$};
\begin{scope}[even odd rule]
\begin{pgfinterruptboundingbox}
\foreach \textnode in {arms-a-1,arms-a-2,arms-a-3,arms-a-4,arms-a-5,arms-a-6,arms-a-7} {
 \clip (-3,-3) rectangle (3,3)
  (\textnode.south west) rectangle (\textnode.north east);
}
\end{pgfinterruptboundingbox}
\draw[two] (-2,-2) rectangle (2,2);
\draw[two] (-1.72,-1.72) rectangle (1.72,1.72);
\draw[two] (-0.42,-0.42) rectangle (0.42,0.42);
\draw[many] (0.73,-0.42) rectangle (1.57,0.42);
\draw[many] (1.02,-0.13) rectangle (1.28,0.13);
\draw[guide] (1.02,-0.13) -- (0.84,-0.62);
\draw[guide] (1.15,0) -- (1.34,-0.62);
\end{scope}
\end{scope}
% (b) The inner box is close to 0.
\begin{scope}[shift={(4.65,0)}]
\path[fill=armtwo!10,even odd rule] (-2,-2) rectangle (2,2) (-1.72,-1.72) rectangle (1.72,1.72);
\path[fill=armmany!13,even odd rule] (-1.40,-1.40) rectangle (1.40,1.40) (-0.85,-0.85) rectangle (0.85,0.85);
\path[fill=armtwo!10] (-0.23,-0.23) rectangle (0.23,0.23);
\fill (0,0) circle (1pt);
\fill (0.45,0.30) circle (1pt);
\node at (0,2.63) {\textup{(b)} $\|z\|_\infty\le128r$, $R>1024r$};
\node[lab] (arms-b-1) at (-1.12,2) {$L/2$};
\node[lab] (arms-b-2) at (-1.10,-1.72) {$2R$};
\node[armtwo,lab] (arms-b-3) at (0.90,1.86) {$O$};
\node[lab] (arms-b-4) at (-0.85,1.40) {$R/2$};
\node[lab] (arms-b-5) at (0,-0.85) {$256r$};
\node[armmany] at (1.11,0) {$A_0$};
\node[lab,anchor=north] (arms-b-6) at (0,-0.23) {$r/4$};
\node[armtwo,anchor=east] at (-0.27,0) {$I$};
\node[anchor=north east,inner sep=1pt] at (0,0) {$0$};
\node[anchor=south west,inner sep=1pt] at (0.45,0.30) {$z$};
\begin{scope}[even odd rule]
\begin{pgfinterruptboundingbox}
\foreach \textnode in {arms-b-1,arms-b-2,arms-b-3,arms-b-4,arms-b-5,arms-b-6} {
 \clip (-3,-3) rectangle (3,3)
  (\textnode.south west) rectangle (\textnode.north east);
}
\end{pgfinterruptboundingbox}
\draw[two] (-2,-2) rectangle (2,2);
\draw[two] (-1.72,-1.72) rectangle (1.72,1.72);
\draw[many] (-1.40,-1.40) rectangle (1.40,1.40);
\draw[many] (-0.85,-0.85) rectangle (0.85,0.85);
\draw[two] (-0.23,-0.23) rectangle (0.23,0.23);
\draw[guide] (0.32,0.17) rectangle (0.58,0.43);
\end{scope}
\end{scope}
% (c) Arms are retained near z and outside a box containing both 0 and z.
\begin{scope}[shift={(9.30,0)}]
\path[fill=armtwo!10,even odd rule] (-2,-2) rectangle (2,2) (-1.72,-1.72) rectangle (1.72,1.72);
\path[fill=armmany!13,even odd rule] (-1.40,-1.40) rectangle (1.40,1.40) (-1.02,-1.02) rectangle (1.02,1.02);
\path[fill=armtwo!10] (-0.23,-0.23) rectangle (0.23,0.23);
\fill (0,0) circle (1pt);
\path[fill=armmany!13,even odd rule] (0.43,-0.23) rectangle (0.89,0.23) (0.59,-0.07) rectangle (0.73,0.07);
\fill (0.66,0) circle (1pt);
\node at (0,2.63) {\textup{(c)} $128r<\|z\|_\infty<R/16$};
\node[lab] (arms-c-1) at (-1.12,2) {$L/2$};
\node[lab] (arms-c-2) at (-1.10,-1.72) {$2R$};
\node[armtwo,lab] (arms-c-3) at (0.90,1.86) {$O$};
\node[lab] (arms-c-4) at (-0.85,1.40) {$R/2$};
\node[font=\scriptsize,lab] (arms-c-5) at (0,-1.02) {$4\|z\|_\infty$};
\node[armmany,lab] (arms-c-6) at (0.62,1.21) {$A_{\rm out}$};
\node[font=\scriptsize,lab,anchor=north east] (arms-c-7) at (0.15,-0.28) {$\|z\|_\infty/8$};
\node[armtwo,anchor=east] at (-0.27,0) {$I$};
\node[anchor=north east,inner sep=1pt] at (0,0) {$0$};
\node[font=\scriptsize,lab,anchor=south] (arms-c-8) at (0.66,0.23) {$\|z\|_\infty/32$};
\node[lab,anchor=north] (arms-c-9) at (0.39,-0.46) {$r$};
\node[armmany,lab] (arms-c-10) at (0.66,0.75) {$A_{\rm in}$};
\node[lab,anchor=north] (arms-c-11) at (0.86,-0.46) {$z$};
\begin{scope}[even odd rule]
\begin{pgfinterruptboundingbox}
\foreach \textnode in {arms-c-1,arms-c-2,arms-c-3,arms-c-4,arms-c-5,arms-c-6,arms-c-7,arms-c-8,arms-c-9,arms-c-10,arms-c-11} {
 \clip (-3,-3) rectangle (3,3)
  (\textnode.south west) rectangle (\textnode.north east);
}
\end{pgfinterruptboundingbox}
\draw[two] (-2,-2) rectangle (2,2);
\draw[two] (-1.72,-1.72) rectangle (1.72,1.72);
\draw[many] (-1.40,-1.40) rectangle (1.40,1.40);
\draw[many] (-1.02,-1.02) rectangle (1.02,1.02);
\draw[two] (-0.23,-0.23) rectangle (0.23,0.23);
\draw[many] (0.43,-0.23) rectangle (0.89,0.23);
\draw[many] (0.59,-0.07) rectangle (0.73,0.07);
\draw[guide] (0.59,-0.07) -- (0.39,-0.46);
\draw[guide] (0.66,0) -- (0.86,-0.46);
\end{scope}
\end{scope}
\end{tikzpicture}%
\else%
\tikzplaceholder{394.15598pt}{144.63791pt}%
\fi
\caption{Arm events in the proof of Proposition~\ref{prop:arms-relative-high-arms}. The labels on square boundaries give their radii in the $\ell^\infty$ norm. Squares are centered at $0$, except those surrounding $z$. The event $I$ requires two alternating arms from the clusters adjacent to $e_0^\times$ to the indicated inner square, and $O$ requires two alternating arms across the purple outer annulus. Each red annulus requires $2k$ disjoint arms, with no prescribed colors for $A_0,A_{\rm out}$. In \textup{(b)}, the dashed square is $\Lambda_r(z)$. The drawings are not to scale. The remaining range $R/16\le \|z\|_\infty<16R$ reduces to \textup{(a)} by replacing $R$ with $\|z\|_\infty/32$, as explained in Step~4.}
\label{fig:arms-relative-cases}
\end{figure}

\smallskip
\emph{Step 2. $\|z\|_\infty\geq16R$.}
Suppose first that $\|z\|_\infty<L/16$. Take $I,O$ from Figure~\ref{fig:arms-relative-cases}(a). Applying \eqref{eq:arms-AB-separated-comparison} to $I,A,O$ and using \eqref{eq:arms-AB-reach-comparison} and \eqref{eq:arms-quasi-multiplicativity}, we have
\begin{equation*}
 \phi_\delta(A\mid\gamma_\delta\not\subset\Lambda_L)\lesssim\frac{\pi_2^\delta(\delta,\|z\|_\infty)\phi_\delta(A)\pi_2^\delta(\|z\|_\infty,L)}{\pi_2^\delta(\delta,L)}\lesssim\phi_\delta(A).
\end{equation*}
If $\|z\|_\infty\ge L/16$, retain only the two arms from $e_0^\times$ to radius $L/100$. Their support is separated from $A$, which is determined by edges outside $\Lambda_{L/50}$ because $\|z\|_\infty-R\ge15\|z\|_\infty/16$. By \eqref{eq:arms-AB-separated-comparison}, \eqref{eq:arms-AB-reach-comparison}, \eqref{eq:arms-quasi-multiplicativity} and \eqref{eq:arms-rectangle-crossing}, we have
\begin{equation*}
 \phi_\delta(A\mid\gamma_\delta\not\subset\Lambda_L)\lesssim\frac{\pi_2^\delta(\delta,L/100)\phi_\delta(A)}{\pi_2^\delta(\delta,L)}\lesssim\phi_\delta(A).
\end{equation*}
In both cases, \eqref{eq:arms-AB-unconditional-high-arms} proves \eqref{eq:arms-AB-relative-arms} with exponent $\lambda_k$.

\smallskip
\emph{Step 3. $\|z\|_\infty\leq128r$.}
If $R\le1024r$, we have
\begin{equation*}
 \phi_\delta(A\mid\gamma_\delta\not\subset\Lambda_L)\le1\le1024^{\lambda_k-1}(r/R)^{\lambda_k-1}.
\end{equation*}
Otherwise, $A$ implies the event $A_0$ in Figure~\ref{fig:arms-relative-cases}(b), since $\Lambda_r(z)\subset\Lambda_{129r}$ and every outer endpoint lies outside $\Lambda_{R-\|z\|_\infty}\supset\Lambda_{R/2}$. Apply \eqref{eq:arms-AB-separated-comparison} to $I,A_0,O$, and divide by \eqref{eq:arms-AB-reach-comparison}. Using \eqref{eq:arms-quasi-multiplicativity} and \eqref{eq:arms-AB-polynomial-lower} with $a=1$, we have
\begin{equation*}
   \phi_\delta(A\mid\gamma_\delta\not\subset\Lambda_L) \leq C\frac{\pi_2^\delta(\delta,r)\phi_\delta(A_0)\pi_2^\delta(R,L)}{\pi_2^\delta(\delta,L)} \leq C\frac{\phi_\delta(A_0)}{\pi_2^\delta(r,R)} \stackrel{\eqref{eq:arms-AB-polynomial-lower}}{\le} C_k(r/R)^{\lambda_k-1},
\end{equation*}
where Step~1 bounds $\phi_\delta(A_0)$ using radii $256r,R/2$.

\smallskip
\emph{Step 4. $128r<\|z\|_\infty<16R$.}
If $\|z\|_\infty\ge R/16$, put $R':=\|z\|_\infty/32$. Then we have $r<R'<R$, $R'\ge R/512$, and $A\subset\mathcal A_{2k}^\delta(z;r,R')$. Step~2 applies to the latter event and gives a bound $C_k(r/R')^{\lambda_k}\le C'_k(r/R)^{\lambda_k}$.

It remains to consider $\|z\|_\infty<R/16$, as in Figure~\ref{fig:arms-relative-cases}(c). The event $A$ implies both $A_{\rm in}$ and $A_{\rm out}$. Indeed, its inner endpoints lie in $\Lambda_{2\|z\|_\infty}$ and its outer endpoints lie outside $\Lambda_{R-\|z\|_\infty}\supset\Lambda_{R/2}$. Step~1 gives
\begin{equation*}
   \phi_\delta(A_{\rm in})\le C_k(r/\|z\|_\infty)^{\lambda_k}\quad\text{and}\quad\phi_\delta(A_{\rm out})\le C_k(\|z\|_\infty/R)^{\lambda_k}.
\end{equation*}
Apply \eqref{eq:arms-AB-separated-comparison} successively to $I$, $A_{\rm in}$, and $A_{\rm out}$, separating each from the remaining events. The intervening square radii are $\|z\|_\infty/8,\|z\|_\infty/4$ about $0$, then $\|z\|_\infty/32,\|z\|_\infty/16$ about $z$, and finally $R/2,R$ about $0$. We obtain
\begin{equation*}
   \phi_\delta(A,\,\gamma_\delta\not\subset\Lambda_L) \leq C\pi_2^\delta(\delta,\|z\|_\infty)\phi_\delta(A_{\rm in})\phi_\delta(A_{\rm out})\pi_2^\delta(R,L).
\end{equation*}
After division by \eqref{eq:arms-AB-reach-comparison}, equations \eqref{eq:arms-quasi-multiplicativity} and \eqref{eq:arms-AB-polynomial-lower} with $a=1$ give
\begin{equation*}
   \phi_\delta(A\mid\gamma_\delta\not\subset\Lambda_L) \leq C\frac{\phi_\delta(A_{\rm in})\phi_\delta(A_{\rm out})}{\pi_2^\delta(\|z\|_\infty,R)} \leq C_k(r/\|z\|_\infty)^{\lambda_k}(\|z\|_\infty/R)^{\lambda_k-1} \leq C_k(r/R)^{\lambda_k-1}.
\end{equation*}
Steps~2--4 prove the claim for $r\ge M\delta$, with $b_k:=\lambda_k-1>0$ for all sufficiently large $k$.

\smallskip
\emph{Step 5. Microscopic inner radii.}
For $\delta\le r<M\delta$, the preceding estimate and the first inequality in Step~3 give
\begin{equation*}
   \phi_\delta(A\mid\gamma_\delta\not\subset\Lambda_L)\lesssim_k 1\wedge(M\delta/R)^{b_k}\le M^{b_k}(r/R)^{b_k}.
\end{equation*}
This proves \eqref{eq:arms-AB-relative-arms}.
\end{proof}

Define
\begin{equation}
 \rho_\delta:=\phi_\delta(\diam\gamma_\delta>1)\quad\text{and}\quad\nu_\delta:=\rho_\delta^{-1}\operatorname{Law}(\gamma_\delta).
 \label{eq:kernel-loop-measures}
\end{equation}
For these measures, convergence will mean weak convergence after multiplication by every continuous function $\chi(\diam\gamma)$ with $\chi:[0,\infty)\to[0,1]$ vanishing on $[0,s]$ for some $s>0$. 

\begin{corollary}
\label{cor:arms-AB-rooted-tightness}
For every $L>0$, the conditional laws
\begin{equation*}
   \operatorname{Law}(\gamma_\delta\mid \gamma_\delta\not\subset\Lambda_L)
\end{equation*}
are tight for uniform convergence modulo increasing reparametrization, as $\delta\to0$. The finite measures $\chi(\diam\gamma)\nu_\delta(\mathrm d\gamma)$ are also tight for every continuous $\chi:[0,\infty)\to[0,1]$ vanishing on $[0,s]$ for some $s>0$.
\end{corollary}

\begin{proof}
\smallskip
\emph{Step 1. Conditional crossing estimates.}
For a loop $\gamma:[0,1]\to\R^2$, let $\mathcal C_k(\gamma;z,r,R)$ denote the event that there are $k$ subintervals of $[0,1]$ with pairwise disjoint interiors such that the restriction of $\gamma$ to each interval crosses $\Lambda_R(z)\setminus\Lambda_r(z)$.

Following the pairings at medial vertices, $2j$ separate FK interface crossings give $2j$ alternating primal and dual arms after changing the radii by fixed factors. Moving $z$ to $z^\delta$ and changing the radii by bounded factors, we obtain from \eqref{eq:arms-AB-relative-arms}, for every fixed $R_0>0$ and $k\ge2k_0$,
\begin{equation}
   \phi_\delta\bigl(\mathcal C_k(\gamma_\delta;z,r,R)\mid \gamma_\delta\not\subset\Lambda_L\bigr) \lesssim_{k,L,R_0}(r/R)^{b_{\lfloor k/2\rfloor}}
 \label{eq:arms-AB-conditional-crossings}
\end{equation}
uniformly in $\delta\le r<R\le R_0$.

\smallskip
\emph{Step 2. Tightness conditional on $\gamma_\delta\not\subset\Lambda_L$.}
By \eqref{eq:arms-AB-reach-comparison}, \eqref{eq:arms-quasi-multiplicativity} and the RSW inequality \eqref{eq:arms-rectangle-crossing}, there is $\beta>0$ such that, for $T\ge8L$,
\begin{equation*}
   \phi_\delta\bigl(\operatorname{diam}\gamma_\delta>T\mid \gamma_\delta\not\subset\Lambda_L\bigr)\lesssim\pi_2^\delta(L,T/4)\lesssim(L/T)^\beta.
\end{equation*}
For every sufficiently large fixed $T$, the laws conditioned additionally on $\diam\gamma_\delta\le T$ are supported on curves in the compact square $\Lambda_{T+1}$ and still satisfy \eqref{eq:arms-AB-conditional-crossings}. By \cite[Theorems~1.1 and~1.2]{ab}, applied with square annuli, these laws are tight. Since the tail bound tends to zero uniformly in $\delta$ as $T\to\infty$, this proves the first assertion.

\smallskip
\emph{Step 3. Finite measures with a lower diameter cutoff.}
For sufficiently small $\delta$, the normalization in \eqref{eq:kernel-loop-measures} satisfies
\begin{equation*}
   \rho_\delta=\phi_\delta(\operatorname{diam}\gamma_\delta>1)\ge\phi_\delta(\gamma_\delta\not\subset\Lambda_2)\stackrel{\eqref{eq:arms-AB-reach-comparison}}{\ge}c\pi_2^\delta(\delta,2)\asymp\pi_2^\delta(\delta,1).
\end{equation*}
Applying \eqref{eq:arms-AB-polynomial-lower} with $a=1/2$ and using \eqref{eq:arms-AB-reach-comparison} and \eqref{eq:arms-quasi-multiplicativity} gives, for all sufficiently small $\delta$,
\begin{equation*}
   \frac{\phi_\delta(\gamma_\delta\not\subset\Lambda_{s/4})}{\rho_\delta}\lesssim\frac{\pi_2^\delta(\delta,s/4)}{\pi_2^\delta(\delta,1)}\lesssim1\vee(4/s)^{1/2}.
\end{equation*}
\begin{samepage}
Finally, $\operatorname{diam}\gamma_\delta>s$ implies $\{\gamma_\delta\not\subset\Lambda_{s/4}\}$. 
Since $0\le\chi\le1$ and $\chi=0$ on $[0,s]$, every measurable set $F$ of curves satisfies
\begin{equation*}
   \int_F\chi(\operatorname{diam}\gamma)\nu_\delta(\mathrm d\gamma) \leq \frac{\phi_\delta(\gamma_\delta\not\subset\Lambda_{s/4})}{\rho_\delta} \phi_\delta(\gamma_\delta\in F\mid \gamma_\delta\not\subset\Lambda_{s/4}).
\end{equation*}
The conditional laws on the right are tight by Step~2 with $L=s/4$. The uniformly bounded prefactor gives tightness of $\chi(\operatorname{diam}\gamma)\nu_\delta(\mathrm d\gamma)$.
\end{samepage}
\end{proof}

\subsection{The domain containing the unexplored part of the loop}
\label{sec:kernel-geometry}

We identify the conditional FK law in the domain left by exploration and prove convergence of that domain and its two marked boundary sides.

\subsubsection{Exploration and the conditional FK law}
\label{sec:kernel-exploration}

Work with $\omega\sim\phi_\delta$ and the loop $\gamma_\delta=\ell(e_0^\times)$ from \eqref{eq:kernel-start}. The edge $e_0^\times$ is medial, whereas the edges $e$ revealed below are primal.

\begin{figure}[htbp]
\centering
\begin{minipage}[t]{0.62\textwidth}
\centering
\textup{(a)} Exploration on the incidence lattice\par
\resizebox{\linewidth}{!}{%
\ifcompiletikz%
\begin{tikzpicture}[x=0.85cm,y=0.85cm,font=\small,line cap=round,line join=round]
\definecolor{exploreprimal}{RGB}{0,92,158}
\definecolor{exploredual}{RGB}{195,91,0}
\tikzset{guide/.style={draw=black!45,line width=0.4pt},lab/.style={fill=white,inner sep=1pt},arrow/.style={postaction={decorate},decoration={markings,mark=at position 0.5 with {\arrow{Stealth}}}}}
\begin{scope}
\clip (-0.75,-4.75) rectangle (7.75,2.75);
% Exactly the triangles traversed before the displayed stopping step.
\fill[black!16] (0,0) -- (0.5,0.5) -- (1,0) -- cycle;
\fill[black!16] (1,0) -- (0.5,0.5) -- (1.5,0.5) -- cycle;
\fill[black!16] (1,0) -- (1.5,0.5) -- (2,0) -- cycle;
\fill[black!16] (2,0) -- (1.5,0.5) -- (2.5,0.5) -- cycle;
\fill[black!16] (2,0) -- (2.5,0.5) -- (3,0) -- cycle;
\fill[black!16] (3,0) -- (2.5,0.5) -- (3,1) -- cycle;
\fill[black!16] (3,1) -- (2.5,1.5) -- (2.5,0.5) -- cycle;
\fill[black!16] (3,1) -- (2.5,1.5) -- (3.5,1.5) -- cycle;
\fill[black!16] (3,1) -- (3.5,1.5) -- (4,1) -- cycle;
\fill[black!16] (4,1) -- (3.5,1.5) -- (4,2) -- cycle;
\fill[black!16] (4,2) -- (3.5,2.5) -- (3.5,1.5) -- cycle;
\fill[black!16] (4,2) -- (3.5,2.5) -- (4.5,2.5) -- cycle;
\fill[black!16] (4,2) -- (4.5,2.5) -- (5,2) -- cycle;
\fill[black!16] (5,2) -- (4.5,2.5) -- (5.5,2.5) -- cycle;
\fill[black!16] (5,2) -- (5.5,2.5) -- (5.5,1.5) -- cycle;
\fill[black!16] (5,1) -- (5.5,1.5) -- (5,2) -- cycle;
\fill[black!16] (5,1) -- (5.5,1.5) -- (6,1) -- cycle;
\fill[black!16] (6,1) -- (5.5,1.5) -- (6.5,1.5) -- cycle;
\fill[black!16] (6,1) -- (6.5,1.5) -- (6.5,0.5) -- cycle;
\fill[black!16] (6,1) -- (5.5,0.5) -- (6.5,0.5) -- cycle;
\fill[black!16] (5,1) -- (5.5,0.5) -- (6,1) -- cycle;
\fill[black!16] (5,0) -- (5.5,0.5) -- (5,1) -- cycle;
\fill[black!16] (5,0) -- (5.5,0.5) -- (5.5,-0.5) -- cycle;
\fill[black!16] (5,-1) -- (5.5,-0.5) -- (5,0) -- cycle;
\fill[black!16] (5,-1) -- (5.5,-0.5) -- (6,-1) -- cycle;
\fill[black!16] (6,-1) -- (5.5,-0.5) -- (6.5,-0.5) -- cycle;
\fill[black!16] (6,-1) -- (6.5,-0.5) -- (7,-1) -- cycle;
\fill[black!16] (7,-1) -- (6.5,-0.5) -- (7.5,-0.5) -- cycle;
\fill[black!16] (7,-1) -- (7.5,-0.5) -- (7.5,-1.5) -- cycle;
\fill[black!16] (7,-1) -- (6.5,-1.5) -- (7.5,-1.5) -- cycle;
% The incidence lattice, with primal and dual vertices distinguished by color.
\foreach \x in {-1,...,8} {
  \foreach \y in {-5,...,3} {
    \foreach \dx/\dy in {-0.5/-0.5,-0.5/0.5,0.5/-0.5,0.5/0.5} {
      \draw[black!22,line width=0.3pt] (\x,\y) -- ({\x+\dx},{\y+\dy});
    }
  }
}
\draw[exploreprimal,line width=0.9pt] (0,0) -- (1,0);
\draw[exploredual,dash pattern=on 2pt off 1.5pt,line width=0.9pt] (0.5,0.5) -- (1.5,0.5);
\draw[exploreprimal,line width=0.9pt] (1,0) -- (2,0);
\draw[exploredual,dash pattern=on 2pt off 1.5pt,line width=0.9pt] (1.5,0.5) -- (2.5,0.5);
\draw[exploreprimal,line width=0.9pt] (2,0) -- (3,0);
\draw[exploreprimal,line width=0.9pt] (3,0) -- (3,1);
\draw[exploredual,dash pattern=on 2pt off 1.5pt,line width=0.9pt] (2.5,1.5) -- (2.5,0.5);
\draw[exploredual,dash pattern=on 2pt off 1.5pt,line width=0.9pt] (2.5,1.5) -- (3.5,1.5);
\draw[exploreprimal,line width=0.9pt] (3,1) -- (4,1);
\draw[exploreprimal,line width=0.9pt] (4,1) -- (4,2);
\draw[exploredual,dash pattern=on 2pt off 1.5pt,line width=0.9pt] (3.5,2.5) -- (3.5,1.5);
\draw[exploredual,dash pattern=on 2pt off 1.5pt,line width=0.9pt] (3.5,2.5) -- (4.5,2.5);
\draw[exploreprimal,line width=0.9pt] (4,2) -- (5,2);
\draw[exploredual,dash pattern=on 2pt off 1.5pt,line width=0.9pt] (4.5,2.5) -- (5.5,2.5);
\draw[exploredual,dash pattern=on 2pt off 1.5pt,line width=0.9pt] (5.5,2.5) -- (5.5,1.5);
\draw[exploreprimal,line width=0.9pt] (5,1) -- (5,2);
\draw[exploreprimal,line width=0.9pt] (5,1) -- (6,1);
\draw[exploredual,dash pattern=on 2pt off 1.5pt,line width=0.9pt] (5.5,1.5) -- (6.5,1.5);
\draw[exploredual,dash pattern=on 2pt off 1.5pt,line width=0.9pt] (6.5,1.5) -- (6.5,0.5);
\draw[exploredual,dash pattern=on 2pt off 1.5pt,line width=0.9pt] (5.5,0.5) -- (6.5,0.5);
\draw[exploreprimal,line width=0.9pt] (5,1) -- (6,1);
\draw[exploreprimal,line width=0.9pt] (5,0) -- (5,1);
\draw[exploredual,dash pattern=on 2pt off 1.5pt,line width=0.9pt] (5.5,0.5) -- (5.5,-0.5);
\draw[exploreprimal,line width=0.9pt] (5,-1) -- (5,0);
\draw[exploreprimal,line width=0.9pt] (5,-1) -- (6,-1);
\draw[exploredual,dash pattern=on 2pt off 1.5pt,line width=0.9pt] (5.5,-0.5) -- (6.5,-0.5);
\draw[exploreprimal,line width=0.9pt] (6,-1) -- (7,-1);
\draw[exploredual,dash pattern=on 2pt off 1.5pt,line width=0.9pt] (6.5,-0.5) -- (7.5,-0.5);
\draw[exploredual,dash pattern=on 2pt off 1.5pt,line width=0.9pt] (7.5,-0.5) -- (7.5,-1.5);
\draw[exploredual,dash pattern=on 2pt off 1.5pt,line width=0.9pt] (6.5,-1.5) -- (7.5,-1.5);
\draw[black,line width=0.95pt,arrow] (0.25,0.25) .. controls (0.416667,0.0833333) and (0.583333,0.0833333) .. (0.75,0.25);
\draw[black,line width=0.95pt] (0.75,0.25) .. controls (0.916667,0.416667) and (1.08333,0.416667) .. (1.25,0.25);
\draw[black,line width=0.95pt] (1.25,0.25) .. controls (1.41667,0.0833333) and (1.58333,0.0833333) .. (1.75,0.25);
\draw[black,line width=0.95pt] (1.75,0.25) .. controls (1.91667,0.416667) and (2.08333,0.416667) .. (2.25,0.25);
\draw[black,line width=0.95pt] (2.25,0.25) .. controls (2.41667,0.0833333) and (2.58333,0.0833333) .. (2.75,0.25);
\draw[black,line width=0.95pt] (2.75,0.25) .. controls (2.91667,0.416667) and (2.91667,0.583333) .. (2.75,0.75);
\draw[black,line width=0.95pt] (2.75,0.75) .. controls (2.58333,0.916667) and (2.58333,1.08333) .. (2.75,1.25);
\draw[black,line width=0.95pt] (2.75,1.25) .. controls (2.91667,1.41667) and (3.08333,1.41667) .. (3.25,1.25);
\draw[black,line width=0.95pt] (3.25,1.25) .. controls (3.41667,1.08333) and (3.58333,1.08333) .. (3.75,1.25);
\draw[black,line width=0.95pt,arrow] (3.75,1.25) .. controls (3.91667,1.41667) and (3.91667,1.58333) .. (3.75,1.75);
\draw[black,line width=0.95pt] (3.75,1.75) .. controls (3.58333,1.91667) and (3.58333,2.08333) .. (3.75,2.25);
\draw[black,line width=0.95pt] (3.75,2.25) .. controls (3.91667,2.41667) and (4.08333,2.41667) .. (4.25,2.25);
\draw[black,line width=0.95pt] (4.25,2.25) .. controls (4.41667,2.08333) and (4.58333,2.08333) .. (4.75,2.25);
\draw[black,line width=0.95pt] (4.75,2.25) .. controls (4.91667,2.41667) and (5.08333,2.41667) .. (5.25,2.25);
\draw[black,line width=0.95pt] (5.25,2.25) .. controls (5.41667,2.08333) and (5.41667,1.91667) .. (5.25,1.75);
\draw[black,line width=0.95pt] (5.25,1.75) .. controls (5.08333,1.58333) and (5.08333,1.41667) .. (5.25,1.25);
\draw[black,line width=0.95pt] (5.25,1.25) .. controls (5.41667,1.08333) and (5.58333,1.08333) .. (5.75,1.25);
\draw[black,line width=0.95pt] (5.75,1.25) .. controls (5.91667,1.41667) and (6.08333,1.41667) .. (6.25,1.25);
\draw[black,line width=0.95pt,arrow] (6.25,1.25) .. controls (6.41667,1.08333) and (6.41667,0.916667) .. (6.25,0.75);
\draw[black,line width=0.95pt] (6.25,0.75) .. controls (6.08333,0.583333) and (5.91667,0.583333) .. (5.75,0.75);
\draw[black,line width=0.95pt] (5.75,0.75) .. controls (5.58333,0.916667) and (5.41667,0.916667) .. (5.25,0.75);
\draw[black,line width=0.95pt] (5.25,0.75) .. controls (5.08333,0.583333) and (5.08333,0.416667) .. (5.25,0.25);
\draw[black,line width=0.95pt] (5.25,0.25) .. controls (5.41667,0.0833333) and (5.41667,-0.0833333) .. (5.25,-0.25);
\draw[black,line width=0.95pt] (5.25,-0.25) .. controls (5.08333,-0.416667) and (5.08333,-0.583333) .. (5.25,-0.75);
\draw[black,line width=0.95pt] (5.25,-0.75) .. controls (5.41667,-0.916667) and (5.58333,-0.916667) .. (5.75,-0.75);
\draw[black,line width=0.95pt] (5.75,-0.75) .. controls (5.91667,-0.583333) and (6.08333,-0.583333) .. (6.25,-0.75);
\draw[black,line width=0.95pt] (6.25,-0.75) .. controls (6.41667,-0.916667) and (6.58333,-0.916667) .. (6.75,-0.75);
\draw[black,line width=0.95pt,arrow] (6.75,-0.75) .. controls (6.91667,-0.583333) and (7.08333,-0.583333) .. (7.25,-0.75);
\draw[black,line width=0.95pt] (7.25,-0.75) .. controls (7.41667,-0.916667) and (7.41667,-1.08333) .. (7.25,-1.25);
\draw[black,line width=0.95pt] (7.25,-1.25) .. controls (7.08333,-1.41667) and (6.91667,-1.41667) .. (6.75,-1.25);
\draw[black!60,line width=0.75pt,dash pattern=on 2.5pt off 2pt] (6.75,-1.25) .. controls (6.58333,-1.08333) and (6.41667,-1.08333) .. (6.25,-1.25);
\draw[black!60,line width=0.75pt,dash pattern=on 2.5pt off 2pt] (6.25,-1.25) .. controls (6.08333,-1.41667) and (6.08333,-1.58333) .. (6.25,-1.75);
\draw[black!60,line width=0.75pt,dash pattern=on 2.5pt off 2pt] (6.25,-1.75) .. controls (6.41667,-1.91667) and (6.41667,-2.08333) .. (6.25,-2.25);
\draw[black!60,line width=0.75pt,dash pattern=on 2.5pt off 2pt] (6.25,-2.25) .. controls (6.08333,-2.41667) and (5.91667,-2.41667) .. (5.75,-2.25);
\draw[black!60,line width=0.75pt,dash pattern=on 2.5pt off 2pt] (5.75,-2.25) .. controls (5.58333,-2.08333) and (5.41667,-2.08333) .. (5.25,-2.25);
\draw[black!60,line width=0.75pt,dash pattern=on 2.5pt off 2pt] (5.25,-2.25) .. controls (5.08333,-2.41667) and (5.08333,-2.58333) .. (5.25,-2.75);
\draw[black!60,line width=0.75pt,dash pattern=on 2.5pt off 2pt,arrow] (5.25,-2.75) .. controls (5.41667,-2.91667) and (5.41667,-3.08333) .. (5.25,-3.25);
\draw[black!60,line width=0.75pt,dash pattern=on 2.5pt off 2pt] (5.25,-3.25) .. controls (5.08333,-3.41667) and (4.91667,-3.41667) .. (4.75,-3.25);
\draw[black!60,line width=0.75pt,dash pattern=on 2.5pt off 2pt] (4.75,-3.25) .. controls (4.58333,-3.08333) and (4.41667,-3.08333) .. (4.25,-3.25);
\draw[black!60,line width=0.75pt,dash pattern=on 2.5pt off 2pt] (4.25,-3.25) .. controls (4.08333,-3.41667) and (3.91667,-3.41667) .. (3.75,-3.25);
\draw[black!60,line width=0.75pt,dash pattern=on 2.5pt off 2pt] (3.75,-3.25) .. controls (3.58333,-3.08333) and (3.41667,-3.08333) .. (3.25,-3.25);
\draw[black!60,line width=0.75pt,dash pattern=on 2.5pt off 2pt] (3.25,-3.25) .. controls (3.08333,-3.41667) and (3.08333,-3.58333) .. (3.25,-3.75);
\draw[black!60,line width=0.75pt,dash pattern=on 2.5pt off 2pt] (3.25,-3.75) .. controls (3.41667,-3.91667) and (3.41667,-4.08333) .. (3.25,-4.25);
\draw[black!60,line width=0.75pt,dash pattern=on 2.5pt off 2pt] (3.25,-4.25) .. controls (3.08333,-4.41667) and (2.91667,-4.41667) .. (2.75,-4.25);
\draw[black!60,line width=0.75pt,dash pattern=on 2.5pt off 2pt] (2.75,-4.25) .. controls (2.58333,-4.08333) and (2.41667,-4.08333) .. (2.25,-4.25);
\draw[black!60,line width=0.75pt,dash pattern=on 2.5pt off 2pt] (2.25,-4.25) .. controls (2.08333,-4.41667) and (1.91667,-4.41667) .. (1.75,-4.25);
\draw[black!60,line width=0.75pt,dash pattern=on 2.5pt off 2pt,arrow] (1.75,-4.25) .. controls (1.58333,-4.08333) and (1.58333,-3.91667) .. (1.75,-3.75);
\draw[black!60,line width=0.75pt,dash pattern=on 2.5pt off 2pt] (1.75,-3.75) .. controls (1.91667,-3.58333) and (1.91667,-3.41667) .. (1.75,-3.25);
\draw[black!60,line width=0.75pt,dash pattern=on 2.5pt off 2pt] (1.75,-3.25) .. controls (1.58333,-3.08333) and (1.41667,-3.08333) .. (1.25,-3.25);
\draw[black!60,line width=0.75pt,dash pattern=on 2.5pt off 2pt] (1.25,-3.25) .. controls (1.08333,-3.41667) and (0.916667,-3.41667) .. (0.75,-3.25);
\draw[black!60,line width=0.75pt,dash pattern=on 2.5pt off 2pt] (0.75,-3.25) .. controls (0.583333,-3.08333) and (0.583333,-2.91667) .. (0.75,-2.75);
\draw[black!60,line width=0.75pt,dash pattern=on 2.5pt off 2pt] (0.75,-2.75) .. controls (0.916667,-2.58333) and (0.916667,-2.41667) .. (0.75,-2.25);
\draw[black!60,line width=0.75pt,dash pattern=on 2.5pt off 2pt] (0.75,-2.25) .. controls (0.583333,-2.08333) and (0.583333,-1.91667) .. (0.75,-1.75);
\draw[black!60,line width=0.75pt,dash pattern=on 2.5pt off 2pt] (0.75,-1.75) .. controls (0.916667,-1.58333) and (0.916667,-1.41667) .. (0.75,-1.25);
\draw[black!60,line width=0.75pt,dash pattern=on 2.5pt off 2pt] (0.75,-1.25) .. controls (0.583333,-1.08333) and (0.416667,-1.08333) .. (0.25,-1.25);
\draw[black!60,line width=0.75pt,dash pattern=on 2.5pt off 2pt,arrow] (0.25,-1.25) .. controls (0.0833333,-1.41667) and (-0.0833333,-1.41667) .. (-0.25,-1.25);
\draw[black!60,line width=0.75pt,dash pattern=on 2.5pt off 2pt] (-0.25,-1.25) .. controls (-0.416667,-1.08333) and (-0.416667,-0.916667) .. (-0.25,-0.75);
\draw[black!60,line width=0.75pt,dash pattern=on 2.5pt off 2pt] (-0.25,-0.75) .. controls (-0.0833333,-0.583333) and (-0.0833333,-0.416667) .. (-0.25,-0.25);
\draw[black!60,line width=0.75pt,dash pattern=on 2.5pt off 2pt] (-0.25,-0.25) .. controls (-0.416667,-0.0833333) and (-0.416667,0.0833333) .. (-0.25,0.25);
\draw[black!60,line width=0.75pt,dash pattern=on 2.5pt off 2pt] (-0.25,0.25) .. controls (-0.0833333,0.416667) and (0.0833333,0.416667) .. (0.25,0.25);
\foreach \x in {-1,...,8} {
  \foreach \y in {-5,...,3} {
    \fill[exploreprimal!85] (\x,\y) circle (0.9pt);
    \fill[exploredual!85] ({\x+0.5},{\y+0.5}) circle (0.9pt);
  }
}
\draw[black,line width=1.3pt] (0,0) -- (0.5,0.5);
\fill (0.25,0.25) circle (1.4pt);
\draw[black,line width=1.3pt] (7,-1) -- (6.5,-1.5);
\fill (6.75,-1.25) circle (1.4pt);
\end{scope}
\node[lab,anchor=east] at (-1.10,-0.18) {$m_\delta$};
\draw[guide] (-1.03,-0.15) -- (-0.50,-0.15) -- (0.20,0.23);
\node[lab,anchor=east] at (-0.95,1.00) {$b$};
\draw[guide] (-0.88,0.97) -- (0.17,0.34);
\node[lab,anchor=west] at (8.35,-1.35) {$a_n$};
\draw[guide] (8.28,-1.35) -- (6.81,-1.28);
\node[lab] at (3.0,-1.45) {$D_\delta^{(n)}$};
\node[lab] at (-1.05,2.10) {$D_\delta^{(n)}$};
\node[lab,anchor=west] at (8.35,1.50) {$T_\delta^{(n)}$};
\draw[guide] (8.28,1.47) -- (6.0,1.30);
\node[lab] at (3.1,-5.35) {unexplored continuation};
\draw[guide] (3.1,-5.13) -- (3.1,-4.34);
\end{tikzpicture}%
\else%
\tikzplaceholder{262.77936pt}{200.89873pt}%
\fi}
\end{minipage}\hfill
\begin{minipage}[t]{0.35\textwidth}
\centering
\textup{(b)} The domain at first exit\par
\resizebox{\linewidth}{!}{%
\ifcompiletikz%
\begin{tikzpicture}[x=1.02cm,y=1.02cm,font=\small,line cap=round,line join=round]
\definecolor{cutprimal}{RGB}{0,92,158}
\definecolor{cutdual}{RGB}{195,91,0}
\definecolor{contactquad}{RGB}{128,70,155}
\tikzset{primal/.style={draw=cutprimal,line width=1.05pt},dual/.style={draw=cutdual,line width=1.05pt,dash pattern=on 3pt off 2pt},guide/.style={draw=black!45,line width=0.45pt},lab/.style={fill=white,inner sep=1pt}}
% The two boundary arcs of the component containing the continuation.
\begin{scope}

\draw[guide,dashed] (0,0) circle (2);
\path[fill=black!12] (0.10,0.20) .. controls (-0.10,0.45) and (-0.90,0.55) .. (-0.90,1.02) .. controls (-0.90,1.75) and (0.30,1.15) .. (1.13,1.65) -- (1.27,1.55) .. controls (0.30,0.95) and (-0.70,1.50) .. (-0.70,1.02) .. controls (-0.70,0.72) and (0.10,0.60) .. (0.30,0.20) -- cycle;
\draw[primal] (0.10,0.20) .. controls (-0.10,0.45) and (-0.90,0.55) .. (-0.90,1.02) .. controls (-0.90,1.75) and (0.30,1.15) .. (1.13,1.65);
\draw[dual] (0.30,0.20) .. controls (0.10,0.60) and (-0.70,0.72) .. (-0.70,1.02) .. controls (-0.70,1.50) and (0.30,0.95) .. (1.27,1.55);
\draw[black,line width=1.5pt] (0.10,0.20) -- (0.30,0.20);
\draw[black,line width=1.5pt] (1.13,1.65) -- (1.27,1.55);
\draw[black,densely dotted,line width=0.85pt] (1.20,1.60) .. controls (2.30,1.60) and (2.65,-0.30) .. (1.78,-1.45) .. controls (0.90,-2.38) and (0.08,-0.90) .. (0.20,0.20);
\node[lab] at (-1.25,-1.52) {$\partial B_r(0)$};
\node[font=\footnotesize] at (0.72,-0.72) {$D_\delta^{(\tau_r^\delta)}$};
\node[lab,anchor=east,font=\footnotesize] at (-1.16,0.83) {$T_\delta^{(\tau_r^\delta)}$};
\draw[guide] (-1.10,0.83) -- (-0.81,1.02);
\fill (0,0) circle (1pt);
\node[lab,anchor=north east] at (-0.03,-0.03) {$0$};
\node[lab,anchor=south west] at (0.34,0.20) {$m_\delta$};
\node[lab,anchor=south] at (1.26,2.06) {$a_{\tau_r^\delta}$};
\draw[guide] (1.26,2.03) -- (1.20,1.67);
\node[lab,anchor=north] at (-0.88,-0.46) {$b$};
\draw[guide] (-0.60,-0.40) -- (0.10,0.17);
\end{scope}
\end{tikzpicture}%
\else%
\tikzplaceholder{135.60178pt}{139.45184pt}%
\fi}
\end{minipage}
\caption{\textup{(a)} Exploration on the incidence lattice with vertex set $\delta\Z^{2,\tssquare}$, defined after \eqref{eq:medial-lattice}. Shading denotes $T_\delta^{(n)}$, and blue and orange indicate primal and dual vertices and revealed diagonals. \textup{(b)} The domain at the first exit step \eqref{eq:kernel-exit-step}. The blue and orange arcs carry primal-wired and dual-wired boundary conditions. The dashed curve in \textup{(a)} and dotted curve in \textup{(b)} show possible continuations.}
\label{fig:kernel-loop-exploration}
\label{fig:kernel-domain-contact}
\end{figure}
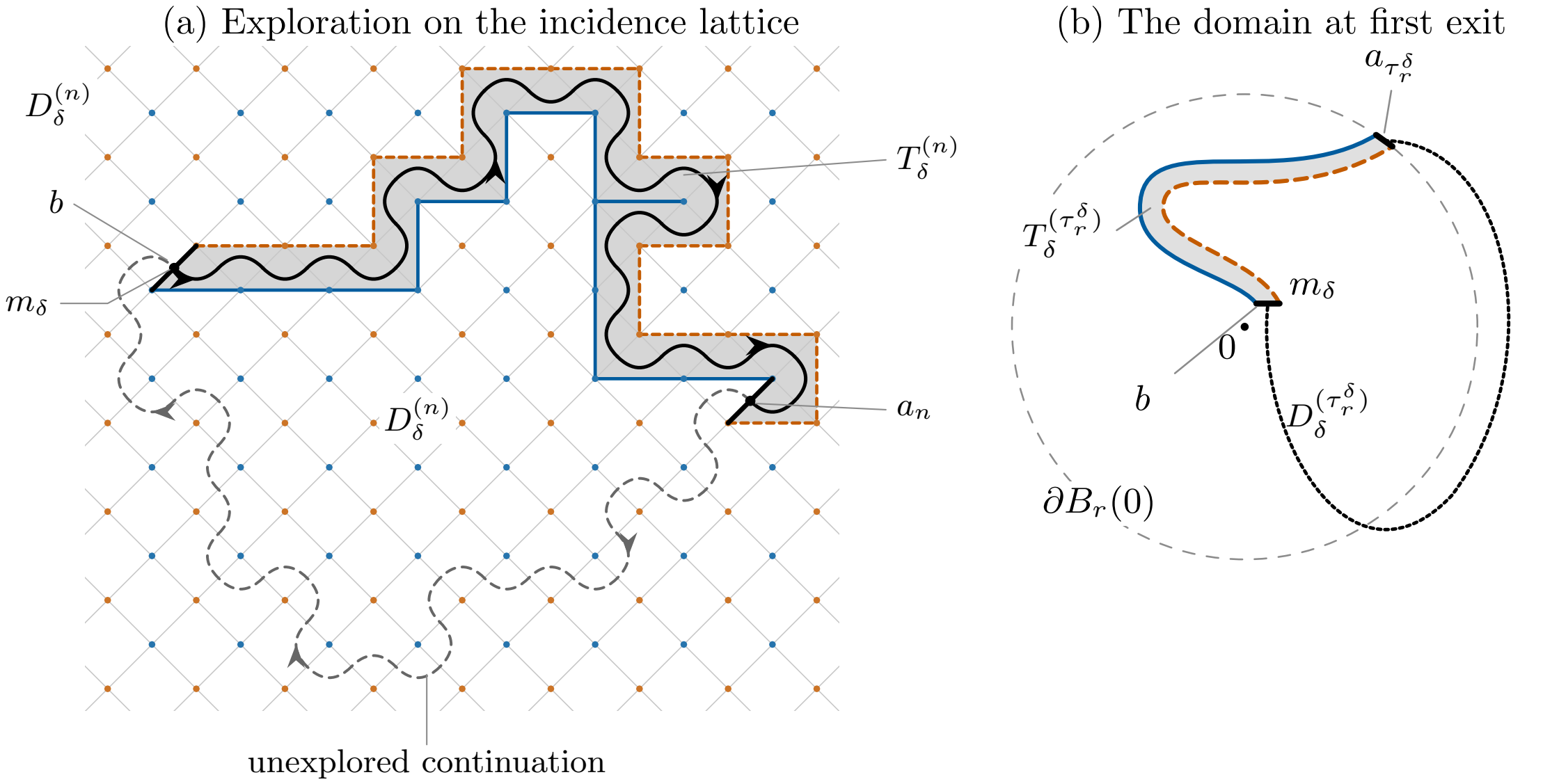

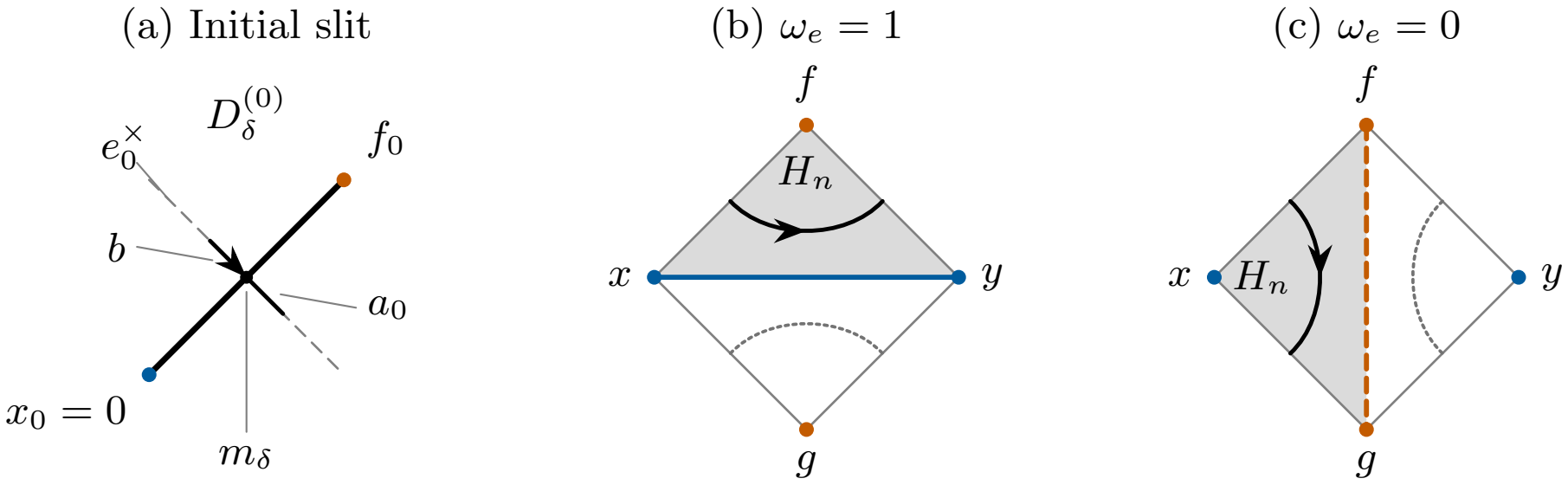
\begin{figure}[htbp]
\centering
\ifcompiletikz%
\begin{tikzpicture}[x=0.93cm,y=0.93cm,font=\small,line cap=round,line join=round]
\definecolor{exploreprimal}{RGB}{0,92,158}
\definecolor{exploredual}{RGB}{195,91,0}
\tikzset{edge/.style={draw=black!50,line width=0.5pt},passage/.style={draw=black,line width=0.9pt,postaction={decorate},decoration={markings,mark=at position 0.5 with {\arrow{Stealth}}}},later/.style={draw=black!55,line width=0.7pt,densely dotted},guide/.style={draw=black!50,line width=0.4pt},lab/.style={fill=white,inner sep=1pt}}
\begin{scope}
\node at (0,2.05) {\textup{(a)} Initial slit};
\draw[black,line width=1.3pt] (-0.8,-0.8) -- (0.8,0.8);
\draw[edge,densely dashed] (-0.8,0.8) -- (0.8,-0.8);
\draw[passage] (-0.30,0.30) -- (0.30,-0.30);
\fill[exploreprimal] (-0.8,-0.8) circle (1.6pt);
\fill[exploredual] (0.8,0.8) circle (1.6pt);
\fill (0,0) circle (1.4pt);
\node[anchor=north east] at (-0.85,-0.85) {$x_0=0$};
\node[anchor=south west] at (0.85,0.85) {$f_0$};
\node[lab] at (0,1.35) {$D_\delta^{(0)}$};
\node[lab,anchor=east] at (-0.95,0.25) {$b$};
\draw[guide] (-0.90,0.25) -- (-0.28,0.14);
\node[lab,anchor=west] at (0.95,-0.25) {$a_0$};
\draw[guide] (0.90,-0.25) -- (0.28,-0.14);
\node[lab] at (-1.0,1.08) {$e_0^\times$};
\draw[guide] (-0.9,0.94) -- (-0.64,0.64);
\node[lab] at (0,-1.48) {$m_\delta$};
\draw[guide] (0,-1.27) -- (0,-0.12);
\end{scope}
\begin{scope}[shift={(4.6,0)}]
\node at (0,2.05) {\textup{(b)} $\omega_e=1$};
\fill[black!14] (-1.25,0) -- (0,1.25) -- (1.25,0) -- cycle;
\draw[edge] (-1.25,0) -- (0,1.25) -- (1.25,0) -- (0,-1.25) -- cycle;
\draw[exploreprimal,line width=1.1pt] (-1.25,0) -- (1.25,0);
\draw[passage] (-0.625,0.625) .. controls (-0.32,0.30) and (0.32,0.30) .. (0.625,0.625);
\draw[later] (-0.625,-0.625) .. controls (-0.32,-0.30) and (0.32,-0.30) .. (0.625,-0.625);
\node at (0,0.86) {$H_n$};
\fill[exploreprimal] (-1.25,0) circle (1.6pt) (1.25,0) circle (1.6pt);
\fill[exploredual] (0,1.25) circle (1.6pt) (0,-1.25) circle (1.6pt);
\node[anchor=east] at (-1.30,0) {$x$};
\node[anchor=west] at (1.30,0) {$y$};
\node[anchor=south] at (0,1.30) {$f$};
\node[anchor=north] at (0,-1.30) {$g$};
\end{scope}
\begin{scope}[shift={(9.2,0)}]
\node at (0,2.05) {\textup{(c)} $\omega_e=0$};
\fill[black!14] (-1.25,0) -- (0,1.25) -- (0,-1.25) -- cycle;
\draw[edge] (-1.25,0) -- (0,1.25) -- (1.25,0) -- (0,-1.25) -- cycle;
\draw[exploredual,line width=1.1pt,dash pattern=on 3pt off 2pt] (0,1.25) -- (0,-1.25);
\draw[passage] (-0.625,0.625) .. controls (-0.30,0.32) and (-0.30,-0.32) .. (-0.625,-0.625);
\draw[later] (0.625,0.625) .. controls (0.30,0.32) and (0.30,-0.32) .. (0.625,-0.625);
\node at (-0.86,0) {$H_n$};
\fill[exploreprimal] (-1.25,0) circle (1.6pt) (1.25,0) circle (1.6pt);
\fill[exploredual] (0,1.25) circle (1.6pt) (0,-1.25) circle (1.6pt);
\node[anchor=east] at (-1.30,0) {$x$};
\node[anchor=west] at (1.30,0) {$y$};
\node[anchor=south] at (0,1.30) {$f$};
\node[anchor=north] at (0,-1.30) {$g$};
\end{scope}
\end{tikzpicture}%
\else%
\tikzplaceholder{345.30891pt}{108.96788pt}%
\fi
\caption{The initial slit and the two updates at $e=xy$. Shading marks $H_n$. Solid arrows show the next passage, and dotted curves show the other passage determined by $\omega_e$.}
\label{fig:kernel-half-rhombi}
\end{figure}

We start at $m_\delta=\delta(1,1)/4$ in direction $(1,-1)$. Figure~\ref{fig:kernel-loop-exploration}(a) shows the explored triangles on the incidence lattice with vertex set $\delta\Z^{2,\tssquare}$, defined after \eqref{eq:medial-lattice}. Figure~\ref{fig:kernel-half-rhombi} gives the local updates. 

\begin{enumerate}
\item \emph{Initial domain.} Set $x_0:=0$ and $f_0:=\delta(1,1)/2$. Make a slit by cutting along $[x_0,f_0]$. The two sides of the slit give distinct boundary copies $a_0,b$ of the segment, both with midpoint $m_\delta$. The chosen direction enters through $a_0$, and $b$ is the terminal side. With $\widehat\C:=\C\cup\{\infty\}$ denoting the \textbf{Riemann sphere}, set
\begin{equation*}
 T_\delta^{(0)}:=[x_0,f_0]\quad\text{and}\quad D_\delta^{(0)}:=\widehat\C\setminus T_\delta^{(0)}.
\end{equation*}
The primal and dual boundary arcs are the single vertices $x_0$ and $f_0$, respectively, and no FK edge is revealed by the initial cut. See Figure~\ref{fig:kernel-half-rhombi}(a). 

\item \emph{Next passage.} In the incidence lattice defined after \eqref{eq:medial-lattice}, suppose $a_n=[x,f]$ enters the square $[x,f,y,g]$, where $e=xy$ is primal and $f,g$ are dual. The center of this square is a medial vertex. Reveal $\omega_e$ if it is not already known, and set 
\begin{equation*}
 (a_{n+1},H_n):=\begin{cases}([y,f],[x,f,y]),&\omega_e=1,\\([x,g],[x,f,g]),&\omega_e=0.\end{cases}
\end{equation*}
Here $H_n$ is the closed triangle traversed, as in Figure~\ref{fig:kernel-half-rhombi}(b,c). Relabeling the vertices gives the rule for every entering side. In the other triangle, the passage joins $[x,g]$ to $[y,g]$ if $\omega_e=1$, and $[y,f]$ to $[y,g]$ if $\omega_e=0$. Entering that triangle later therefore requires no new edge revelation.

\item \emph{Update and termination.} Set
\begin{equation*}
 T_\delta^{(n+1)}:=T_\delta^{(n)}\cup H_n=[x_0,f_0]\cup\bigcup_{j=0}^{n}H_j.
\end{equation*}
If $a_{n+1}=b$, stop. Otherwise, $\widehat\C\setminus T_\delta^{(n+1)}$ may have several connected components. Let $D_\delta^{(n+1)}$ be the component entered through $a_{n+1}$, and repeat the passage rule there. Its closure contains the unexplored continuation toward $b$. When the complement is connected, we have $D_\delta^{(n+1)}=\widehat\C\setminus T_\delta^{(n+1)}$. Each side is recorded with its adjacent remaining square or triangle, so coincident planar sides remain distinct. 
\end{enumerate}

Write $\tau_{\rm end}^\delta:=\min\{n\in\N:a_n=b\}$ for the \textbf{completion step}, $\gamma_\delta^{(n)}$ for the explored curve from $m_\delta$ to the midpoint of $a_n$, and $\mathcal F_n$ for the sigma-field generated by the first $n$ passages and the FK edge states revealed during them. In set inclusions, a curve denotes its image. Each marked side represents the prime end at its midpoint approached from the remaining domain.

The next lemma records the geometry of the removed triangles and the FK domain Markov property. Its proof follows directly from the construction, so we omit it. 

\begin{lemma}
\label{lem:kernel-DLR}
At every finite exploration stopping step $n<\tau_{\rm end}^\delta$, the marked domain $(D_\delta^{(n)};a_n,b)$ is simply connected on $\widehat\C$, and the unexplored curve lies in $\overline{D_\delta^{(n)}}$ and joins $a_n$ to $b$. The set $T_\delta^{(n)}$ is compact and connected, contains $\gamma_\delta^{(n)}$, and satisfies
\begin{equation}
 \forall z\in T_\delta^{(n)},\quad\exists w\in\gamma_\delta^{(n)}:\quad [z,w]\subset T_\delta^{(n)}\quad\text{and}\quad |z-w|\le\delta.
 \label{eq:kernel-triangle-distance}
\end{equation}
Let $\phi_{D_\delta^{(n)}}^{a_n,b}$ denote the critical FK--Ising law with the primal arc from $a_n$ to $b$ wired and the other arc dual wired, as in Figure~\ref{fig:kernel-loop-exploration}(a). Then, we have
\begin{equation*}
 \operatorname{Law}\bigl((\omega_e)_{e\text{ unrevealed in }D_\delta^{(n)}}\mid\mathcal F_n\bigr)=\phi_{D_\delta^{(n)}}^{a_n,b}.
\end{equation*}
\end{lemma}

\subsubsection{First exits, triple visits, and contacts}

For $r>\delta$, define the \textbf{first exit step} by
\begin{equation}
 \tau_r^\delta:=\inf\{n\in\{0,\ldots,\tau_{\rm end}^\delta\}:|\operatorname{mid}(a_n)|\ge r\}.
 \label{eq:kernel-exit-step}
\end{equation}
Here $\operatorname{mid}(a)$ is the midpoint of a side and $\inf\varnothing:=\infty$. 

On $\{\tau_r^\delta<\tau_{\rm end}^\delta\}$, the remaining marked domain is $(D_\delta^{(\tau_r^\delta)};a_{\tau_r^\delta},b)$. Figure~\ref{fig:kernel-domain-contact}(b) shows the case $\infty\in D_\delta^{(\tau_r^\delta)}$. If the complement of $T_\delta^{(\tau_r^\delta)}$ is connected, this case necessarily holds. Otherwise, it holds exactly when the continuation lies in the unbounded complementary component. 

Each triangle added before $\tau_r^\delta$ has diameter $\delta$ and contains its entering midpoint in $B_r(0)$, so we have $T_\delta^{(\tau_r^\delta)}\subset\overline B_{r+\delta}(0)$. Every point outside this ball can be joined to $\infty$ without meeting $T_\delta^{(\tau_r^\delta)}$. Consequently, if $\infty\notin D_\delta^{(\tau_r^\delta)}$, we have $D_\delta^{(\tau_r^\delta)}\subset\overline B_{r+\delta}(0)$. The continuation stays in its closure by Lemma~\ref{lem:kernel-DLR}, so we obtain
\begin{equation}
 \{\tau_r^\delta<\tau_{\rm end}^\delta,\ \infty\notin D_\delta^{(\tau_r^\delta)}\}\subset\{r\le\max_t|\gamma_\delta(t)|\le r+\delta\}.
 \label{eq:kernel-bounded-component}
\end{equation}

Recall $\nu_\delta=\rho_\delta^{-1}\operatorname{Law}(\gamma_\delta)$ from \eqref{eq:kernel-loop-measures}. Corollary~\ref{cor:arms-AB-rooted-tightness} gives a subsequence and a measure $\nu$ such that
\begin{equation*}
 \lim_{\delta\to0}\chi(\diam\gamma)\nu_\delta(\mathrm d\gamma)=\chi(\diam\gamma)\nu(\mathrm d\gamma)\qquad\text{weakly}
\end{equation*}
for every continuous $\chi:[0,\infty)\to[0,1]$ that vanishes on $[0,s]$ for some $s>0$. Multiplication by $\chi(\diam\gamma)$ is what we mean by a \textbf{diameter cutoff}. It removes sufficiently small loops and produces a finite measure. In particular, $\nu(\diam\gamma\ge s)<\infty$ for every $s>0$. 

For a continuous loop $\gamma:[0,1]\to\C$ starting at $0$, define
\begin{equation*}
 M(\gamma):=\max_{t\in[0,1]}|\gamma(t)|\quad\text{and}\quad\tau_r(\gamma):=\inf\{t\in[0,1]:|\gamma(t)|\ge r\}.
\end{equation*}
We use the same formula for $M(\gamma_\delta)$, whose starting point is $m_\delta$. 

We use radii $r>0$ satisfying
\begin{equation}
 \nu(M=r)=0\quad\text{and}\quad\tau_r(\gamma)=\inf\{t\in[0,1]:|\gamma(t)|>r\}\quad\text{for }\nu\text{-a.e. }\gamma\text{ with }M(\gamma)>r.
 \label{eq:kernel-regular-radius}
\end{equation}
The first property in \eqref{eq:kernel-regular-radius} fails at only countably many radii, since $\nu(M\ge s)<\infty$ for every $s>0$. For each $\gamma$, the equality in the second property can fail for $r<M(\gamma)$ only at a right discontinuity of the nondecreasing function $r\mapsto\tau_r(\gamma)$, hence at only countably many radii. Fubini's theorem now gives \eqref{eq:kernel-regular-radius} for almost every $r>0$.

We also need convergence of the stopped curves. If $\lim_{j\to\infty}\|\gamma_{(j)}-\gamma\|_\infty=0$, then, for every sufficiently small $\eps>0$ and all sufficiently large $j$, we have
\begin{equation*}
 \tau_{r-\eps}(\gamma)\le\tau_r(\gamma_{(j)})\le\tau_{r+\eps}(\gamma).
\end{equation*}
For a radius satisfying \eqref{eq:kernel-regular-radius}, both bounds tend to $\tau_r(\gamma)$ as $\eps\to0$, for $\nu$-almost every $\gamma$ with $M(\gamma)>r$. The stopping times therefore converge, and uniform continuity of $\gamma$ gives uniform convergence of the stopped curves after reparametrization.

Choose a continuous diameter cutoff $\chi$ equal to one on $[r/2,\infty)$. For sufficiently small $\delta$, we have $\chi(\diam\gamma_\delta)=1$ on $\{\tau_r^\delta<\tau_{\rm end}^\delta\}$ and $\chi(\diam\gamma)=1$ on $\{M>r\}$. The maximum over the side midpoints differs from $M(\gamma_\delta)$ by at most $\delta$, so we have
\begin{equation*}
 \{M(\gamma_\delta)>r+\delta\}\subset\{\tau_r^\delta<\tau_{\rm end}^\delta\}\subset\{M(\gamma_\delta)\ge r\}.
\end{equation*}
Since $M$ is continuous and $\nu(M=r)=0$, the convergence of $\chi(\diam\gamma)\nu_\delta$ passes to these restrictions. Combining this with \eqref{eq:kernel-bounded-component}, we have
\begin{equation}
 \lim_{\delta\to0}\nu_\delta|_{\{\tau_r^\delta<\tau_{\rm end}^\delta\}}=\nu|_{\{M>r\}}\ \text{weakly}\quad\text{and}\quad\lim_{\delta\to0}\nu_\delta(\tau_r^\delta<\tau_{\rm end}^\delta,\ \infty\notin D_\delta^{(\tau_r^\delta)})=0.
 \label{eq:kernel-exit-measures}
\end{equation}
The preceding hitting-time comparison, with $\eps+\delta$ in place of $\eps$, gives the same convergence for the stopped curves.

The following lemma excludes \textbf{triple visits}, that is, three visits to one point separated by nonconstant excursions. It complements Proposition~\ref{prop:mixing-returns}, which excludes nonterminal returns to $0$. 

\begin{lemma}[Absence of triple visits away from $0$]
\label{lem:kernel-no-triple-visits}
Let $\nu$ be a subsequential limit of $\nu_\delta$ after diameter cutoffs. For $\nu$-almost every loop $\gamma$, parametrized without constant intervals, we have
\begin{equation*}
 \#\{t\in[0,1]:\gamma(t)=z\}\le2,\qquad z\in\C\setminus\{0\}.
\end{equation*}
\end{lemma}

\begin{proof}
For a compact $K\subset\C\setminus\{0\}$, $0<R<\dist(K,0)/100$ and $0<\eps<R$, let $A_{\eps,R}(z)$ be the event that three disjoint parameter intervals of $\gamma_\delta$ each have both endpoints outside $B_R(z)$ and meet $B_\eps(z)$. These passages force six alternating arms, as in Corollary~\ref{cor:arms-AB-rooted-tightness}, and the loop also gives two arms from $e_0^\times$ to radius $R$. By \cite[Corollary~6.7, equation~(6.9)]{dmt} and rescaling, for some $c>0$ we have
\begin{equation}
 \pi_6^\delta(r,R)\lesssim(r/R)^{2+c}
 \label{eq:kernel-sixarm}
\end{equation}
uniformly in $\delta\le r<R$. For $0<\eps<R/8$ and an $\eps$-net $K_\eps$ of $K$ with $|K_\eps|\lesssim_K\eps^{-2}$, the separated comparison \eqref{eq:arms-AB-separated-comparison}, \eqref{eq:kernel-sixarm} and $\rho_\delta\asymp\pi_2^\delta(\delta,1)$ give, for sufficiently small $\delta$,
\begin{equation*}
 \nu_\delta\Bigl(\bigcup_{z\in K_\eps}A_{2\eps,R}(z)\Bigr)\lesssim_{K,R}\eps^{-2}\pi_6^\delta(4\eps,R/2)\lesssim_{K,R}\eps^c.
\end{equation*}
Three visits to a point of $K$, separated by excursions of diameter at least $100R$, force these events for arbitrarily small $\eps$. First let $\delta\to0$ and then $\eps\to0$. Taking a countable exhaustion of $\C\setminus\{0\}$ by such sets $K$ and letting $R\to0$ through a countable sequence excludes every triple visit separated by nonconstant excursions. This proves the assertion for parametrizations without constant intervals.
\end{proof}

For a compact connected set $T\subset\C$, write $\operatorname{fill}(T)$ for $T$ together with all bounded components of $\C\setminus T$. A family $(T_n)$ is \textbf{uniformly locally connected} if 
\begin{equation*}
 \forall\eps>0,\quad\exists\eta>0,\quad\forall n,\quad x,y\in T_n,\ |x-y|<\eta\ \Longrightarrow\ \exists B\subset T_n\text{ connected}:\ x,y\in B,\ \diam B<\eps.
\end{equation*}
The next lemma gives a criterion in terms of the pairs $s,t$ for which a limiting curve satisfies $\alpha(s)=\alpha(t)$.

\begin{samepage}
\begin{lemma}
\label{lem:mixing-matched-contacts}
Let continuous curves $\alpha_n,\alpha:[0,1]\to\C$ satisfy $\lim_{n\to\infty}\|\alpha_n-\alpha\|_\infty=0$, and let $T_n$ be compact, connected, locally connected sets containing $\alpha_n([0,1])$. Suppose $(\eps_n)$ is decreasing with $\eps_n\to0$ and every point of $T_n$ can be joined to $\alpha_n([0,1])$ within $T_n$ by a compact connected set of diameter at most $\eps_n$. Assume also that whenever $\alpha(s)=\alpha(t)$, there are parameters with $\lim_{n\to\infty}(s_n,t_n)=(s,t)$ and compact connected sets $B_n\subset T_n$ satisfying
\begin{equation*}
 \alpha_n(s_n),\alpha_n(t_n)\in B_n\quad\text{and}\quad\lim_{n\to\infty}\diam B_n=0.
\end{equation*}
Then the sets $T_n$, and the sets $\operatorname{fill}(T_n)$, are uniformly locally connected.
\end{lemma}
\end{samepage}

\begin{proof}

Suppose uniform local connectivity fails. Then some $\eps_*>0$ and points $x_j,y_j\in T_{n_j}$ satisfy $\lim_{j\to\infty}|x_j-y_j|=0$, but no connected subset of $T_{n_j}$ containing both points has diameter less than $\eps_*$. Since each $T_n$ is compact and locally connected, we may pass to a subsequence with $n_j\to\infty$. Choose compact connected sets $X_j,Y_j\subset T_{n_j}$ and parameters $p_j,q_j\in[0,1]$ such that
\begin{equation*}
 x_j,\alpha_{n_j}(p_j)\in X_j,\qquad y_j,\alpha_{n_j}(q_j)\in Y_j\quad\text{and}\quad\max\{\diam X_j,\diam Y_j\}\le\eps_{n_j}.
\end{equation*}
We have
\begin{equation*}
 \limsup_{j\to\infty}|\alpha_{n_j}(p_j)-\alpha_{n_j}(q_j)|\le\lim_{j\to\infty}(2\eps_{n_j}+|x_j-y_j|)=0.
\end{equation*}
After passing to a subsequence with $(p_j,q_j)\to(s,t)$, uniform convergence gives $\alpha(s)=\alpha(t)$. The assumption for $\alpha(s)=\alpha(t)$ gives $s_{n_j}\to s$, $t_{n_j}\to t$ and compact connected sets $B_{n_j}\subset T_{n_j}$ such that
\begin{equation*}
 \alpha_{n_j}(s_{n_j}),\alpha_{n_j}(t_{n_j})\in B_{n_j}\quad\text{and}\quad\lim_{j\to\infty}\diam B_{n_j}=0.
\end{equation*}
By uniform convergence and continuity of $\alpha$, adding the subcurves of $\alpha_{n_j}$ between $p_j,s_{n_j}$ and $q_j,t_{n_j}$ to $X_j\cup B_{n_j}\cup Y_j$ gives a connected subset of $T_{n_j}$ containing $x_j,y_j$ with diameter less than $\eps_*$ for large $j$, contrary to the choice of $x_j,y_j$.

For the fillings, take $x,y\in\operatorname{fill}(T_n)$. If $[x,y]\cap T_n=\varnothing$, the segment lies in one bounded complementary component. Otherwise, let $p,q$ be its first and last points in $T_n$, from $x$ to $y$. Since $|p-q|\le|x-y|$, uniform local connectivity of $(T_n)$ gives a connected $B\subset T_n$ containing $p,q$ such that $[x,p]\cup B\cup[q,y]\subset\operatorname{fill}(T_n)$ is connected and has diameter tending to zero uniformly in $n$ as $|x-y|\to0$. This proves uniform local connectivity of the fillings.
\end{proof}

Fix a radius $r>0$ satisfying \eqref{eq:kernel-regular-radius}, with $\nu(M>r)>0$. This $r$ remains fixed as $\delta\to0$. Normalize the finite restrictions in \eqref{eq:kernel-exit-measures} to probability measures and couple the stopped curves, parametrized on $[0,1]$, so that 
\begin{equation*}
 \alpha_\delta:=\gamma_\delta^{(\tau_r^\delta)},\qquad\alpha:=\gamma[0,\tau_r(\gamma)]\quad\text{and}\quad\lim_{\delta\to0}\|\alpha_\delta-\alpha\|_\infty=0\quad\text{almost surely}.
\end{equation*}
Let $D$ be the component of $\widehat\C\setminus\alpha([0,1])$ containing $\infty$, and put $\mathbb D_{\mathrm{ext}}:=\{z\in\widehat\C:|z|>1\}$. We normalize conformal maps $f:\mathbb D_{\mathrm{ext}}\to D$ by $f(\infty)=\infty$ and $\lim_{z\to\infty}f(z)/z>0$. The metric $d_{\mathrm{sph}}$ below is the \textbf{chordal metric} on the sphere, defined by
\begin{equation*}
 d_{\mathrm{sph}}(z,w):=\frac{|z-w|}{\sqrt{1+|z|^2}\sqrt{1+|w|^2}}\quad\text{and}\quad d_{\mathrm{sph}}(z,\infty):=\frac1{\sqrt{1+|z|^2}},\qquad z,w\in\C,
\end{equation*}
with $d_{\mathrm{sph}}(\infty,\infty):=0$ and symmetry. In particular, $z_j\to\infty$ in this metric precisely when $|z_j|\to\infty$.

A \textbf{prime end} records an approach to the boundary from within the domain. Under a conformal map $f:\mathbb D_{\mathrm{ext}}\to D$, prime ends correspond bijectively to points of $\partial\mathbb D_{\mathrm{ext}}$, as in \cite[Section~2.1]{Karrila2024}.

\begin{definition}[Marked Carath\'eodory convergence]
\label{def:kernel-marked-convergence}
Let $(D_\delta;a_\delta,b_\delta)$ and $(D;a,b)$ be simply connected domains in $\widehat\C$ with at least two points in each complement and two distinct marked prime ends. Choose $z_0\in D$ with $z_0\in D_\delta$ for all sufficiently small $\delta$. Let $\psi_\delta:\mathbb D\to D_\delta$ and $\psi:\mathbb D\to D$ be the conformal maps with $\psi_\delta(0)=\psi(0)=z_0$. For $z_0\in\C$, require $\psi_\delta'(0)>0$ and $\psi'(0)>0$. For $z_0=\infty$, require $(1/\psi_\delta)'(0)>0$ and $(1/\psi)'(0)>0$. We say that $(D_\delta;a_\delta,b_\delta)$ converges to $(D;a,b)$ in the marked Carath\'eodory sense if, for some such $z_0$, $\psi_\delta\to\psi$ locally uniformly on $\mathbb D$ in the chordal metric and the extensions of the inverse maps to the prime ends satisfy
\begin{equation*}
 \psi_\delta^{-1}(a_\delta)\to\psi^{-1}(a)\quad\text{and}\quad\psi_\delta^{-1}(b_\delta)\to\psi^{-1}(b).
\end{equation*}
\end{definition}
For exterior domains we can take $z_0=\infty$ and use the coordinate $1/z$ there. In that case the disk maps in Definition~\ref{def:kernel-marked-convergence} are obtained from the normalized exterior maps by inversion in the source.

\begin{samepage}
\begin{proposition}
\label{prop:kernel-contacts}
For the fixed $r$ and the coupled stopped curves $\alpha_\delta,\alpha$, a further subsequence has the following properties almost surely. For all sufficiently small $\delta$, we have $\infty\in D_\delta^{(\tau_r^\delta)}$.
The families $T_\delta^{(\tau_r^\delta)}$ and $\operatorname{fill}(T_\delta^{(\tau_r^\delta)})$ are uniformly locally connected. The normalized conformal maps $f_\delta:\mathbb D_{\mathrm{ext}}\to D_\delta^{(\tau_r^\delta)}$ and $f:\mathbb D_{\mathrm{ext}}\to D$ extend continuously to the boundary and satisfy
\begin{equation}
 \lim_{\delta\to0}\sup_{z\in\overline{\mathbb D_{\mathrm{ext}}}}d_{\mathrm{sph}}(f_\delta(z),f(z))=0.
 \label{eq:kernel-domain-maps}
\end{equation}
The endpoints $\alpha(1)$ and $\alpha(0)=0$ determine distinct prime ends $a,b$ of $D$, and $(D_\delta^{(\tau_r^\delta)};a_{\tau_r^\delta},b)$ converges to $(D;a,b)$ in the sense of Definition~\ref{def:kernel-marked-convergence}.
\end{proposition}
\end{samepage}

\begin{proof}
To apply Lemma~\ref{lem:mixing-matched-contacts}, we construct compact connected sets $S_\delta(s,t)\subset T_\delta^{(\tau_r^\delta)}$ such that $\alpha_\delta(s),\alpha_\delta(t)\in S_\delta(s,t)$ and $\diam S_\delta(s,t)\to0$ whenever $\alpha(s)=\alpha(t)$. We adapt \cite[Appendix~A, Proposition~21]{bh}.

\smallskip
\noindent\emph{Step 1. Constructing a connection inside $\overline B_{\varrho+\delta}(z)$.}
Fix $u>0$, $0<r_0<r/8$, and $0<\lambda<\varrho<u/100$. Let $n$ be an exploration stopping step, possibly $\infty$. On $\{n<\tau_r^\delta\}$, put $z:=\operatorname{mid}(a_n)$ and write $\gamma_\delta^{[j,n]}$ for the portion explored between steps $j$ and $n$. We require
\begin{equation}
 \overline B_{u/4}(z)\subset B_r(0)\setminus\overline B_{2r_0}(0)\quad\Longleftrightarrow\quad 2r_0+u/4<|z|<r-u/4.
 \label{eq:kernel-contact-location}
\end{equation}
For some $j<n$, suppose there are $y\in H_j\cap\partial D_\delta^{(n)}$ and a path $\eta:[0,1]\to\overline{D_\delta^{(n)}}$ such that
\begin{equation}
 \eta(0)=z,\quad\eta(1)=y,\quad\eta((0,1))\subset D_\delta^{(n)},\quad\operatorname{len}(\eta)\le \lambda\quad\text{and}\quad\diam\gamma_\delta^{[j,n]}\ge u.
 \label{eq:kernel-near-contact}
\end{equation}
All choices below are measurable with respect to $\mathcal F_n$. In particular, $\eta$ is a geometric path, with no open or dual-open requirement. See the short dashed segment in Figure~\ref{fig:kernel-contact-crossings}(b).

Choose the circular crosscut $A_\delta\subset\partial B_\varrho(z)\cap D_\delta^{(n)}$ separating $a_n$ from $b$, as in Figure~\ref{fig:kernel-contact-crossings}(a). Take the two boundary arcs $L_\delta,R_\delta$ from $z,y$ to $A_\delta$ shown in the figure. They bound the quadrilateral
\begin{equation}
 \partial Q_\delta=L_\delta\cup A_\delta\cup R_\delta\cup\eta([0,1])\quad\text{and}\quad Q_\delta\subset D_\delta^{(n)}\cap B_\varrho(z).
 \label{eq:kernel-contact-quad}
\end{equation}
The arcs $L_\delta,R_\delta$ lie in $\partial D_\delta^{(n)}\cap T_\delta^{(n)}$. They follow triangle boundaries, within distance $\delta$ of the corresponding portions of $\gamma_\delta^{(n)}$, rather than the curve itself. Figure~\ref{fig:kernel-contact-crossings}(b) shows this distinction on the lattice. 
%Step~3 justifies using only these two portions near a limiting contact.

Let $\kappa_\delta$ be the first index $k\ge n$ for which $H_k\cap A_\delta\ne\varnothing$. It is less than $\tau_{\rm end}^\delta$, since the continuation ends at $b$ and must cross $A_\delta$. The event illustrated by the solid green portion in Figure~\ref{fig:kernel-contact-crossings}(b) is
\begin{equation}
 \mathcal C_\delta:=\Bigl\{\exists n\le p\le q<\kappa_\delta:\ H_p\cap L_\delta\ne\varnothing,\ H_q\cap R_\delta\ne\varnothing,\ \bigcup_{k=p}^qH_k\subset\overline B_{\varrho+\delta}(z)\Bigr\}.
 \label{eq:kernel-contact-event}
\end{equation}
We define continuous extremal length by
\begin{equation*}
 \operatorname{EL}_{Q_\delta}(L_\delta,R_\delta):=\sup_g\frac{\bigl(\inf_\xi\int_\xi g\,\dd s\bigr)^2}{\int_{Q_\delta}g(w)^2\,\dd w},
\end{equation*}
where $g$ ranges over nonnegative Borel functions on $Q_\delta$ with $0<\int_{Q_\delta}g(w)^2\,\dd w<\infty$, and $\xi$ ranges over curves with endpoints on $L_\delta,R_\delta$ whose interiors lie in $Q_\delta$ and are locally rectifiable. Here $\dd s$ denotes arc length and $\dd w$ denotes planar area. We use the same definition for the other pair of opposite sides.

For $\lambda+\delta<\varrho$, every curve in $Q_\delta$ joining $\eta$ to $A_\delta$ crosses the annulus $B_\varrho(z)\setminus\overline B_{\lambda+\delta}(z)$, so the variational definition with weight $|w-z|^{-1}$ on this annulus and zero elsewhere gives
\begin{equation*}
 \operatorname{EL}_{Q_\delta}(\eta,A_\delta)\ge\frac{\bigl(\int_{\lambda+\delta}^{\varrho}r^{-1}\dd r\bigr)^2}{\int_{B_\varrho(z)\setminus\overline B_{\lambda+\delta}(z)}|w-z|^{-2}\dd w}=\frac1{2\pi}\log\frac{\varrho}{\lambda+\delta}.
\end{equation*}
By reciprocity of continuous extremal length \cite[Section~3.3, the paragraph following equation~(3.9)]{CDH}, we obtain
\begin{equation}
 \operatorname{EL}_{Q_\delta}(L_\delta,R_\delta)=\operatorname{EL}_{Q_\delta}(\eta,A_\delta)^{-1}\lesssim\Bigl(\log\frac{\varrho}{\lambda+\delta}\Bigr)^{-1}.
 \label{eq:kernel-contact-extremal}
\end{equation}

Thus $\lim_{(\lambda+\delta)/\varrho\to0}\operatorname{EL}_{Q_\delta}(L_\delta,R_\delta)=0$. The boundary conditions from Lemma~\ref{lem:kernel-DLR} are opposite on $L_\delta,R_\delta$. Use the orientation in Figure~\ref{fig:kernel-contact-crossings}(b), with $L_\delta$ dual wired and $R_\delta$ primal wired. Let $E_\delta^{\mathrm{RSW}}$ be the event that there are a primal-open path $P_\delta:x_L\leftrightarrow x_R$, with $x_R\in R_\delta$, and a dual-open path $P_\delta^*:x_L^*\leftrightarrow x_R^*$, with $x_L^*\in L_\delta$, as drawn there. The incidence edge $e_L$ joins the primal endpoint $x_L$ to a dual vertex on $L_\delta$, and $e_R$ joins the dual endpoint $x_R^*$ to a primal vertex on $R_\delta$. Set
\begin{equation}
 \widehat P_\delta:=P_\delta\cup e_L\quad\text{and}\quad\widehat P_\delta^*:=P_\delta^*\cup e_R.
 \label{eq:kernel-contact-crosscuts}
\end{equation}
We require these paths to be disjoint crosscuts of $Q_\delta$ joining $L_\delta$ to $R_\delta$, with $\widehat P_\delta$ separating $\eta$ from $\widehat P_\delta^*$. Both paths must stay at distance at least $3\delta$ from $A_\delta$. The incidence edges are not declared open or dual open. If $L_\delta$ is primal wired and $R_\delta$ dual wired, we exchange the primal and dual roles in this construction.

\begin{figure}[!htb]
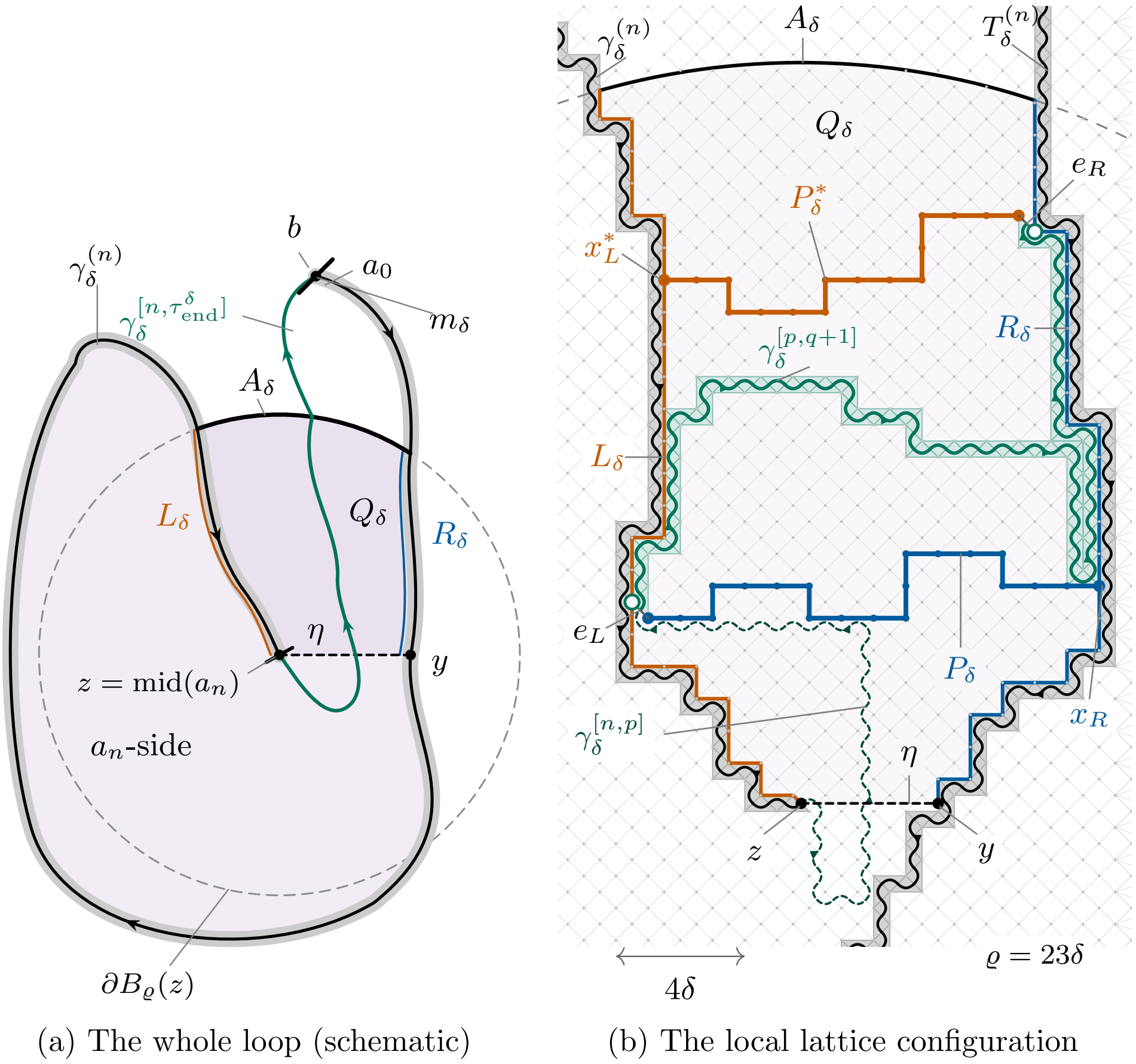

\centering
\begin{minipage}[b]{0.40\textwidth}
\centering
\resizebox{\linewidth}{!}{%
\ifcompiletikz%
%
\else%
\tikzplaceholder{149.99918pt}{223.99052pt}%
\fi}
\par\smallskip
\textup{(a)} The whole loop (schematic)
\end{minipage}\hspace{0.02\textwidth}
\begin{minipage}[b]{0.43\textwidth}
\centering
\resizebox{\linewidth}{!}{%
\ifcompiletikz%
%
%
\else%
\tikzplaceholder{162.07057pt}{285.03226pt}%
\fi}
\par\smallskip
\textup{(b)} The local lattice configuration
\end{minipage}
\caption{\textup{(a)} Black is $\gamma_\delta^{(n)}$, grey is $T_\delta^{(n)}$, and green completes the loop from $z=\operatorname{mid}(a_n)$ to the terminal side $b$ at $m_\delta$. The initial sides $a_0,b$ have the same midpoint but opposite boundary copies. The crosscut $A_\delta$ separates $a_n$ from $b$. Crossing $\eta$ leaves $Q_\delta$ but stays on the $a_n$-side of $A_\delta$. \textup{(b)} Orange $L_\delta$ is dual wired and blue $R_\delta$ is primal wired. The crossings $P_\delta,P_\delta^*$ attach to $R_\delta,L_\delta$, respectively. The dotted edges $e_L,e_R$ complete the crosscuts in \eqref{eq:kernel-contact-crosscuts}. Dashed green leaves through $\eta$ and returns. Solid green joins $e_L$ to $e_R$. Light green marks $\bigcup_{k=p}^qH_k$. The set $S_\delta$ also includes the two grey triangles $H_{i_L},H_{i_R}$ at the circled contacts with $L_\delta,R_\delta$.}
\label{fig:kernel-contact-crossings}
\end{figure}

Using the discrete--continuous comparison in \cite[Section~3.3, equation~(3.9) and the following paragraph]{CDH}, we apply iterated RSW \cite[Theorem~1.1]{CDH} conditional on $\mathcal F_n$ in two disjoint parts of $Q_\delta$, with outer radius $\varrho-3\delta$. The first crossing attaches to the primal wiring on $R_\delta$ and the second to the dual wiring on $L_\delta$. Equation~\eqref{eq:kernel-contact-extremal} and a union bound give, uniformly in the induced boundary conditions, a function $\vartheta:(0,1)\to[0,1]$ such that
\begin{equation}
 \phi_\delta\bigl((E_\delta^{\mathrm{RSW}})^{\complement}\mid\mathcal F_n\bigr)\le\vartheta((\lambda+\delta)/\varrho)\quad\text{and}\quad\lim_{v\to0}\vartheta(v)=0.
 \label{eq:kernel-contact-rsw}
\end{equation}

On $E_\delta^{\mathrm{RSW}}$, the continuation from $z$ may leave $Q_\delta$ through $\eta$, as the dashed green curve does in Figure~\ref{fig:kernel-contact-crossings}(b). It must nevertheless cross $A_\delta$ to reach $b$, as shown in panel~(a). Consider its last visit to $\eta$ before step $\kappa_\delta$. From then until $\kappa_\delta$, it stays in $\overline Q_\delta$. The exploration rule places the two passages in each square on opposite sides of its open primal or dual diagonal; see Figure~\ref{fig:kernel-half-rhombi}(b,c). Thus the continuation cannot cross $P_\delta$ or $P_\delta^*$. Since $\widehat P_\delta$ and $\widehat P_\delta^*$ separate $\eta$ from $A_\delta$ in this order, the continuation must cross them through $e_L$ and $e_R$, respectively. It cannot return through $e_L$, since an incidence side is traversed at most once. For the corresponding indices, we therefore have
\begin{equation}
 a_p=e_L,\quad a_{q+1}=e_R,\quad n\le p\le q<\kappa_\delta\quad\text{and}\quad\gamma_\delta^{[p,q+1]}\subset\overline Q_\delta.
 \label{eq:kernel-contact-forced-passage}
\end{equation}
The $3\delta$ separation from $A_\delta$ ensures $q<\kappa_\delta$. Since every triangle has diameter at most $\delta$, the solid green portion satisfies \eqref{eq:kernel-contact-event}. Thus $E_\delta^{\mathrm{RSW}}\subset\mathcal C_\delta$, and we obtain
\begin{equation}
 \phi_\delta(\mathcal C_\delta^{\complement}\mid\mathcal F_n)\le\phi_\delta\bigl((E_\delta^{\mathrm{RSW}})^{\complement}\mid\mathcal F_n\bigr)\stackrel{\eqref{eq:kernel-contact-rsw}}{\le}\vartheta((\lambda+\delta)/\varrho).
 \label{eq:kernel-contact-local}
\end{equation}

Choose $i_L,i_R<n$ so that $H_{i_L}$ and $H_{i_R}$ meet $H_p$ and $H_q$ on $L_\delta$ and $R_\delta$, respectively. Set
\begin{equation*}
 S_\delta:=H_{i_L}\cup\bigcup_{k=p}^qH_k\cup H_{i_R}.
\end{equation*}
Consecutive triangles share a side, so $S_\delta$ is compact and connected. It meets both specified portions of the past exploration and satisfies 
\begin{equation}
 S_\delta\subset T_\delta^{(q+1)}\cap\overline B_{\varrho+\delta}(z)\quad\text{and}\quad\diam S_\delta\le2\varrho+2\delta.
 \label{eq:kernel-small-connection}
\end{equation}
This small diameter is the purpose of the green passage. The curve portion $\gamma_\delta^{[j,n]}$ has diameter at least $u$, and the RSW paths themselves need not belong to $T_\delta^{(q+1)}$.

\smallskip
\noindent\emph{Step 2. Ensuring that the connection is formed before $\tau_r^\delta$.}
Let $q$ be the smallest last index among the pairs $(p,q)$ in \eqref{eq:kernel-contact-event}, with $q:=\infty$ if there is no such pair. Choose a corresponding $p$ when $q<\infty$. We need $q<\tau_r^\delta$, since then \eqref{eq:kernel-small-connection} gives $S_\delta\subset T_\delta^{(\tau_r^\delta)}$.

If $\tau_r^\delta\le q<\infty$, then $n<\tau_r^\delta<p$, since $H_p,\ldots,H_q\subset B_r(0)$. The full loop $\gamma_\delta$ therefore has three disjoint portions visiting $B_{\varrho+\delta}(z)$: near $H_j$, at step $n$, and after $\tau_r^\delta$. Each portion enters from and returns to $\partial B_{u/4}(z)$. Indeed, the first two visits are separated by $\diam\gamma_\delta^{[j,n]}\ge u$, the last two by the exit from $B_r(0)$, and the root lies outside $B_{u/4}(z)$. Their primal and dual sides consequently give six alternating arms across $B_{u/8}(z)\setminus\overline B_{2(\varrho+\delta)}(z)$.
The slightly smaller annulus accommodates the triangles of diameter at most $\delta$. Figure~\ref{fig:kernel-three-passages} shows the three visits and the surrounding annulus. 

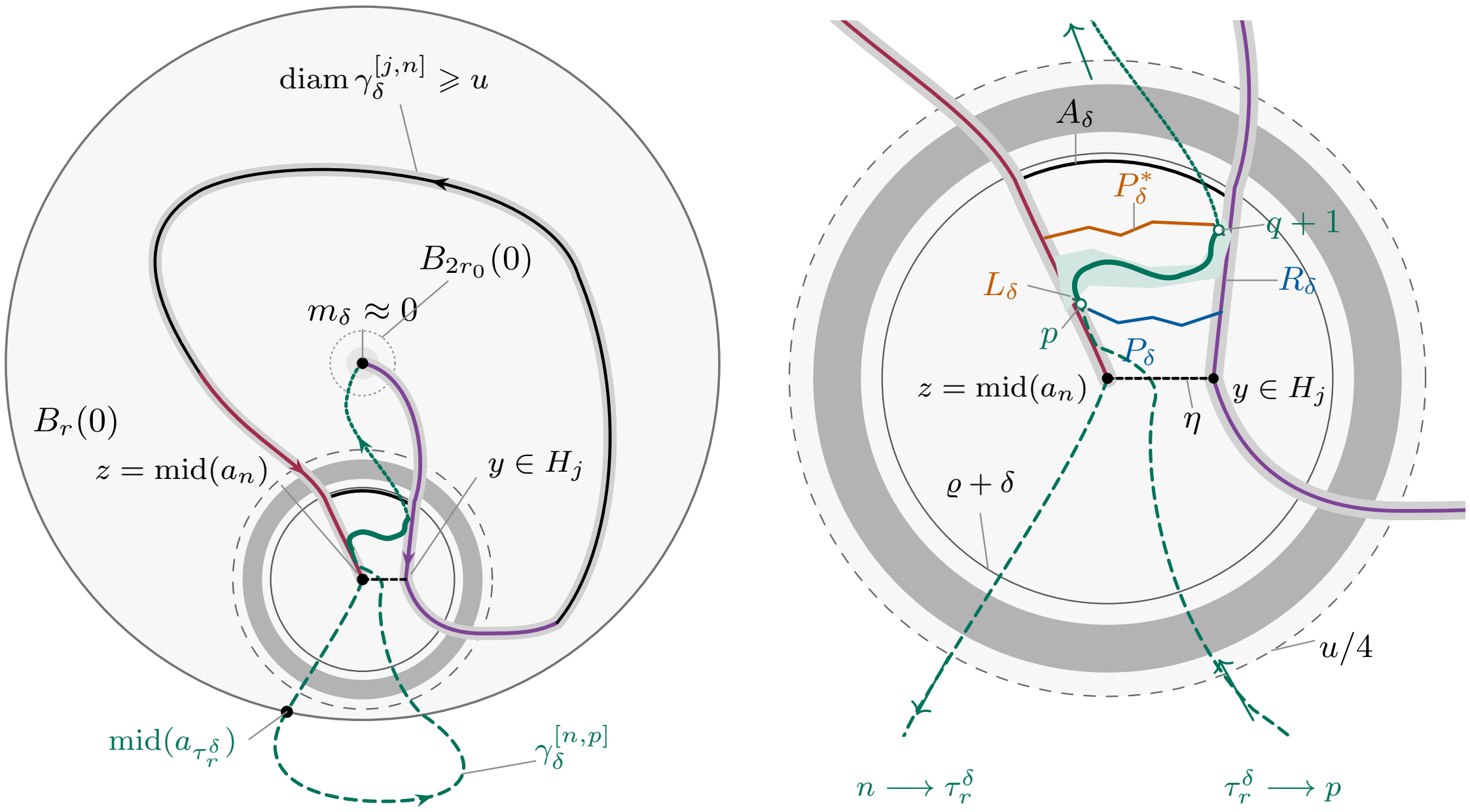
\begin{figure}[!htb]
\centering
\begingroup
\definecolor{passpurple}{RGB}{126,67,151}
\definecolor{passred}{RGB}{160,45,75}
\definecolor{passgreen}{RGB}{0,115,91}
\definecolor{passblue}{RGB}{0,92,158}
\definecolor{passorange}{RGB}{195,91,0}
\def\passj{(0,2) .. controls (.5,1.9) and (.62,1.1) .. (.48,.72) .. controls (.45,.45) and (.42,.2) .. (.4,0) .. controls (.47,-.25) and (.65,-.5) .. (1.1,-.5) .. controls (1.4,-.5) and (1.6,-.5) .. (1.8,-.4)}
\def\passold{(1.8,-.4) .. controls (2.3,.2) and (2.5,1.6) .. (2.0,2.8) .. controls (1.7,3.8) and (-.7,4.0) .. (-1.5,3.6) .. controls (-2.2,3.2) and (-1.9,2.5) .. (-1.5,1.9)}
\def\passn{(-1.5,1.9) .. controls (-1.1,1.3) and (-.55,1.1) .. (-.35,.75) .. controls (-.22,.45) and (-.08,.2) .. (0,0)}
\def\passout{(0,0) .. controls (-.1,-.3) and (-.45,-.8) .. (-.7,-1.224903) .. controls (-.95,-1.6) and (-.8,-2.0) .. (.05,-2.05) .. controls (1.1,-2.1) and (1.15,-1.65) .. (.55,-1.25) .. controls (.20,-.9) and (.12,-.3) .. (.18,-.08) .. controls (.20,.03) and (.02,.10) .. (-.04,.12) .. controls (-.07,.17) and (-.085,.22) .. (-.1,.28)}
\def\passbridge{(-.1,.28) .. controls (-.14,.34) and (-.13,.40) .. (-.07,.42) .. controls (.06,.49) and (.17,.34) .. (.28,.39) .. controls (.35,.41) and (.39,.43) .. (.39,.48) .. controls (.39,.51) and (.40,.54) .. (.42,.56)}
\def\passend{(.42,.56) .. controls (.38,.9) and (-.2,1.35) .. (-.15,1.65) .. controls (-.12,1.85) and (-.06,1.95) .. (0,2)}
\begin{minipage}[b]{.49\textwidth}
\centering
\resizebox{\linewidth}{!}{%
\ifcompiletikz%
\begin{tikzpicture}[x=1cm,y=1cm,font=\small,line cap=round,line join=round]
\tikzset{lab/.style={fill=none,inner sep=1.5pt},guide/.style={black!45,line width=.4pt},flow/.style={postaction={decorate},decoration={markings,mark=at position .55 with {\arrow{Stealth[length=1.6mm]}}}}}
\fill[black!3] (0,2) circle (3.3);
\draw[black!55,line width=.6pt] (0,2) circle (3.3);
\fill[black!10] (0,2) circle (.15);
\draw[black!40,densely dotted] (0,2) circle (.3);
\path[fill=black!30,even odd rule] (0,0) circle (1.11) (0,0) circle (.93);
\draw[black!60,dashed] (0,0) circle (1.2);
\draw[black!65] (0,0) circle (.85);
\draw[black,line width=.9pt] (115.031340:.82) arc[start angle=115.031340,end angle=54.661033,radius=.82];
\draw[black!18,line width=3.5pt] \passj;
\draw[black!18,line width=3.5pt] \passold;
\draw[black!18,line width=3.5pt] \passn;
\draw[passpurple,line width=1.0pt,flow] \passj;
\draw[black,line width=.8pt,flow] \passold;
\draw[passred,line width=1.0pt,flow] \passn;
\draw[passgreen,line width=.9pt,dash pattern=on 3pt off 2pt,flow] \passout;
\draw[passgreen,line width=1.4pt] \passbridge;
\draw[passgreen,line width=.9pt,densely dotted,flow] \passend;
\draw[black,dash pattern=on 1.5pt off 1pt,line width=.7pt] (0,0)--(.4,0);
\fill (0,0) circle (1.5pt) (0,2) circle (1.5pt) (-.7,-1.224903) circle (1.6pt);
\node[lab] at (0,2.48) {$m_\delta\approx0$};
\draw[guide] (0,2.31)--(0,2.05);
\node[lab] at (1.05,2.95) {$B_{2r_0}(0)$};
\draw[guide] (.79,2.76)--(.18,2.24);
\node[lab] at (-2.65,1.45) {$B_r(0)$};
\node[font=\footnotesize,lab,anchor=east] at (-.8,1.0) {$z=\operatorname{mid}(a_n)$};
\draw[guide] (-.75,.87)--(-.05,.06);
\node[font=\footnotesize,lab,anchor=west] at (1.1,1.05) {$y\in H_j$};
\draw[guide] (1.05,.94)--(.45,.05);

\node[font=\footnotesize,passgreen,lab,anchor=east] at (-1.1,-1.55) {$\operatorname{mid}(a_{\tau_r^\delta})$};
\draw[guide] (-1.05,-1.48)--(-.70,-1.224903);
\node[font=\footnotesize,lab] at (.20,4.65) {$\diam\gamma_\delta^{[j,n]}\ge u$};
\draw[guide] (.35,4.39)--(.50,3.78);
\node[font=\footnotesize,passgreen,lab] at (1.95,-1.55) {$\gamma_\delta^{[n,p]}$};
\draw[guide] (1.60,-1.68)--(.92,-1.80);

\end{tikzpicture}%
\else%
\tikzplaceholder{188.38828pt}{211.30055pt}%
\fi}
\par\smallskip
\textup{(a)} $n<\tau_r^\delta<p$
\end{minipage}\hfill
\begin{minipage}[b]{.49\textwidth}
\centering
\resizebox{\linewidth}{!}{%
\ifcompiletikz%
\begin{tikzpicture}[x=2.5cm,y=2.5cm,font=\small,line cap=round,line join=round]
\tikzset{lab/.style={fill=none,inner sep=1.3pt},guide/.style={black!45,line width=.4pt},flow/.style={postaction={decorate},decoration={markings,mark=at position .55 with {\arrow{Stealth[length=1.6mm]}}}}}
\fill[black!3] (0,0) circle (1.2);
\path[fill=black!30,even odd rule] (0,0) circle (1.11) (0,0) circle (.93);
\draw[black!60,dashed] (0,0) circle (1.2);
\draw[black!65] (0,0) circle (.85);
\draw[black,line width=.9pt] (115.031340:.82) arc[start angle=115.031340,end angle=54.661033,radius=.82];
\begin{scope}
\clip (-1.35,-1.35) rectangle (1.35,1.35);
\draw[black!18,line width=5pt] \passj;
\draw[black!18,line width=5pt] \passn;
\draw[passpurple,line width=1.0pt] \passj;
\draw[passred,line width=1.0pt] \passn;
\draw[passgreen,line width=.9pt,dash pattern=on 3pt off 2pt] \passout;
\draw[passgreen,line width=.9pt,densely dotted] \passend;
\fill[passgreen!18] (-.16,.25)--(-.20,.46)--(-.06,.49)--(.16,.42)--(.35,.43)--(.44,.61)--(.47,.54)--(.42,.38)--(.17,.34)--(-.07,.35)--cycle;
\draw[passblue,line width=.85pt] (-.07,.26)--(.04,.21)--(.17,.23)--(.28,.20)--(.43,.25);
\draw[passorange,line width=.85pt] (-.235,.53)--(-.07,.57)--(.05,.54)--(.17,.59)--(.40,.58);
\draw[black!65,densely dotted,line width=.65pt] (-.13,.30)--(-.07,.26);
\draw[black!65,densely dotted,line width=.65pt] (.40,.58)--(.44,.54);
\draw[passgreen,line width=1.4pt] \passbridge;
\draw[black,line width=.8pt,dash pattern=on 1.5pt off 1pt] (0,0)--(.4,0);
\fill (0,0) circle (1.5pt) (.4,0) circle (1.4pt);
\draw[passgreen,fill=white,line width=.6pt] (-.1,.28) circle (1.3pt) (.42,.56) circle (1.3pt);
\end{scope}
\node[font=\footnotesize,lab,anchor=east] at (-.05,-.04) {$z=\operatorname{mid}(a_n)$};
\node[font=\footnotesize,lab,anchor=west] at (.45,-.05) {$y\in H_j$};
\node[lab] at (.32,-.17) {$\eta$};
\draw[guide] (.32,-.11)--(.30,-.005);

\node[passorange,lab] at (-.40,.35) {$L_\delta$};
\draw[guide] (-.30,.35)--(-.14,.31);
\node[passblue,lab] at (.72,.37) {$R_\delta$};
\draw[guide] (.64,.37)--(.445,.37);
\node[passgreen,lab] at (-.22,.15) {$p$};
\draw[guide] (-.17,.19)--(-.105,.27);
\node[passgreen,lab] at (.74,.58) {$q+1$};
\draw[guide] (.59,.58)--(.43,.56);
\node[passblue,lab] at (.12,.10) {$P_\delta$};
\node[passorange,lab] at (.10,.72) {$P_\delta^*$};
\node[lab] at (-.12,1.00) {$A_\delta$};
\draw[guide] (-.12,.92)--(-.12,.811);
\draw[guide] (.10,.66)--(.10,.56);
\node[font=\footnotesize,lab] at (-.48,-.4) {$\varrho+\delta$};
\draw[guide] (-.48,-.51)--(-.45,-.721);
\node[lab] at (.90,-1.02) {$u/4$};
\draw[guide] (.78,-.99)--(.62,-1.027);
\node[font=\footnotesize,passgreen,lab] at (-.72,-1.54) {$n\longrightarrow\tau_r^\delta$};
\node[font=\footnotesize,passgreen,lab] at (.66,-1.54) {$\tau_r^\delta\longrightarrow p$};
\draw[passgreen,->,line width=.6pt] (-.60,-1.05)--(-.72,-1.27);
\draw[passgreen,->,line width=.6pt] (.55,-1.29)--(.42,-1.06);
\draw[passgreen,->,line width=.6pt] (-.06,1.13)--(-.14,1.34);
\end{tikzpicture}%
\else%
\tikzplaceholder{192.05695pt}{211.36609pt}%
\fi}
\par\smallskip
\textup{(b)} The three passages near $z$
\end{minipage}
\endgroup
\caption{The event in Step~2, with $n<\tau_r^\delta<p$. \textup{(a)} Purple and red distinguish the earlier and later visits. The point $z$ marks step $n$, while $y$ lies in the triangle $H_j$. Here the $a_n$-side of $A_\delta$ extends outside $B_r(0)$. Dashed green leaves through $\eta$, exits $B_r(0)$, and returns before $p$. \textup{(b)} An enlargement of the same curves. The return through $\eta$ reaches the left gap, and solid green crosses to the right gap as in Figure~\ref{fig:kernel-contact-crossings}(b). Dotted green continues after $q+1$ toward $b$. The three passages each cross $B_{u/4}(z)\setminus\overline B_{\varrho+\delta}(z)$ twice. In both panels, darker grey highlights the smaller annulus $B_{u/8}(z)\setminus\overline B_{2(\varrho+\delta)}(z)$ carrying six alternating arms. The radii and triangle widths are not to scale.}
\label{fig:kernel-three-passages}
\end{figure}

Apply the argument of Lemma~\ref{lem:kernel-no-triple-visits} on a $\varrho$-net of $\overline B_r(0)\setminus B_{2r_0}(0)$, with $R:=\min\{r_0,u\}/100$. The net has $O_r(\varrho^{-2})$ points, and \eqref{eq:arms-quasi-multiplicativity} bounds the contribution of the two arms from the root to radius $r_0/10$ by $\rho_\delta^{-1}\pi_2^\delta(\delta,r_0/10)\lesssim_{r_0}1$. Thus \eqref{eq:arms-AB-separated-comparison} gives
\begin{equation}
 \nu_\delta(\tau_{r_0}^\delta<\tau_{\rm end}^\delta,\ n<\tau_r^\delta\le q<\infty)\le C_{r,r_0}\varrho^{-2}\pi_6^\delta(4\varrho,R)\stackrel{\eqref{eq:kernel-sixarm}}{\le}C_{r,r_0,u}\varrho^c.
 \label{eq:kernel-contact-after-exit}
\end{equation}

By \eqref{eq:kernel-contact-location} and Corollary~\ref{cor:arms-AB-rooted-tightness}, we have $\nu_\delta(n<\tau_r^\delta)\le\nu_\delta(\tau_{r_0}^\delta<\tau_{\rm end}^\delta)\le C_{r_0}$ uniformly in $\delta$. Taking the $\phi_\delta$-expectation of \eqref{eq:kernel-contact-local} on $\{n<\tau_r^\delta\}$, dividing by $\rho_\delta$, and adding \eqref{eq:kernel-contact-after-exit}, we obtain
\begin{equation}
 \nu_\delta(\tau_{r_0}^\delta<\tau_{\rm end}^\delta,\ n<\tau_r^\delta\le q)\le C_{r_0}\vartheta((\lambda+\delta)/\varrho)+C_{r,r_0,u}\varrho^c.
 \label{eq:kernel-contact-mass}
\end{equation}
On $\{q<\tau_r^\delta\}$, the compact connected set $S_\delta$ from Step~1 satisfies
\begin{gather}
 S_\delta\subset T_\delta^{(\tau_r^\delta)}\cap\overline B_{\varrho+\delta}(z),
\quad\diam S_\delta\le2\varrho+2\delta,\quad
 S_\delta\cap L_\delta\ne\varnothing,\quad\text{and}\quad S_\delta\cap R_\delta\ne\varnothing.
 \label{eq:kernel-contact-before-exit}
\end{gather}
\smallskip
\noindent\emph{Step 3. Selecting finitely many stopping steps.}
We select a contact only when it adds a curve portion of diameter at least $u/2$. Before each selection, we stop at a sufficiently close approach and test whether the subsequent exploration makes the small connection before $\tau_r^\delta$. Figure~\ref{fig:kernel-contact-tests} distinguishes the first test from a later test, when a contact containing the same sample point has already been selected. Continuity bounds the number of tests.

\emph{(a) Selecting contacts.}
Recall that $\alpha_\delta:[0,1]\to\C$ is the stopped curve $\gamma_\delta^{(\tau_r^\delta)}$, reparametrized on $[0,1]$. Let $t_n^\delta$ be its parameter at exploration step $n$, so that
\begin{equation*}
 \alpha_\delta(t_n^\delta)=\operatorname{mid}(a_n),\qquad n\in\{0,\ldots,\tau_r^\delta\},\quad t_0^\delta=0\quad\text{and}\quad t_{\tau_r^\delta}^\delta=1.
\end{equation*}
A \textbf{contact interval} is $[t_j^\delta,t_{k+1}^\delta]$ with $j+2\le k<\tau_r^\delta$ and $H_j\cap H_k\ne\varnothing$. Joining the endpoints within these two triangles gives a clockwise or counterclockwise contact. Treat the two orientations separately. For either orientation, intervals containing a common interior parameter are nested, as illustrated in Figure~\ref{fig:kernel-contact-selection}(a). 

Sample the curve at successive exits from balls of radius $u/4$. Denote these sample parameters by $\theta_i^\delta$ and define 
\begin{equation}
 \theta_0^\delta:=0\quad\text{and}\quad \theta_{i+1}^\delta:=\min\{t_n^\delta>\theta_i^\delta:|\alpha_\delta(t_n^\delta)-\alpha_\delta(\theta_i^\delta)|\ge u/4\}\wedge1,
 \label{eq:kernel-contact-sample-times}
\end{equation}
with $\min\varnothing:=\infty$, stopping at $1$. Then
\begin{equation}
 \sup_{v\in[\theta_i^\delta,\theta_{i+1}^\delta]}|\alpha_\delta(v)-\alpha_\delta(\theta_i^\delta)|\le u/4+2\delta.
 \label{eq:kernel-contact-sample-diameter}
\end{equation}
For each $\theta_i^\delta<1$ and each orientation, retain the following nested list of contact intervals, which we call \textbf{selected intervals}. We order contact intervals by increasing right endpoint, breaking ties by the largest left endpoint. Take the first contact interval $I_{i,0}^\delta=[s_{i,0}^\delta,t_{i,0}^\delta]$ with $\theta_i^\delta$ in its interior and $\diam\alpha_\delta(I_{i,0}^\delta)\ge u/2$. 
Thereafter take $I_{i,k+1}^\delta=[s_{i,k+1}^\delta,t_{i,k+1}^\delta]$ to be the first contact interval satisfying
\begin{equation}
 I_{i,k}^\delta\subset I_{i,k+1}^\delta\quad\text{and}\quad\diam\alpha_\delta(I_{i,k+1}^\delta\setminus I_{i,k}^\delta)\ge u/2.
 \label{eq:kernel-contact-selection}
\end{equation}
Write $\mathscr I_\delta(u)$ for the indexed family selected for all $i$ and both orientations. To bound its size, choose $a>0$ so that $|v-w|\le a$ implies $|\alpha_\delta(v)-\alpha_\delta(w)|<u/32$. Every sample interval except the last has length greater than $a$. Each subsequent selection adds, on the left or the right, an interval of length greater than $a$, and these added intervals have disjoint interiors. For $\delta<u/1000$, this gives
\begin{equation}
 |\mathscr I_\delta(u)|\le2(1+1/a)(1+2/a).
 \label{eq:kernel-contact-pathwise-count}
\end{equation}
Uniform convergence to the continuous curve $\alpha$ permits a common $a>0$ along each coupled sequence. Consequently,
\begin{equation}
 \lim_{m\to\infty}\limsup_{\delta\to0}\nu_\delta(\tau_r^\delta<\tau_{\rm end}^\delta,\ |\mathscr I_\delta(u)|>m)=0.
 \label{eq:kernel-contact-count}
\end{equation}

\emph{(b) Testing before a contact.}
Use Step~2 with $u/2$ in place of $u$, and choose $\varrho<u/200$. Before selecting $I_{i,k}^\delta$, stop at the first step $n$ for which a path $\eta$ of length at most $\lambda$ joins the tip to an earlier triangle $H_j$, as shown by the dashed segment in Figure~\ref{fig:kernel-contact-tests}. In the chosen orientation, we require that \eqref{eq:kernel-contact-location} and \eqref{eq:kernel-near-contact} hold with $u/2$ in place of $u$, and that
\begin{equation}
 \begin{cases}
 t_j^\delta<\theta_i^\delta<t_n^\delta,\quad\diam\alpha_\delta([t_j^\delta,t_n^\delta])\ge3u/4,&k=0,\\
 t_j^\delta\le s_{i,k-1}^\delta,\quad t_{i,k-1}^\delta\le t_n^\delta,\quad\diam\alpha_\delta([t_j^\delta,s_{i,k-1}^\delta]\cup[t_{i,k-1}^\delta,t_n^\delta])\ge3u/4,&k\ge1.
 \end{cases}
 \label{eq:kernel-contact-candidates}
\end{equation}
The threshold $3u/4$ leaves room to replace the short path $\eta$ by the green connection. To keep its contact on the same earlier portion, require every $\ell<n$ with $H_\ell\cap R_\delta\ne\varnothing$ to satisfy
\begin{equation}
 \diam\alpha_\delta([t_j^\delta\wedge t_\ell^\delta,t_j^\delta\vee t_\ell^\delta])\le u/32\quad\text{and}\quad\begin{cases}t_\ell^\delta<\theta_i^\delta,&k=0,\\t_\ell^\delta\le s_{i,k-1}^\delta,&k\ge1.\end{cases}
 \label{eq:kernel-contact-old-indices}
\end{equation}
Thus, in the chosen orientation, the test step is
\begin{equation}
 n_{i,k}(\lambda):=\inf\left\{n<\tau_r^\delta:\ \begin{array}{l}t_n^\delta<t_{i,k}^\delta,\ \exists j<n,\ y,\eta\text{ satisfying}\\ \eqref{eq:kernel-contact-location}\text{--}\eqref{eq:kernel-near-contact}\text{ and }\eqref{eq:kernel-contact-candidates}\text{--}\eqref{eq:kernel-contact-old-indices}\end{array}\right\}.
 \label{eq:kernel-contact-test}
\end{equation}
Set $t_{i,k}^\delta:=\infty$ if $I_{i,k}^\delta$ does not exist. For $k\ge1$, the test starts only after $I_{i,k-1}^\delta$ has been selected, with $n_{i,k}(\lambda):=\infty$ if this never occurs. The restriction $t_n^\delta<t_{i,k}^\delta$ requires the test to start before the exploration reaches $t_{i,k}^\delta$. All conditions are decided by the revealed curve and previously selected contacts, so $n_{i,k}(\lambda)$ is a stopping step.

At a finite $n=n_{i,k}(\lambda)$, a \textbf{test} asks whether the subsequent exploration forms the connection specified by \eqref{eq:kernel-contact-event} before $\tau_r^\delta$. With $q$ its first completion index, the test succeeds when $q<\tau_r^\delta$ and fails when $\tau_r^\delta\le q$, including $q=\infty$. In Figure~\ref{fig:kernel-contact-tests}, the dashed path $\eta$ specifies the close approach at step $n$, and the green curve illustrates a successful continuation. The corresponding curve parameter is $t_{n_{i,k}(\lambda)}^\delta$.

\begin{figure}[!htb]
\centering
\ifcompiletikz%
\begin{tikzpicture}[x=.94cm,y=.94cm,font=\small,line cap=round,line join=round]
\definecolor{testpurple}{RGB}{126,67,151}
\definecolor{testred}{RGB}{160,45,75}
\definecolor{testgreen}{RGB}{0,115,91}
\tikzset{lab/.style={fill=none,inner sep=1.3pt},guide/.style={black!45,line width=.45pt},flow/.style={postaction={decorate},decoration={markings,mark=at position .48 with {\arrow{Stealth[length=1.6mm]}}}}}
\begin{scope}
\node at (0,3.55) {\textup{(a)} First test ($k=0$)};
\fill[testgreen!5] (.28,0) circle (.90);
\draw[black!35,densely dashed] (.28,0) circle (.90);
\draw[black!55,line width=.8pt] (-.85,-.70) .. controls (-.63,-.43) and (-.48,-.28) .. (-.39,-.16) .. controls (-.34,-.09) and (-.31,-.04) .. (-.28,0);
\draw[testred,line width=1.1pt,postaction={decorate},decoration={markings,mark=at position .20 with {\arrow{Stealth[length=1.7mm]}},mark=at position .76 with {\arrow{Stealth[length=1.7mm]}}}]
(-.28,0) .. controls (-.48,.40) and (-1.55,.43) .. (-1.50,1.40) .. controls (-1.46,2.25) and (-.80,2.60) .. (0,2.55) .. controls (.92,2.50) and (1.47,1.94) .. (1.50,1.25) .. controls (1.53,.45) and (.46,.42) .. (.28,0);
\draw[black,dash pattern=on 2pt off 1.5pt,line width=.8pt] (-.28,0)--(.28,0);
\draw[testgreen,line width=1.2pt,flow] (.28,0) .. controls (.58,-.31) and (.63,-.57) .. (.23,-.60) .. controls (-.14,-.63) and (-.29,-.39) .. (-.39,-.16);
\fill (-.28,0) circle (1.4pt) (.28,0) circle (1.4pt);
\fill[black] (0,2.64)--(.09,2.55)--(0,2.46)--(-.09,2.55)--cycle;
\fill[testgreen] (-.39,-.16) circle (1.7pt);
\node[font=\footnotesize,lab,anchor=south] at (0,2.69) {$\alpha_\delta(\theta_i^\delta)$};
\node[font=\footnotesize,lab,anchor=east] at (-.72,.15) {$y\in H_j$};
\draw[guide] (-.68,.10)--(-.30,.01);
\node[lab,anchor=west] at (.42,.08) {$z$};
\node[lab] at (0,.22) {$\eta$};
\node[lab,anchor=east] at (-.62,-.62) {$H_\ell\cap H_q$};
\draw[guide] (-.61,-.53)--(-.42,-.19);
\node[lab] at (.94,-.91) {$\varrho+\delta$};
\draw[guide] (.83,-.77)--(.78,-.74);
\node[font=\footnotesize,testred,lab] at (0,1.25) {$\alpha_\delta([t_j^\delta,t_n^\delta])$};
\node[font=\footnotesize,testgreen,lab] at (0,-1.38) {$\theta_i^\delta\in\operatorname{int}J$};
\end{scope}
\begin{scope}[shift={(6.7,0)}]
\node at (0,3.55) {\textup{(b)} Later test ($k\ge1$)};
\fill[testgreen!5] (.28,0) circle (.90);
\draw[black!35,densely dashed] (.28,0) circle (.90);
\draw[black!55,line width=.8pt] (-.85,-.70) .. controls (-.63,-.43) and (-.48,-.28) .. (-.39,-.16) .. controls (-.34,-.09) and (-.31,-.04) .. (-.28,0);
\draw[testred,line width=1.1pt,flow] (-.28,0) .. controls (-.48,.40) and (-1.62,.44) .. (-1.50,1.23) .. controls (-1.43,1.80) and (-.45,1.37) .. (0,1.40);
\draw[testpurple,line width=1.2pt,postaction={decorate},decoration={markings,mark=at position .28 with {\arrow{Stealth[length=1.7mm]}},mark=at position .75 with {\arrow{Stealth[length=1.7mm]}}}] (0,1.40) arc[start angle=270,end angle=-90,radius=.65];
\draw[testred,line width=1.1pt,flow] (0,1.40) .. controls (.45,1.37) and (1.43,1.80) .. (1.50,1.23) .. controls (1.62,.44) and (.48,.40) .. (.28,0);
\draw[black,dash pattern=on 2pt off 1.5pt,line width=.8pt] (-.28,0)--(.28,0);
\draw[testgreen,line width=1.2pt,flow] (.28,0) .. controls (.58,-.31) and (.63,-.57) .. (.23,-.60) .. controls (-.14,-.63) and (-.29,-.39) .. (-.39,-.16);
\fill (-.28,0) circle (1.4pt) (.28,0) circle (1.4pt);
\draw[black,fill=white,line width=.7pt] (0,1.40) circle (2.2pt);
\fill[black] (0,2.79)--(.09,2.70)--(0,2.61)--(-.09,2.70)--cycle;
\node[font=\footnotesize,lab,anchor=south] at (0,2.84) {$\alpha_\delta(\theta_i^\delta)$};
\fill[testgreen] (-.39,-.16) circle (1.7pt);
\node[font=\footnotesize,testpurple,lab,anchor=west] at (.95,2.12) {$\alpha_\delta(I_{i,k-1}^\delta)$};
\draw[guide] (.91,2.12)--(.67,2.12);
\node[font=\footnotesize,lab,anchor=east] at (-.72,.15) {$y\in H_j$};
\draw[guide] (-.68,.10)--(-.30,.01);
\node[lab,anchor=west] at (.42,.08) {$z$};
\node[lab] at (0,.22) {$\eta$};
\node[lab,anchor=east] at (-.62,-.62) {$H_\ell\cap H_q$};
\draw[guide] (-.61,-.53)--(-.42,-.19);

\node[lab] at (.94,-.91) {$\varrho+\delta$};
\draw[guide] (.83,-.77)--(.78,-.74);
\node[font=\footnotesize,testgreen,lab] at (0,-1.38) {$I_{i,k-1}^\delta\subset J$};
\end{scope}
\end{tikzpicture}%
\else%
\tikzplaceholder{298.96408pt}{146.45923pt}%
\fi
\caption{The tests in Step~3. Black diamonds mark the same sample point $\alpha_\delta(\theta_i^\delta)$ in both panels. In \textup{(a)} no contact has been selected; in \textup{(b)} purple is the preceding selection $\alpha_\delta(I_{i,k-1}^\delta)$, containing that sample point. Its endpoint contact is drawn as an open circle, suppressing the two intersecting triangles. Red satisfies \eqref{eq:kernel-contact-candidates}, and the dashed path $\eta$ gives the short approach from $z=\alpha_\delta(t_n^\delta)$. Green illustrates a successful continuation yielding $J=[t_\ell^\delta,t_{q+1}^\delta]$ as indicated beneath each panel. Only its final portion is constrained to the small ball by Step~1.}
\label{fig:kernel-contact-tests}
\end{figure}
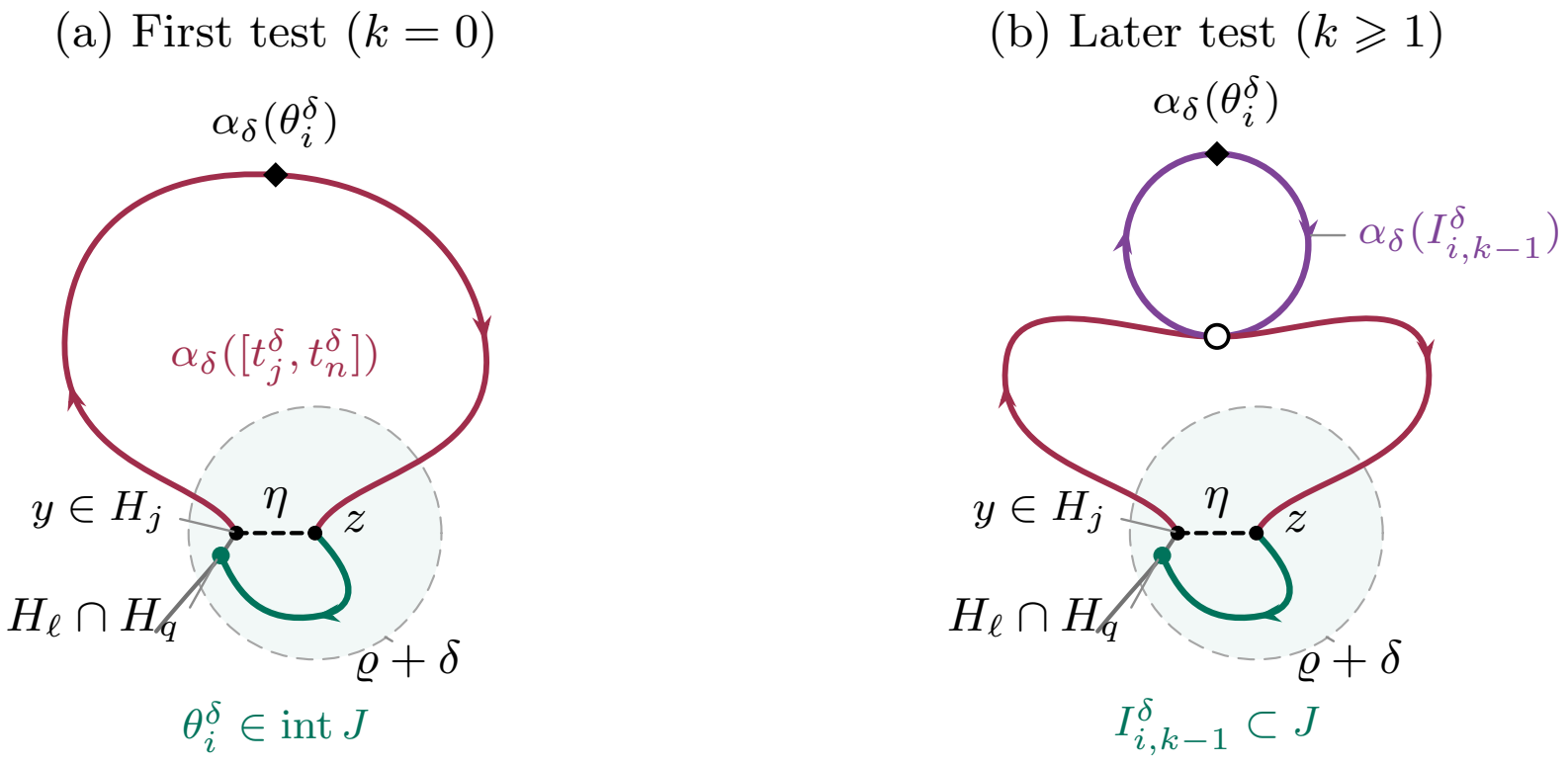

On $\{q<\tau_r^\delta\}$, use the connection \eqref{eq:kernel-contact-before-exit}. Its green passage meets some $H_\ell$ along $R_\delta$ and gives the contact interval $J=[t_\ell^\delta,t_{q+1}^\delta]$, as in Figure~\ref{fig:kernel-contact-tests}. It contains $\theta_i^\delta$ or the preceding selected interval, respectively, and
\begin{equation*}
 \diam\alpha_\delta(J)\ge3u/4-u/16>u/2\quad(k=0),\qquad\diam\alpha_\delta(J\setminus I_{i,k-1}^\delta)\ge3u/4-u/16>u/2\quad(k\ge1).
\end{equation*}
Since $J$ satisfies the conditions for selecting $I_{i,k}^\delta$ in Step~3(a), we have $t_{i,k}^\delta\le t_{q+1}^\delta$. At $t_{i,k}^\delta$ we start looking for the next test $n_{i,k+1}(\lambda)$, which concerns an enlargement of $I_{i,k}^\delta$. A selected interval obtained before a test starts is used directly. There is at most one test per selected interval and one final test per sample point and orientation. Counting both orientations, \eqref{eq:kernel-contact-pathwise-count} gives
\begin{equation}
 \#\{\text{tests at scale }u\}\le|\mathscr I_\delta(u)|+2(1+1/a)\le4(1+1/a)^2.
 \label{eq:kernel-contact-test-count}
\end{equation}
The bound holds uniformly in $\lambda$, with the common $a>0$ used in \eqref{eq:kernel-contact-pathwise-count}, and implies the same tightness property as \eqref{eq:kernel-contact-count}.

List the tests chronologically as $n_1,n_2,\ldots$, with first connection indices $q^{(\ell)}$, using $\infty$ for missing tests or connections. For the first $m$ tests, the union bound gives
\begin{equation}
 \nu_\delta\Bigl(\bigcup_{\ell=1}^m\{\tau_{r_0}^\delta<\tau_{\rm end}^\delta,\ n_\ell<\tau_r^\delta\le q^{(\ell)}\}\Bigr)\stackrel{\eqref{eq:kernel-contact-mass}}{\le}m\bigl[C_{r_0}\vartheta((\lambda+\delta)/\varrho)+C_{r,r_0,u}\varrho^c\bigr].
 \label{eq:kernel-contact-finite-failure}
\end{equation}
By \eqref{eq:kernel-contact-count} and \eqref{eq:kernel-contact-test-count}, choose $m$ large enough that the $\nu_\delta$-mass of $\{\tau_r^\delta<\tau_{\rm end}^\delta,\ \#\{\text{tests at scale }u\}>m\}$ is small for all sufficiently small $\delta$ uniformly in $\lambda$. For this $m$, choose $\varrho$ small enough to make $mC_{r,r_0,u}\varrho^c$ small, and then choose $\lambda$, followed by $\delta$, small enough to make $mC_{r_0}\vartheta((\lambda+\delta)/\varrho)$ small. Together with \eqref{eq:kernel-contact-finite-failure}, these choices make the $\nu_\delta$-mass of $\{\tau_r^\delta<\tau_{\rm end}^\delta,\ \text{some test fails}\}$ arbitrarily small. The same holds in the probability coupling, since \eqref{eq:kernel-exit-measures} gives $\lim_{\delta\to0}\nu_\delta(\tau_r^\delta<\tau_{\rm end}^\delta)=\nu(M>r)>0$.

\emph{(c) Limiting contacts and right endpoints.}
Parametrize without constant intervals and keep $u$ fixed. By \eqref{eq:kernel-contact-pathwise-count}, pass to a subsequence along which the selected endpoints converge:
\begin{equation}
 \theta_i^\delta\to\theta_i,\qquad (s_{i,k}^\delta,t_{i,k}^\delta)\to(s_{i,k},t_{i,k})\quad\text{and}\quad I_{i,k}:=[s_{i,k},t_{i,k}].
 \label{eq:kernel-contact-limit-intervals}
\end{equation}
The intervals $I_{i,k}$ are the limits of the discrete selections in Step~3(a). For each $i$ and orientation they form a nested list, and $\alpha(s_{i,k})=\alpha(t_{i,k})$ because the discrete endpoint distance is at most $2\delta$. If $I_{i,k}^\delta=[t_j^\delta,t_{m+1}^\delta]$, put $S_\delta^{i,k}:=H_j\cup H_m$. These two triangles intersect, so
\begin{equation}
 \alpha_\delta(s_{i,k}^\delta),\alpha_\delta(t_{i,k}^\delta)\in S_\delta^{i,k}\subset T_\delta^{(\tau_r^\delta)}\quad\text{and}\quad\diam S_\delta^{i,k}\le2\delta.
 \label{eq:kernel-selected-connection}
\end{equation}

We first explain why the tests apply near a contact $\alpha(s)=\alpha(t)=z_*\ne0$, with $0<s<t<1$. By Lemma~\ref{lem:kernel-no-triple-visits}, these are the only visits to $z_*$. Choose small disjoint intervals $I_s,I_t$ around $s,t$. Uniform convergence gives, for $z$ near $z_*$ and $\varrho,\delta$ sufficiently small,
\begin{equation}
 \alpha_\delta^{-1}(B_\varrho(z))\subset I_s\cup I_t\quad\text{and}\quad\sup I_s<\inf I_t.
 \label{eq:kernel-two-intervals}
\end{equation}
Shrink $I_s$ so that $\diam\alpha(I_s)<u/64$. At the first approach within $\lambda/2$ of $\alpha_\delta(I_t)$ to $\alpha_\delta(I_s)$, either the triangles meet or the intervening segment gives the following bounds for sufficiently small $\delta\le \lambda/8$:
\begin{gather}
 t_j^\delta\in I_s,\quad t_n^\delta\in I_t\quad\text{and}\quad\operatorname{len}(\eta)\le \lambda/2+4\delta\le \lambda,\notag\\
 \ell<n,\ H_\ell\cap R_\delta\ne\varnothing\ \Longrightarrow\ t_\ell^\delta\in I_s\quad\text{and}\quad\diam\alpha_\delta([t_j^\delta\wedge t_\ell^\delta,t_j^\delta\vee t_\ell^\delta])\le u/32.
 \label{eq:kernel-contact-test-localization}
\end{gather}
If $\sup I_s<\theta_i$ for $k=0$, or $\sup I_s<s_{i,k-1}$ for $k\ge1$, the membership $t_\ell^\delta\in I_s$ also gives the ordering in \eqref{eq:kernel-contact-old-indices}.

For $n=n_{i,k}(\lambda)$ with $q<\tau_r^\delta$ and $\lambda,\varrho,\delta\to0$, \eqref{eq:kernel-near-contact} and \eqref{eq:kernel-contact-before-exit} give
\begin{equation*}
 |\alpha_\delta(t_j^\delta)-z|\le \lambda+\delta\quad\text{and}\quad\alpha_\delta(t_{q+1}^\delta)\in S_\delta\subset\overline B_{\varrho+\delta}(z).
\end{equation*}
Pass to a subsequence with $t_j^\delta\to s'$, $t_n^\delta\to t'$, and $t_{q+1}^\delta\to t''$. The diameter threshold gives $s'<t'$, and \eqref{eq:kernel-contact-location} keeps the common image away from $0$. Uniform convergence and the absence of triple visits therefore give
\begin{equation}
 \alpha(s')=\alpha(t')=\alpha(t''),\quad s'<t'\le t''\quad\stackrel{\mathrm{L.\,\ref{lem:kernel-no-triple-visits}}}{\Longrightarrow}\quad t''=t'.
 \label{eq:kernel-contact-delay}
\end{equation}
By \eqref{eq:kernel-contact-test} and the selection rule in Step~3(a), we have
\begin{equation}
 t_n^\delta\le t_{i,k}^\delta\le t_{q+1}^\delta\quad\stackrel{\eqref{eq:kernel-contact-delay}}{\Longrightarrow}\quad t_{i,k}=\lim_{\delta\to0}t_{i,k}^\delta=t'.
 \label{eq:kernel-test-completion}
\end{equation}
\smallskip
\noindent\emph{Step 4. Connecting every pair $\alpha(s)=\alpha(t)$.}
Fix an interval $I=[s,t]$ with $0<s<t<1$ and $\diam\alpha(I)\ge u$, and suppose $z_*:=\alpha(s)=\alpha(t)$ satisfies \eqref{eq:kernel-contact-location}. By \eqref{eq:kernel-contact-sample-diameter}, each image $\alpha([\theta_i,\theta_{i+1}])$ has diameter at most $u/2$, so some $\theta_i$ lies in $(s,t)$. The target interval $I$ need not be selected. Use its orientation and the selected limiting intervals from \eqref{eq:kernel-contact-limit-intervals}.

First, there is a selected interval inside $I$. As the exploration approaches $z_*$ near parameter $t$, either its first selected interval has already been obtained or \eqref{eq:kernel-contact-test-localization} and $\diam\alpha(I)\ge u>3u/4$ supply the first test $n_{i,0}(\lambda)$. In the second case, outside the failure event in \eqref{eq:kernel-contact-finite-failure}, \eqref{eq:kernel-test-completion} gives $t_{i,0}\le t$. Thus $t_{i,0}\le t$ in both cases, and nestedness places $I_{i,0}$ inside $I$.

The selected list is finite at fixed $u$. Choose its last member contained in $I$ by setting
\begin{equation}
 k:=\max\{j:I_{i,j}\subseteq I\}.
 \label{eq:kernel-contact-last}
\end{equation}
In Figure~\ref{fig:kernel-contact-selection}(a), purple is $\alpha(I_{i,k})$, while red shows the remaining end portions $\alpha([s,s_{i,k}])$ and $\alpha([t_{i,k},t])$. We claim that
\begin{equation}
 \diam\alpha(I\setminus I_{i,k})\le u.
 \label{eq:kernel-contact-omitted}
\end{equation}
Suppose instead that $\diam\alpha(I\setminus I_{i,k})>u$. The absence of triple visits gives $\dist(z_*,\alpha(I_{i,k}))>0$, so choose $I_s,I_t$ as in Step~3(c), with $\sup I_s<s_{i,k}$ and $t_{i,k}<\inf I_t$. The diameter bound gives \eqref{eq:kernel-contact-candidates}, while \eqref{eq:kernel-contact-test-localization} gives the short path $\eta$ and \eqref{eq:kernel-contact-old-indices}. If $I_{i,k+1}$ has already been selected when this approach occurs, then $t_{i,k+1}\le t$. Otherwise the test $n_{i,k+1}(\lambda)$ starts with limiting parameter $t'\le t$ and, on its success, \eqref{eq:kernel-test-completion} gives $t_{i,k+1}=t'\le t$. In either case, the selection rule gives
\begin{equation}
 I_{i,k}\subsetneq I_{i,k+1}\subseteq I,
 \label{eq:kernel-contact-larger}
\end{equation}
contradicting \eqref{eq:kernel-contact-last}. This proves \eqref{eq:kernel-contact-omitted}. 

Return to the discrete curve, as in Figure~\ref{fig:kernel-contact-selection}(b). For $I_{i,k}^\delta=[t_j^\delta,t_{m+1}^\delta]$, the endpoint triangles already intersect, so the shaded set $S_\delta^{i,k}=H_j\cup H_m$ from \eqref{eq:kernel-selected-connection} joins the selected endpoints. To connect $\alpha_\delta(s)$ to $\alpha_\delta(t)$, take its union with the two already explored red end pieces:
\begin{equation}
 S_\delta(s,t):=S_\delta^{i,k}\cup\alpha_\delta([s\wedge s_{i,k}^\delta,s\vee s_{i,k}^\delta])\cup\alpha_\delta([t\wedge t_{i,k}^\delta,t\vee t_{i,k}^\delta]).
 \label{eq:kernel-contact-enlarged-set}
\end{equation}
This is a compact connected subset of $T_\delta^{(\tau_r^\delta)}$ containing $\alpha_\delta(s),\alpha_\delta(t)$. The dashed selected excursion remains part of the explored curve but is bypassed in this connection. Uniform convergence and \eqref{eq:kernel-contact-omitted} bound each red image by $u+o_\delta(1)$, so we have
\begin{equation}
 \diam S_\delta(s,t)\le\diam S_\delta^{i,k}+2u+o_\delta(1)\stackrel{\eqref{eq:kernel-selected-connection}}{\le}2u+2\delta+o_\delta(1).
 \label{eq:kernel-contact-all-diameter}
\end{equation}

\begin{figure}[!htb]
\centering
\ifcompiletikz%
\begin{tikzpicture}[x=0.86cm,y=0.86cm,font=\small,line cap=round,line join=round]
\definecolor{selectpurple}{RGB}{126,67,151}
\definecolor{selectred}{RGB}{160,45,75}
\definecolor{selectgreen}{RGB}{0,115,91}
\tikzset{lab/.style={fill=none,inner sep=1.4pt},guide/.style={black!50,line width=.45pt},flow/.style={postaction={decorate},decoration={markings,mark=at position .5 with {\arrow{Stealth[length=1.6mm]}}}}}
\begin{scope}
\node at (0,3.0) {\textup{(a)} Continuum curve $\alpha$};
\node at (0,2.48) {Last selected interval inside $I$};
\draw[selectred,line width=1.2pt,flow] (0,-1.60) .. controls (-1.15,-1.70) and (-1.90,-1.1) .. (-1.65,-.55) .. controls (-1.35,.03) and (-.45,.10) .. (0,0);
\draw[selectpurple,line width=1.3pt,postaction={decorate},decoration={markings,mark=at position .22 with {\arrow{Stealth[length=1.6mm]}},mark=at position .73 with {\arrow{Stealth[length=1.6mm]}}}] (0,0) arc[start angle=270,end angle=-90,radius=.80];
\draw[selectred,line width=1.2pt,flow] (0,0) .. controls (.45,.10) and (1.35,.03) .. (1.65,-.55) .. controls (1.90,-1.10) and (1.15,-1.70) .. (0,-1.60);
\fill (0,0) circle (1.6pt) (0,-1.60) circle (1.6pt);
\node[font=\footnotesize,lab] at (0,-.50) {$\alpha(s_{i,k})=\alpha(t_{i,k})$};
\draw[guide] (0,-.08)--(0,-.29);
\node[lab] at (0,-2.05) {$\alpha(s)=\alpha(t)$};
\draw[guide] (0,-1.87)--(0,-1.67);
\node[selectpurple,lab] at (0,.68) {$\alpha(I_{i,k})$};
\node[selectred,lab] at (0,-1.10) {$\alpha(I\setminus I_{i,k})$};
\fill[black] (0,1.69)--(.09,1.60)--(0,1.51)--(-.09,1.60)--cycle;
\node[lab,anchor=south] at (0,1.74) {$\alpha(\theta_i)$};
\node[font=\footnotesize,selectred,lab] at (0,-3.0) {$\diam\alpha(I\setminus I_{i,k})\le u$};
\end{scope}
\begin{scope}[shift={(7.6,0)}]
\node at (0,3.0) {\textup{(b)} Discrete curve $\alpha_\delta$};
\node at (0,2.48) {Constructing $S_\delta(s,t)$};
\node[font=\footnotesize,lab] (selection-label-1) at (0,1.35) {\phantom{$\alpha_\delta(I_{i,k}^\delta)$}};
\node[font=\footnotesize,lab,anchor=east] (selection-label-2) at (-1.7,.55) {\phantom{$\alpha_\delta(s_{i,k}^\delta)$}};
\node[font=\footnotesize,lab,anchor=west] (selection-label-3) at (1.7,.55) {\phantom{$\alpha_\delta(t_{i,k}^\delta)$}};
% Incidence lattice: edges only, with no vertex dots.
\begin{scope}[even odd rule]
\clip (-2.48,-1.03) rectangle (2.48,2.20);
\begin{pgfinterruptboundingbox}
\foreach \textnode in {selection-label-1,selection-label-2,selection-label-3} {
 \clip (-5,-5) rectangle (5,5) (\textnode.south west) rectangle (\textnode.north east);
}
\end{pgfinterruptboundingbox}
\foreach \c in {-4.2,-3,-1.8,-.6,.6,1.8,3,4.2}{
\draw[black!9,line width=.25pt] (-3,{\c+3})--(3,{\c-3});
\draw[black!9,line width=.25pt] (-3,{-3-\c})--(3,{3-\c});
}
\end{scope}
% These two half-squares share their vertical side. Their union is the bridge.
\path[fill=selectgreen,fill opacity=.22,draw=selectgreen,draw opacity=.65,line width=.65pt] (-.6,0)--(0,-.6)--(0,.6)--cycle;
\path[fill=selectgreen,fill opacity=.22,draw=selectgreen,draw opacity=.65,line width=.65pt] (.6,0)--(0,-.6)--(0,.6)--cycle;
% The selected excursion passes through both triangles and is bypassed by S.
\draw[black!55,dash pattern=on 2.2pt off 1.7pt,line width=.9pt] (-.3,-.3)--(-.3,.3)--(-.9,.3)--(-.9,.9)--(-1.5,.9)--(-1.5,1.5)--(-.9,1.5)--(-.9,2.1)--(.9,2.1)--(.9,1.5)--(1.5,1.5)--(1.5,.9)--(.9,.9)--(.9,.3)--(.3,.3)--(.3,-.3);
\node[font=\footnotesize,lab] at (0,1.35) {$\alpha_\delta(I_{i,k}^\delta)$};
\draw[selectred,line width=1.25pt] (-2.1,-.9)--(-1.5,-.9)--(-1.5,-.3)--(-.9,-.3)--(-.3,-.3);
\draw[selectred,line width=1.25pt] (.3,-.3)--(.9,-.3)--(.9,-.9)--(1.5,-.9)--(2.1,-.9);
\fill[black] (-2.1,-.9) circle (1.5pt) (2.1,-.9) circle (1.5pt) (-.3,-.3) circle (1.5pt) (.3,-.3) circle (1.5pt);
\node[lab,anchor=north] at (-2.1,-1.06) {$\alpha_\delta(s)$};
\node[lab,anchor=north] at (2.1,-1.06) {$\alpha_\delta(t)$};
\node[font=\footnotesize,lab,anchor=east] at (-1.7,.55) {$\alpha_\delta(s_{i,k}^\delta)$};
\node[font=\footnotesize,lab,anchor=west] at (1.7,.55) {$\alpha_\delta(t_{i,k}^\delta)$};
\draw[guide] (-1.65,.40)--(-.36,-.24);
\draw[guide] (1.65,.40)--(.36,-.24);
\node[font=\footnotesize,selectgreen,lab] at (0,-1.72) {$S_\delta^{i,k}=H_j\cup H_m$};
\draw[selectgreen!65!black,line width=.45pt] (0,-1.49)--(0,-.68);
\node[font=\footnotesize,selectred,lab] at (0,-2.35) {each red piece: diameter $\le u+o_\delta(1)$};
\node[font=\footnotesize,lab] at (0,-3.0) {$\diam S_\delta(s,t)\le2u+2\delta+o_\delta(1)$};
\end{scope}
\end{tikzpicture}%
\else%
\tikzplaceholder{322.51692pt}{160.33812pt}%
\fi
\caption{The two parts of Step~4. \textup{(a)} The last selected interval inside $I=[s,t]$ leaves the red end portions. A red image of diameter greater than $u$ would force a larger selection inside $I$, contradicting \eqref{eq:kernel-contact-last}. \textup{(b)} The corresponding discrete contact has intersecting endpoint triangles, shaded green. Their union and the two red pieces form $S_\delta(s,t)$ in \eqref{eq:kernel-contact-enlarged-set}. The dashed excursion is bypassed, regardless of its diameter. This panel constructs a set from the already explored curve. Triangle sizes and endpoint separations are schematic.}
\label{fig:kernel-contact-selection}
\end{figure}
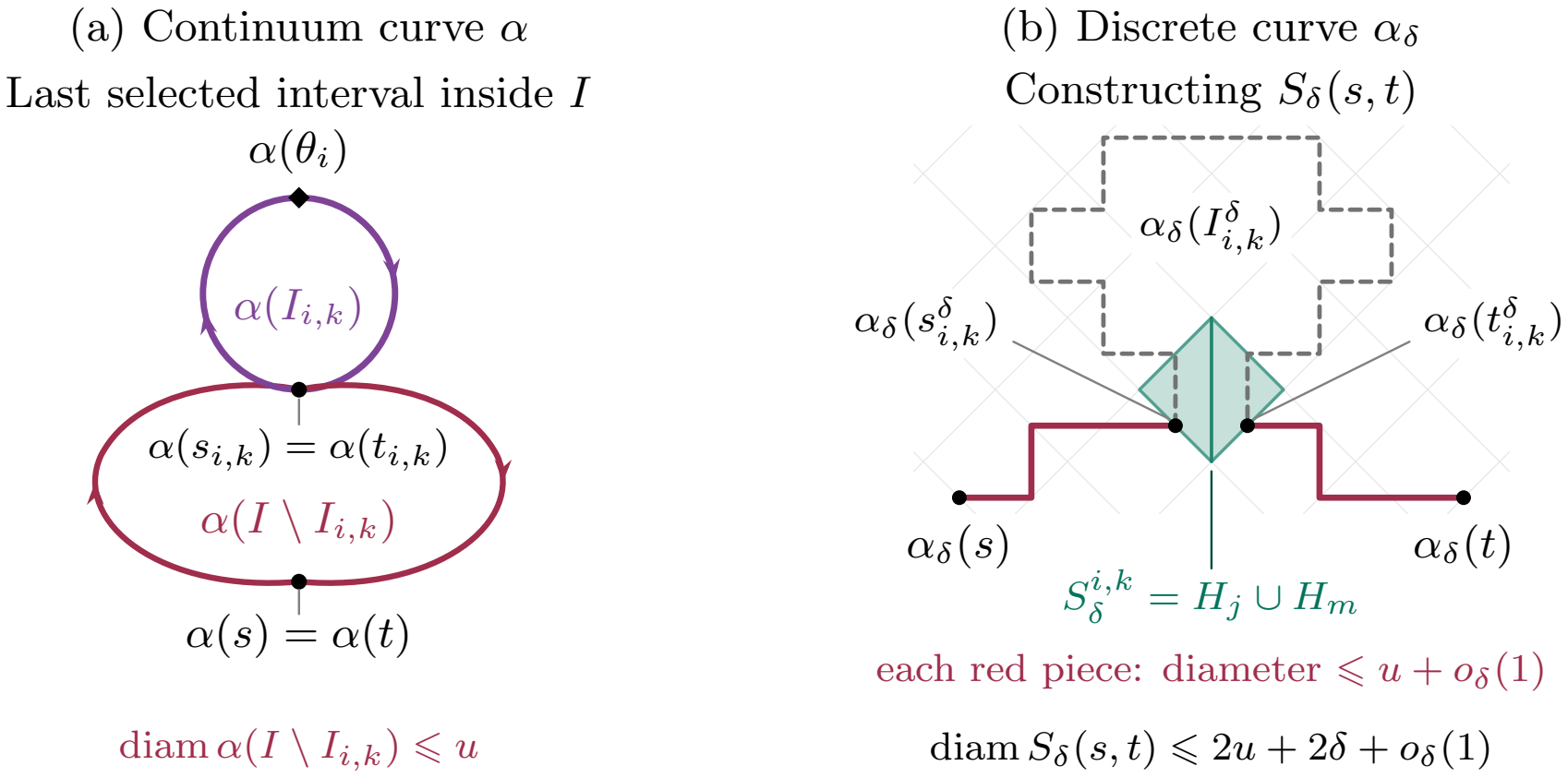

We now specify the diagonal subsequence. Choose $j_0\in\{1,2,\ldots\}$ with $2^{-j_0}<r/8$, and put $u_j=r_{0,j}:=2^{-j}$ for $j\ge j_0$. At stage $\ell\ge j_0$, consider the first $m_\ell:=\ell$ tests at each scale $j\in\{j_0,\ldots,\ell\}$. Let $C_\ell$ dominate the constants in \eqref{eq:kernel-contact-finite-failure} at these scales, including normalization to the coupling law $\mathbb P$. Choose $\varrho_\ell$, then $\lambda_\ell$, then a decreasing mesh subsequence $\delta_\ell$ such that
\begin{equation*}
 0<\varrho_\ell<u_\ell/1000,\qquad 0<\lambda_\ell<\varrho_\ell/\ell\quad\text{and}\quad\delta_\ell<\lambda_\ell/8.
\end{equation*}
We also require
\begin{equation}
 \mathbb P(\|\alpha_{\delta_\ell}-\alpha\|_\infty>\lambda_\ell/8)+\ell^2C_\ell\bigl[\vartheta((\lambda_\ell+\delta_\ell)/\varrho_\ell)+\varrho_\ell^c\bigr]\le2^{-\ell}.
 \label{eq:kernel-contact-diagonal-error}
\end{equation}
These choices are possible because $\vartheta(v)\to0$ as $v\to0$ and $\alpha_\delta\to\alpha$ almost surely. The factor $\ell^2$ bounds the number of tests over all scales under consideration. 

By \eqref{eq:kernel-contact-finite-failure} and \eqref{eq:kernel-contact-diagonal-error}, Borel--Cantelli ensures that eventually $\|\alpha_{\delta_\ell}-\alpha\|_\infty\le \lambda_\ell/8$ and every one of these tests that occurs succeeds, almost surely. Fix $j$ and let $\ell\to\infty$. The bound \eqref{eq:kernel-contact-test-count} is uniform along the coupled sequence, so eventually all tests at scale $j$ are among the first $m_\ell=\ell$. Let $0<s<t<1$ satisfy $\alpha(s)=\alpha(t)$, $\diam\alpha([s,t])\ge u_j$ and \eqref{eq:kernel-contact-location} with $z=\alpha(s)$, $u=u_j$ and $r_0=r_{0,j}$. Equations~\eqref{eq:kernel-two-intervals}--\eqref{eq:kernel-contact-test-localization} give the path $\eta$ and the inequalities required in \eqref{eq:kernel-contact-test}, and \eqref{eq:kernel-test-completion} identifies the limiting right endpoint. Thus \eqref{eq:kernel-contact-omitted} and \eqref{eq:kernel-contact-all-diameter} give connections with limiting diameter at most $2u_j$. Whenever $\alpha(s)=\alpha(t)$ and $\alpha$ is nonconstant on $[s,t]$, these conditions hold for all sufficiently large $j$. Letting $j\to\infty$ and choosing the corresponding connections along $(\delta_\ell)$, we obtain
\begin{equation}
 \alpha_\delta(s),\alpha_\delta(t)\in S_\delta(s,t)\subset T_\delta^{(\tau_r^\delta)}\quad\text{and}\quad\lim_{\delta\to0}\diam S_\delta(s,t)=0.
 \label{eq:kernel-contact-connections}
\end{equation}
For a constant interval, take $S_\delta(s,t):=\alpha_\delta([s,t])$, whose diameter is at most $2\|\alpha_\delta-\alpha\|_\infty$. Finally, Proposition~\ref{prop:mixing-returns} and the first-exit definition give, after deleting constant intervals,
\begin{equation}
 \alpha^{-1}(\{0\})=\{0\}\quad\text{and}\quad\alpha^{-1}(\{\alpha(1)\})=\{1\}.
 \label{eq:kernel-unique-endpoints}
\end{equation}
Thus $\alpha(s)=\alpha(t)$ with $s\ne t$ requires $s,t\in(0,1)$.

\smallskip
\noindent\emph{Step 5. Conformal maps and marked prime ends.}
By \eqref{eq:kernel-triangle-distance} and \eqref{eq:kernel-contact-connections}, Lemma~\ref{lem:mixing-matched-contacts} shows that $T_\delta^{(\tau_r^\delta)}$ and their fillings are uniformly locally connected. By \eqref{eq:kernel-exit-measures}, pass to a further subsequence on which $\infty\in D_\delta^{(\tau_r^\delta)}$ eventually almost surely. These domains are then the complements of the filled sets, as illustrated in Figure~\ref{fig:kernel-prime-ends}, and
\begin{equation}
 \limsup_{\delta\to0}d_{\mathrm H}\bigl(T_\delta^{(\tau_r^\delta)},\alpha([0,1])\bigr)\stackrel{\eqref{eq:kernel-triangle-distance}}{\le}\lim_{\delta\to0}(\delta+\|\alpha_\delta-\alpha\|_\infty)=0.
 \label{eq:kernel-domain-hausdorff}
\end{equation}
Thus their Carath\'eodory limit viewed from $\infty$ is $D$. The boundary convergence criterion in \cite[Section~3.1.1]{Karrila2024}, applied on the sphere, states that this convergence and uniform local connectivity of the complements give continuous boundary extensions and uniform convergence of the normalized maps on $\overline{\mathbb D_{\mathrm{ext}}}$. This proves \eqref{eq:kernel-domain-maps}.

\begin{figure}[!htb]
\centering
\ifcompiletikz%
\begin{tikzpicture}[x=.95cm,y=.95cm,font=\small,line cap=round,line join=round]
\definecolor{endpurple}{RGB}{126,67,151}
\definecolor{endgreen}{RGB}{0,115,91}
\tikzset{lab/.style={fill=none,inner sep=1.3pt},guide/.style={black!45,line width=.45pt}}
\fill[black!8] (0,0) circle (1.12);
\draw[black!70,line width=.85pt] (0,0) circle (1.12);
\node at (-.05,1.80) {$\mathbb D_{\mathrm{ext}}$};
\node at (-1.75,-.10) {$\infty$};
\fill[endpurple] (45:1.12) circle (2pt);
\fill[endgreen] (225:1.12) circle (2pt);
\node[endpurple,lab,anchor=south west] at (.86,.86) {$f^{-1}(a)$};
\node[endgreen,lab,anchor=north east] at (-.86,-.86) {$f^{-1}(b)$};
\draw[->,line width=.75pt] (2.0,.35)--(3.7,.35);
\node[above] at (2.85,.40) {$f$};
\begin{scope}[shift={(6.1,0)}]
% The loop is filled, while its two attached arcs remain slits.
\fill[black!10] (0,.57) circle (.75);
\draw[black!75,line width=.95pt] (0,.57) circle (.75);
\draw[black!75,line width=.95pt] (-1.65,-1.0) .. controls (-1.1,-1.20) and (-.72,-.24) .. (0,-.18) .. controls (.73,-.12) and (1.20,.18) .. (1.55,1.05);
\fill[endgreen] (-1.65,-1.0) circle (2pt);
\fill[endpurple] (1.55,1.05) circle (2pt);
\node[endgreen,lab,anchor=north] at (-1.65,-1.08) {$0\ (b)$};
\node[endpurple,lab,anchor=south] at (1.55,1.14) {$\alpha(1)\ (a)$};
\node at (1.20,-.90) {$D$};
\node at (2.0,-.70) {$\infty$};
\node[font=\footnotesize,lab] at (0,1.92) {$\operatorname{fill}(\alpha([0,1]))$};
\draw[guide] (0,1.72)--(0,1.30);
\end{scope}
\end{tikzpicture}%
\else%
\tikzplaceholder{282.16183pt}{98.19008pt}%
\fi
\caption{Step~5. The normalized map $f$ sends the exterior disc to $D$, the complement of the filled curve. The two endpoints determine distinct prime ends $a,b$. Uniform convergence of $f_\delta$ up to the boundary identifies the limits of their boundary preimages. The domain and marked points are schematic.}
\label{fig:kernel-prime-ends}
\end{figure}
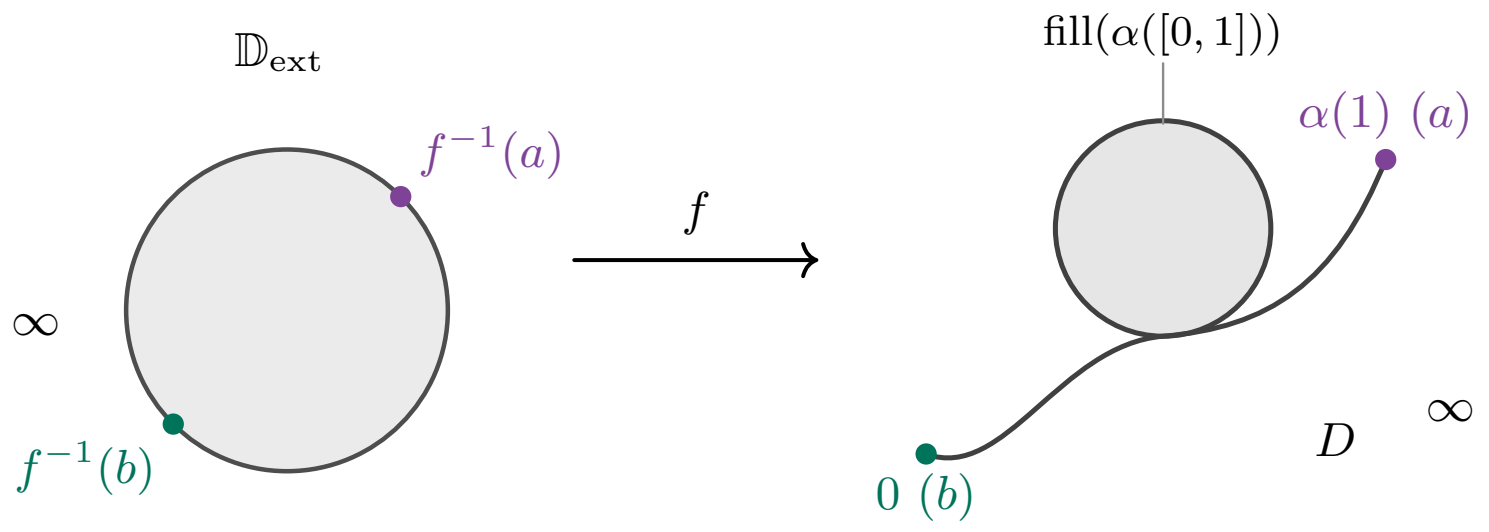

It remains to identify the two marked prime ends. By \eqref{eq:kernel-unique-endpoints}, each endpoint is visited only once and determines a single prime end. For any subsequence along which $\xi_\delta:=f_\delta^{-1}(a_{\tau_r^\delta})$ converges to $\xi$, uniform boundary convergence gives
\begin{equation*}
 f(\xi)\stackrel{\eqref{eq:kernel-domain-maps}}{=}\lim_{\delta\to0}f_\delta(\xi_\delta)=\lim_{\delta\to0}\alpha_\delta(1)=\alpha(1),\qquad\text{hence}\quad\xi=f^{-1}(a).
\end{equation*}
Every subsequential limit is therefore $f^{-1}(a)$, and the same argument at $b$ proves convergence of both marked preimages. Their images $\alpha(1)\in\partial B_r(0)$ and $0$ are distinct, so $a\ne b$.
\end{proof}

\subsection{The FK observable in an exterior domain}
\label{sec:kernel-exterior}

Let $(D_\delta;a_\delta,b_\delta)$ be a deterministic family of marked exterior domains constructed as in Section~\ref{sec:kernel-geometry}; see Figure~\ref{fig:kernel-domain-contact}(b). 
For an explored set $T_\delta^{(n)}$, put $K_\delta:=\operatorname{fill}(T_\delta^{(n)})$. Thus $D_\delta$ is the component of $\widehat\C\setminus T_\delta^{(n)}$ containing $\infty$. We assume, for fixed $R_0,d_0>0$, that
\begin{equation}
 D_\delta=\widehat\C\setminus K_\delta,\qquad K_\delta\subset B_{R_0}(0),\qquad \diam K_\delta\ge d_0.
 \label{eq:kernel-exterior-domains}
\end{equation} Write $\phi_{D_\delta}^{a_\delta,b_\delta}$ for the critical FK law with the primal-wired and dual-wired arcs of Lemma~\ref{lem:kernel-DLR}, and let $\gamma$ be its interface from $a_\delta$ to $b_\delta$.

The dual-open circuit argument in disjoint dyadic annuli, based on \eqref{eq:arms-rectangle-crossing} and FKG, shows that $\gamma$ is almost surely finite and that $\phi_{D_\delta}^{a_\delta,b_\delta}(\gamma\not\subset B_R(0))\to0$ as $R\to\infty$, uniformly for $K_\delta\subset B_{R_0}(0)$ and all sufficiently small $\delta$. 

Recall that $\delta\Z^{2,\times}$ is the medial lattice, whereas the incidence lattice joins primal vertices in $\delta\Z^2$ to adjacent dual vertices in $\delta\Z^{2,*}$. These lattices are dual to each other. Figure~\ref{fig:lattice-conventions}(b,c) shows both lattices: a medial face is centered at a primal or dual vertex, whereas an incidence square has two primal and two dual corners and a medial center $z$. 

For an incidence side $e=[u,v]$, with $u$ primal and $v$ dual, write $e\in\gamma$ when the interface visits its midpoint. For a boundary side, the visit is to the specified copy of $e$. On the visit event, let $W_\gamma(b_\delta,e)$ be the total signed turn of the reversed interface from $b_\delta$ to $e$. Write $b_\delta=[u_b,v_b]$ with $u_b$ primal and $v_b$ dual, and choose either square root in $\zeta_{b_\delta}:=(\ii (v_b-u_b)/|v_b-u_b|)^{-1/2}$. The FK observable \cite[equations~(2.2)--(2.3)]{cs09} is
\begin{equation}
 F_\delta(e):=\zeta_{b_\delta}(\sqrt2\delta)^{-1/2}\phi_{D_\delta}^{a_\delta,b_\delta}\bigl[ \1_{\{e\in\gamma\}} e^{-\frac{\ii}{2} W_\gamma(b_\delta,e)} \bigr].
 \label{eq:kernel-observable}
\end{equation}

Condition on the states of all edges except the primal diagonal of a full incidence square with center $z$. By the circuit estimate from \eqref{eq:arms-rectangle-crossing}, almost surely a dual-open circuit surrounds both the square and $K_\delta$. This circuit is unchanged by switching the diagonal and confines the interface and the affected strands for either state of the diagonal. The conditional FK weights have ratio $\sqrt2$ or $1/\sqrt2$ according to whether the switch splits or joins a loop, and the winding factors are those of the same finite pairing in \cite[proof of Proposition~2.2]{cs09}. Averaging the paired contributions gives a value $F_\delta(z)$ whose orthogonal projection onto $[\ii(v-u)]^{-1/2}\R$ is $F_\delta([u,v])$ for each side $[u,v]$. For a retained half-square, define $F_\delta(z)$ at the center of the corresponding square by its projections on the two retained incidence sides. Write $[u_1,u_2]$ and $[v_1,v_2]$ for the primal and dual boundary diagonals, respectively, oriented from $a_\delta$ to $b_\delta$ along their respective arcs. By \cite[Remark~2.3, equation~(2.6)]{cs09}, we have $F_\delta(z)\in(u_2-u_1)^{-1/2}\R$ on the primal-wired arc and $F_\delta(z)\in(v_2-v_1)^{-1/2}\R$ on the dual-wired arc. Thus $F_\delta$ is s-holomorphic. 

At fixed $\delta$, the bound $|F_\delta(e)|\le (\sqrt2\delta)^{-1/2}\phi_{D_\delta}^{a_\delta,b_\delta}(e\in\gamma)$ from \eqref{eq:kernel-observable} shows that $F_\delta(e)$ tends to zero at infinity, since $\gamma$ is almost surely finite. Consequently, $F_\delta(z)$ is bounded and also tends to zero at infinity.

\begin{lemma}
\label{lem:kernel-exterior-decay}
Let $u:\Z^2\to\C$ be bounded and harmonic outside a finite set. If $\lim_{|x|\to\infty}u(x)=0$, then $u(x)=O(|x|^{-1})$.
\end{lemma}

\begin{proof}
Set $q(x):=\tfrac14\sum_{y:|y-x|=1}(u(y)-u(x))$, which has finite support. Let $G_0(x,y)$ be the Green function of simple random walk on $\Z^2$ killed on hitting $0$. By \cite[Proposition~6.2.3]{LawlerLimic2010}, we have
\begin{equation*}
 u(x)-u(0)=-\sum_{y\ne0}G_0(x,y)q(y).
\end{equation*}
For each fixed $y\ne0$, \cite[Proposition~4.6.3 and Theorem~4.4.4]{LawlerLimic2010} give $G_0(x,y)=c_y+O_y(|x|^{-1})$ as $|x|\to\infty$. The sum is finite, so $u(x)=c+O(|x|^{-1})$ for some $c$, and the assumed limit gives $c=0$.
\end{proof}

Let $\mathcal V_\delta$ be the primal and dual vertices incident to the squares and half-squares retained in $D_\delta$, including their boundary vertices. Vertices strictly inside $K_\delta$ are excluded, and boundary copies separated by a cut are kept distinct. We seek a function $\mathfrak p_\delta:\mathcal V_\delta\to\R$ satisfying, for every retained incidence side $[u,v]$ with $u$ primal and $v$ dual, 
\begin{equation}
 \mathfrak p_\delta(u)-\mathfrak p_\delta(v)=\sqrt2\delta\,|F_\delta([u,v])|^2.
 \label{eq:kernel-primitive-increments}
\end{equation}

We will use two random walks on the primal and dual graphs of the retained cells, with the boundary modification of \cite[Lemma~3.14 and Remark~4.2]{cs09}. The primal walk $X$ has conductance $1$ on interior primal edges and is absorbed at primal-wired vertices with boundary value $1$. For each boundary half-square whose diagonal is dual-wired, attach to its primal corner two auxiliary absorbing vertices with value $0$, each joined by an edge of conductance $\tan(\frac{\pi}{8})=\sqrt2-1$. Splitting the half-angle $\frac{\pi}{4}$ in two preserves the contribution of the replaced edge to the discrete Laplacian at the primal corner, as in \cite[Lemma~3.14]{cs09}. The dual walk $Y$ is defined by interchanging primal and dual and the boundary values $0,1$. At each step, the transition probabilities are proportional to the incident conductances. The added vertices are placed within $O(\delta)$ of the corresponding half-square, as in the cited construction. Thus both walks are absorbed with value $1$ on the primal-wired arc and $0$ on the dual-wired arc.

\begin{proposition}
\label{prop:kernel-primitive}
The increments in \eqref{eq:kernel-primitive-increments} determine $\mathfrak p_\delta:\mathcal V_\delta\to\R$ up to an additive constant. With value $0$ on the dual-wired boundary arc, $\mathfrak p_\delta$ has value $1$ on the primal-wired boundary arc and satisfies $0\le\mathfrak p_\delta\le1$ on $\mathcal V_\delta$.
\end{proposition}

\begin{proof}
Write $I_\delta(e)$ for the signed increment in \eqref{eq:kernel-primitive-increments} along an oriented incidence side $e$, with the sign $+$ from dual to primal. Let $e_1,\ldots,e_4$ be the successive sides of a full incidence square with center $z$, starting with a dual-to-primal side. Since each pair of opposite sides gives two orthogonal projections of $F_\delta(z)$, we have
\begin{equation*}
 \sum_{j=1}^4 I_\delta(e_j)=\sqrt2\delta\bigl[(|F_\delta(e_1)|^2+|F_\delta(e_3)|^2)-(|F_\delta(e_2)|^2+|F_\delta(e_4)|^2)\bigr]=0.
\end{equation*}
On a boundary half-square, the reversed interface visits both incidence sides together with a fixed turn between them, so the two observable values have equal moduli. Assigning zero increment to the boundary diagonal gives zero circulation around the half-square.

Let $\partial_1 f(x):=f(x+\delta/2)-f(x-\delta/2)$ and $\partial_2 f(x):=f(x+\ii\delta/2)-f(x-\ii\delta/2)$. At any primal or dual vertex $x$ whose four surrounding incidence squares are full and share uncut sides, \cite[Lemma~3.2]{cs09} gives $(\partial_2-\ii \partial_1)F_\delta(x)=0$. For a medial vertex $z$ whose four corners satisfy this condition, we have
\begin{equation*}
 0=(\partial_2+\ii\partial_1)(\partial_2-\ii\partial_1)F_\delta(z)=\sum_{s\in\{1,-1,\ii,-\ii\}}F_\delta(z+\delta s)-4F_\delta(z).
\end{equation*}
Thus $F_\delta$ is harmonic outside a finite set on each translate in \eqref{eq:medial-lattice}. Since $F_\delta(z)\to0$ at infinity, Lemma~\ref{lem:kernel-exterior-decay} gives $F_\delta(z)=O(|z|^{-1})$ at fixed $\delta$ and $K_\delta$.

For $R\in\delta\N$ large enough, let $C_R$ be the positively oriented boundary of $\{x+\ii y:|x|+|y|\le R\}$, enclosing $K_\delta$. This is a large circuit of incidence edges on $\delta\Z^{2,\tssquare}$. Every edge $e$ of $C_R$ borders a square whose center $z\in\delta\Z^{2,\times}$ satisfies $|z|\asymp R$. The decay just proved and the fact that orthogonal projection does not increase the modulus give $|F_\delta(e)|\le|F_\delta(z)|\lesssim R^{-1}$. Consequently, we have 
\begin{equation*}
 \Bigl|\sum_{e\in C_R} I_\delta(e)\Bigr|
 \le \sum_{e\in C_R}|I_\delta(e)|
 \lesssim \frac{R}{\delta}\,\delta R^{-2}
 = R^{-1}.
\end{equation*}
Summing over the faces between $C_R$ and $C_{R'}$ gives $\sum_{e\in C_{R'}}I_\delta(e)=\sum_{e\in C_R}I_\delta(e)$ for $R'>R$. The bound above makes the common sum zero as $R'\to\infty$. Since $D_\delta$ is simply connected on $\widehat\C$, the planar domain has one homology generator, represented by $C_R$. With the cut boundary copies kept distinct, a closed edge walk $C$ of winding number $m$ around $K_\delta$ differs from $mC_R$ by a sum of retained face boundaries. Hence we have
\begin{equation*}
 \sum_{e\in C} I_\delta(e)=m\sum_{e\in C_R}I_\delta(e)=0.
\end{equation*}
Path sums therefore define $\mathfrak p_\delta$ up to an additive constant.

Let $x_R$ be the intersection of $C_R$ with a fixed outward lattice ray. The increments along the ray are absolutely summable, since a side at radius $R$ contributes $O(\delta R^{-2})$. Moreover, for every vertex $x$ of $C_R$ we have
\begin{equation*}
 |\mathfrak p_\delta(x)-\mathfrak p_\delta(x_R)|
 \le \sum_{e\in C_R}|I_\delta(e)|
 \lesssim R^{-1}.
\end{equation*}
Thus $\mathfrak p_\delta$ is bounded at infinity.

The zero diagonal increments make $\mathfrak p_\delta$ constant on each wired arc. At $b_\delta=[u_b,v_b]$ the interface visit is certain and its winding from $b_\delta$ to itself is zero. By \eqref{eq:kernel-observable}, we have
\begin{equation*}
 \mathfrak p_\delta(u_b)-\mathfrak p_\delta(v_b)
 =\sqrt2\delta\,|F_\delta(b_\delta)|^2=1.
\end{equation*}
Set the dual boundary value to $0$, so the primal boundary value is $1$, and extend these values to the auxiliary absorbing vertices of $X$ and $Y$. By \cite[Proposition~3.6(iii) and Lemma~3.14]{cs09}, $\mathfrak p_\delta$ is subharmonic for $X$ and superharmonic for $Y$. Each walk agrees with a recurrent square-lattice walk off a finite set and can reach an absorbing vertex from every interior vertex. Thus the absorption times $\tau$ are almost surely finite. By optional stopping and bounded convergence, we obtain
\begin{equation*}
 \mathfrak p_\delta(u)\le \E_u[\mathfrak p_\delta(X_\tau)]\le 1
 \quad\text{and}\quad
 \mathfrak p_\delta(v)\ge \E_v[\mathfrak p_\delta(Y_\tau)]\ge 0.
\end{equation*}
For adjacent primal and dual vertices $u,v$, \eqref{eq:kernel-primitive-increments} gives $\mathfrak p_\delta(u)\ge \mathfrak p_\delta(v)$, so $0\le\mathfrak p_\delta(v)\le\mathfrak p_\delta(u)\le1$.
\end{proof}

\subsubsection{Convergence of the observable}
\label{sec:kernel-observable-convergence}

Let $w:D\to\mathbb H$ be a conformal map with $w(a)=0$ and $w(b)=\infty$. Denote the primal-wired and dual-wired arcs of the prime-end boundary by $\Gamma$ and $\Gamma^*$, and write $\omega_D(z;\Gamma)$ for the harmonic measure of $\Gamma$ seen from $z$.

We extend the bounded-domain observable convergence in \cite[Theorem~4.3]{cs09} to $D_\delta$. Proposition~\ref{prop:kernel-primitive} supplies the bounded primitive, including the vanishing of its period around $K_\delta$.

\begin{proposition}
\label{prop:kernel-observable-convergence}
Suppose $(D_\delta;a_\delta,b_\delta)$ converges to $(D;a,b)$ in the sense of Definition~\ref{def:kernel-marked-convergence}. Then $\mathfrak p_\delta$ converges locally uniformly on the primal and dual vertices in $D\cap\C$ to $\mathfrak p:D\to[0,1]$, and the family $F_\delta$ is locally precompact on $\delta\Z^{2,\times}\cap D$. Every subsequential limit $F$ is holomorphic on $D\cap\C$ and satisfies 
\begin{equation}
 \mathfrak p(z)=\omega_D(z;\Gamma),\qquad F(z)^2=c\,\frac{w'(z)}{w(z)},\qquad z\in D\cap\C,
 \label{eq:kernel-F-limit}
\end{equation}
where $c=1/\pi$ if $w(\Gamma)=(-\infty,0)$ and $c=-1/\pi$ if $w(\Gamma)=(0,\infty)$. In particular, $F_\delta^2$ has the stated limit without passing to a subsequence, and $F$ is determined up to a common sign.
\end{proposition}

\begin{proof}
By Proposition~\ref{prop:kernel-primitive}, $0\le\mathfrak p_\delta\le1$. The interior estimates of \cite[Theorem~3.12]{cs09} apply in each disk compactly contained in $D\cap\C$. They give local precompactness and the bound $|F_\delta(z)|\lesssim\dist(z,\partial D_\delta)^{-1/2}$ when $\dist(z,\partial D_\delta)\ge C\delta$. On compact subsets, this bound and \eqref{eq:kernel-primitive-increments} give increments of order $\delta$, so $\mathfrak p_\delta$ is locally precompact and the primal and dual limits coincide. By \cite[Proposition~3.6(ii) and proof of Theorem~4.3]{cs09}, summing the increments in \eqref{eq:kernel-primitive-increments} along lattice paths approximating a segment $[z_1,z_2]$ in such a disk gives $\mathfrak p(z_2)-\mathfrak p(z_1)=\operatorname{Im}\int_{z_1}^{z_2}F(z)^2\,\dd z$ in the limit. Thus each subsequential limit satisfies
\begin{equation}
 F^2=2\ii\partial\mathfrak p\quad\text{on }D\cap\C,
 \label{eq:kernel-continuum-primitive}
\end{equation}
with $F$ holomorphic and $\mathfrak p$ harmonic.

To identify the boundary values of $\mathfrak p$, let $\omega_\delta(z;A;D_\delta)$ be the probability that the primal or dual walk is absorbed on $A$, and let $d_{D_\delta}(z,A)$ be the infimum of the radii of balls about $z$ in which the walk can reach $A$ before absorption elsewhere. Since $K_\delta$ is connected and $\diam K_\delta\ge d_0$, the annulus argument in \cite[proof of Proposition~2.11]{cs08}, stopped at radius $\min\{d_{D_\delta}(z,A),d_0/16\}$, gives, for some $\beta>0$,
\begin{equation}
 \omega_\delta(z;A;D_\delta)\lesssim \left(\frac{\dist(z,\partial D_\delta)+\delta}{\min\{d_{D_\delta}(z,A),d_0/16\}}\right)^\beta.
 \label{eq:kernel-beurling}
\end{equation}

Near a prime end in the interior of either wired arc, take $A$ to be the opposite arc of $D_\delta$. The optional stopping inequalities in the proof of Proposition~\ref{prop:kernel-primitive} give $\mathfrak p_\delta(u)\le\omega_\delta(u;A;D_\delta)$ when $A$ is primal wired and $1-\mathfrak p_\delta(v)\le\omega_\delta(v;A;D_\delta)$ when $A$ is dual wired. Marked convergence keeps $A$ at positive internal distance, so \eqref{eq:kernel-beurling} gives $\mathfrak p=1$ on $\Gamma$ and $\mathfrak p=0$ on $\Gamma^*$.

Finally, $0\le\mathfrak p\le1$, so $\zeta\mapsto\mathfrak p(1/\zeta)$ extends harmonically across $0$. Uniqueness on $D\subset\widehat\C$ gives $\mathfrak p=\omega_D(\cdot;\Gamma)$. In half-plane coordinates this is $\arg w/\pi$ if $w(\Gamma)=(-\infty,0)$ and $1-\arg w/\pi$ otherwise. Substitution in \eqref{eq:kernel-continuum-primitive} gives \eqref{eq:kernel-F-limit} for every subsequential limit.
\end{proof}

\subsubsection{Convergence of the unexplored interface}

Recall that $\mathbb D_{\mathrm{ext}}=\{z\in\widehat\C:|z|>1\}$, and that $d_{\mathrm{sph}}$ is the chordal metric defined before Proposition~\ref{prop:kernel-contacts}. In particular, $\infty$ is an interior point of both $\mathbb D_{\mathrm{ext}}$ and $D_\delta$.

In a bounded Dobrushin domain, the FK crossing estimate gives tightness and the fermionic observable identifies the limit as $\mathrm{SLE}_{16/3}$ \cite[Theorem~2]{cdhks}. We follow this proof on the original lattice. Figure~\ref{fig:kernel-interface-tightness}(d) reduces a crossing through $\infty$ to a bounded quadrilateral. Figure~\ref{fig:kernel-interface-domains} shows the domain on which we evaluate the observable after exploration.

\begin{proposition}
\label{prop:kernel-exterior-kernel}
For each marked exterior domain $(D_\delta;a_\delta,b_\delta)$ satisfying \eqref{eq:kernel-exterior-domains}, let $\gamma_\delta$ be the interface from $a_\delta$ to $b_\delta$ under $\phi_{D_\delta}^{a_\delta,b_\delta}$. 
Suppose $(D_\delta;a_\delta,b_\delta)$ converges to $(D;a,b)$ in the sense of Definition~\ref{def:kernel-marked-convergence}. Assume also that the normalized exterior maps $f_\delta:\mathbb D_{\mathrm{ext}}\to D_\delta$ and $f:\mathbb D_{\mathrm{ext}}\to D$ extend continuously to the boundary and that $f_\delta\to f$ uniformly on $\overline{\mathbb D_{\mathrm{ext}}}$ in the chordal metric. Then $\gamma_\delta$ converges in law to chordal $\mathrm{SLE}_{16/3}$ from $a$ to $b$ in $D$, for uniform convergence in the chordal metric after increasing reparametrization. 
\end{proposition}

\begin{proof}
Choose $w_\delta:D_\delta\to\mathbb H$ and $w:D\to\mathbb H$ sending the marked ends to $0,\infty$. Normalizing $w_\delta\circ f_\delta$ and $w\circ f$ at a common third boundary point gives $w_\delta^{-1}\to w^{-1}$ uniformly on $\overline{\mathbb H}$ in the chordal metric. 

When $D_\delta$ is obtained by exploring a configuration under the full-plane law $\phi_\delta$ in \eqref{e.phi_delta}, the law $\phi_{D_\delta}^{a_\delta,b_\delta}$ is the conditional law of the unexplored edges given the exploration (Lemma~\ref{lem:kernel-DLR}). Write $\widetilde\gamma_\delta=w_\delta(\gamma_\delta)$ for the image of the interface in $\mathbb H$. Since the last passage of $\gamma_\delta$ meets $b_\delta$ normally, $\widetilde\gamma_\delta$ reaches unbounded height and has infinite capacity. Parametrize it so that the hull of $\widetilde\gamma_\delta[0,t]$ has half-plane capacity $2t$, and let $W^\delta$ be its Loewner driving function.

\smallskip
\emph{Step 1. Tightness.}
Starting from $D_\delta^{(0)}=D_\delta$ and $a_0=a_\delta$, use the exploration of Section~\ref{sec:kernel-exploration} with target $b_\delta$. After $j$ passages, $\mathcal F_j$ records the exploration and $D_\delta^{(j)}$ is the component facing $b_\delta$ with tip $a_j$ (Figure~\ref{fig:kernel-interface-tightness}(a,b)). Let $Q\subset D_\delta^{(j)}$ be an avoidable quadrilateral of modulus $L$, as in panel~(c). Thus the tip can reach $b_\delta$ along a path avoiding $Q$. In rectangle coordinates $(0,L)\times(0,1)$ the horizontal sides $S_1,S_3$ lie on $\partial D_\delta^{(j)}$. Let $C_Q$ be the event that a subarc of the remaining interface crosses $Q$ between the vertical sides $S_0,S_2$. The red arrow in panel~(c) shows such a subarc, starting at the dot on $S_2$.

\begin{figure}[htbp]
\centering
\ifcompiletikz%
\begin{tikzpicture}[x=.90cm,y=.85cm,font=\footnotesize,line cap=round,line join=round]
\definecolor{primal}{RGB}{0,90,153}
\definecolor{dual}{RGB}{187,86,0}
\definecolor{crossing}{RGB}{168,44,57}
\definecolor{blocker}{RGB}{0,111,73}
\definecolor{quad}{RGB}{217,210,241}
\tikzset{cut/.style={black!72,dash pattern=on 2pt off 1.5pt},bank/.style={line width=1pt},lbl/.style={inner sep=.6pt},target/.style={circle,fill=black,inner sep=1.2pt}}
\begin{scope}[shift={(0.0,0)}]
\node at (3.32,4.67) {\textup{(a)} The exploration in $D_\delta$};
\fill[blue!3] (-.06,-.48) rectangle (6.73,4.32);
\fill[black!17] (3.150,2.900) arc (90:250:1) .. controls (3.22,.75) and (4.15,1.04) .. (4.20,1.80) .. controls (4.28,2.27) and (3.86,2.24) .. (3.75,2.54) .. controls (3.58,2.92) and (3.36,2.94) .. (3.150,2.900) -- cycle;
\draw[primal,bank] (3.150,2.900) arc (90:250:1) .. controls (3.22,.75) and (4.15,1.04) .. (4.20,1.80);
\draw[dual,bank] (4.20,1.80) .. controls (4.28,2.27) and (3.86,2.24) .. (3.75,2.54) .. controls (3.58,2.92) and (3.36,2.94) .. (3.150,2.900);
\draw[black,line width=.55pt] (3.150,2.900) .. controls (3.57,3.71) and (4.95,3.86) .. (5.58,3.06) .. controls (6.41,2.00) and (5.79,.39) .. (4.94,.59) .. controls (4.69,.63) and (4.61,.78) .. (4.49,.96);
\node[target] at (3.150,2.900) {};
\node[target] at (4.20,1.80) {};
\fill[violet] (4.49,.96) circle (1.7pt);
\node[above left,lbl] at (3.14,2.97) {$a_\delta$};
\node[left,lbl] at (4.13,1.79) {$b_\delta$};
\node[below,lbl,text=violet] at (4.49,.94) {$a_j$};
\node at (3.15,1.72) {$K_\delta$};
\draw[black!65,densely dotted,-{Stealth[length=1.3mm]}] (4.49,.96) .. controls (4.96,1.19) and (4.78,1.78) .. (4.20,1.80);
\node at (1.20,2.5) {$D_\delta$};
\node at (4.89,2.74) {$\gamma_\delta$};
\draw[->,black!60] (5.03,2.88)--(5.23,3.37);
\node at (.45,3.91) {$\infty$};
\end{scope}
\begin{scope}[shift={(7.05,0)}]
\node at (3.32,4.67) {\textup{(b)} The remaining domain $D_\delta^{(j)}$};
\fill[green!5] (-.06,-.48) rectangle (6.73,4.32);
\fill[black!17] (3.150,2.900) arc (90:250:1) .. controls (3.22,.75) and (4.15,1.04) .. (4.20,1.80) .. controls (4.28,2.27) and (3.86,2.24) .. (3.75,2.54) .. controls (3.58,2.92) and (3.36,2.94) .. (3.150,2.900) -- cycle;
\draw[primal,bank] (3.150,2.900) arc (90:250:1) .. controls (3.22,.75) and (4.15,1.04) .. (4.20,1.80);
\draw[dual,bank] (4.20,1.80) .. controls (4.28,2.27) and (3.86,2.24) .. (3.75,2.54) .. controls (3.58,2.92) and (3.36,2.94) .. (3.150,2.900);
\draw[primal,line width=3.1pt] (3.150,2.900) .. controls (3.57,3.71) and (4.95,3.86) .. (5.58,3.06) .. controls (6.41,2.00) and (5.79,.39) .. (4.94,.59) .. controls (4.69,.63) and (4.61,.78) .. (4.49,.96);
\begin{scope}
\clip (3.150,2.900) .. controls (3.57,3.71) and (4.95,3.86) .. (5.58,3.06) .. controls (6.41,2.00) and (5.79,.39) .. (4.94,.59) .. controls (4.69,.63) and (4.61,.78) .. (4.49,.96) -- (4.20,1.80) -- (3.75,2.54) -- (3.150,2.900) -- cycle;
\draw[dual,line width=3.1pt] (3.150,2.900) .. controls (3.57,3.71) and (4.95,3.86) .. (5.58,3.06) .. controls (6.41,2.00) and (5.79,.39) .. (4.94,.59) .. controls (4.69,.63) and (4.61,.78) .. (4.49,.96);
\end{scope}
\draw[black,line width=.55pt] (3.150,2.900) .. controls (3.57,3.71) and (4.95,3.86) .. (5.58,3.06) .. controls (6.41,2.00) and (5.79,.39) .. (4.94,.59) .. controls (4.69,.63) and (4.61,.78) .. (4.49,.96);
\node[target] at (3.150,2.900) {};
\node[target] at (4.20,1.80) {};
\fill[violet] (4.49,.96) circle (1.7pt);
\node[above left,lbl] at (3.14,2.97) {$a_\delta$};
\node[left,lbl] at (4.13,1.79) {$b_\delta$};
\node[below,lbl,text=violet] at (4.49,.94) {$a_j$};
\node at (3.15,1.72) {$K_\delta$};
\node at (1.23,2.5) {$D_\delta^{(j)}$};
\node at (5.06,2.12) {$D_\delta^{(j)}$};
\draw[->,black!65] (3.58,.39)..controls(3.92,.38)and(4.19,.73)..(4.28,1.01);
\node[anchor=east] at (3.57,.39) {open passage};
\node at (.45,3.91) {$\infty$};
\end{scope}
\begin{scope}[shift={(0,-5.72)}]
\begin{scope}[shift={(0.0,0)}]
\node at (3.32,4.67) {\textup{(c)} The crossing event $C_Q$};
\fill[green!5] (-.06,-.48) rectangle (6.73,4.32);
\fill[quad] (2.284,2.400) .. controls (1.834,2.500) and (1.830,2.275) .. (1.830,1.900) .. controls (1.830,1.525) and (1.834,1.300) .. (2.284,1.400) arc (210:235:1) .. controls (2.126,0.981) and (0.320,1.286) .. (0.320,1.900) .. controls (0.320,2.514) and (2.126,2.819) .. (2.576,2.719) arc (125:150:1) -- cycle;
\fill[black!17] (3.150,2.900) arc (90:250:1) .. controls (3.22,.75) and (4.15,1.04) .. (4.20,1.80) .. controls (4.28,2.27) and (3.86,2.24) .. (3.75,2.54) .. controls (3.58,2.92) and (3.36,2.94) .. (3.150,2.900) -- cycle;
\draw[primal,bank] (3.150,2.900) arc (90:250:1) .. controls (3.22,.75) and (4.15,1.04) .. (4.20,1.80);
\draw[dual,bank] (4.20,1.80) .. controls (4.28,2.27) and (3.86,2.24) .. (3.75,2.54) .. controls (3.58,2.92) and (3.36,2.94) .. (3.150,2.900);
\draw[primal,line width=3.1pt] (3.150,2.900) .. controls (3.57,3.71) and (4.95,3.86) .. (5.58,3.06) .. controls (6.41,2.00) and (5.79,.39) .. (4.94,.59) .. controls (4.69,.63) and (4.61,.78) .. (4.49,.96);
\begin{scope}
\clip (3.150,2.900) .. controls (3.57,3.71) and (4.95,3.86) .. (5.58,3.06) .. controls (6.41,2.00) and (5.79,.39) .. (4.94,.59) .. controls (4.69,.63) and (4.61,.78) .. (4.49,.96) -- (4.20,1.80) -- (3.75,2.54) -- (3.150,2.900) -- cycle;
\draw[dual,line width=3.1pt] (3.150,2.900) .. controls (3.57,3.71) and (4.95,3.86) .. (5.58,3.06) .. controls (6.41,2.00) and (5.79,.39) .. (4.94,.59) .. controls (4.69,.63) and (4.61,.78) .. (4.49,.96);
\end{scope}
\draw[black,line width=.55pt] (3.150,2.900) .. controls (3.57,3.71) and (4.95,3.86) .. (5.58,3.06) .. controls (6.41,2.00) and (5.79,.39) .. (4.94,.59) .. controls (4.69,.63) and (4.61,.78) .. (4.49,.96);
\node[target] at (3.150,2.900) {};
\node[target] at (4.20,1.80) {};
\fill[violet] (4.49,.96) circle (1.7pt);
\node[above left,lbl] at (3.14,2.97) {$a_\delta$};
\node[left,lbl] at (4.13,1.79) {$b_\delta$};
\node[below,lbl,text=violet] at (4.49,.94) {$a_j$};
\node at (3.15,1.72) {$K_\delta$};
\draw[cut] (2.284,2.400) .. controls (1.834,2.500) and (1.830,2.275) .. (1.830,1.900) .. controls (1.830,1.525) and (1.834,1.300) .. (2.284,1.400);
\draw[cut] (2.576,2.719) .. controls (2.126,2.819) and (0.320,2.514) .. (0.320,1.900) .. controls (0.320,1.286) and (2.126,0.981) .. (2.576,1.081);
\node[lbl] at (2.55,1.92) {$S_0$};
\draw[black!52,thin] (2.34,1.92)--(1.86,1.90);
\node[text=primal,lbl] at (2.87,2.42) {$S_3$};
\draw[primal,thin] (2.70,2.44)--(2.419,2.582);
\node[text=primal,lbl] at (2.87,1.39) {$S_1$};
\draw[primal,thin] (2.70,1.36)--(2.419,1.218);
\node at (.40,3.93) {$\infty$};
\draw[blocker,line width=1.4pt] (2.395,2.556) .. controls (1.945,2.656) and (1.040,2.392) .. (1.040,1.900) .. controls (1.040,1.408) and (1.945,1.144) .. (2.395,1.244);
\draw[crossing,dash pattern=on 2.4pt off 1.3pt,line width=1.1pt,-{Stealth[length=1.55mm]}] (.32,1.90) .. controls (.77,1.72) and (1.44,2.09) .. (1.83,1.90);
\filldraw[fill=crossing,draw=white,line width=.35pt] (.32,1.90) circle (2.1pt);
\node[above,lbl] at (.64,2.02) {$Q$};
\node[below,lbl] at (.32,1.73) {$S_2$};
\draw[black!65,densely dotted,-{Stealth[length=1.3mm]}] (4.49,.96) .. controls (4.96,1.19) and (4.78,1.78) .. (4.20,1.80);
\end{scope}
\begin{scope}[shift={(7.05,0)}]
\node at (3.32,4.67) {\textup{(d)} A bounded strip $Q'$ when $\infty\in Q$};
\fill[green!5] (-.06,-.48) rectangle (6.73,4.32);
\path[fill=quad,even odd rule] (-.06,-.48) rectangle (6.73,4.32) (2.284,2.400) .. controls (1.834,2.500) and (1.830,2.275) .. (1.830,1.900) .. controls (1.830,1.525) and (1.834,1.300) .. (2.284,1.400) arc (210:235:1) .. controls (2.0,.65) and (3.25,-.30) .. (4.31,-.30) .. controls (5.42,-.30) and (6.48,.42) .. (6.48,2.14) .. controls (6.48,3.48) and (5.25,4.10) .. (3.8,4.10) .. controls (2.10,4.1) and (2.0,3.23) .. (2.576,2.719) arc (125:150:1) -- cycle;
\fill[blocker!25] (2.331,2.474) .. controls (1.881,2.574) and (1.550,2.330) .. (1.550,1.900) .. controls (1.550,1.470) and (1.881,1.226) .. (2.331,1.326) arc (215:228:1) .. controls (2.031,1.057) and (0.670,1.343) .. (0.670,1.900) .. controls (0.670,2.457) and (2.031,2.743) .. (2.481,2.643) arc (132:145:1) -- cycle;
\fill[black!17] (3.150,2.900) arc (90:250:1) .. controls (3.22,.75) and (4.15,1.04) .. (4.20,1.80) .. controls (4.28,2.27) and (3.86,2.24) .. (3.75,2.54) .. controls (3.58,2.92) and (3.36,2.94) .. (3.150,2.900) -- cycle;
\draw[primal,bank] (3.150,2.900) arc (90:250:1) .. controls (3.22,.75) and (4.15,1.04) .. (4.20,1.80);
\draw[dual,bank] (4.20,1.80) .. controls (4.28,2.27) and (3.86,2.24) .. (3.75,2.54) .. controls (3.58,2.92) and (3.36,2.94) .. (3.150,2.900);
\draw[primal,line width=3.1pt] (3.150,2.900) .. controls (3.57,3.71) and (4.95,3.86) .. (5.58,3.06) .. controls (6.41,2.00) and (5.79,.39) .. (4.94,.59) .. controls (4.69,.63) and (4.61,.78) .. (4.49,.96);
\begin{scope}
\clip (3.150,2.900) .. controls (3.57,3.71) and (4.95,3.86) .. (5.58,3.06) .. controls (6.41,2.00) and (5.79,.39) .. (4.94,.59) .. controls (4.69,.63) and (4.61,.78) .. (4.49,.96) -- (4.20,1.80) -- (3.75,2.54) -- (3.150,2.900) -- cycle;
\draw[dual,line width=3.1pt] (3.150,2.900) .. controls (3.57,3.71) and (4.95,3.86) .. (5.58,3.06) .. controls (6.41,2.00) and (5.79,.39) .. (4.94,.59) .. controls (4.69,.63) and (4.61,.78) .. (4.49,.96);
\end{scope}
\draw[black,line width=.55pt] (3.150,2.900) .. controls (3.57,3.71) and (4.95,3.86) .. (5.58,3.06) .. controls (6.41,2.00) and (5.79,.39) .. (4.94,.59) .. controls (4.69,.63) and (4.61,.78) .. (4.49,.96);
\node[target] at (3.150,2.900) {};
\node[target] at (4.20,1.80) {};
\fill[violet] (4.49,.96) circle (1.7pt);
\node[above left,lbl] at (3.14,2.97) {$a_\delta$};
\node[left,lbl] at (4.13,1.79) {$b_\delta$};
\node[below,lbl,text=violet] at (4.49,.94) {$a_j$};
\node at (3.15,1.72) {$K_\delta$};
\draw[cut] (2.284,2.400) .. controls (1.834,2.500) and (1.830,2.275) .. (1.830,1.900) .. controls (1.830,1.525) and (1.834,1.300) .. (2.284,1.400);
\draw[cut] (2.576,2.719) .. controls (2.0,3.23) and (2.10,4.1) .. (3.8,4.10) .. controls (5.25,4.10) and (6.48,3.48) .. (6.48,2.14) .. controls (6.48,.42) and (5.42,-.30) .. (4.31,-.30) .. controls (3.25,-.30) and (2.0,.65) .. (2.576,1.081);
\node[lbl] at (2.55,1.92) {$S_0$};
\draw[black!52,thin] (2.34,1.92)--(1.86,1.90);
\node[text=primal,lbl] at (2.87,2.42) {$S_3$};
\draw[primal,thin] (2.70,2.44)--(2.419,2.582);
\node[text=primal,lbl] at (2.87,1.39) {$S_1$};
\draw[primal,thin] (2.70,1.36)--(2.419,1.218);
\node at (.40,3.93) {$\infty$};
\draw[blocker] (2.331,2.474) .. controls (1.881,2.574) and (1.550,2.330) .. (1.550,1.900) .. controls (1.550,1.470) and (1.881,1.226) .. (2.331,1.326);
\draw[blocker] (2.481,2.643) .. controls (2.031,2.743) and (0.670,2.457) .. (0.670,1.900) .. controls (0.670,1.343) and (2.031,1.057) .. (2.481,1.157);
\node at (1.11,1.89) {$Q'$};
\node at (.65,3.12) {$Q$};
\node[anchor=east,lbl] at (6.43,2.16) {$S_2$};
\end{scope}
\end{scope}
\end{tikzpicture}%
\else%
\tikzplaceholder{354.4049pt}{272.02725pt}%
\fi
\caption{\textup{(a)} The explored part of $\gamma_\delta$ is black. \textup{(b)} Blue and orange mark the primal-wired and dual-wired boundary arcs of $D_\delta^{(j)}$. \textup{(c)} The dotted route avoids $Q$. The red dot marks entry on $S_2$ for the crossing to $S_0$. A green open path from $S_1$ to $S_3$ would block it. \textup{(d)} Every lengthwise crossing of this unbounded $Q$ traverses the green strip $Q'$.}
\label{fig:kernel-interface-tightness}
\label{fig:kernel-domain-selection}
\end{figure}
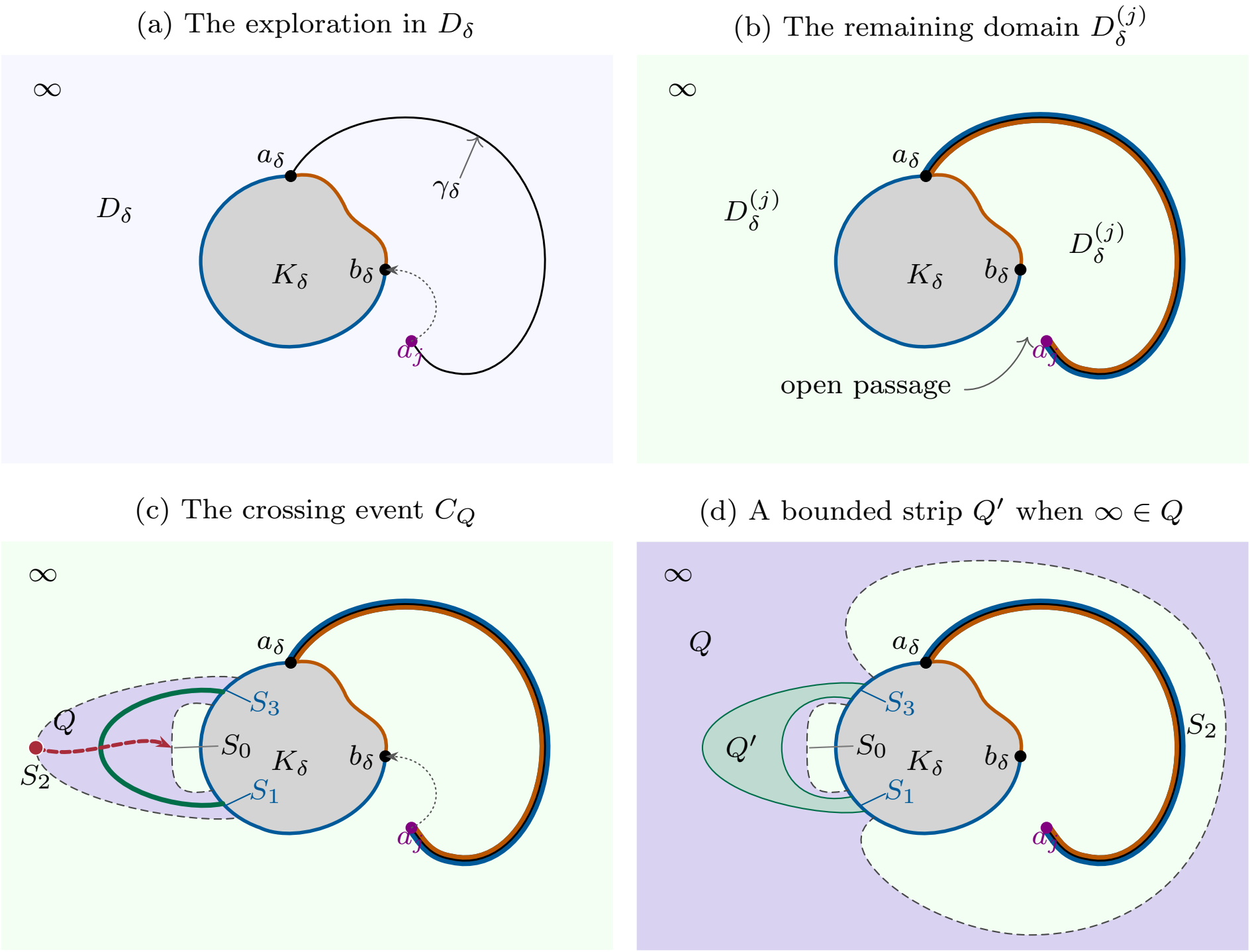

For bounded $\overline Q$, the FK crossing estimate of \cite[Section~2]{cdhks}, uniform in the boundary conditions by \cite[Theorem~1.1]{CDH}, gives constants $L_0,\eta>0$ such that
\begin{equation*}
 L\ge L_0\quad\Longrightarrow\quad \phi_{D_\delta}^{a_\delta,b_\delta}(C_Q\mid\mathcal F_j)\le 1-\eta.
\end{equation*}

If $\infty\in\overline Q$, take two vertical strips of width $L/4$ with disjoint closures in rectangle coordinates. At least one has bounded image $Q'$, since $\infty\notin\partial D_\delta^{(j)}$. Every lengthwise crossing of $Q$ crosses $Q'$, so the bound holds for $L\ge4L_0$ (Figure~\ref{fig:kernel-interface-tightness}(d)).

It suffices to check completed passages by the FK domain Markov property, as in the proof of \cite[Proposition~4.3]{KScurves}. The bound $1-\eta$ gives Condition~C2 by \cite[Corollary~2.7]{KScurves}, hence G2 by \cite[Proposition~2.6]{KScurves}. By \cite[Theorem~1.5]{KScurves}, the curves are tight modulo reparametrization. Let $\widetilde\gamma$ be a subsequential limit with Loewner driving function $W$, parametrized by the same capacity convention. By \cite[Corollary~1.7]{KScurves} and the Skorokhod representation theorem, we may couple the subsequence so that $(\widetilde\gamma_\delta,W^\delta)\to(\widetilde\gamma,W)$ almost surely, uniformly on compact time intervals and in the chordal metric for the curves.

\smallskip
\emph{Step 2. The slit domain.}
See Figure~\ref{fig:kernel-interface-domains}.
Let $g_t^\delta$ and $g_t$ be the Loewner maps for $\widetilde\gamma_\delta[0,t]$ and $\widetilde\gamma[0,t]$. For $t>0$, let $j_\delta(t)$ be the index of the first passage completed at or after $t$, with completion time $t_\delta$, and set $j_\delta(0)=0$. The marked lattice domain $(D_\delta^{(j_\delta(t))};a_{j_\delta(t)},b_\delta)$ has the same limit in the sense of Definition~\ref{def:kernel-marked-convergence} as the slit domain obtained by removing the explored trace and keeping the component facing $b_\delta$.\footnote{In Figure~\ref{fig:kernel-interface-domains}(c) the domains exhaust $\mathbb H$ on compact sets by \eqref{eq:kernel-triangle-distance} and interior convergence of the slit maps. Each deleted cell meets the explored curve, whose $w_\delta$-image stays uniformly bounded up to $t_\delta$ by Step~1. The cell images have uniformly vanishing chordal diameter since $w_\delta^{-1}\to w^{-1}$ uniformly and no boundary interval of $w^{-1}$ is constant. Thus $t_\delta\to t$ by Step~1, since the capacity parametrization of $\widetilde\gamma$ has no constant intervals. They therefore stay away from $\infty$, also in slit coordinates since the inverse slit maps are $z+O(1/z)$ uniformly near $\infty$. For small $r>0$ the continuation stays in $B(W_t,r)$ for a short fixed capacity interval by Step~1 and the Loewner height bound. Positive capacity gives an interior point of the limiting segment there. By interior convergence the marked tip can thus be joined to $W_t+\ii r/2$ inside this disk. A crosscut on $\partial B(W_t,2r)$ separates both from a fixed interior base point. Its far side has diameter $O(\sqrt r)$ in normalized disk coordinates by \cite[Proposition~6.1]{BinderRojasYampolsky2014}. Let $r\to0$.} Thus, on the component facing $b$ of $D\setminus w^{-1}(\widetilde\gamma[0,t])$, the limiting map taking the tip to $0$ and the target to $\infty$ is
\begin{equation*}
 z\longmapsto g_t(w(z))-W_t.
\end{equation*}

\begin{figure}[htbp]
\centering
\ifcompiletikz%
\begin{tikzpicture}[x=1cm,y=1cm,font=\footnotesize,line cap=round,line join=round,
  explored/.style={draw=red!58!black,line width=1pt},
  future/.style={draw=green!43!black,line width=1pt,-{Stealth[length=1.45mm]}},
  bank/.style={draw=black!58,fill=black!19,line width=.4pt},
  slittip/.style={circle,fill=violet!85!black,draw=white,line width=.3pt,inner sep=1.5pt},
  lab/.style={inner sep=1pt}]
% Three views of the same stopped interface. The width of the removed cells is exaggerated.
\begin{scope}
\node at (1.73,2.99) {\textup{(a)} $D_\delta^{(j_\delta(t))}$};
\fill[blue!3] (0,.10) rectangle (3.46,2.72);
\path[bank] (1.57,1.50) .. controls (1.40,1.60) and (1.23,1.91) .. (.97,2.03)
  -- (.71,2.13)--(.76,2.36)--(1.07,2.26) .. controls (1.36,2.09) and (1.51,1.74) .. (1.72,1.65)--cycle;
\filldraw[fill=black!35,draw=black!67,line width=.55pt] (2.18,1.12) circle (.77);
\draw[black!45,thin] (1.42,1.70)--(1.54,1.78)--(1.21,1.88)--(1.31,2.08)--(.97,2.03)--(1.07,2.26)--(.71,2.13);
\draw[explored] (1.60,1.63) .. controls (1.39,1.77) and (1.27,2.11) .. (.735,2.245);
\draw[future] (.735,2.245) .. controls (.62,2.28) and (.43,2.33) .. (.32,2.48);
\node[slittip] at (.735,2.245) {};
\node[lab,below left] at (1.61,1.65) {$a_\delta$};
\fill (2.42,.39) circle (1.2pt);
\node[lab,right] at (2.48,.38) {$b_\delta$};
\node at (2.18,1.13) {$K_\delta$};
\end{scope}
\begin{scope}[shift={(4.35,0)}]
\node at (1.73,2.99) {\textup{(b)} $w_\delta(D_\delta^{(j_\delta(t))})$};
\fill[blue!3] (0,.30) rectangle (3.46,2.72);
\draw[black!75] (0,.30)--(3.46,.30);
\path[bank] (1.29,.30)--(1.32,.76)--(1.28,1.12)--(1.35,1.52)--(1.31,1.89)
  --(1.73,1.89)--(1.72,1.48)--(1.78,1.09)--(1.70,.71)--(1.74,.30)--cycle;
\draw[black!45,thin] (1.29,.30)--(1.70,.71)--(1.32,.76)--(1.78,1.09)--(1.28,1.12)
  --(1.72,1.48)--(1.35,1.52)--(1.73,1.89);
\draw[explored] (1.52,.30)--(1.52,1.89);
\draw[future] (1.52,1.89) .. controls (1.52,2.07) and (1.49,2.30) .. (1.57,2.45);
\node[slittip] at (1.52,1.89) {};
\node[lab,below] at (1.52,.26) {$0$};
\node[lab] at (2.81,1.32) {$\mathbb H$};
\end{scope}
\begin{scope}[shift={(8.70,0)}]
\node at (1.73,2.99) {\textup{(c)} $g^\delta_{t_\delta}(w_\delta(D_\delta^{(j_\delta(t))}))$};
\fill[blue!3] (0,.30) rectangle (3.46,2.72);
\draw[black!75] (0,.30)--(3.46,.30);
\path[bank] (.32,.30) .. controls (.49,.66) and (.66,.95) .. (.99,1.00)
  .. controls (1.35,1.06) and (1.56,.58) .. (1.73,.30)--cycle;
\path[bank] (1.73,.30) .. controls (1.92,.63) and (2.12,1.05) .. (2.46,1.00)
  .. controls (2.80,.95) and (2.96,.65) .. (3.14,.30)--cycle;
\draw[explored] (.40,.30)--(3.06,.30);
\draw[future] (1.73,.30) .. controls (1.72,.73) and (1.65,1.15) .. (1.83,1.59);
\node[slittip] at (1.73,.30) {};
\node[lab,below] at (1.73,.24) {$W^\delta_{t_\delta}$};
\end{scope}
\draw[black!65,-{Stealth[length=1.3mm]}] (3.56,1.38)--(4.25,1.38) node[midway,above,lab] {$w_\delta$};
\draw[black!65,-{Stealth[length=1.3mm]}] (7.91,1.38)--(8.60,1.38) node[midway,above,lab] {$g^\delta_{t_\delta}$};
\end{tikzpicture}%
\else%
\tikzplaceholder{346.18544pt}{100.71483pt}%
\fi
\caption{The discrete slit domain in three coordinates. The purple point is the current tip and green shows the continuation. The target $b_\delta$ is at $\infty$ in \textup{(b,c)}. In \textup{(a,b)} the light gray triangles follow the explored red curve. In \textup{(c)} the Loewner map sends the two sides of that curve to the red interval. The gray regions show the images of the deleted triangles, with their widths exaggerated.}
\label{fig:kernel-interface-domains}
\end{figure}
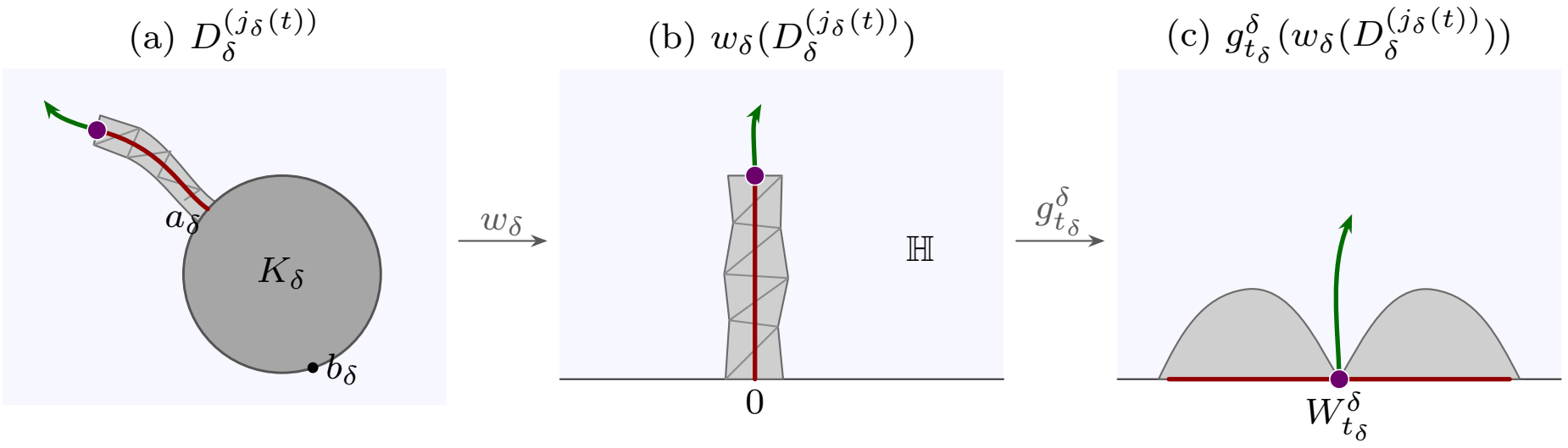

\smallskip
\emph{Step 3. Identification of the limit.}
For an unvisited incidence side $e$ in $D_\delta^{(j)}$, write $F_\delta^{(j)}(e)$ for \eqref{eq:kernel-observable} in $(D_\delta^{(j)};a_j,b_\delta)$. By Lemma~\ref{lem:kernel-DLR}, $F_\delta^{(j)}(e)$ is the conditional expectation given $\mathcal F_j$ of the original weighted visit to $e$, as in \cite[Lemma~6.6]{DuminilSmirnov2012}. At a medial vertex $z_\delta$ with its full square still in $D_\delta^{(j)}$, the two opposite sides $e_1,e_3$ give orthogonal projections, so $F_\delta^{(j)}(z_\delta)=F_\delta^{(j)}(e_1)+F_\delta^{(j)}(e_3)$. The sum of the two conditional expectations is a martingale in $j$ and agrees with the medial observable as long as the square remains in $D_\delta^{(j)}$.

Fix $T<\infty$ and take $\xi\in\mathbb H$ with $\operatorname{Im}\xi>2\sqrt T+1$ and $z=w^{-1}(\xi)\in\C$. By local uniform convergence of $w_\delta$ to $w$, we can choose $\eps>0$ such that $\overline{B_{2\eps}(z)}\subset D\cap\C$ and $\operatorname{Im}w_\delta>2\sqrt T$ on $B_{2\eps}(z)$ for small $\delta$. Each triangle explored by passage $j_\delta(t)$ for $t\le T$ has diameter at most $\delta$ and an entering point on $w_\delta^{-1}(\widetilde\gamma_\delta[0,t])$. By \cite[Lemma~1]{LalleyLawlerNarayanan2009}, this trace in half-plane coordinates has height at most $2\sqrt t$. Hence no explored triangle meets $B_\eps(z)$. For medial vertices $z_\delta\to z$, the interior estimate of \cite[Theorem~3.12]{cs09} gives
\begin{equation*}
 |F_\delta^{(j_\delta(t))}(z_\delta)|\lesssim\eps^{-1/2}
\end{equation*}
uniformly in $0\le t\le T$ and small $\delta$ whenever $z_\delta\in D_\delta^{(j_\delta(t))}$. If the square has been cut off from $b_\delta$, both conditional expectations vanish because its sides are unvisited and the continuation stays in $D_\delta^{(j_\delta(t))}$.

By local precompactness, take a joint subsequential limit of $(\widetilde\gamma_\delta,W^\delta)$ and the observable fields at all rational $t\in[0,T]$. Write $M_t(\xi)$ for the limit of $F_\delta^{(j_\delta(t))}(z_\delta)/F_\delta(z_\delta)$, using the conditional expectations on squares cut off from $b_\delta$. By \eqref{eq:kernel-F-limit}, $|F_\delta(z_\delta)|$ stays bounded away from zero. Optional sampling at $j_\delta(s)$ and $j_\delta(t)$ and the uniform bound give
\begin{equation*}
 \E[M_t(\xi)-M_s(\xi)\mid\sigma(\widetilde\gamma[0,s])]=0
\end{equation*}
for rational $0\le s\le t\le T$, by testing against bounded continuous functions of the curve up to $s$.

Use \eqref{eq:kernel-F-limit} with $w$ for the initial domain and $g_t\circ w-W_t$ for the limit in Step~2. For the remaining lattice domains, the connected complement contains $K_\delta$, so the argument for \eqref{eq:kernel-beurling} applies. In a bounded component the primitive and its bounds follow from \cite[Proposition~3.6 and Remark~4.2]{cs09}. The two maps send the primal-wired arcs to the same half-line, so \eqref{eq:kernel-F-limit} and the chain rule give
\begin{equation*}
 M_t(\xi)^2=\lim_{\delta\to0}\frac{F_\delta^{(j_\delta(t))}(z_\delta)^2}{F_\delta(z_\delta)^2}=\frac{\xi g_t'(\xi)}{g_t(\xi)-W_t}.
\end{equation*}
By holomorphicity, $M_t$ agrees up to a common sign with the square root normalized to $1$ at infinity. The Loewner equation bounds the modulus of this root at $\xi=\ii n$ by $n/\sqrt{n^2-4T}$ for $n>2\sqrt T+1$. Since $\E M_t(\ii n)=1$ and the root tends to $1$, bounded convergence fixes the sign to be positive almost surely. The square root is adapted to $\widetilde\gamma$ and continuous in time, so bounded convergence extends the martingale identities from rational times to all times.

After stopping when $|W_t|$ reaches a fixed level, the coefficients of $1/\xi$ and $1/\xi^2$ give the martingale identities for $W_t$ and $W_t^2-\tfrac{16}{3}t$, as in \cite[proof of Proposition~6.7]{DuminilSmirnov2012}. Thus $W=\sqrt{16/3}\,B$ for a standard Brownian motion $B$, and $\widetilde\gamma$ is chordal $\mathrm{SLE}_{16/3}$ in $\mathbb H$. Uniform convergence of $w_\delta^{-1}$ carries this limit back to $D$.
\end{proof}

\subsection{The loop measure and the polarization covariance}
\label{sec:kernel-assembly}

Let $\mu_0^1$ be Zhan's rooted $\mathrm{SLE}_{16/3}$ loop measure at $0$. By \cite[Theorem~4.1(ii), (vii)]{zhan}, a measure on nonconstant oriented loops rooted at $0$ with finite mass on $\{\diam\gamma>R\}$ for every $R>0$ is a multiple of $\mu_0^1$ if it has the following property. At any stopping time after departure and before return to $0$, given the explored curve, the remainder is chordal $\mathrm{SLE}_{16/3}$ from the tip to $0$ in the complementary component with these two marked prime ends. By \cite[Theorem~4.1(v), (vi)]{zhan}, for $S_a(z):=az$ with $a\in\C\setminus\{0\}$, we have
\begin{equation}
 (S_a)_*\mu_0^1=|a|^{1/3}\mu_0^1\qquad\text{and}\qquad\mu_0^1(\diam\gamma>R)=CR^{-1/3},\qquad R>0,
 \label{eq:kernel-SLE-scaling}
\end{equation}
for some $C>0$.

\begin{proposition}
\label{prop:kernel-T}
For every compact $K\subset\R^2$ and $r>0$, we have
\begin{equation}
 \lim_{\delta\to0}\sup_{\substack{x,y\in K\\|x-y|\ge r}}\left|\E_{\delta}[\Phi_\delta(x)\Phi_\delta(y)]-\frac12|x-y|^{-1/3}\right|=0.
 \label{eq:T}
\end{equation}
\end{proposition}

\begin{proof}
\smallskip
\emph{Step 1. Limit of the rooted loop measures.}
Let $\nu$ be a subsequential limit of $\nu_\delta$ after diameter cutoffs, as in the paragraph following \eqref{eq:kernel-bounded-component}. By \eqref{eq:kernel-loop-measures}, a continuous diameter cutoff equal to one on $[1,\infty)$ has integral at least $\nu_\delta(\diam>1)=1$ against $\nu_\delta$. Its integral against $\nu$ is therefore at least one.

Fix $r$ satisfying \eqref{eq:kernel-regular-radius} with $\nu(M>r)>0$. Let $\alpha_\delta,\beta_\delta$ be the two parts of $\gamma_\delta$ at $\tau_r^\delta$ and let $\alpha,\beta$ be the two parts of $\gamma$ at $\tau_r$. Put $A_{\delta,r}:=\{\tau_r^\delta<\tau_{\rm end}^\delta,\ \infty\in D_\delta^{(\tau_r^\delta)}\}$. By \eqref{eq:kernel-exit-measures}, $\nu_\delta|_{A_{\delta,r}}$ converges weakly to $\nu|_{\{M>r\}}$. The hitting-time comparison preceding \eqref{eq:kernel-exit-measures}, applied to the whole curves, also gives joint convergence of the two parts under these finite measures.

For bounded continuous functions $G,H$ on curves, Lemma~\ref{lem:kernel-DLR} gives
\begin{equation}
 \int_{A_{\delta,r}}G(\alpha_\delta)H(\beta_\delta)\dd\nu_\delta
 =\int_{A_{\delta,r}}G(\alpha_\delta)\phi_{D_\delta^{(\tau_r^\delta)}}^{a_{\tau_r^\delta},b}[H(\beta_\delta)]\dd\nu_\delta,
 \label{eq:fk-future}
\end{equation}
since $A_{\delta,r}$ and $\alpha_\delta$ are determined at step $\tau_r^\delta$ on $\{\tau_r^\delta<\tau_{\rm end}^\delta\}$.

Couple the stopped curves under the normalized restrictions in \eqref{eq:kernel-exit-measures}. The probability of $\infty\notin D_\delta^{(\tau_r^\delta)}$ under the discrete laws tends to zero by \eqref{eq:kernel-exit-measures}, so $A_{\delta,r}$ holds eventually almost surely along the further subsequence in Proposition~\ref{prop:kernel-contacts}. This proposition gives convergence to the marked domain $(D;a,b)$, with $a$ at the exit tip and $b$ at $0$. At the exit step, the filled set $K_\delta=\operatorname{fill}(T_\delta^{(\tau_r^\delta)})$ satisfies $K_\delta\subset\overline B_{r+\delta}(0)$ and $\diam K_\delta\ge r-|m_\delta|$, so \eqref{eq:kernel-exterior-domains} holds with $R_0=2r$ and $d_0=r/2$ for sufficiently small $\delta$. By Proposition~\ref{prop:kernel-exterior-kernel}, the FK expectation converges along the coupling. Joint convergence on the left of \eqref{eq:fk-future} and bounded convergence with the converging masses on the right give
\begin{equation}
 \int_{\{M>r\}}G(\alpha)H(\beta)\dd\nu
 =\int_{\{M>r\}}G(\alpha)\E_{\mathrm{SLE}_{16/3}(D;a,b)}[H]\dd\nu.
 \label{eq:sle-future}
\end{equation}
Thus the conditional law of $\beta$ given $\alpha$ on $\{M>r\}$ is chordal $\mathrm{SLE}_{16/3}$ from the exit tip to $0$ in $D$.

Proposition~\ref{prop:mixing-returns}, applied at continuity levels of $\max_t\|\gamma(t)\|_\infty$ tending to zero, excludes returns to $0$ before the loop ends. Two arcs ending at $0$ from distinct complementary components would form a crosscut in a small Jordan neighborhood by the Jordan--Schoenflies theorem. Only the initial trace is near $0$ before the terminal return and it lies on one side of the crosscut, so the other side joins the components.

Choose a decreasing sequence $r_j\to0$ satisfying \eqref{eq:kernel-regular-radius} with $\nu(M>r_j)>0$. For a stopping time $T$ before the terminal return, \eqref{eq:sle-future} and \cite[equation~(2.4)]{zhan} give chordal $\mathrm{SLE}_{16/3}$ from the tip at $T$ to $0$ in the remaining component on $\{\tau_{r_j}<T\}$. Taking the union over $j$ gives the property in \cite[Theorem~4.1(ii)]{zhan} after departure and before return. By \cite[Theorem~4.1(vii)]{zhan}, $\nu=c\mu_0^1$ for some $c>0$. Using a diameter cutoff equal to one on $[1,\infty)$ and the continuity of the diameter tail in \eqref{eq:kernel-SLE-scaling}, we obtain
\begin{equation*}
 1=\lim_{\delta\to0}\nu_\delta(\diam>1)=\nu(\diam>1)=cC.
\end{equation*}
Every subsequential limit thus equals $C^{-1}\mu_0^1$. By Corollary~\ref{cor:arms-AB-rooted-tightness}, for every diameter cutoff $\chi$ we have the weak convergence
\begin{equation}
 \lim_{\delta\to0}\chi(\diam\gamma)\nu_\delta(\mathrm d\gamma)=C^{-1}\chi(\diam\gamma)\mu_0^1(\mathrm d\gamma).
 \label{eq:loop-limit}
\end{equation}

\smallskip
\emph{Step 2. Enclosure probabilities.}
By \eqref{eq:kernel-SLE-scaling}, $\mu_0^1(\infty\in\gamma)=0$. For $w\ne0$, the map $z\mapsto wz/(w-z)$ fixes $0$ with derivative $1$ and sends $w$ to $\infty$, so \cite[Theorem~4.1(v)]{zhan} gives $\mu_0^1(w\in\gamma)=0$.
For a loop $\gamma$ in $\C$, let $\operatorname{int}\gamma$ be the union of the components of $\C\setminus\gamma$ on which the winding number of $\gamma$ is nonzero. By \eqref{eq:kernel-SLE-scaling}, there is a constant $m_*\ge0$ such that
\begin{equation}
 \mu_0^1(w\in\operatorname{int}\gamma)=m_*|w|^{-1/3},\qquad w\ne0.
 \label{eq:wind-mass}
\end{equation}
The mass is finite because $w\in\operatorname{int}\gamma$ implies $\diam\gamma\ge |w|$ for a loop rooted at $0$.

Let $w_\delta\in\delta\Z^2$ tend to $w\ne0$.
The discrete loop $\gamma_\delta$ through $e_0^\times$ (the medial edge from $(0,\delta/2)$ to $(\delta/2,0)$) is rooted at its midpoint $m_\delta=\tfrac\delta4(1,1)$. On $\{w_\delta\in\operatorname{int}\gamma_\delta\}$, we have $\diam\gamma_\delta\ge |w_\delta-m_\delta|$. 
By \eqref{eq:enclosure-probability} and \eqref{eq:kernel-loop-measures}, the $\nu_\delta$-mass of this event is $P_\delta(0,w_\delta)/\rho_\delta$. With a diameter cutoff equal to one on $[|w|/2,\infty)$, we apply \eqref{eq:loop-limit} to $\1_{\{w_\delta\in\operatorname{int}\gamma_\delta\}}$, since the winding number is locally constant under uniform perturbations of the loop and small displacements of a point off its trace. By \eqref{eq:wind-mass}, we obtain
\begin{equation}
 \lim_{\delta\to0}\frac{P_\delta(0,w_\delta)}{\rho_\delta}=C^{-1}m_*|w|^{-1/3}.
 \label{eq:enc-limit}
\end{equation}
Since $\rho_\delta\le\phi_\delta(\gamma_\delta\not\subset\Lambda_{1/4})$, \eqref{eq:arms-AB-reach-comparison}, \eqref{eq:arms-quasi-multiplicativity} and \eqref{eq:arms-reference-rounding} give $\rho_\delta\lesssim P_\delta(0,e_1^\delta)$. Applying \eqref{eq:enc-limit} with $w_\delta=e_1^\delta$ gives $m_*>0$. Dividing \eqref{eq:enc-limit} by twice its value at $w=e_1$ gives $\lim_{\delta\to0}\frac{P_\delta(0,w_\delta)}{2P_\delta(0,e_1^\delta)}=\frac12|w|^{-1/3}$.
By translation invariance and \eqref{eq:root-covariance-ratio}, this proves \eqref{eq:T} along every sequence $x_\delta\to x$, $y_\delta\to y$ with $x\ne y$. The set of pairs in $K^2$ at distance at least $r$ is compact, so the convergence there is uniform.
\end{proof}

Recall the covariance form $\mathfrak C$ from \eqref{eq:C-bilinear}.

%\begin{corollary}
%\label{cor:kernel-rooted-measure}
%For every continuous $\chi:[0,\infty)\to[0,1]$ vanishing on $[0,s]$ for some $s>0$, the finite measures $\chi(\diam\gamma)\nu_\delta(\mathrm d\gamma)$ converge weakly to $C^{-1}\chi(\diam\gamma)\mu_0^1(\mathrm d\gamma)$. In particular, for every $R>0$, we have
%\begin{equation*}
% \lim_{\delta\downarrow0}\frac{\phi_\delta(\diam\ell(e_0^\times)>R)}{\phi_\delta(\diam\ell(e_0^\times)>1)}=R^{-1/3}.
%\end{equation*}
%\end{corollary}

%\begin{proof}
%The weak convergence was proved in Step~1. Take a cutoff equal to one on $[R,\infty)$ and use \eqref{eq:kernel-SLE-scaling}, which gives zero mass to $\{\diam\gamma=R\}$.
%\end{proof}

\begin{corollary}
\label{cor:polarisation-second}
For every bounded compactly supported Borel function $f:\R^2\to\R$, we have
\begin{equation}
 \lim_{\delta\to0}\E_{\delta}[\langle \Phi_\delta,f\rangle^2]=\mathfrak C(f,f).
 \label{eq:microscopic-second}
\end{equation}
\end{corollary}

\begin{proof}
Equation~\eqref{eq:T} gives pointwise convergence of the covariance off the diagonal. For $K=\supp f$, the absolute value of $f(x)f(y)\E_{\delta}[\Phi_\delta(x)\Phi_\delta(y)]$ is bounded by $C_{K,1/3}\|f\|_\infty^2\1_{K\times K}(x,y)|x-y|^{-2/3}$ by \eqref{eq:B} with $\eta=1/3$. Dominated convergence and \eqref{eq:C-bilinear} give the result.
\end{proof}

\section{The \texorpdfstring{mixed covariance between $\Phi_\delta$ and $\Psi_{\delta,\eps}$}{mixed covariance} at primal vertices}
\label{sec:mixed-covariance}
\makeatletter\@mparswitchfalse\makeatother

We first use the FK loop representation \eqref{eq:loop-positive-mixed-reduction} to identify the dependence of the mixed covariance on $x,y$. For distinct primal vertices, Lemma~\ref{prop:mixed-shape} identifies the mixed covariance up to a deterministic coefficient multiplying $\tfrac12|x-y|^{-1/3}$ and an error controlled by \eqref{eq:mixed-error}. Comparing two smoothing radii then shows that the coefficient tends to one, as claimed in \eqref{eq:calibration}.

\subsection{Loop counts and small-loop products}
\label{sec:small-products}
\subsubsection{Conditioning, diameter counts, and positive products}

For $x\in\R^2$ and $0<r<R$, define
\begin{equation}
 K_\delta(x;r,R):=\max\{k\ge0:B_R(x)\setminus\bar B_r(x)\text{ has }k\text{ pairwise disjoint FK interface crossings}\}.
 \label{def:annular-crossings}
\end{equation}
Each crossing is a segment of an FK loop, and the segments may come from different loops. For the square annulus $\Lambda_R(x)\setminus\Lambda_r(x)$, $\mathcal C_k(\gamma;x,r,R)$ requires $k$ crossings by $\gamma$, and $\mathcal A_{2j}^\delta(x;r,R)$ requires $2j$ alternating primal-open and dual-open arms.
Choose $\asymp\log(R/r)$ separated annuli centered at $x$ inside $B_R(x)\setminus\bar B_r(x)$, all with the same fixed ratio of radii. If $K_\delta(x;r,R)\ge1$, none of the chosen annuli contains a primal-open circuit around $x$. By \eqref{eq:arms-rectangle-crossing} and the FKG inequality, the probability of such a circuit in each annulus is bounded below uniformly in the edge states outside it. Conditioning successively as in the proof of \eqref{eq:arms-AB-unconditional-high-arms}, we obtain, for some $c,\zeta>0$,
\begin{equation}
 \phi_\delta(K_\delta(x;r,R)\ge1)\lesssim(r/R)^\zeta,\qquad \delta\le cr,\quad r<R/8.
 \label{eq:annular-crossing}
\end{equation}
For $\delta\le r$ and $R>8r$, restrict each circular crossing to $\Lambda_{R/2}(x)\setminus\Lambda_{2r}(x)$. The resulting square crossings are still disjoint. Following the medial pairings as before \eqref{eq:arms-AB-conditional-crossings}, $k\ge2$ such crossings give $2\lfloor k/2\rfloor$ alternating arms after a fixed change of radii. The exponential arm bound in the proof of \cite[Lemma~5.7]{CDH} therefore gives $\phi_\delta(K_\delta(x;r,R)\ge k)\le Ae^{-bk}$ at a sufficiently large fixed ratio, uniformly in the boundary conditions.

Given $\lambda>0$, take $m$ with $bm>\lambda$. For $R/r$ large enough, $m$ separated annuli of this fixed ratio fit between the two boundaries. The event $\{K_\delta(x;r,R)\ge k\}$ requires $k$ crossings in each annulus. Conditioning on their complements in turn bounds its probability by $A^m e^{-bmk}$. Thus for some $L_\lambda>4$,
\begin{equation}
 R/r\ge L_\lambda\quad\Longrightarrow\quad
 \phi_\delta\bigl[e^{\lambda K_\delta(x;r,R)}\bigr]\lesssim_\lambda 1.
 \label{eq:wide-count}
\end{equation}
For $r<\delta$, only a bounded number of medial edges can meet the inner circle, which gives \eqref{eq:wide-count} in this case as well. Both estimates are uniform in $x$ and in the boundary conditions induced on the annulus.
We use the FK loops $\mathcal L_\delta$ defined before \eqref{eq:loop-observable}. For $w\in\delta\Z^{2,\tssquare}$ and $0\le r<R$, set
\begin{equation}
 N_\delta(w;r,R):=\#\{\ell\in\mathcal L_\delta:w\in\operatorname{int}\ell,\ r<\diam\ell\le R\}.
 \label{eq:enclosing-count}
\end{equation}

Explore from outside until a loop $\ell$ surrounding $w$ is revealed. By the FK domain Markov property \cite[Section~1.2.2]{KS}, conditional on the exploration the unrevealed edges inside $\ell$ have the wired FK law $\phi_{\operatorname{int}\ell}^1$ on the primal or dual lattice of the cluster along the inner side of $\ell$.

\begin{lemma}\label{lem:products-laplace}
Write $d:=\dist(w,\ell)$ and $d':=\dist(w,\ell')$, where $\ell'$ is the outermost loop inside $\ell$ surrounding $w$. Set $d':=0$ if no such loop exists. For every $\rho>0$, there are $\beta,\delta_0>0$ such that, for $\delta\le\delta_0d$, we have
\begin{equation}
 \phi_{\operatorname{int}\ell}^1[(d'/d)^\beta]\le\rho
 \label{eq:products-laplace}
\end{equation}
uniformly in $w,\ell$.
\end{lemma}

\begin{proof}
Take $z\in\ell$ with $|w-z|=d$. For $0<u<1/64$, on $\{d'\ge(1-u)d\}$, the loop $\ell'$ meets $[w,z]\cap\bar B_{ud}(z)$ and exits $B_{d/2}(z)$. Following its adjacent vertices of the color opposite to the wired boundary gives an open arm across $B_{d/4}(z)\setminus\bar B_{2ud}(z)$ if $\delta\le cud$ for some $c>0$.

After duality, the comparison with free boundary conditions used in the proof of Lemma~\ref{lem:mixing-mixing-energy} bounds the arm probability by its full-plane value. Applying the circuit argument from the proof of \eqref{eq:annular-crossing} gives, for some $C,\zeta>0$,
\begin{equation}
 \phi_{\operatorname{int}\ell}^1(d'\ge(1-u)d)\le Cu^\zeta
 \label{eq:products-radius-upper}
\end{equation}
uniformly in $w,\ell$ for $0<u<1/64$ and $\delta\le cud$.

Choose $u$ and $\beta$ with $Cu^\zeta\le\rho/2$ and $(1-u)^\beta\le\rho/2$. Since $d'\le d$, we have
\begin{equation*}
 \phi_{\operatorname{int}\ell}^1[(d'/d)^\beta]\le (1-u)^\beta+\phi_{\operatorname{int}\ell}^1(d'\ge(1-u)d)\stackrel{\eqref{eq:products-radius-upper}}{\le}\rho.
\end{equation*}
This proves \eqref{eq:products-laplace} with $\delta_0=cu$.
\end{proof}

\begin{lemma}\label{prop:products-nesting}
For every $\lambda>0$ and $0<r<R$, we have
\begin{equation}
 \phi_\delta[e^{\lambda N_\delta(w;r,R)}]\lesssim_{\lambda,R/r}1
 \label{eq:nesting-input}
\end{equation}
uniformly in $\delta>0$ and $w\in\delta\Z^{2,\tssquare}$.
\end{lemma}

\begin{proof}
Set $s:=r/(16L_{2\lambda})$ with $L_{2\lambda}$ from \eqref{eq:wide-count}. Condition on the edge states in $\Lambda_{4R}(w)^{\complement}$ and explore inward to the first loop surrounding $w$ and contained in $B_{2R}(w)$. Let $d_j$ be the distance from $w$ to the $j$th subsequent surrounding loop, with $d_0$ the distance to the first loop. Set $d_j=0$ if the corresponding loop does not exist, and let $\mathcal F_j$ record the exploration up to that loop or until the search ends. Then $d_0\le2R$ and $d_{j+1}\le d_j$.

Choose $\rho\in(0,e^{-2\lambda})$ and take $\beta,\delta_0$ from Lemma~\ref{lem:products-laplace}. For $\delta\le\delta_0 s$, \eqref{eq:products-laplace} applied to the conditional law on $\{d_j\ge s\}$ gives
\begin{equation*}
 \phi_\delta[d_{j+1}^\beta\1_{\{d_{j+1}\ge s\}}\mid\mathcal F_j]
 \stackrel{\eqref{eq:products-laplace}}{\le} \rho d_j^\beta\1_{\{d_j\ge s\}}.
\end{equation*}
Iterating this inequality, we obtain $\phi_\delta(d_n\ge s)\le (2R/s)^\beta\rho^n$.

Every loop counted by $N_\delta(w;r,R)$ lies in $B_{2R}(w)$. If its distance from $w$ is less than $s$, it crosses $B_{r/8}(w)\setminus\bar B_{2s}(w)$ since its diameter exceeds $r$. Thus we have
\begin{equation*}
 N_\delta(w;r,R)\le \sum_{j\ge0}\1_{\{d_j\ge s\}}+K_\delta(w;2s,r/8).
\end{equation*}
The tail bound gives
\begin{equation*}
 \phi_\delta\bigl[e^{2\lambda\sum_{j\ge0}\1_{\{d_j\ge s\}}}\bigr]
 \le 1+e^{2\lambda}(2R/s)^\beta \sum_{n\ge0}(\rho e^{2\lambda})^n
 \lesssim_{\lambda,R/r}1.
\end{equation*}
For $\delta\le\delta_0s$, the Cauchy--Schwarz inequality and \eqref{eq:wide-count} give
\begin{equation*}
 \phi_\delta[e^{\lambda N_\delta(w;r,R)}]
 \le \phi_\delta\bigl[e^{2\lambda\sum_{j\ge0}\1_{\{d_j\ge s\}}}\bigr]^{1/2}
     \phi_\delta[e^{2\lambda K_\delta(w;2s,r/8)}]^{1/2}
 \lesssim_{\lambda,R/r}1.
\end{equation*}
For $\delta>\delta_0s$, counting the edges in $B_{R+C\delta}(w)$ gives $N_\delta(w;r,R)\lesssim (1+R/\delta)^2\lesssim_\lambda (R/r)^2$.
\end{proof}

\subsubsection{Averaging positive local variables}

For a Borel set $A\subset\R^2$, write $\mathcal F_\delta(A):=\sigma(\omega_e:e\subset A)$, viewing each FK edge as a closed line segment.

\begin{lemma}\label{lem:kernel-average-mgf}
Fix $K\ge1$, $W>0$, and $M\ge1$. There are $c\in(0,1)$ and $C<\infty$, depending only on $K,W,M$, such that the following holds. For $y\in\R^2$, $\eps>0$, and $\delta\le t\le c\eps$, choose the center $z_*\in\R^2$ of the grid square of index $0$. Set $z_i=z_*+ti$ and $Q_i=z_i+[-t/2,t/2)^2$ for $i\in\Z^2$.

Let $0\le w_i\le W(t/\eps)^2$ be deterministic weights on the indices with $Q_i\cap B_{2\eps}(y)\ne\varnothing$ and assume $\sum_i w_i\le1$. For each $i$ with $w_i>0$, let $X_i\ge0$ be $\mathcal F_\delta(\Lambda_{Kt}(z_i))$-measurable with $\phi_\delta[e^{X_i}]\le M$. Set $A_t:=\sum_{i:w_i>0} w_i X_i$. For every $\theta\in\R$ with $|\theta|t/\eps\le c$, we have almost surely
\begin{equation}
 \log\phi_\delta\!\left[e^{\theta(A_t-\phi_\delta[A_t])}
   \,\middle|\,\mathcal F_\delta(B_{10\eps}(y)^{\complement})\right]
 \le C\bigl(|\theta|\sqrt{t/\eps}+\theta^2t/\eps\bigr).
 \label{eq:kernel-average-mgf}
\end{equation}
The same bound holds without conditioning.
\end{lemma}

\begin{proof}
For $a\ge\delta$ and $b\ge Ca$, let $X\ge0$ be integrable and $\mathcal F_\delta(\Lambda_a(z))$-measurable. Move $z$ to $z^\delta$, enlarging the inner square and shrinking the outer square by $O(\delta)$. The resulting radii have ratio $\lesssim a/b$. For $B\in\mathcal F_\delta(\Lambda_b(z)^{\complement})$, applying \eqref{eq:mixing-ratio-mixing} to $\{X>v\}$ and $B$ after rescaling and integrating over $v\ge0$ gives
\begin{equation*}
 \bigl|\phi_\delta[X\1_B]-\phi_\delta[X]\phi_\delta(B)\bigr|
 \le\int_0^\infty\bigl|\phi_\delta(\{X>v\}\cap B)-\phi_\delta(X>v)\phi_\delta(B)\bigr|\,\dd v
 \lesssim (a/b)\phi_\delta[X]\phi_\delta(B).
\end{equation*}
Since this holds for every such $B$, for any $\sigma$-field $\mathcal G\subset\mathcal F_\delta(\Lambda_b(z)^{\complement})$ we have
\begin{equation}
 \bigl|\phi_\delta[X\mid\mathcal G]-\phi_\delta[X]\bigr|\lesssim (a/b)\phi_\delta[X]
 \quad\text{almost surely}.
 \label{eq:kernel-RM}
\end{equation}

Put $L:=\lceil\sqrt{\eps/t}\rceil$ and partition the indices with $w_i>0$ into classes modulo $L\Z^2$. Set $\mathcal H_0:=\mathcal F_\delta(B_{10\eps}(y)^{\complement})$. In each nonempty class $I$, order the indices as $i_1,\ldots,i_m$ and set $\mathcal H_k:=\mathcal H_0\vee\sigma(X_{i_1},\ldots,X_{i_k})$ for $1\le k\le m$.

If $j<k$, then $\|z_{i_j}-z_{i_k}\|_\infty\ge Lt$. For $c$ small enough, $\Lambda_{Lt/3}(z_{i_k})$ contains $\Lambda_{Kt}(z_{i_k})$, is disjoint from $\Lambda_{Kt}(z_{i_j})$ for $j<k$, and lies in $B_{10\eps}(y)$ (Figure~\ref{fig:kernel-average-grid}). Thus $\mathcal H_{k-1}\subset\mathcal F_\delta(\Lambda_{Lt/3}(z_{i_k})^{\complement})$, and \eqref{eq:kernel-RM} applies with $a=Kt$ and $b=Lt/3$.

\begin{figure}[htbp]
\centering
\ifcompiletikz%
\begin{tikzpicture}[x=1.13cm,y=1.13cm,font=\footnotesize,>=Stealth]
  \begin{scope}
    \clip (-4.23,-1.35) rectangle (4.23,1.35);
    \foreach \j in {-24,...,24}
      \draw[gray!25,very thin] ({.18*\j+.09},-1.35) -- ({.18*\j+.09},1.35);
    \foreach \j in {-8,...,8}
      \draw[gray!25,very thin] (-4.23,{.18*\j+.09}) -- (4.23,{.18*\j+.09});
  \end{scope}
  \draw[orange!80!black,fill=orange!25,thick] (-3.60,-.36) rectangle (-2.88,.36);
  \draw[gray!75,densely dotted,thick] (2.88,-.36) rectangle (3.60,.36);
  \draw[blue!65!black,dashed,thick] (-1.08,-1.08) rectangle (1.08,1.08);
  \draw[green!45!black,fill=green!13,thick] (-.36,-.36) rectangle (.36,.36);
  \draw[black,fill=black!50] (-.09,-.09) rectangle (.09,.09);
  \node[anchor=west,inner sep=1.5pt,text=blue!65!black] (outer) at (1.55,1.58)
      {$\Lambda_{Lt/3}(z_{i_k})$};
  \draw[blue!65!black,-{Stealth[length=1.4mm]}] (outer.west) -- (1.31,1.50) -- (.92,1.08);
  \draw[<->] (-3.24,1.55) -- node[above] {$Lt$} (0,1.55);
  \draw[gray] (-3.24,1.46) -- (-3.24,1.64) (0,1.46) -- (0,1.64);
  \draw[thin] (.02,.03) -- (.48,.65) node[right,fill=white,inner sep=1pt] {$Q_{i_k}$};
  \node[below,align=center] at (-3.24,-1.38) {Previous\\$X_{i_{k-1}}$};
  \node[below,align=center] at (0,-1.38) {Current\\$X_{i_k}$};
  \node[below,align=center] at (3.24,-1.38) {Next\\$X_{i_{k+1}}$};
\end{tikzpicture}%
\else%
\tikzplaceholder{272.00351pt}{132.32861pt}%
\fi
\caption{An example of the reveal order within one class, proceeding along a row. At step $k$, $X_{i_{k-1}}$ has been revealed and $X_{i_{k+1}}$ is still unknown. The green square $\Lambda_{Kt}(z_{i_k})$ contains the edges determining $X_{i_k}$. All earlier variables are determined outside the dashed square.}
\label{fig:kernel-average-grid}
\end{figure}
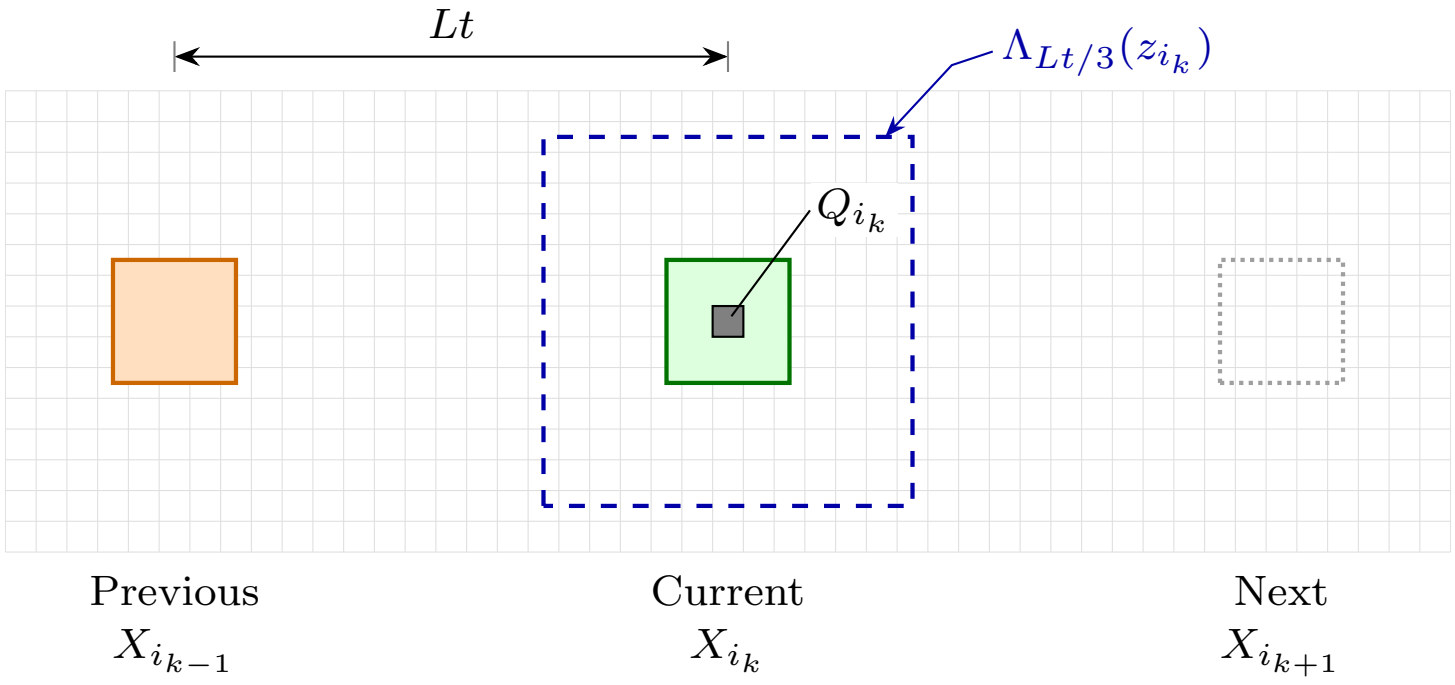

For $i=i_k$ and $|u|\le1/2$, we use $e^v-1-v\le \tfrac12 v^2 e^{|v|}$ and $\log a\le a-1$ to obtain
\begin{equation*}
 \log \phi_\delta[e^{u(X_i-\phi_\delta[X_i])}\mid \mathcal H_{k-1}]
 \le u\bigl(\phi_\delta[X_i\mid \mathcal H_{k-1}]-\phi_\delta[X_i]\bigr) + \tfrac12 u^2 \phi_\delta[X_i^2 e^{\frac{1}{2} X_i}\mid \mathcal H_{k-1}]
 \lesssim |u|/L+u^2,
\end{equation*}
where the last bound uses \eqref{eq:kernel-RM} for $X_i$ and $X_i^2e^{\frac{1}{2} X_i}$ together with $\phi_\delta[e^{X_i}]\le M$.

For a class $I$, set $S_I:=\sum_{i\in I}w_i(X_i-\phi_\delta[X_i])$. Take $c\le1/(8W)$, so that $|\theta|L^2w_i\le1/2$. Applying the conditional bound with $u=\theta L^2w_i$ and conditioning successively on $\mathcal H_{m-1},\ldots,\mathcal H_0$, we obtain
\begin{equation*}
 \log\phi_\delta[e^{\theta L^2S_I}\mid\mathcal H_0]
 \lesssim |\theta|L\sum_{i\in I}w_i+\theta^2L^4\sum_{i\in I}w_i^2.
\end{equation*}
Set $S_I=0$ for any empty class. By H\"older's inequality with exponent $L^2$, we have
\begin{equation*}
 \phi_\delta[e^{\theta\sum_I S_I}\mid\mathcal H_0]
 = \phi_\delta\Bigl[\prod_I e^{\theta S_I}\,\Bigm|\,\mathcal H_0\Bigr]
 \stackrel{\text{H\"older}}{\le} \prod_I \phi_\delta[e^{\theta L^2S_I}\mid\mathcal H_0]^{1/L^2}.
\end{equation*}
Taking logarithms and using $\sum_I S_I=A_t-\phi_\delta[A_t]$, we obtain
\begin{equation*}
\begin{split}
 \log\phi_\delta[e^{\theta(A_t-\phi_\delta[A_t])}\mid\mathcal H_0]
 &\le L^{-2}\sum_I\log\phi_\delta[e^{\theta L^2 S_I}\mid\mathcal H_0]\\
 &\lesssim \frac{|\theta|}{L}\sum_iw_i+\theta^2L^2\sum_iw_i^2
 \lesssim |\theta|\sqrt{t/\eps}+\theta^2t/\eps,
\end{split}
\end{equation*}
where we used $\sum_iw_i\le1$ and $\sum_iw_i^2\le W(t/\eps)^2$. Exponentiating and taking expectations proves the unconditional estimate.
\end{proof}

\subsubsection{Loop shells and the nonlinear correction}
\label{sec:weighted-enclosing-count}

Fix $\eps>0$ and $y\in\R^2$. For $0\le s<t$, set
\begin{equation}\label{e.A_delta,s,t=}
 A_{\delta;s,t}:=\sum_{x'}\varphi_{\delta,\eps,y}^{\tssquare}(x') N_\delta(x';s,t).
\end{equation}
For $\delta\le t\le c\eps$, recall the squares $Q_i$ from Lemma~\ref{lem:kernel-average-mgf} and write $A_{\delta;t/2,t}=\sum_{i:w_i>0} w_i X_i$, where
\begin{equation*}
 w_i:=\sum_{x'\in Q_i}\varphi_{\delta,\eps,y}^{\tssquare}(x'),
 \qquad X_i:=\frac1{w_i}\sum_{x'\in Q_i}
 \varphi_{\delta,\eps,y}^{\tssquare}(x') N_\delta(x';t/2,t).
\end{equation*}
The weights sum to one, and each square of positive weight meets $B_{2\eps}(y)$. When $\delta\le t$, a cell centered in $\bar B_t(z)$ lies in $\bar B_{2t}(z)$. Thus \eqref{eq:face-weights} gives
\begin{equation}
 \sum_{x'\in\bar B_t(z)}\varphi_{\delta,\eps,y}^{\tssquare}(x')
 \le \int_{\bar B_{2t}(z)}\varphi_{\eps,y}(x)\,\dd x
 \le C_\varphi(t/\eps)^2
 \label{eq:density-bound}
\end{equation}
uniformly in $z\in\R^2$ and $\delta\le t\le\eps$. In particular, $w_i\le C_\varphi(t/\eps)^2$. The loops counted at $x'\in Q_i$ lie in $\bar B_t(x')$, so $X_i$ is $\mathcal F_\delta(\Lambda_{Kt}(z_i))$-measurable for a fixed $K$. For $p\ge1$ and $t\ge2\delta$, we have
\begin{equation}
 \phi_\delta[X_i^p] \lesssim_p \phi_\delta[e^{X_i}] \lesssim 1,
 \label{eq:kernel-Xi-mom}
\end{equation}
where the last bound follows from Jensen's inequality and \eqref{eq:nesting-input} with $\lambda=1$.

For $r>0$, write $\mathcal L_\delta^{\leq r}:=\{\ell\in\mathcal L_\delta:\diam\ell\leq r\}$.
For $\delta\le r\le c\eps$, set $t_j:=r2^{-j}$ for $0\le j\le J$, where $\delta\le t_J<2\delta$, and put $t_{J+1}:=0$. Thus $A_{\delta;0,r}=\sum_{j=0}^J A_{\delta;t_{j+1},t_j}$. By translation invariance and critical self-duality, the mean of $A_{\delta;0,r}$ is $\phi_\delta[N_\delta(0;0,r)]$.
Let $\mathcal H_0:=\mathcal F_\delta(B_{10\eps}(y)^{\complement})$ and $\lambda_j:=2^{-j/2}/\sum_{k=0}^J2^{-k/2}$. For $A_{\delta;0,t_J}$, use $N_\delta(x';0,t_J)$ in the definition of $X_i$ at $t=t_J$ and count the edges in $B_{t_J+C\delta}(x')$ to obtain $X_i\lesssim1$. For $|\theta|r/\eps\le c$ with $c$ sufficiently small, we have $|\theta|t_j/(\eps \lambda_j)\lesssim |\theta|r/\eps$, so H\"older's inequality and \eqref{eq:kernel-average-mgf} give
\begin{equation}
\begin{split}
 \log\phi_\delta[e^{\theta(A_{\delta;0,r}-\phi_\delta[N_\delta(0;0,r)])}\mid\mathcal H_0]
 &\le \sum_{j=0}^J \lambda_j \log\phi_\delta[e^{(\theta/\lambda_j)(A_{\delta;t_{j+1},t_j}-\phi_\delta[A_{\delta;t_{j+1},t_j}])}\mid\mathcal H_0]\\
 &\lesssim |\theta|\sum_{j=0}^J \sqrt{t_j/\eps}+\theta^2\sum_{j=0}^J t_j/(\eps \lambda_j)
 \lesssim |\theta|\sqrt{r/\eps}+\theta^2r/\eps.
\end{split}
 \label{eq:kernel-nesting-mgf}
\end{equation}

\begin{lemma}\label{prop:kernel-UV}
Under \eqref{eq:density-bound}, for every $p>0$ there are $c_p,K_p>0$ such that, whenever $\delta\le r<c_p\eps$, we have almost surely
\begin{equation}
 \phi_\delta\Bigl[\bigl|e^{-\frac{\pi}{2} \phi_\delta[N_\delta(0;0,r)]}\mathcal A_{-\frac{\pi}{2} \varphi_{\delta,\eps,y}^{\tssquare}}(\mathcal L_\delta^{\leq r})-1\bigr|^p
 \,\Bigm|\,\mathcal H_0\Bigr]^{1/p} \le K_p\sqrt{r/\eps}.
 \label{eq:kernel-UV}
\end{equation}
\end{lemma}

\begin{proof}
Take $f=\varphi_{\delta,\eps,y}^{\tssquare}$ in the definition of $p_\ell$ before Lemma~\ref{lem:loop-rooted-cancellation}. Summing first over faces or first over loops gives $A_{\delta;0,r}=\sum_{\ell\in\mathcal L_\delta^{\leq r}}p_\ell$. Set $X:=A_{\delta;0,r}-\phi_\delta[N_\delta(0;0,r)]$ and $d:=\tfrac{\pi}{2}A_{\delta;0,r}-\log\mathcal A_{-\frac{\pi}{2}\varphi_{\delta,\eps,y}^{\tssquare}}(\mathcal L_\delta^{\leq r})$. The normalized product in \eqref{eq:kernel-UV} is $e^{\frac{\pi}{2}X-d}$.
For $a\in[-1/4,1]$, we have
\begin{equation}
 \tfrac{\pi}{2}a-\log(\cos(\tfrac{\pi}{2}a)+\sin(\tfrac{\pi}{2}a))
 =\int_0^{\tfrac{\pi}{2}a}\frac{2\sin v}{\cos v+\sin v}\,\dd v\ge0.
 \label{eq:loop-factor-log}
\end{equation}
For $a\in[0,1]$, the integral is at most $\tfrac{\pi^2}{4}a^2$. Taking $a=p_\ell$ in each factor of \eqref{eq:loop-observable} gives $0\le d\le \tfrac{\pi^2}{4}\sum_{\ell\in\mathcal L_\delta^{\leq r}}p_\ell^2$. Since $d\ge0$,
\begin{equation*}
 |e^{\frac{\pi}{2}X-d}-1|\le |e^{\frac{\pi}{2}X}-1|+e^{\frac{\pi}{2}X}(1-e^{-d})
 \le (1+e^{\frac{\pi}{2}X})(\tfrac{\pi}{2}|X|+d).
\end{equation*}
For $p\ge1$, H\"older's and Minkowski's inequalities give
\begin{equation*}
\begin{split}
 & \phi_\delta[|e^{\frac{\pi}{2} X-d}-1|^p \mid \mathcal H_0]^{1/p}\\
 \le{} & \phi_\delta[(1+e^{\frac{\pi}{2} X})^{2p} \mid \mathcal H_0]^{1/(2p)}
 \Bigl(\tfrac{\pi}{2}\phi_\delta[|X|^{2p} \mid \mathcal H_0]^{1/(2p)}
 + \phi_\delta[d^{2p} \mid \mathcal H_0]^{1/(2p)}\Bigr).
\end{split}
\end{equation*}

Take $c_p$ such that $\sqrt{c_p}\le\min\{c,1/(p\pi)\}$, with $c$ as in \eqref{eq:kernel-nesting-mgf}. For $\delta\le r<c_p\eps$, applying \eqref{eq:kernel-nesting-mgf} with $\theta=\pm\sqrt{\eps/r}$ gives
\begin{equation*}
 \phi_\delta[(\eps/r)^p |X|^{2p} + e^{p\pi X} \mid \mathcal H_0]
 \lesssim_p \phi_\delta[e^{\sqrt{\eps/r}|X|} \mid \mathcal H_0] \lesssim_p 1.
\end{equation*}
If $t_{j+1}<\diam\ell\le t_j$, then $\operatorname{int}\ell\subset\bar B_{t_j}(z)$ for $z\in\ell$. Hence \eqref{eq:density-bound} gives $p_\ell\le C_\varphi(t_j/\eps)^2$. Multiplying by $p_\ell$ and summing over this shell gives
\begin{equation}
 \sum_{t_{j+1}<\diam\ell\le t_j}
 p_\ell^2
 \le C_\varphi(t_j/\eps)^2 A_{\delta;t_{j+1},t_j}.
 \label{eq:shell-mass2}
\end{equation}
By Jensen's inequality and \eqref{eq:kernel-RM} with $a=Kt_j$ and $b=\eps$, we have
\begin{equation}
 \phi_\delta[A_{\delta;t_{j+1},t_j}^{2p} \mid \mathcal H_0]
 \le \sum_{i:w_i>0} w_i \phi_\delta[X_i^{2p} \mid \mathcal H_0] \stackrel{\eqref{eq:kernel-Xi-mom},\,\eqref{eq:kernel-RM}}{\lesssim_p} 1,
 \label{eq:shell-mom}
\end{equation}
where the last bound uses \eqref{eq:kernel-Xi-mom} for $j<J$ and $X_i\lesssim1$ for $j=J$. Applying Minkowski's inequality to the sum bounding $d$ and using \eqref{eq:shell-mass2} and \eqref{eq:shell-mom}, we obtain
\begin{equation}
 \phi_\delta[d^{2p} \mid \mathcal H_0]^{1/(2p)}
 \lesssim \sum_{j=0}^J (t_j/\eps)^2 \phi_\delta[A_{\delta;t_{j+1},t_j}^{2p} \mid \mathcal H_0]^{1/(2p)}
 \lesssim_p (r/\eps)^2.
 \label{eq:kernel-Q}
\end{equation}

The bounds for $X$ and $d$ in the H\"older estimate give \eqref{eq:kernel-UV} for $p\ge1$. Jensen's inequality extends \eqref{eq:kernel-UV} from $p=1$ to $0<p<1$.
\end{proof}

For $1\le p<\infty$, set $L=16 L_{8p}$ with $L_{8p}$ from \eqref{eq:wide-count}. For $0<a<1$, $t>0$, $y\in\R^2$ and $\delta\le at$, take $\eps=t$ and set
\begin{equation*}
 J_\varphi^+ := e^{\frac{\pi}{2} A_{\delta;at,Lt} + 2K_\delta(y;2t,Lt/8)}
 e^{-\frac{\pi}{2} \phi_\delta[N_\delta(0;0,at)]}
 \mathcal A_{-\frac{\pi}{2} \varphi_{\delta,t,y}^{\tssquare}}(\mathcal L_\delta^{\leq at}).
\end{equation*}
With $C_0=4L+10$, $J_\varphi^+$ is $\mathcal F_\delta(B_{C_0t}(y))$-measurable.

\begin{lemma}\label{prop:local-positive-products}
Let $1\le p<\infty$ and $0<a<\min\{1,c_1,c_{2p},(2K_1)^{-2}\}$, where $c_1,c_{2p},K_1$ are from Lemma~\ref{prop:kernel-UV}. 
For every $t>0$, $y\in\R^2$ and $\delta\le at$, we have
\begin{equation}
 \mathcal A_{-\frac{\pi}{2} \varphi_{\delta,t,y}^{\tssquare}}(\mathcal L_\delta) \le e^{\frac{\pi}{2} \phi_\delta[N_\delta(0;0,at)]} J_\varphi^+,
 \qquad \phi_\delta[(J_\varphi^+)^p]\lesssim_{a,p}1.
 \label{eq:positive-majorant}
\end{equation}
\end{lemma}
\begin{proof}
A loop of diameter greater than $Lt$ whose factor differs from one has positive mass on both sides, so it meets $B_{2t}(y)$ and reaches outside $B_{Lt/8}(y)$. Distinct such loops give disjoint crossings, so \eqref{def:annular-crossings} bounds their number by $K_\delta(y;2t,Lt/8)$. Each factor is at most $\sqrt2$, so their product is bounded by $(\sqrt2)^{K_\delta(y;2t,Lt/8)}\le e^{2K_\delta(y;2t,Lt/8)}$. For $\ell\in\mathcal L_\delta^{\leq Lt}\setminus\mathcal L_\delta^{\leq at}$, we use $D(p_\ell)\le e^{\pi p_\ell/2}$, where $p_\ell$ is the mass of $\varphi_{\delta,t,y}^{\tssquare}$ enclosed by $\ell$. By \eqref{eq:loop-observable}, we have
\begin{equation}
\begin{split}
 \mathcal A_{-\frac{\pi}{2} \varphi_{\delta,t,y}^{\tssquare}}(\mathcal L_\delta)
 &= \mathcal A_{-\frac{\pi}{2} \varphi_{\delta,t,y}^{\tssquare}}(\mathcal L_\delta\setminus\mathcal L_\delta^{\leq Lt})
    \mathcal A_{-\frac{\pi}{2} \varphi_{\delta,t,y}^{\tssquare}}(\mathcal L_\delta^{\leq Lt}\setminus\mathcal L_\delta^{\leq at})
    \mathcal A_{-\frac{\pi}{2} \varphi_{\delta,t,y}^{\tssquare}}(\mathcal L_\delta^{\leq at})\\
 &\le e^{\frac{\pi}{2} A_{\delta;at,Lt} + 2K_\delta(y;2t,Lt/8)}
    \mathcal A_{-\frac{\pi}{2} \varphi_{\delta,t,y}^{\tssquare}}(\mathcal L_\delta^{\leq at})
 = e^{\frac{\pi}{2} \phi_\delta[N_\delta(0;0,at)]} J_\varphi^+.
\end{split}
 \label{eq:large-loop}
\end{equation}

For the moment bound in \eqref{eq:positive-majorant}, we use the Cauchy--Schwarz and Jensen inequalities, \eqref{eq:nesting-input} and \eqref{eq:wide-count} to obtain
\begin{equation}
 \phi_\delta[e^{p\pi A_{\delta;at,Lt}+4pK_\delta(y;2t,Lt/8)}]
 \lesssim_p \biggl( \sum_{x'} \varphi_{\delta,t,y}^{\tssquare}(x') \phi_\delta[e^{2p\pi N_\delta(x';at,Lt)}] \biggr)^{1/2} \stackrel{\eqref{eq:nesting-input}}{\lesssim_{a,p}} 1.
 \label{eq:loop-exp}
\end{equation}
By H\"older's inequality, \eqref{eq:loop-exp} and \eqref{eq:kernel-UV} with $\eps=t$, $r=at$ and moment order $2p$, we obtain the moment bound in \eqref{eq:positive-majorant}.
\end{proof}

\begin{lemma}\label{cor:positive-locality}
Let $a$ satisfy the assumptions of Lemma~\ref{prop:local-positive-products} at $p=1$, and take $C_1$ sufficiently large. There is $C<\infty$ such that for every $t>0$, $y\in\R^2$ and $\delta\le at$, we have almost surely
\begin{equation}
 \tfrac12 \le e^{-\frac{\pi}{2} \phi_\delta[N_\delta(0;0,at)]}
 \phi_\delta[\mathcal A_{-\frac{\pi}{2} \varphi_{\delta,t,y}^{\tssquare}}(\mathcal L_\delta)
 \mid \mathcal F_\delta(B_{C_1t}(y)^{\complement})] \le C.
 \label{eq:conditional-partition}
\end{equation}
The same bounds hold without conditioning.
There are $\Lambda>1$ and $\beta>0$ such that for $0<t/s\le\Lambda^{-1}$ and all sufficiently small $\delta$, we have almost surely
\begin{equation}
 \left|\frac{\phi_\delta[\mathcal A_{-\frac{\pi}{2} \varphi_{\delta,t,y}^{\tssquare}}(\mathcal L_\delta) \mid \mathcal F_\delta(B_s(y)^{\complement})]}{\phi_\delta[\mathcal A_{-\frac{\pi}{2} \varphi_{\delta,t,y}^{\tssquare}}(\mathcal L_\delta)]}-1\right|
 \le C\bigl((t/s)^{1/2}+(t/s)^{\beta/2}\bigr).
 \label{eq:partition-locality}
\end{equation}
\end{lemma}
\begin{proof}
For $p=1$, \eqref{eq:positive-majorant} and \eqref{eq:kernel-RM} give
\begin{equation*}
 e^{-\frac{\pi}{2} \phi_\delta[N_\delta(0;0,at)]}
 \phi_\delta[\mathcal A_{-\frac{\pi}{2} \varphi_{\delta,t,y}^{\tssquare}}(\mathcal L_\delta) \mid \mathcal F_\delta(B_{C_1t}(y)^{\complement})]
 \le \phi_\delta[J_\varphi^+ \mid \mathcal F_\delta(B_{C_1t}(y)^{\complement})]
 \lesssim \phi_\delta[J_\varphi^+] \lesssim_a 1.
\end{equation*}
For $C_1\ge10$, taking the conditional expectation of \eqref{eq:kernel-UV} with $p=1$, $r=at$ and $\eps=t$ gives
\begin{equation*}
 \tfrac12 \le 1-K_1\sqrt a \stackrel{\eqref{eq:kernel-UV}}{\le} e^{-\frac{\pi}{2} \phi_\delta[N_\delta(0;0,at)]}
 \phi_\delta[\mathcal A_{-\frac{\pi}{2} \varphi_{\delta,t,y}^{\tssquare}}(\mathcal L_\delta^{\leq at})
 \mid \mathcal F_\delta(B_{C_1t}(y)^{\complement})].
\end{equation*}
Since each loop factor is at least one, this gives the lower bound in \eqref{eq:conditional-partition}. Taking expectations gives the bounds without conditioning.

To prove \eqref{eq:partition-locality}, take $r\ge C_2 C_1t$ and $s\ge C_3r$, with $C_2>32$ and $C_3$ sufficiently large, and set $G_r:=\{K_\delta(y;2C_1t,r/2)\ge1\}$. Every loop in $\mathcal L_\delta\setminus\mathcal L_\delta^{\leq r}$ whose enclosed mass lies in $(0,1)$ crosses $B_{r/2}(y)\setminus\bar B_{2C_1t}(y)$ by the argument for \eqref{eq:large-loop}. By \eqref{eq:positive-majorant}, we have
\begin{equation*}
 0 \le \mathcal A_{-\frac{\pi}{2} \varphi_{\delta,t,y}^{\tssquare}}(\mathcal L_\delta) - \mathcal A_{-\frac{\pi}{2} \varphi_{\delta,t,y}^{\tssquare}}(\mathcal L_\delta^{\leq r}) \le e^{\frac{\pi}{2} \phi_\delta[N_\delta(0;0,at)]} J_\varphi^+ \1_{G_r}.
\end{equation*}
The event $G_r$ is determined by the edges in $\Lambda_{2r}(y)\setminus B_{C_1t}(y)$. Conditioning first on $\mathcal F_\delta(B_{C_1t}(y)^{\complement})$ and using \eqref{eq:kernel-RM} and the $p=1$ moment bound in \eqref{eq:positive-majorant}, we obtain
\begin{equation*}
 \phi_\delta[J_\varphi^+ \1_{G_r} \mid \mathcal F_\delta(B_s(y)^{\complement})]
 \lesssim_a \phi_\delta[\1_{G_r} \mid \mathcal F_\delta(B_s(y)^{\complement})] \lesssim \phi_\delta(G_r).
\end{equation*}
Using the lower bound in \eqref{eq:conditional-partition} without conditioning, we obtain
\begin{equation}
 \phi_\delta[\mathcal A_{-\frac{\pi}{2}\varphi_{\delta,t,y}^{\tssquare}}(\mathcal L_\delta) -
 \mathcal A_{-\frac{\pi}{2}\varphi_{\delta,t,y}^{\tssquare}}(\mathcal L_\delta^{\leq r})
 \mid \mathcal F_\delta(B_s(y)^{\complement})]
 \lesssim_a \phi_\delta[\mathcal A_{-\frac{\pi}{2}\varphi_{\delta,t,y}^{\tssquare}}(\mathcal L_\delta)] \phi_\delta(G_r).
 \label{eq:partition-tail}
\end{equation}

For all sufficiently small $\delta$, we have
\begin{equation*}
\begin{split}
 &\bigl|\phi_\delta[\mathcal A_{-\frac{\pi}{2} \varphi_{\delta,t,y}^{\tssquare}}(\mathcal L_\delta)
 \mid \mathcal F_\delta(B_s(y)^{\complement})] - \phi_\delta[\mathcal A_{-\frac{\pi}{2} \varphi_{\delta,t,y}^{\tssquare}}(\mathcal L_\delta)]\bigr|\\
 \stackrel{\mathclap{\eqref{eq:partition-tail}}}{\lesssim_a}{} &
 \bigl|\phi_\delta[\mathcal A_{-\frac{\pi}{2} \varphi_{\delta,t,y}^{\tssquare}}(\mathcal L_\delta^{\leq r})
 \mid \mathcal F_\delta(B_s(y)^{\complement})] - \phi_\delta[\mathcal A_{-\frac{\pi}{2} \varphi_{\delta,t,y}^{\tssquare}}(\mathcal L_\delta^{\leq r})]\bigr| + \phi_\delta[\mathcal A_{-\frac{\pi}{2} \varphi_{\delta,t,y}^{\tssquare}}(\mathcal L_\delta)]  \phi_\delta(G_r)\\
 \stackrel{\mathclap{\eqref{eq:kernel-RM},\,\eqref{eq:annular-crossing}}}{\lesssim_a}{} &
 \phi_\delta[\mathcal A_{-\frac{\pi}{2} \varphi_{\delta,t,y}^{\tssquare}}(\mathcal L_\delta)]
 \biggl(\frac rs+\biggl(\frac{C_1t}{r}\biggr)^\beta\biggr).
\end{split}
\end{equation*}
Dividing by $\phi_\delta[\mathcal A_{-\frac{\pi}{2} \varphi_{\delta,t,y}^{\tssquare}}(\mathcal L_\delta)]$ and taking $r=\sqrt{C_1ts}$ proves \eqref{eq:partition-locality} for $\Lambda\ge C_1\max\{C_2^2,C_3^2\}$.
\end{proof}

\subsection{The mixed covariance up to its normalization}
\label{sec:products-penetration}

Fix an incident primal--dual pair $(u,u^*)$. Recall the polarization normalization $\mathsf a_\delta$ from \eqref{eq:normalization} and the loop $\ell(u,u^*)$ crossing $[u,u^*]$ from \eqref{eq:incident-edge-loop}. We first bound the probability that this loop enters $B_s(y)$. The probability that it encloses a prescribed vertex is $P_\delta$ in \eqref{eq:enclosure-probability}.
\begin{lemma}\label{prop:root-penetration}
There exist $C<\infty$ and $\zeta>0$ such that for distinct $u,y$, $0<s<|u-y|/C$ and all sufficiently small $\delta$, we have
\begin{equation}
 2\mathsf a_\delta^2 \phi_\delta(\ell(u,u^*)\cap B_s(y)\ne\varnothing)
 \le C|u-y|^{-1/3}\left(\frac{s}{|u-y|}\right)^\zeta.
 \label{eq:products-root-hit}
\end{equation}
For fixed $s$, the bound holds locally uniformly in distinct $u,y$, with $u$ approximated by primal vertices and $u^*$ any incident dual vertex.
\end{lemma}
\begin{proof}
Write $d=|u-y|$ and take $s<d/1024$. If $\ell(u,u^*)$ enters $B_s(y)$, it reaches $B_{d/4}(y)$ and there is an interface crossing from radius $s$ to $d/64$ about $y$. Tracing from $[u,u^*]$ until the first entrance into $B_{d/4}(y)$ or the return to the marked edge decides the first event outside $\Lambda_{d/8}(y)$. For fixed $s$ and sufficiently small $\delta$, the crossing event $\{K_\delta(y;s,d/64)\ge1\}$, with $K_\delta$ defined in \eqref{def:annular-crossings}, is determined inside $\Lambda_{d/32}(y)$. Thus, we have
\begin{equation*}
\begin{split}
 2\mathsf a_\delta^2  \phi_\delta(\ell(u,u^*)\cap B_s(y)\ne\varnothing)
 &\stackrel{\mathclap{\eqref{eq:mixing-ratio-mixing}}}{\lesssim}
 2\mathsf a_\delta^2  \phi_\delta(\ell(u,u^*)\cap B_{d/4}(y)\ne\varnothing)\,\phi_\delta(K_\delta(y;s,d/64)\ge1)\\
 &\stackrel{\mathclap{\eqref{eq:loop-radius},\,\eqref{eq:arms-enclosure},\,\eqref{eq:root-covariance-ratio}}}{\lesssim}
 \E_{\delta}[\Phi_\delta(0)\Phi_\delta((d/4)e_1)]\,\phi_\delta(K_\delta(y;s,d/64)\ge1)\\
 &\stackrel{\mathclap{\eqref{eq:T},\,\eqref{eq:annular-crossing}}}{\lesssim}
 d^{-1/3}(s/d)^\zeta,
\end{split}
\end{equation*}
verifying~\eqref{eq:products-root-hit}.
\end{proof}
Let $E_\varphi$ and $E_\varphi^{\rm part}$ denote the full and partial enclosure events in \eqref{eq:loop-enclosure-events} for the face weights $\varphi_{\delta,\eps,y}^{\tssquare}$ of \eqref{eq:face-weights}. Recall from \eqref{eq:mollifier} that $\mathsf r_\eps=e^{S_\varphi/6}\eps^{-1/6}$. 
\begin{lemma}\label{prop:products-M2}
For every $\eps>0$ and $y\in\R^2$, we have
\begin{equation}
 \limsup_{\delta\to0} \mathsf a_\delta^{-1}
 \phi_\delta[\mathcal A_{-\frac{\pi}{2}\varphi_{\delta,\eps,y}^{\tssquare}}(\mathcal L_\delta)]
 \lesssim \eps^{1/6}.
 \label{eq:products-endpoint-order}
\end{equation}
Moreover, there are $C,\zeta>0$ such that for every compact $K\subset\R^2$ and $\eps>0$, we have
\begin{equation}
 \limsup_{\delta\to0}
 \sup_{\substack{u\in K\cap\delta\Z^2,\ y\in K\\ |u-y|\ge C\eps}}
 |u-y|^{1/3+\zeta}\mathsf a_\delta\mathsf r_\eps
 \phi_\delta[\mathcal A_{-\frac{\pi}{2}\varphi_{\delta,\eps,y}^{\tssquare}}(\mathcal L_\delta)
 \1_{E_\varphi^{\rm part}}] \lesssim \eps^\zeta.
 \label{eq:products-M2-rate}
\end{equation}
\end{lemma}

\begin{proof}
Fix $\eps>0$ and a compact $K\subset\R^2$. Choose $a,C_1$ as in Lemma~\ref{cor:positive-locality}. Write $d=|u-y|$ and take $u,y\in K$ with $d\ge C\eps$ for sufficiently large $C$. For $s>0$, let $H_s:=\{\ell(u,u^*)\cap B_s(y)\ne\varnothing\}$. For sufficiently small $\delta$, we have
\begin{equation*}
 E_\varphi^{\rm part}\subset H_{2C_1\eps}\in\mathcal F_\delta(B_{C_1\eps}(y)^{\complement}).
\end{equation*}
Conditioning on this $\sigma$-field gives
\begin{equation}
 2\mathsf a_\delta^2 e^{-\frac{\pi}{2}\phi_\delta[N_\delta(0;0,a\eps)]}
 \phi_\delta[\mathcal A_{-\frac\pi2\varphi_{\delta,\eps,y}^{\tssquare}}(\mathcal L_\delta)
 \1_{E_\varphi^{\rm part}}]
 \stackrel{\eqref{eq:conditional-partition}}{\lesssim} 2\mathsf a_\delta^2 \phi_\delta(H_{2C_1\eps})\stackrel{\eqref{eq:products-root-hit}}{\lesssim}d^{-1/3}(\eps/d)^\zeta.
 \label{eq:products-weighted-hit}
\end{equation}

For $2C_1\eps\le s<|u-y|$ and sufficiently small $\delta$, define $E_s$ by
\begin{equation}
 E_s:=\{B_s(y)\subset\operatorname{int}\ell(u,u^*)\}=E_\varphi\setminus H_s.
 \label{eq:products-enclosure-split}
\end{equation}
Since $y^\delta\in B_s(y)$, we have $E_s\subset\{y^\delta\in\operatorname{int}\ell(u,u^*)\}\subset E_s\cup H_s$. Taking probabilities gives
\begin{equation}
 0 \le \E_{\delta}[\Phi_\delta(u)\Phi_\delta(y)] - 2\mathsf a_\delta^2 \phi_\delta(E_s)
 \stackrel{\eqref{eq:lattice-phase},\,\eqref{eq:loop-single-root-two-point}}{=}
 2\mathsf a_\delta^2 \phi_\delta(\{y^\delta\in\operatorname{int}\ell(u,u^*)\}\setminus E_s)
 \le 2\mathsf a_\delta^2 \phi_\delta(H_s).
 \label{eq:products-enclosure-probability}
\end{equation}
With $s=2C_1\eps$ and $C$ sufficiently large, for all sufficiently small $\delta$, we have
\begin{equation}
 2\mathsf a_\delta^2 d^{1/3} \phi_\delta(E_{2C_1\eps})
 \stackrel{\mathclap{\eqref{eq:products-enclosure-probability}}}{\ge}
 d^{1/3} \E_{\delta}[\Phi_\delta(u)\Phi_\delta(y)] - 2\mathsf a_\delta^2 d^{1/3} \phi_\delta(H_{2C_1\eps})
 \stackrel{\mathclap{\eqref{eq:T},\,\eqref{eq:products-root-hit}}}{\ge} \tfrac14 - C'(\eps/d)^\zeta \ge \tfrac18
 \label{eq:products-box-lower}
\end{equation}
uniformly for $u\in K\cap\delta\Z^2$ and $y\in K$ with $d\ge C\eps$.
The exploration in the proof of Lemma~\ref{prop:root-penetration} gives $H_s,E_s\in\mathcal F_\delta(B_{s/2}(y)^{\complement})$. Restricting the full-enclosure term in \eqref{eq:loop-positive-mixed-reduction} to $E_{2C_1\eps}$ and conditioning on $\mathcal F_\delta(B_{C_1\eps}(y)^{\complement})$, we obtain
\begin{equation}
\begin{split}
 M_\delta(u;\varphi_{\delta,\eps,y}^{\tssquare})+C_\eps\delta
 &\stackrel{\eqref{eq:conditional-partition}}{\ge} \tfrac12 e^{\frac{\pi}{2}\phi_\delta[N_\delta(0;0,a\eps)]}\phi_\delta(E_{2C_1\eps})
 -\phi_\delta[\mathcal A_{-\frac\pi2\varphi_{\delta,\eps,y}^{\tssquare}}(\mathcal L_\delta)\1_{E_\varphi^{\rm part}}]\\
 &\stackrel{\eqref{eq:products-box-lower},\,\eqref{eq:products-weighted-hit}}{\gtrsim} \mathsf a_\delta^{-2} e^{\frac{\pi}{2}\phi_\delta[N_\delta(0;0,a\eps)]}d^{-1/3}.
\end{split}
 \label{eq:products-positive-mixed}
\end{equation}
By \eqref{eq:products-weighted-hit}, \eqref{eq:products-box-lower} and $d\ge C\eps$, the ratio of the subtracted term to the first term on the right of \eqref{eq:products-positive-mixed} is $O(C^{-\zeta})$, so the last inequality follows for sufficiently large $C$.

Take $x=y+2C\eps e_1$ and enlarge $K$ to contain a neighborhood of $\operatorname{supp}\varphi_{\eps,x}$. On this support, $C\eps\le |z^\delta-y|\le 3C\eps$ for small $\delta$. Multiply by $\mathsf a_\delta$ and average the preceding bound at $u=z^\delta$ against $\varphi_{\eps,x}(z)\,\dd z$ to obtain 
\begin{equation}
\begin{split}
 \mathsf a_\delta^{-1} e^{\frac{\pi}{2}\phi_\delta[N_\delta(0;0,a\eps)]}\eps^{-1/3}
 &\stackrel{\eqref{eq:products-positive-mixed},\,\eqref{eq:M-mixed}}{\lesssim} \E_{\delta}\bigl[\langle \Phi_\delta,\varphi_{\eps,x}\rangle\cos(\pi\langle H_\delta^{\tssquare},\varphi_{\eps,y}\rangle)\bigr]
 + C_\eps\mathsf a_\delta\delta\\
 &\stackrel{\mathrm{Cauchy\text{--}Schwarz}}{\le} \E_{\delta}[\langle \Phi_\delta,\varphi_{\eps,x}\rangle^2]^{1/2} + C_\eps\mathsf a_\delta\delta.
\end{split}
 \label{eq:products-averaged-mixed}
\end{equation}
Since $\tau_\delta(0)^2=1$, the diagonal case $x=y=0$ of \eqref{eq:B} with $\eta=2/3$ gives
\begin{equation}
 (\delta\mathsf a_\delta)^2\stackrel{\eqref{eq:lattice-phase}}{=}\delta^2\E_{\delta}[\Phi_\delta(0)^2]\stackrel{\eqref{eq:B}}{\lesssim}\delta.
 \label{eq:products-diagonal-normalization}
\end{equation}
Thus the error $C_\eps\mathsf a_\delta\delta$ vanishes at fixed $\eps$. Taking the mesh limit gives
\begin{equation}
 \limsup_{\delta\to0} \mathsf a_\delta^{-1} e^{\frac{\pi}{2}\phi_\delta[N_\delta(0;0,a\eps)]}
 \stackrel{\eqref{eq:products-averaged-mixed},\,\eqref{eq:products-diagonal-normalization}}{\lesssim} \eps^{1/3} \lim_{\delta\to0} \E_{\delta}[\langle \Phi_\delta,\varphi_{\eps,x}\rangle^2]^{1/2}
 \stackrel{\eqref{eq:microscopic-second},\,\eqref{eq:C-bilinear}}{=} \eps^{1/6} \mathfrak C(\varphi,\varphi)^{1/2}.
 \label{eq:products-b-upper}
\end{equation}
The upper bound in \eqref{eq:conditional-partition} without conditioning and \eqref{eq:products-b-upper} give \eqref{eq:products-endpoint-order}. Multiplying \eqref{eq:products-weighted-hit} by $\mathsf a_\delta^{-1}\mathsf r_\eps e^{\frac{\pi}{2}\phi_\delta[N_\delta(0;0,a\eps)]}|u-y|^{1/3+\zeta}$ and using \eqref{eq:products-b-upper} and \eqref{eq:mollifier} gives \eqref{eq:products-M2-rate}.
\end{proof}

\begin{lemma}\label{prop:products-factor}
Locally uniformly for $u\ne y$, we have
\begin{equation*}
 \lim_{\eps\to0}\limsup_{\delta\to0}
 \left|\frac{2\mathsf a_\delta^2\phi_\delta[\mathcal A_{-\frac{\pi}{2} \varphi_{\delta,\eps,y}^{\tssquare}}(\mathcal L_\delta) \1_{E_\varphi}]}{\phi_\delta[\mathcal A_{-\frac{\pi}{2} \varphi_{\delta,\eps,y}^{\tssquare}}(\mathcal L_\delta)]}
       -\frac12|u-y|^{-1/3}\right|=0.
\end{equation*}
\end{lemma}

\begin{proof}
Fix a compact $K$ and $r>0$. Take $u\in K\cap\delta\Z^2$ and $y\in K$ with $|u-y|\ge r$, and put $s=\sqrt{\eps r}$. For sufficiently small $\eps$ and then sufficiently small $\delta$, we have $E_s,H_s\in\mathcal F_\delta(B_{s/2}(y)^{\complement})$ by the proof of Lemma~\ref{prop:products-M2}. Conditioning on this $\sigma$-field gives
\begin{align*}
\begin{split}
 2\mathsf a_\delta^2 \left|\frac{\phi_\delta[\mathcal A_{-\frac\pi2\varphi_{\delta,\eps,y}^{\tssquare}}(\mathcal L_\delta)\1_{E_s}]}{\phi_\delta[\mathcal A_{-\frac\pi2\varphi_{\delta,\eps,y}^{\tssquare}}(\mathcal L_\delta)]} - \phi_\delta(E_s)\right|
 &\ \stackrel{\mathclap{\eqref{eq:partition-locality}}}{\lesssim}\  2\mathsf a_\delta^2 \phi_\delta(E_s)\bigl((\eps/s)^{1/2}+(\eps/s)^{\beta/2}\bigr)\\
 &\ \stackrel{\mathclap{\eqref{eq:products-enclosure-probability},\,\eqref{eq:T}}}{\lesssim}\  r^{-1/3}\bigl((\eps/s)^{1/2}+(\eps/s)^{\beta/2}\bigr).
\end{split}
\end{align*}
By \eqref{eq:products-enclosure-split} and $s/2\ge C_1\eps$, we have $E_\varphi\setminus E_s\subset H_s\in\mathcal F_\delta(B_{C_1\eps}(y)^{\complement})$. Conditioning on this $\sigma$-field gives
\begin{equation*}
 \frac{2\mathsf a_\delta^2\phi_\delta[\mathcal A_{-\frac\pi2\varphi_{\delta,\eps,y}^{\tssquare}}(\mathcal L_\delta)\1_{E_\varphi\setminus E_s}]}{\phi_\delta[\mathcal A_{-\frac\pi2\varphi_{\delta,\eps,y}^{\tssquare}}(\mathcal L_\delta)]}
 \stackrel{\eqref{eq:conditional-partition}}{\lesssim} 2\mathsf a_\delta^2\phi_\delta(H_s)
 \stackrel{\eqref{eq:products-root-hit}}{\lesssim}r^{-1/3}(s/r)^\zeta.
\end{equation*}
By \eqref{eq:products-enclosure-probability} and \eqref{eq:products-root-hit}, we have $\E_{\delta}[\Phi_\delta(u)\Phi_\delta(y)] - 2\mathsf a_\delta^2 \phi_\delta(E_s)\lesssim r^{-1/3}(s/r)^\zeta$. Since $s/r=\eps/s=\sqrt{\eps/r}$, these estimates and \eqref{eq:T} give the result by taking $\delta\to0$ and then $\eps\to0$.
\end{proof}

For distinct primal vertices $u,y$, define 
\begin{equation}
 \mathbf e_{\delta,\eps}(u,y):=2\mathsf a_\delta\mathsf r_\eps M_\delta(u;\varphi_{\delta,\eps,y}^{\tssquare})-\mathbf c_{\delta,\eps}|u-y|^{-1/3},\qquad\text{where}\quad \mathbf c_{\delta,\eps}:=\frac{\mathsf r_\eps}{2\mathsf a_\delta}\phi_\delta[\mathcal A_{-\frac\pi2\varphi_{\delta,\eps,0}^{\tssquare}}(\mathcal L_\delta)].
 \label{eq:mixed-input}
\end{equation}

\begin{lemma}\label{prop:mixed-shape}
For every compact $K\subset\R^2$ and $r>0$, we have
\begin{equation}
 \lim_{\eps\to0}\limsup_{\delta\to0}
 \sup_{u,y\in K\cap\delta\Z^2,\ |u-y|\ge r}|\mathbf e_{\delta,\eps}(u,y)|=0.
 \label{eq:mixed-error}
\end{equation}
\end{lemma}

\begin{proof}
Fix $0<\eps<r/C$. For all sufficiently small $\delta$, \eqref{eq:loop-positive-mixed-reduction} and \eqref{eq:products-M2-rate} give, uniformly for $u,y\in K\cap\delta\Z^2$ with $|u-y|\ge r$, 
\begin{equation*}
 2\mathsf a_\delta\mathsf r_\eps
 \bigl|M_\delta(u;\varphi_{\delta,\eps,y}^{\tssquare})
 -\phi_\delta[\mathcal A_{-\frac\pi2\varphi_{\delta,\eps,y}^{\tssquare}}(\mathcal L_\delta)\1_{E_\varphi}]\bigr|
 \le C_\eps\mathsf a_\delta\mathsf r_\eps\delta+Cr^{-1/3}(\eps/r)^\zeta.
\end{equation*}
The first term on the right tends to zero as $\delta\to0$ by \eqref{eq:products-diagonal-normalization}. The second tends to zero as $\eps\to0$.

By \eqref{eq:mixed-input} and translation invariance of the full-plane FK law in \eqref{e.phi_delta}, dividing the remaining difference by $2\mathbf c_{\delta,\eps}$ gives the difference in Lemma~\ref{prop:products-factor}. We also have
\begin{equation}
 \limsup_{\delta\to0}2\mathbf c_{\delta,\eps}
 \stackrel{\eqref{eq:products-endpoint-order}}{\lesssim}\mathsf r_\eps\eps^{1/6}
 \stackrel{\eqref{eq:mollifier}}{=}e^{S_\varphi/6}.
 \label{e.limsup2c<}
\end{equation}
This bound is independent of $\eps$, so the uniform convergence in Lemma~\ref{prop:products-factor} yields \eqref{eq:mixed-error}.
\end{proof}

\subsection{A lower bound for the expected number of surrounding loops}
\label{sec:ratio}
Recall $N_\delta(0;r,s)$ from \eqref{eq:enclosing-count}. For $R>0$, let $\mathcal L_{\mathrm{CLE}}$ be the loops of a nested \textbf{conformal loop ensemble} $\mathrm{CLE}_{16/3}$ in $(-R,R)^2$ \cite[Section~4.3 of the arXiv version]{SheffieldCLE}.

\begin{proposition}\label{prop:b-ratio}
For every $c\in(0,1/(3\pi))$ and $s>0$, we have for all sufficiently small $r/s>0$
\begin{equation}
 \liminf_{\delta\to0}\phi_\delta[N_\delta(0;r,s)]\ge c\log\frac{s}{r}.
 \label{eq:b-ratio}
\end{equation}
\end{proposition}

\begin{proof}
For $0<r<s/6$ and $R/s$ sufficiently large, set
\begin{equation*}
 N_{\mathrm{CLE}}(0;r,s):=\#\{\ell\in\mathcal L_{\mathrm{CLE}} : 0\in\operatorname{int}\ell,\ r<\diam\ell<s\}.
\end{equation*}
Let $M_R(t)$ count the loops $\ell\in\mathcal L_{\mathrm{CLE}}$ with $B_t(0)\subset\operatorname{int}\ell$. A loop counted by $M_R(r)-M_R(s/6)$ meets $B_{s/6}(0)$. If $\ell\subset B_{s/3}(0)$, then $2r\le\diam\ell\le 2s/3$, so $\ell$ contributes to $N_{\mathrm{CLE}}(0;r,s)$. By \cite[Lemma~4.2]{MWW}, we have
\begin{equation*}
 \E\#\{\ell\in\mathcal L_{\mathrm{CLE}} : 0\in\operatorname{int}\ell,\ \ell\cap B_{s/6}(0)\ne\varnothing,\ \ell\not\subset B_{s/3}(0)\}\lesssim 1.
\end{equation*}
Let $f_R$ be a conformal map from the unit disk onto $(-R,R)^2$ with $f_R(0)=0$. By \cite[Corollary~3.2, equation~(3.8)]{MWW}, with the coefficient $1/(3\pi)$ for $\kappa=16/3$ from \cite[Theorem~1 and equation~(2)]{SSW}, we have $\E M_R(t) = (3\pi)^{-1}\log(|f_R'(0)|/t) + O(1)$ uniformly in $R>0$ and $0<t\le R/2$. Taking $t=r$ and $t=s/6$ gives
\begin{equation*}
 \E[M_R(r)-M_R(s/6)] = \frac{1}{3\pi}\log\frac{s}{6r} + O(1).
\end{equation*}
Consequently, for some $C$ independent of $r,s,R$, we have
\begin{equation}
 \E N_{\mathrm{CLE}}(0;r,s) \ge \E[M_R(r) - M_R(s/6)] - C \ge c\log\frac{s}{r}
 \label{eq:cle-loop-count}
\end{equation}
whenever $(1/(3\pi)-c)\log(s/r)\ge 2C$.

The distance between two loops is the infimum of $\sup_{t\in[0,1]} |\ell_1(t)-\ell_2(t)|$ over their parametrizations $\ell_1,\ell_2:[0,1]\to\R^2$. By \cite[Theorem~A.1 and equation~(A.1)]{CJN2020}, the FK loop collection under $\phi^0_{\Lambda_R}$ converges in law to $\mathcal L_{\mathrm{CLE}}$ as $\delta\to0$ in the Hausdorff metric induced by this distance. The conditions $0\in\operatorname{int}\ell$ and $r<\diam\ell<s$ define an open set of loops by continuity of diameter and stability of nonzero winding. The count in this open set is lower semicontinuous and is bounded by $N_\delta(0;r,s)$ on the FK collection. By the Portmanteau theorem, we have
\begin{equation}
 \liminf_{\delta\to0} \phi^0_{\Lambda_R}[N_\delta(0;r,s)] \ge \E N_{\mathrm{CLE}}(0;r,s) \stackrel{\eqref{eq:cle-loop-count}}{\ge} c\log(s/r).
 \label{eq:free-loop-count}
\end{equation}

For small $\delta$, $N_\delta(0;r,s)$ is $\mathcal F_\delta(\Lambda_{2s})$-measurable, so conditioning on all edges leaving $\Lambda_R$ being closed gives
\begin{equation*}
 \liminf_{\delta\to0} \phi_\delta[N_\delta(0;r,s)]
 \stackrel{\eqref{eq:kernel-RM}}{\ge} \frac{\liminf_{\delta\to0} \phi^0_{\Lambda_R}[N_\delta(0;r,s)]}{1+Cs/R}
 \stackrel{\eqref{eq:free-loop-count}}{\ge} \frac{c\log(s/r)}{1+Cs/R}.
\end{equation*}
Letting $R\to\infty$ gives \eqref{eq:b-ratio}.
\end{proof}

\subsection{Moment bounds for the signed loop products}
\label{sec:negative}

\begin{lemma}\label{lem:negative-UV}
Let $C_0$ be as defined before Lemma~\ref{prop:local-positive-products} at $p=8$, and fix $a>0$ sufficiently small. Suppose $x,y\in\delta\Z^2$, $0<\eta<\eps\le\frac{|x-y|}{32C_0}$, and $\delta<\frac{a\eta}{100}$. Then we have
\begin{equation}
 \phi_\delta\!\Big[\big|\mathcal A_{\frac{\pi}{2}(\varphi_{\delta,\eps,y}^{\tssquare}-\varphi_{\delta,\eta,x}^{\tssquare})}(\mathcal L_\delta)\big|^2\Big]^{1/2}
 \lesssim e^{-\frac{\pi}{2}\phi_\delta[N_\delta(0;a\eta,a\eps)]}.
 \label{eq:two-majorant}
\end{equation}
Let $\mathcal L_{\delta,+}^{\leq a\eps}:=\{\ell\in\mathcal L_\delta^{\leq a\eps}:\operatorname{int}\ell\cap\supp\varphi_{\delta,\eps,y}^{\tssquare}\ne\varnothing\}$. For every collection $\mathcal L_{\delta,+}^{\leq a\eps}\subseteq\mathcal L\subseteq\mathcal L_\delta$, we have 
\begin{equation}
 \phi_\delta\!\Big[\big|\mathcal A_{\frac{\pi}{2}(\varphi_{\delta,\eps,y}^{\tssquare}-\boldsymbol{\delta}_x)}(\mathcal L)\big|^4\Big]^{1/4}
 \lesssim e^{-\frac{\pi}{2}\phi_\delta[N_\delta(0;0,a\eps)]}.
 \label{eq:point-majorant}
\end{equation}
For fixed $a$, both bounds are uniform over $\delta, x,y,\eta,\eps$ satisfying the prescribed conditions. %The collection $\mathcal L$ in \eqref{eq:point-majorant} may depend on the FK configuration.
\end{lemma}

\begin{proof}
Take $a$ as in Lemma~\ref{prop:local-positive-products} at $p=8$, with $C_\varphi a^2\le 1/4$ and $8\pi a\le c$, where $C_\varphi$ and $c$ are from \eqref{eq:density-bound} and \eqref{eq:kernel-nesting-mgf}, respectively. Put $f=\varphi_{\delta,\eps,y}^{\tssquare}$ and let $g$ be either $\boldsymbol{\delta}_x$ or $\varphi_{\delta,\eta,x}^{\tssquare}$. For a weight $w$, write $p_\ell(w)=\sum_{z\in\operatorname{int}\ell}w(z)$. With $D$ as defined before Lemma~\ref{lem:loop-rooted-cancellation}, the addition formulas and $|D(v-1)|\le D(v)$ give, for $u,v\in[0,1]$,
\begin{equation}
 |D(v-u)| = \bigl|\cos(\tfrac{\pi}{2} u) D(v) + \sin(\tfrac{\pi}{2} u) D(v-1)\bigr| \le D(u) D(v).
 \label{eq:factor-inequalities}
\end{equation}
The supports of $f$ and $g$ are more than $a\eps$ apart, so $p_\ell(f)p_\ell(g)=0$ for $\diam\ell\le a\eps$. By \eqref{eq:density-bound}, $p_\ell(f)\le 1/4$ for these loops. Thus we have
\begin{equation*}
 |D(p_\ell(g)-p_\ell(f))| = D(-p_\ell(f)) D(p_\ell(g)) \stackrel{\eqref{eq:loop-factor-log}}{\le} e^{-\pi p_\ell(f)} D(p_\ell(f)) D(p_\ell(g)).
\end{equation*}

Let $\mathcal L_{\delta,+}^{\leq a\eps}\subseteq\mathcal L\subseteq\mathcal L_\delta$. Multiplying the bounds for the factors of \eqref{eq:loop-observable}, with \eqref{eq:factor-inequalities} for $\diam\ell>a\eps$, and using $D\ge1$ on $[0,1]$, we obtain
\begin{equation*}
 \begin{split}
  |\mathcal A_{\frac{\pi}{2}(f-g)}(\mathcal L)|
  &\le e^{-\pi \sum_{\ell\in\mathcal L_{\delta,+}^{\leq a\eps}} p_\ell(f)} \mathcal A_{-\frac{\pi}{2}f}(\mathcal L) \mathcal A_{-\frac{\pi}{2}g}(\mathcal L)\\
  &\stackrel{\mathclap{\eqref{e.A_delta,s,t=}}}{\le} e^{-\pi A_{\delta;0,a\eps}} \mathcal A_{-\frac{\pi}{2}f}(\mathcal L_\delta) \mathcal A_{-\frac{\pi}{2}g}(\mathcal L).
 \end{split}
\end{equation*}

By the Cauchy--Schwarz inequality, we have
\begin{equation*}
 \phi_\delta\bigl[e^{-4\pi A_{\delta;0,a\eps}} \mathcal A_{-\frac{\pi}{2}f}(\mathcal L_\delta)^4\bigr]^{1/4}
 \stackrel{\eqref{eq:positive-majorant}}{\lesssim} e^{\frac{\pi}{2}\phi_\delta[N_\delta(0;0,a\eps)]} \phi_\delta[e^{-8\pi A_{\delta;0,a\eps}}]^{1/8}
 \stackrel{\eqref{eq:kernel-nesting-mgf}}{\lesssim} e^{-\frac{\pi}{2}\phi_\delta[N_\delta(0;0,a\eps)]}.
\end{equation*}
Taking $g=\boldsymbol{\delta}_x$, for which $\mathcal A_{-\frac{\pi}{2}g}(\mathcal L)=1$, proves \eqref{eq:point-majorant}. For $g=\varphi_{\delta,\eta,x}^{\tssquare}$ and $\mathcal L=\mathcal L_\delta$, the Cauchy--Schwarz inequality gives
\begin{equation*}
 \begin{split}
 \phi_\delta[|\mathcal A_{\frac{\pi}{2}(f-g)}(\mathcal L_\delta)|^2]^{1/2}
 &\le \phi_\delta[e^{-4\pi A_{\delta;0,a\eps}}\mathcal A_{-\frac{\pi}{2}f}(\mathcal L_\delta)^4]^{1/4}
 \phi_\delta[\mathcal A_{-\frac{\pi}{2}g}(\mathcal L_\delta)^4]^{1/4}\\
 &\stackrel{\eqref{eq:positive-majorant}}{\lesssim} e^{\frac{\pi}{2}\phi_\delta[N_\delta(0;0,a\eta)-N_\delta(0;0,a\eps)]} = e^{-\frac{\pi}{2}\phi_\delta[N_\delta(0;a\eta,a\eps)]},
 \end{split}
\end{equation*}
which proves \eqref{eq:two-majorant}.
\end{proof}
\makeatletter\if@twoside\@mparswitchtrue\fi\makeatother

\subsection{Replacing the smaller smooth charge by a point charge}
\label{sec:factorization}

\begin{proposition}\label{prop:asymmetric}
Fix $a,C_0$ as in Lemma~\ref{lem:negative-UV}. Let $\zeta$ be as in \eqref{eq:annular-crossing}, and take $\beta,\Lambda$ as in \eqref{eq:partition-locality}, with $\Lambda\ge64$. Suppose $d>0$, $0<\eps\le d/(32C_0)$, $0<s\le d/256$ and $0<\eta<\min\{\eps,s/\Lambda\}$. For primal vertices $x,y$, put $f=\varphi_{\delta,\eps,y}^{\tssquare}$ and $g=\varphi_{\delta,\eta,x}^{\tssquare}$. Then
\begin{equation}
\begin{split}
 \limsup_{\delta\to0}\sup_{\substack{x,y\in\delta\Z^2\\|x-y|\ge d}}
 e^{\frac{\pi}{2}\phi_\delta[N_\delta(0;a\eta,a\eps)]}
 \left|\E_{\delta} e^{\ii\pi\langle f-g,H_\delta\rangle_{\tssquare}}
 -\phi_\delta[\mathcal A_{-\frac{\pi}{2}g}(\mathcal L_\delta)]M_\delta(x;f)\right|\\
 \lesssim (\eta/s)^{\zeta/2}+(s/d)^{\zeta/2}+(\eta/s)^{1/2}+(\eta/s)^{\beta/2}.
\end{split}
 \label{eq:asymmetric}
\end{equation}
The constant depends only on $\varphi$ and the fixed constants in the hypotheses.
\end{proposition}

\begin{proof}
We define the normalized products by
\begin{gather*}
  U := e^{\frac{\pi}{2} \phi_\delta[N_\delta(0;a\eta,a\eps)]} \mathcal A_{\frac{\pi}{2}(f-g)}(\mathcal L_\delta),\qquad
  P := e^{-\frac{\pi}{2} \phi_\delta[N_\delta(0;0,a\eta)]} \mathcal A_{-\frac{\pi}{2}g}(\mathcal L_\delta), \\
  \text{and}\qquad Q := e^{\frac{\pi}{2} \phi_\delta[N_\delta(0;0,a\eps)]} \mathcal A_{\frac{\pi}{2}(f-\boldsymbol{\delta}_x)}(\mathcal L_\delta).
\end{gather*}
By \eqref{eq:BKW-products}, the quantity inside the supremum is $|\phi_\delta[U]-\phi_\delta[P]\phi_\delta[Q]|$. For $\delta<a\eta/100$, equations \eqref{eq:two-majorant}, \eqref{eq:positive-majorant} and \eqref{eq:point-majorant} give $\phi_\delta[U^2]+\phi_\delta[P^4]+\phi_\delta[Q^4]\lesssim1$, uniformly in $|x-y|\ge d$.

\smallskip
\emph{Step 1. Replacing $g$ by the point charge at $x$.}
With $K_\delta$ from \eqref{def:annular-crossings}, we claim that
\begin{equation}
 U=PQ\qquad\text{on }\{K_\delta(x;2\eta,s/2)=0\}.
 \label{eq:good-identity}
\end{equation}
On the event in \eqref{eq:good-identity}, a loop $\ell$ meeting $B_{2\eta}(x)$ stays in $B_s(x)$, since otherwise it crosses from radius $2\eta$ to $s/2$. Its interior is disjoint from $\supp f$, so the enclosed charge for $\frac{\pi}{2}(f-\boldsymbol{\delta}_x)$ is $-\frac{\pi}{2}\1_{\{x\in\operatorname{int}\ell\}}$. By \eqref{eq:loop-observable}, we obtain
\begin{equation*}
 \mathcal A_{\frac{\pi}{2}(f-g)}(\{\ell\}) = \mathcal A_{-\frac{\pi}{2}g}(\{\ell\}), \qquad \mathcal A_{\frac{\pi}{2}(f-\boldsymbol{\delta}_x)}(\{\ell\}) = 1.
\end{equation*}
If $\ell$ is disjoint from $B_{2\eta}(x)$, the ball lies entirely inside or entirely outside $\ell$, so we have
\begin{equation*}
 \mathcal A_{\frac{\pi}{2}(f-g)}(\{\ell\}) = \mathcal A_{\frac{\pi}{2}(f-\boldsymbol{\delta}_x)}(\{\ell\}), \qquad \mathcal A_{-\frac{\pi}{2}g}(\{\ell\}) = 1.
\end{equation*}
Multiplying the factors and using \eqref{eq:enclosing-count} for the prefactors proves \eqref{eq:good-identity}. 

\begin{samepage}
By H\"older's inequality, we have
\begin{equation}
 |\phi_\delta[U-PQ]| \stackrel{\mathclap{\eqref{eq:good-identity}}}{\le} \phi_\delta\bigl[|U-PQ| \1_{\{K_\delta(x;2\eta,s/2)\ge1\}}\bigr] \lesssim \phi_\delta(K_\delta(x;2\eta,s/2)\ge1)^{1/2} \stackrel{\mathclap{\eqref{eq:annular-crossing}}}{\lesssim}(\eta/s)^{\zeta/2}.
 \label{eq:first-factor-error}
\end{equation}
\end{samepage}

\smallskip
\emph{Step 2. Restricting $Q$ to loops outside $B_{2s}(x)$.}
Let $Q_s$ be $Q$ with the product restricted to loops disjoint from $B_{2s}(x)$. Every loop in $\mathcal L_{\delta,+}^{\leq a\eps}$ from Lemma~\ref{lem:negative-UV} lies in $B_{\eps+\delta+a\eps}(y)$, disjoint from $B_{2s}(x)$, so \eqref{eq:point-majorant} gives $\phi_\delta[Q_s^4] \lesssim 1$.

The crossing argument in the proof of \eqref{eq:good-identity} gives $Q=Q_s$ when $K_\delta(x;4s,d/4)=0$. Using the fourth-moment bounds for $P,Q,Q_s$ as in Step~1, we get
\begin{equation}
 |\phi_\delta[P(Q-Q_s)]|+\phi_\delta[P]\,|\phi_\delta[Q-Q_s]|
 \lesssim\phi_\delta(K_\delta(x;4s,d/4)\ge1)^{1/2} \stackrel{\eqref{eq:annular-crossing}}{\lesssim}(s/d)^{\zeta/2}.
 \label{eq:second-factor-error}
\end{equation}

\smallskip
\emph{Step 3. Conditioning on the exterior of $B_s(x)$.}
By \eqref{eq:partition-locality} at center $x$ and scale $\eta$, we have
\begin{equation}
 \bigl|\phi_\delta[PQ_s]-\phi_\delta[P]\phi_\delta[Q_s]\bigr|
 =\bigl|\phi_\delta[(\phi_\delta[P\mid\mathcal F_\delta(B_s(x)^{\complement})]-\phi_\delta[P])Q_s]\bigr|
 \lesssim (\eta/s)^{1/2}+(\eta/s)^{\beta/2}.
 \label{eq:third-factor-error}
\end{equation}
Combining \eqref{eq:first-factor-error}--\eqref{eq:third-factor-error} gives \eqref{eq:asymmetric}.
\end{proof}

\subsection{Determination of the mixed-covariance constant}
\label{sec:calibrate}

\begin{proposition}\label{prop:calibration}
For the mollifier $\varphi$ fixed in \eqref{eq:mollifier}, the coefficient $\mathbf c_{\delta,\eps}$ defined in \eqref{eq:mixed-input} satisfies
\begin{equation}
 \lim_{\eps\to0}\limsup_{\delta\to0}|\mathbf c_{\delta,\eps}-1|=0.
 \label{eq:calibration}
\end{equation}
\end{proposition}

\begin{proof}

For distinct $x,y\in\R^2$, let $x^\delta,y^\delta$ be the cell vertices defined before \eqref{eq:normalization}. For $\eps,\eta>0$ with $\eps+\eta<|x-y|$, write $f=\varphi_{\delta,\eps,y^\delta}^{\tssquare}$ and $g=\varphi_{\delta,\eta,x^\delta}^{\tssquare}$. By \eqref{eq:face-weights} and \eqref{eq:face-pairing}, $\langle f-g,H_\delta\rangle_{\tssquare}=\langle H_\delta^{\tssquare},\varphi_{\eps,y^\delta}-\varphi_{\eta,x^\delta}\rangle$. By \eqref{eq:arms-circle-translation}, we have
\begin{equation*}
 \bigl|\E_{\delta} e^{\ii\pi\langle f-g,H_\delta\rangle_{\tssquare}} - \E_{\delta} e^{\ii\pi\langle H_\delta^{\tssquare},\varphi_{\eps,y}-\varphi_{\eta,x}\rangle}\bigr| \lesssim_{\eps,\eta} \delta.
\end{equation*}
For fixed $\eps,\eta$, we obtain
\begin{equation}
 \lim_{\delta\to0} \mathsf r_\eps\mathsf r_\eta \E_{\delta} e^{\ii\pi\langle f-g,H_\delta\rangle_{\tssquare}} \stackrel{\eqref{eq:height-characteristic}}{=} \mathsf r_\eps\mathsf r_\eta e^{-\frac{\pi^2}{2} \E[\langle h,\varphi_{\eps,y}-\varphi_{\eta,x}\rangle^2]} \stackrel{\eqref{eq:continuum-two-scale}}{=} e^{\frac{1}{3} G_{\eps,\eta}(y,x)} = |x-y|^{-1/3}.
 \label{eq:Gaussian-neutral}
\end{equation}
By the definition of $G_{\eps,\eta}$ in \eqref{eq:regularized-log-kernel} and the mean-value property on the disjoint balls $B_\eps(y)$ and $B_\eta(x)$, we have $G_{\eps,\eta}(y,x)=-\log|x-y|$.

Take $x=0$, $y=e_1$ and fix $0<\eps<1/(64C_0)$, with $C_0$ from Lemma~\ref{lem:negative-UV}. For sufficiently small $\eta<\eps$, take $d=1/2$ and $s=\sqrt\eta$ in Proposition~\ref{prop:asymmetric}. Since $|e_1^\delta|\ge d$ for sufficiently small $\delta$, we can use \eqref{eq:asymmetric} at $0,e_1^\delta$ with right-hand side $\lesssim \eta^{\min\{\zeta,1,\beta\}/4}$. Choose $c\in(0,1/(3\pi))$ such that $1/6-\pi c/2<\min\{\zeta,1,\beta\}/4$. By \eqref{eq:b-ratio} and \eqref{eq:mollifier}, for sufficiently small $\eta/\eps$ we have
\begin{equation}
 \limsup_{\delta\to0} \mathsf r_\eps\mathsf r_\eta e^{-\frac{\pi}{2} \phi_\delta[N_\delta(0;a\eta,a\eps)]} \lesssim \eps^{-1/3}(\eps/\eta)^{1/6-\pi c/2}.
 \label{eq:scale-cancellation}
\end{equation}
Since $\eta^{\min\{\zeta,1,\beta\}/4}(\eps/\eta)^{1/6-\pi c/2}\to0$ as $\eta\to0$, combining \eqref{eq:asymmetric}, \eqref{eq:scale-cancellation} and \eqref{eq:Gaussian-neutral} gives
\begin{equation*}
 \lim_{\eta\to0} \limsup_{\delta\to0}
 \bigl|1-\mathsf r_\eps\mathsf r_\eta \phi_\delta[\mathcal A_{-\frac{\pi}{2}g}(\mathcal L_\delta)] M_\delta(0;f)\bigr| = 0.
\end{equation*}
By \eqref{eq:mixed-input}, we have
\begin{equation}
 \mathsf r_\eps\mathsf r_\eta \phi_\delta[\mathcal A_{-\frac{\pi}{2}g}(\mathcal L_\delta)] M_\delta(0;f)
 = 2\mathbf c_{\delta,\eta} \mathsf a_\delta \mathsf r_\eps M_\delta(0;f)
 = \mathbf c_{\delta,\eta}\bigl(\mathbf c_{\delta,\eps}|e_1^\delta|^{-1/3}+\mathbf e_{\delta,\eps}(0,e_1^\delta)\bigr).
 \label{eq:product-algebra}
\end{equation}
For each fixed $t>0$, \eqref{eq:loop-observable}, \eqref{eq:mixed-input} and \eqref{e.limsup2c<} give $0\le\mathbf c_{\delta,t}\lesssim_\varphi 1$ for sufficiently small $\delta$. Using \eqref{eq:product-algebra}, these bounds at $t=\eta,\eps$ and $|e_1^\delta|\to1$ as $\delta\to0$, we obtain, for all sufficiently small $\eps$,
\begin{equation}
 \limsup_{\eta\to0}\limsup_{\delta\to0}
 |1-\mathbf c_{\delta,\eta}\mathbf c_{\delta,\eps}|
 \lesssim_\varphi \limsup_{\delta\to0}|\mathbf e_{\delta,\eps}(0,e_1^\delta)|.
 \label{eq:product-error}
\end{equation}
Now \eqref{eq:mixed-error} gives
\begin{equation}
 \lim_{\eps\to0}\limsup_{\eta\to0}\limsup_{\delta\to0}
 |1-\mathbf c_{\delta,\eta}\mathbf c_{\delta,\eps}|=0.
 \label{eq:product-limit}
\end{equation}

Fix $0<\rho<1$. By \eqref{eq:product-limit}, for every sufficiently small $\eps$ there are $0<\xi<\eta<\eps$ such that the three products in the quotient below lie in $[1-\rho,1+\rho]$ for all sufficiently small $\delta$. We have
\begin{equation*}
 \frac{(1-\rho)^2}{1+\rho}
 \le \mathbf c_{\delta,\eps}^{\,2}
 = \frac{(\mathbf c_{\delta,\eps}\mathbf c_{\delta,\eta})(\mathbf c_{\delta,\eps}\mathbf c_{\delta,\xi})}
 { \mathbf c_{\delta,\eta}\mathbf c_{\delta,\xi}}
 \le \frac{(1+\rho)^2}{1-\rho}.
\end{equation*}
Since every loop factor in \eqref{eq:mixed-input} is positive by \eqref{eq:loop-observable}, we have $\mathbf c_{\delta,\eps}\ge0$, and letting $\rho\to0$ proves \eqref{eq:calibration}. 
\end{proof}

\begin{proof}[Proof of Proposition~\ref{prop:intro-moments}]
For $x,y\in K$ with $|x-y|\ge r$, the vertices $x^\delta,y^\delta$ lie in a fixed compact enlargement of $K$ and are at distance at least $r/2$ for small $\delta$. Equations~\eqref{eq:M-mixed} and~\eqref{eq:mixed-input} give
\begin{equation*}
 2\E_\delta[\Phi_\delta(x^\delta)\Psi_{\delta,\eps}(y^\delta)]=\mathbf c_{\delta,\eps}|x^\delta-y^\delta|^{-1/3}+\mathbf e_{\delta,\eps}(x^\delta,y^\delta).
\end{equation*}
Uniformly over these points, $\bigl||x^\delta-y^\delta|^{-1/3}-|x-y|^{-1/3}\bigr|=O_r(\delta)$. Applying \eqref{eq:mixed-error} and \eqref{eq:calibration} proves \eqref{e.intro-PhiPsi}.
\end{proof}

\section{Joint convergence and proof of Theorem~\ref{thm:field}}
\label{sec:closure}

We compare $\Phi_\delta$ with $\Psi_{\delta,\eps}$ in local Sobolev spaces, then use Lemma~\ref{prop:height-phase} to obtain the joint convergence in Theorem~\ref{thm:field}. Recall from \eqref{eq:lattice-phase} and \eqref{eq:lattice-regularization} that $\Phi_\delta(x)=\mathsf a_\delta\tau_\delta(x^\delta)$ and $\Psi_{\delta,\eps}(x)=\mathsf r_\eps\cos(\pi\langle H_\delta^{\tssquare},\varphi_{\eps,x}\rangle)$. The field $\Psi$ is defined by \eqref{eq:continuum-construction}.

Recall the Green's function $J_s$ of $(1-\Delta)^s$ from \eqref{eq:sobolev-kernel} and $G_{\eps,\eta}$ from \eqref{eq:regularized-log-kernel}.

\begin{lemma}\label{lem:sobolev-tightness}
For $s\in(1/6,1)$, $\zeta\in C_{\mathrm c}^\infty(\R^2;\R)$ and $\eps\in(0,1)$, we have
\begin{equation}
 \begin{split}
  \lim_{\delta\to0}\E_{\delta}\|\zeta\Phi_\delta\|_{\mathrm H^{-s}}^2
  &=\frac12\iint\zeta(x)\zeta(y)J_s(x-y)|x-y|^{-1/3}\dd x\dd y,\\
  \lim_{\delta\to0}\E_{\delta}\|\zeta\Psi_{\delta,\eps}\|_{\mathrm H^{-s}}^2
  &=\frac12\iint\zeta(x)\zeta(y)J_s(x-y)e^{\frac13 G_{\eps,\eps}(x,y)}\dd x\dd y.
 \end{split}
 \label{eq:strong-microscopic}
\end{equation}
\end{lemma}

\begin{proof}
By \eqref{eq:sobolev-integral}, we have
\begin{equation*}
 \E_{\delta}\|\zeta\Phi_\delta\|_{\mathrm H^{-s}}^2=\iint\zeta(x)\zeta(y)J_s(x-y)\E_{\delta}[\Phi_\delta(x)\Phi_\delta(y)]\dd x\dd y.
\end{equation*}
By \eqref{eq:B} with $0<\gamma<2s-1/3$ and \eqref{eq:sobolev-kernel-bound}, the integrand is dominated on $\supp\zeta\times\supp\zeta$ by an integrable multiple of $|x-y|^{2s-2-1/3-\gamma}$. Dominated convergence and \eqref{eq:T} give the first limit. For the second limit, use \eqref{eq:sobolev-integral} with $\zeta\Psi_{\delta,\eps}$. At fixed $\eps$, the bound $|\E_{\delta}[\Psi_{\delta,\eps}(x)\Psi_{\delta,\eps}(y)]|\le\mathsf r_\eps^2$ and \eqref{eq:sobolev-kernel-bound} allow us to integrate the pointwise limit in \eqref{eq:regularized-covariance-limit} by dominated convergence.
\end{proof}

\begin{proof}[Proof of Theorem~\ref{thm:field}]
\smallskip
\emph{Step 1. Convergence in $\mathrm H^{-s}$.}
Fix $s\in(1/6,1)$ and $\zeta\in C_{\mathrm c}^\infty(\R^2;\R)$. We first compare $\Phi_\delta$ with the field $y\mapsto\Psi_{\delta,\eps}(y^\delta)$. Apply \eqref{eq:arms-circle-translation} to $f=\varphi_{\eps,0}$ at $x=y$, with $b=y^\delta-y$. Since $|y^\delta-y|\le\sqrt2\,\delta$, the Lipschitz bound for the cosine and $\|\cdot\|_{\mathrm H^{-s}}\le\|\cdot\|_{\mathrm L^2}$ give, for fixed $\eps\in(0,1)$,
\begin{equation*}
 \E_{\delta}\|\zeta(\Psi_{\delta,\eps}((\cdot)^\delta)-\Psi_{\delta,\eps})\|_{\mathrm H^{-s}}^2
 \le \int |\zeta(y)|^2 \E_{\delta}|\Psi_{\delta,\eps}(y^\delta)-\Psi_{\delta,\eps}(y)|^2\dd y
 \lesssim_\eps \|\zeta\|_{\mathrm L^2}^2\delta^2.
\end{equation*}
Expanding the square gives
\begin{equation*}
 \E_{\delta}\|\zeta(\Phi_\delta-\Psi_{\delta,\eps}((\cdot)^\delta))\|_{\mathrm H^{-s}}^2=\E_{\delta}\|\zeta\Phi_\delta\|_{\mathrm H^{-s}}^2-2\E_{\delta}\langle\zeta\Phi_\delta,\zeta\Psi_{\delta,\eps}((\cdot)^\delta)\rangle_{\mathrm H^{-s}}+\E_{\delta}\|\zeta\Psi_{\delta,\eps}((\cdot)^\delta)\|_{\mathrm H^{-s}}^2.
\end{equation*}
For fixed $\eps$, the translation bound gives the same mesh limit for the two regularized second moments by the triangle inequality. By \eqref{eq:strong-microscopic}, $\lim_{\eps\to0}\lim_{\delta\to0}\E_{\delta}\|\zeta\Psi_{\delta,\eps}\|_{\mathrm H^{-s}}^2$ equals $\lim_{\delta\to0}\E_{\delta}\|\zeta\Phi_\delta\|_{\mathrm H^{-s}}^2$, using \eqref{eq:continuum-majorant} and the pointwise limit of $G_{\eps,\eps}$ from Lemma~\ref{lem:continuum}. It suffices to show
\begin{equation}
 \lim_{\eps\to0}\limsup_{\delta\to0}\biggl|\E_{\delta}\langle\zeta\Phi_\delta,\zeta\Psi_{\delta,\eps}((\cdot)^\delta)\rangle_{\mathrm H^{-s}}-\frac12\iint\zeta(y)\zeta(z)J_s(y-z)|y-z|^{-1/3}\dd y\dd z\biggr|=0.
 \label{eq:integrated-mixed}
\end{equation}

For $t\in(0,1)$, the functions $\varphi_{t,u}$ in \eqref{eq:mollifier} satisfy $\int\varphi_{t,u}(y)\dd u=1$ for every $y\in\R^2$, so \eqref{eq:sobolev-integral} gives
\begin{equation*}
 \E_{\delta}\langle\zeta\Phi_\delta,\zeta\Psi_{\delta,\eps}((\cdot)^\delta)\rangle_{\mathrm H^{-s}}=\iiiint\zeta(y)\zeta(z)J_s(y-z)\varphi_{t,u}(y)\varphi_{t,v}(z)\E_{\delta}[\Phi_\delta(y)\Psi_{\delta,\eps}(z^\delta)]\dd y\dd z\dd u\dd v.
\end{equation*}
If $|u-v|>4t$, then $|y-z|\ge2t$ on the supports of $\zeta\varphi_{t,u}$ and $\zeta\varphi_{t,v}$. Since $\Phi_\delta(y)=\Phi_\delta(y^\delta)$, we obtain
\begin{equation*}
 \begin{split}
 &\biggl|\iiiint_{|u-v|>4t}\zeta(y)\zeta(z)J_s(y-z)\varphi_{t,u}(y)\varphi_{t,v}(z)\bigl(\E_{\delta}[\Phi_\delta(y)\Psi_{\delta,\eps}(z^\delta)]-\tfrac12|y-z|^{-1/3}\bigr)\dd y\dd z\dd u\dd v\biggr|\\
 \lesssim_{\zeta,s}{} & \sup_{\substack{y,z\in\supp\zeta\\|y-z|\ge2t}}\bigl|\E_{\delta}[\Phi_\delta(y^\delta)\Psi_{\delta,\eps}(z^\delta)]-\tfrac12|y-z|^{-1/3}\bigr|.
 \end{split}
\end{equation*}
By Proposition~\ref{prop:intro-moments} with $K=\supp\zeta$ and $r=2t$, the $\limsup_{\delta\to0}$ of the right side tends to zero as $\eps\to0$.

For fixed $t,\eps$, the translation bound with $\zeta\varphi_{t,u}$ in place of $\zeta$ and the triangle inequality in $\mathrm L^2(\dd u\times\mathbb P_\delta;\mathrm H^{-s})$ give the same limit for the integrated second moments of the two regularized fields, since $\int\|\zeta\varphi_{t,u}\|_{\mathrm L^2}^2\dd u=t^{-2}\|\zeta\|_{\mathrm L^2}^2\|\varphi\|_{\mathrm L^2}^2$. For the integral over $|u-v|\le4t$, the Cauchy--Schwarz inequality gives
\begin{equation}
 \begin{split}
  &\limsup_{\delta\to0}\iint_{|u-v|\le4t}|\E_{\delta}\langle\zeta\varphi_{t,u}\Phi_\delta,\zeta\varphi_{t,v}\Psi_{\delta,\eps}((\cdot)^\delta)\rangle_{\mathrm H^{-s}}|\dd u\dd v\\
 &\qquad\lesssim t^2\lim_{\delta\to0}\int\E_{\delta}[\|\zeta\varphi_{t,u}\Phi_\delta\|_{\mathrm H^{-s}}^2+\|\zeta\varphi_{t,u}\Psi_{\delta,\eps}\|_{\mathrm H^{-s}}^2]\dd u\\
 &\qquad\lesssim\iint_{|y-z|\le2t}|\zeta(y)\zeta(z)|J_s(y-z)|y-z|^{-1/3}\dd y\dd z.
\end{split}
 \label{eq:near-mixed}
\end{equation}
For the last inequality we apply \eqref{eq:strong-microscopic} with $\zeta\varphi_{t,u}$ in place of $\zeta$ and bound $e^{G_{\eps,\eps}(y,z)/3}$ using \eqref{eq:continuum-two-scale} and \eqref{eq:continuum-majorant}. The bound $t^2\int\varphi_{t,u}(y)\varphi_{t,u}(z)\dd u\lesssim\1_{\{|y-z|\le2t\}}$ gives the displayed integral and preserves the integrability of the dominating kernels for fixed $t,\eps$.

For the continuum term over $|u-v|\le4t$, we have $|y-z|\le6t$ on the supports of the two mollifiers. Its absolute value is therefore bounded by the same integral with $6t$ in place of $2t$. By \eqref{eq:sobolev-kernel-bound}, both integrals are $O(t^{2s-1/3})$. Letting $t\to0$ proves \eqref{eq:integrated-mixed}.

The square expansion gives the first limit in \eqref{eq:Sobolev-replacement} with $\Psi_{\delta,\eps}((\cdot)^\delta)$ in place of $\Psi_{\delta,\eps}$. The translation bound and the triangle inequality give the limit for $\Psi_{\delta,\eps}$.

\smallskip
\emph{Step 2. Joint convergence.}
Fix $s>1/6$, $t>0$ and write $V_\delta:=H_\delta^{\tssquare}-\langle H_\delta^{\tssquare},\chi\rangle$. For $x,u,y,v$ in a compact set $K\supset\supp\chi$, \eqref{eq:height-increment-regularity} bounds the absolute value of the expected product of the increments of $H_\delta^{\tssquare}$ from $u$ to $x$ and from $v$ to $y$ by $C_K\sum_{z\in\{x,u\},\,w\in\{y,v\}}L(z-w)$, where $L(z):=1+\log^+(1/|z|)$ and $L(0):=+\infty$. Indeed, the increment lengths are bounded and each point lies within $\delta/2$ of its face center, so $|z-w|\le |z_c-w_c|+\delta$ for the centers $z_c,w_c$ of their respective cells. Integrating against $\chi(u)\chi(v)\dd u\dd v$ gives $|\E_{\delta}[V_\delta(x)V_\delta(y)]|\lesssim_{K,\chi}L(x-y)$ for $x\ne y$, since $L$ is locally integrable. For $0<a<\min\{t,1\}$ and $\zeta\in C_{\mathrm c}^\infty(\R^2;\R)$ supported in $K$, \eqref{eq:sobolev-integral} and \eqref{eq:sobolev-kernel-bound} give
\begin{equation*}
 \sup_{0<\delta\le1}\E_{\delta}\|\zeta V_\delta\|_{\mathrm H^{-a}}^2\lesssim_{K,\chi,a}\iint_{K\times K}|\zeta(x)\zeta(y)|\,|x-y|^{2a-2}L(x-y)\dd x\dd y<\infty.
\end{equation*}
Compact embedding from $\mathrm H^{-a}$ to $\mathrm H^{-t}$ on fixed support, applied along a compact exhaustion, gives tightness in $\mathrm H^{-t}_{\loc}$. Since $\mathbb T$ is compact and pairings against $\mathcal D_0$ determine a distribution modulo constants, \eqref{eq:height-phase} identifies the joint limit of $(H_\delta^{\tssquare},\Theta_\delta)$ as $(h,\Theta)$.

For fixed $\eps>0$, the tests $\varphi_{\eps,x}-\chi$ have common compact support and uniformly bounded $\mathrm H^t$ norms as $x$ ranges over a compact set. Hence $x\mapsto\mathsf r_\eps\cos(\theta+\pi\langle v,\varphi_{\eps,x}-\chi\rangle)$ depends continuously on $(v,\theta)\in(\mathrm H^{-t}_{\loc}/\R)\times\mathbb T$ in the locally uniform topology, which implies convergence in $\mathrm H^{-s}_{\loc}$. By \eqref{eq:lattice-regularization}, $(\Psi_{\delta,\eps},H_\delta^{\tssquare},\Theta_\delta)$ therefore converges in law to $(\Psi_\eps,h,\Theta)$.

It remains to check that for every $\zeta\in C_{\mathrm c}^\infty(\R^2;\R)$, we have
\begin{equation}
 \lim_{\eps\to0}\limsup_{\delta\to0}\E_{\delta}\|\zeta(\Phi_\delta-\Psi_{\delta,\eps})\|_{\mathrm H^{-s}}^2=0,\qquad\lim_{\eps\to0}\E\|\zeta(\Psi_\eps-\Psi)\|_{\mathrm H^{-s}}^2=0.
 \label{eq:Sobolev-replacement}
\end{equation}
The first limit follows from Step~1, with continuous inclusion for $s\ge1$. The second follows from \eqref{eq:continuum-construction}. Applying these estimates to a countable family of cutoffs defining the local topology, the converging-together theorem yields \eqref{eq:field}.

\smallskip
\emph{Step 3. The atomic convention.}
For $f\in C_{\mathrm c}^1(\R^2;\R)$ supported in a fixed compact set, the mean-value estimate on each cell and the diagonal bound \eqref{eq:products-diagonal-normalization} give
\begin{equation*}
 \bigl|\mathsf a_\delta\delta^2\sum_{u\in \delta\Z^2}\tau_\delta(u)f(u)-\langle \Phi_\delta,f\rangle\bigr|\lesssim \mathsf a_\delta\delta\|\nabla f\|_\infty\lesssim\delta^{1/2}\|\nabla f\|_\infty.
\end{equation*}
This uniform bound gives convergence in $\mathcal D'$, so \eqref{eq:field} proves the atomic assertion.
\end{proof}

\appendix 
\section{Proof of Lemma~\ref{lem:state-construction}}\label{s.appendix}

\smallskip
\emph{Step 1. Construction of $\mathbb P_\delta$ and proof of \textup{(\ref{item:state-pair})} and \textup{(\ref{item:state-AT})}.}
Fix an even domain $D$ as defined before \eqref{eq:spin-compatibility}. Identify the boundary circuit $\partial D$ to one vertex $\partial$ and delete its edges. In this step, $(V_D,E_D)$ denotes the resulting multigraph embedded in the sphere. Its dual is $(V_D^*,E_D^*)$, and every remaining primal edge $e$ has a dual edge $e^*$. Deleted edges contribute no disagreements because $\tau|_{\partial D}=+1$. Fix $\tau:V_D\to\{-1,1\}$ with $\tau(\partial)=+1$.
Write $E_=(\tau):=\{uv\in E_D:\tau(u)=\tau(v)\}$ and $E_{\ne}(\tau):=E_D\setminus E_=(\tau)$.

For a dual-spin configuration $\tau^*:V_D^*\to\{-1,1\}$, define its set of disagreements as a set of primal edges by
\begin{equation*}
 F(\tau^*):=\{e\in E_D:e^*=u^*v^*\text{ and }\tau^*(u^*)\ne\tau^*(v^*)\}.
\end{equation*}
Around each primal vertex $u$, list the dual vertices corresponding to its incident faces in cyclic order. Each edge of $F(\tau^*)$ incident to $u$ records a sign change in this cyclic list. The number of sign changes is even because the list returns to its initial spin. Thus we have $\deg_{F(\tau^*)}(u)\in2\Z$ for every $u\in V_D$, where a loop edge contributes two to the degree.

Conversely, let $F\subset E_D$ satisfy $\deg_F(u)\in2\Z$ for every $u\in V_D$. Fix a dual vertex $v_0^*$ and a sign $\boldsymbol{\epsilon}\in\{-1,1\}$. For each $v^*\in V_D^*$, choose a simple dual path $\gamma^*$ from $v_0^*$ to $v^*$ and set
\begin{equation*}
 \tau^*(v^*):=\boldsymbol{\epsilon}(-1)^{\#\{e\in F:e^*\in\gamma^*\}}.
\end{equation*}
This value is independent of the chosen path. Indeed, for a simple dual cycle, let $S\subset V_D$ be the vertices on one side. The number of edges of $F$ crossed by the cycle is congruent modulo $2$ to $\sum_{u\in S}\deg_F(u)$, hence is even. Decomposing any closed dual walk into cycles gives the same parity conclusion. It follows that $F(\tau^*)=F$. Since the dual graph is connected, prescribing $\tau^*(v_0^*)=\boldsymbol{\epsilon}$ determines every other spin. The two choices of $\boldsymbol{\epsilon}$ therefore give exactly two configurations, which differ by a global sign change.

The constraint $\tau\perp\tau^*$ in \eqref{eq:spin-compatibility} is equivalent to $F(\tau^*)\subset E_=(\tau)$.
Recall $N_E(\tau)$ from the paragraph preceding \eqref{eq:finite-spin-law}. We have $N_{E_D}(\tau)=|E_{\ne}(\tau)|$ and $N_{E_D^*}(\tau^*)=|F(\tau^*)|$.  Summing \eqref{eq:finite-spin-law} over the dual spins therefore gives
\begin{equation}
 \sum_{\tau^*:V_D^*\to\{-1,1\}}\mu_D^+(\tau,\tau^*)=\frac{2}{Z_D^+}\mathsf c^{-|E_{\ne}(\tau)|}\sum_{\substack{F\subset E_=(\tau)\\\deg_F(u)\in2\Z\ \forall u\in V_D}}\mathsf c^{-|F|}.
 \label{eq:finite-polarization-marginal}
\end{equation}
The factor $2$ counts the two dual-spin configurations associated with each $F$.

We now compare this marginal with the finite AT law on $(V_D,E_D)$ at $(\mathsf J,\mathsf U)$, subject to $\sigma(\partial)=\widetilde\sigma(\partial)$. For a prescribed product $\tau=\sigma\widetilde\sigma$, this boundary condition is equivalent to $\tau(\partial)=1$. When it holds, the map $\sigma\mapsto(\sigma,\tau\sigma)$ is a bijection from all functions $\sigma:V_D\to\{-1,1\}$ to the allowed AT pairs with product $\tau$.
Define their total weight $\mathsf W_D:\{-1,1\}^{V_D}\to[0,\infty)$ by
\begin{equation*}
 \mathsf W_D(\tau):=\1_{\{\tau(\partial)=1\}}\sum_{\sigma\in\{-1,1\}^{V_D}}\exp\bigg(\sum_{uv\in E_D}\bigl(\mathsf J\sigma(u)\sigma(v)(1+\tau(u)\tau(v))+\mathsf U\tau(u)\tau(v)\bigr)\bigg).
\end{equation*}
Both $\mathsf W_D(\tau)$ and the marginal in \eqref{eq:finite-spin-law} vanish when $\tau(\partial)=-1$. For the fixed $\tau$ with $\tau(\partial)=1$, we verify the two coefficients. Equation~\eqref{eq:AT-parameters} gives
\begin{equation}
 \sinh(2\mathsf J)=e^{-2\mathsf U}.
 \tag{\ref*{eq:AT-sinh}}
\end{equation}
Consequently, we have
\begin{equation}
 \tanh(2\mathsf J)=\frac{\sinh(2\mathsf J)}{\sqrt{1+\sinh(2\mathsf J)^2}}\stackrel{\eqref{eq:AT-sinh}}{=}\frac1{\sqrt{1+e^{4\mathsf U}}}\stackrel{\eqref{eq:AT-parameters}}{=}\frac1{\sqrt{2+\sqrt2}}=\mathsf c^{-1}.
 \label{eq:AT-c-coefficients}
\end{equation}
For $F\subset E_=(\tau)$, regrouping the spin factors by vertices gives
\begin{align}
 \sum_{\sigma\in\{-1,1\}^{V_D}}\prod_{uv\in F}\sigma(u)\sigma(v)
 &=\sum_{\sigma\in\{-1,1\}^{V_D}}\prod_{u\in V_D}\sigma(u)^{\deg_F(u)}=\prod_{u\in V_D}\bigg(\sum_{r\in\{-1,1\}}r^{\deg_F(u)}\bigg)\nonumber\\
 &=\prod_{u\in V_D}\bigl(1+(-1)^{\deg_F(u)}\bigr)=2^{|V_D|}\1_{\{\deg_F(u)\in2\Z\ \forall u\in V_D\}}.
 \label{eq:finite-spin-parity}
\end{align}
The sum includes the spin at $\partial$, whose common value in the two AT configurations is unrestricted. For $uv\in E_=(\tau)$, the fact that spins take values in $\{\pm1\}$ and equation~\eqref{eq:AT-c-coefficients} give $e^{2\mathsf J\sigma(u)\sigma(v)}=\cosh(2\mathsf J)+\sigma(u)\sigma(v)\sinh(2\mathsf J)=\cosh(2\mathsf J)(1+\mathsf c^{-1}\sigma(u)\sigma(v))$. Expanding the product over these edges, we obtain
\begin{align}
 \mathsf W_D(\tau)
 &=e^{\mathsf U|E_=(\tau)|-\mathsf U|E_\ne(\tau)|}\sum_{\sigma\in\{-1,1\}^{V_D}}\prod_{uv\in E_=(\tau)}e^{2\mathsf J\sigma(u)\sigma(v)}\nonumber
 \\
 &=e^{\mathsf U|E_D|-2\mathsf U|E_{\ne}(\tau)|}\cosh(2\mathsf J)^{|E_=(\tau)|}\sum_{\sigma\in\{-1,1\}^{V_D}}\prod_{uv\in E_=(\tau)}\bigl(1+\mathsf c^{-1}\sigma(u)\sigma(v)\bigr)\nonumber\\
 &\stackrel{\eqref{eq:AT-sinh},\,\eqref{eq:AT-c-coefficients}}{=}e^{\mathsf U|E_D|}\cosh(2\mathsf J)^{|E_D|}\mathsf c^{-|E_{\ne}(\tau)|}\sum_{F\subset E_=(\tau)}\mathsf c^{-|F|}\sum_{\sigma\in\{-1,1\}^{V_D}}\prod_{uv\in F}\sigma(u)\sigma(v)\nonumber\\
 &\stackrel{\eqref{eq:finite-spin-parity}}{=}2^{|V_D|}e^{\mathsf U|E_D|}\cosh(2\mathsf J)^{|E_D|}\mathsf c^{-|E_{\ne}(\tau)|}\sum_{\substack{F\subset E_=(\tau)\\\deg_F(u)\in2\Z\ \forall u\in V_D}}\mathsf c^{-|F|}.
 \label{eq:finite-AT-polarization}
\end{align}
The prefactor $2^{|V_D|}e^{\mathsf U|E_D|}\cosh(2\mathsf J)^{|E_D|}$ is independent of $\tau$. Thus \eqref{eq:finite-polarization-marginal} and \eqref{eq:finite-AT-polarization}, including their common condition $\tau(\partial)=1$, give the same normalized law of $\tau$.

A simultaneous flip of the two AT spins exchanges the two common boundary signs and preserves their product, so $+/+$ boundary conditions give the same law of $\tau$. For fixed $\tau^*$, summing instead over $\tau$ counts each even dual subgraph of the agreement edges of $\tau^*$ once, since $\tau(\partial)=1$ fixes the primal sign. The expansion in \eqref{eq:finite-AT-polarization} on $(V_D^*,E_D^*)$, with no boundary constraint, therefore identifies the law of $\tau^*$ as the free/free AT polarization law.

Let $\nu_D^{\mathrm{AT}}$ denote the finite AT law above. Sample $(\tau,\tau^*)$ with law $\mu_D^+$ and, conditionally on this pair, sample $(\sigma,\widetilde\sigma)$ from $\nu_D^{\mathrm{AT}}$ conditioned on $\sigma\widetilde\sigma=\tau$. For any event $A$ concerning $(\sigma,\widetilde\sigma)$, summing over $t\in\{-1,1\}^{V_D}$ with $t(\partial)=1$ gives the resulting probability
\begin{equation*}
 \sum_t\mu_D^+(\tau=t)\nu_D^{\mathrm{AT}}(A\mid\sigma\widetilde\sigma=t)\stackrel{\eqref{eq:finite-polarization-marginal},\,\eqref{eq:finite-AT-polarization}}{=}\sum_t\nu_D^{\mathrm{AT}}(\sigma\widetilde\sigma=t)\nu_D^{\mathrm{AT}}(A\mid\sigma\widetilde\sigma=t)=\nu_D^{\mathrm{AT}}(A).
\end{equation*}
Thus the $(\sigma,\widetilde\sigma)$ marginal is $\nu_D^{\mathrm{AT}}$.

Choose even domains $D_n$ with $\overline B_n(0)\subset\operatorname{int}D_n$, extend the four spin fields by $+1$ outside their respective vertex sets, and take a subsequential local weak limit $\mathbb Q_\delta$ as $n\to\infty$. Such a subsequence exists by compactness of the product of the finite spin spaces. Under $\mathbb Q_\delta$, the pair $(\tau_\delta,\tau_\delta^*)$ has law $\mu_\delta$ by \eqref{eq:full-plane-spin-law}, and $\sigma_\delta\widetilde\sigma_\delta=\tau_\delta$ almost surely.
For each finite vertex set $\Lambda\subset\delta\Z^2$, the AT conditional identity \eqref{eq:AT-conditional-law} holds in $D_n$ for all sufficiently large $n$. Its conditional probabilities depend on only finitely many spins, so the identity passes to the local weak limit. Hence the $(\sigma_\delta,\widetilde\sigma_\delta)$ marginal of $\mathbb Q_\delta$ satisfies \eqref{eq:AT-conditional-law}.

It remains to make the joint law translation invariant and its AT marginal invariant under either global spin flip. For $z\in\delta\Z^2$, let $T_z$ translate every spin field $f$ by $(T_zf)(x):=f(x-z)$. For $\boldsymbol{\epsilon}_1,\boldsymbol{\epsilon}_2\in\{-1,1\}$, let $S_{\boldsymbol{\epsilon}_1,\boldsymbol{\epsilon}_2}$ be the transformation
\begin{equation*}
 (\sigma_\delta,\widetilde\sigma_\delta,\tau_\delta,\tau_\delta^*)
 \longmapsto
 (\boldsymbol{\epsilon}_1\sigma_\delta,\boldsymbol{\epsilon}_2\widetilde\sigma_\delta,
   \boldsymbol{\epsilon}_1\boldsymbol{\epsilon}_2\tau_\delta,\tau_\delta^*).
\end{equation*}
Set $\Lambda_N^\delta:=\delta\Z^2\cap[-N\delta,N\delta]^2$, and define
\begin{equation}
 \mathbb P_{\delta,N}:=\frac1{4|\Lambda_N^\delta|}\sum_{z\in\Lambda_N^\delta}\sum_{\boldsymbol{\epsilon}_1,\boldsymbol{\epsilon}_2\in\{-1,1\}}(T_z\circ S_{\boldsymbol{\epsilon}_1,\boldsymbol{\epsilon}_2})_*\mathbb Q_\delta,
 \label{eq:joint-law-average}
\end{equation}
where $T_*\mathbb Q_\delta$ denotes the law obtained by applying $T$ to a sample from $\mathbb Q_\delta$. Write $\mathbb E_{\delta,N}$ for expectation under $\mathbb P_{\delta,N}$. The transformations preserve $\sigma_\delta\widetilde\sigma_\delta=\tau_\delta$ and the AT interaction in \eqref{eq:AT-conditional-law}. They also preserve the law $\mu_\delta$ of $(\tau_\delta,\tau_\delta^*)$, by its translation and sign symmetries established after \eqref{eq:full-plane-spin-law}. Thus every summand in \eqref{eq:joint-law-average} has the required marginals in \textup{(\ref{item:state-pair})} and the required AT conditional law in \textup{(\ref{item:state-AT})}.

For $\eta_1,\eta_2\in\{-1,1\}$, the identity $S_{\eta_1,\eta_2}\circ S_{\boldsymbol{\epsilon}_1,\boldsymbol{\epsilon}_2}=S_{\eta_1\boldsymbol{\epsilon}_1,\eta_2\boldsymbol{\epsilon}_2}$ permutes the four terms for each $z$. Consequently, we have $(S_{\eta_1,\eta_2})_*\mathbb P_{\delta,N}=\mathbb P_{\delta,N}$. In particular, the choices $(\eta_1,\eta_2)=(-1,1)$ and $(1,-1)$ give invariance of the AT marginal under the two individual spin flips. Write $A\mathbin{\triangle}B:=(A\setminus B)\cup(B\setminus A)$. For a bounded cylinder function $F$ of the four spin fields and $z_0\in\delta\Z^2$, translating the sum in \eqref{eq:joint-law-average} gives
\begin{equation*}
 \left|\mathbb E_{\delta,N}[F\circ T_{z_0}]-\mathbb E_{\delta,N}[F]\right|\le\|F\|_\infty\frac{|(\Lambda_N^\delta+z_0)\mathbin{\triangle}\Lambda_N^\delta|}{|\Lambda_N^\delta|}=O_{z_0,\delta,F}(N^{-1}).
\end{equation*}
Take a subsequential local weak limit of $\mathbb P_{\delta,N}$ as $N\to\infty$ and call it $\mathbb P_\delta$. The last bound proves translation invariance, and the exact sign identities pass to the limit. The marginal and conditional identities also pass to convex combinations and local weak limits, as above. This proves \textup{(\ref{item:state-pair})} and \textup{(\ref{item:state-AT})}.

\smallskip
\emph{Step 2. Construction of the height $H_\delta$.}
Recall the incidence graph defined before \eqref{eq:discrete-height-gradient}. Its elementary faces are quadrilaterals $(u,v^*,v,u^*)$ in cyclic order. Their diagonals $uv$ and $u^*v^*$ form a crossing pair as defined before \eqref{eq:spin-compatibility}. By \textup{(\ref{item:state-pair})}, the spins satisfy \eqref{eq:spin-compatibility} almost surely on every such pair.

Fix $u_0\in\delta\Z^2$ and set $H_\delta(u_0):=(1-\tau_\delta(u_0))/2$. We construct $H_\delta$ by summing increments along incidence paths from $u_0$. By \eqref{eq:height-incidence-increment}, we prescribe
\begin{equation}
 H_\delta(v^*)-H_\delta(u):=\frac12\tau_\delta(u)\tau_\delta^*(v^*)
 \quad\text{whenever }u\in\delta\Z^2\text{ is incident to }v^*\in\delta\Z^{2,*},
 \tag{\ref*{eq:height-incidence-increment}}
\end{equation}
with the negative increment for the reverse orientation. Along $u\to v^*\to v\to u^*\to u$, the primal-to-dual steps carry plus signs and the dual-to-primal steps carry minus signs. Their sum is
\begin{equation*}
 \tfrac12\bigl(\tau_\delta(u)\tau_\delta^*(v^*)-\tau_\delta(v)\tau_\delta^*(v^*)+\tau_\delta(v)\tau_\delta^*(u^*)-\tau_\delta(u)\tau_\delta^*(u^*)\bigr)=\tfrac12(\tau_\delta(u)-\tau_\delta(v))(\tau_\delta^*(v^*)-\tau_\delta^*(u^*))\stackrel{\eqref{eq:spin-compatibility}}{=}0.
\end{equation*}
Every finite closed incidence path is an integer sum of oriented boundaries of these quadrilaterals, after cancelling immediate reversals. Its total increment is therefore zero. Thus $H_\delta$ is independent of the chosen path. Since incidence paths alternate between primal and dual vertices and every increment is $\pm1/2$, the height is integer-valued on $\delta\Z^2$ and takes values in $\Z+1/2$ on $\delta\Z^{2,*}$.

We now prove \eqref{eq:spin-height} successively along any incidence path from $u_0$. The initial value gives $\cos(\pi H_\delta(u_0))=\tau_\delta(u_0)$. Suppose first that $\cos(\pi H_\delta(u))=\tau_\delta(u)$ is known at a primal vertex $u$. For the next dual vertex $v^*$, equation~\eqref{eq:height-incidence-increment} and $H_\delta(u)\in\Z$ give
\begin{equation*}
 \sin(\pi H_\delta(v^*))=\sin\bigl(\pi H_\delta(u)+\tfrac\pi2\tau_\delta(u)\tau_\delta^*(v^*)\bigr)=\cos(\pi H_\delta(u))\tau_\delta(u)\tau_\delta^*(v^*)=\tau_\delta^*(v^*).
\end{equation*}
Conversely, if $\sin(\pi H_\delta(v^*))=\tau_\delta^*(v^*)$ is known, then the next primal vertex $v$ satisfies
\begin{equation*}
 \cos(\pi H_\delta(v))=\cos\bigl(\pi H_\delta(v^*)-\tfrac\pi2\tau_\delta(v)\tau_\delta^*(v^*)\bigr)=\sin(\pi H_\delta(v^*))\tau_\delta(v)\tau_\delta^*(v^*)=\tau_\delta(v),
\end{equation*}
where we used \eqref{eq:height-incidence-increment} and $H_\delta(v^*)\in\Z+1/2$. These two implications prove \eqref{eq:spin-height} at every vertex by induction along the path.

Changing $u_0$ leaves all increments unchanged, so the two constructions differ by a constant. At any primal vertex, \eqref{eq:spin-height} forces this constant to belong to $2\Z$. Hence the height modulo $2\Z$ is independent of $u_0$. The increment rule \eqref{eq:height-incidence-increment} commutes with $\delta\Z^2$ translations, and the stationarity of $\mu_\delta$ therefore gives stationarity of the height modulo $2\Z$. This verifies the construction of $H_\delta$ used in \textup{(\ref{item:state-six-vertex})}.

\smallskip
\emph{Step 3. Proof of \textup{(\ref{item:state-six-vertex})}.}
Recall the discrete gradient from \eqref{eq:discrete-height-gradient}. Equation~\eqref{eq:height-incidence-increment} gives $\nabla(2H_\delta)(u,v^*)=\tau_\delta(u)\tau_\delta^*(v^*)\in\{-1,1\}$.
Orient each medial edge according to \eqref{eq:six-vertex-height} with $\mathsf H^{\mathrm{6V}}=2H_\delta$. Around a medial vertex, the four height increments sum to zero and belong to $\{-1,1\}$, so exactly two equal $+1$ and two equal $-1$. Thus the arrows satisfy the ice rule. The residue classes of $2H_\delta$ determine the spins by
\begin{equation*}
 \begin{aligned}
 \tau_\delta(u)=+1&\iff 2H_\delta(u)\in4\Z,&\qquad \tau_\delta(u)=-1&\iff 2H_\delta(u)\in2+4\Z,\\
 \tau_\delta^*(v^*)=+1&\iff 2H_\delta(v^*)\in1+4\Z,&\qquad \tau_\delta^*(v^*)=-1&\iff 2H_\delta(v^*)\in3+4\Z.
 \end{aligned}
\end{equation*}
These are exactly the spin definitions in \cite[(230)--(232)]{DCKLM}, and our increment rule for $2H_\delta$ is their equation~(247).

We also verify the weights. Apply the same construction to a finite spin pair $(\tau,\tau^*)$ with law $\mu_D^+$, normalizing the integer height $\mathsf H^{\mathrm{6V}}$ to zero on $\partial D$, and denote its arrows by $\omega^{\mathrm{6V}}$. At an interior medial vertex $z$, let $uv$ and $u^*v^*$ be the primal and dual edges crossing at $z$. The increment rule gives
\begin{equation*}
 \mathsf H^{\mathrm{6V}}(v)-\mathsf H^{\mathrm{6V}}(u)=(\tau(u)-\tau(v))\tau^*(v^*)\quad\text{and}\quad\mathsf H^{\mathrm{6V}}(v^*)-\mathsf H^{\mathrm{6V}}(u^*)=\tau(u)(\tau^*(v^*)-\tau^*(u^*)).
\end{equation*}
Both opposite height pairs agree exactly when $\tau(u)=\tau(v)$ and $\tau^*(u^*)=\tau^*(v^*)$. Then the heights alternate between two adjacent integers around $z$, so the two incoming arrows are opposite. Otherwise one spin pair disagrees and the incoming arrows are adjacent. Compatibility \eqref{eq:spin-compatibility} excludes simultaneous disagreements. Hence the factor at $z$ in \eqref{eq:finite-spin-law} satisfies
\begin{equation*}
 \mathsf c^{-\1_{\{\tau(u)\ne\tau(v)\}}-\1_{\{\tau^*(u^*)\ne\tau^*(v^*)\}}}=\mathsf c^{-1}\begin{cases}\mathsf c,&\tau(u)=\tau(v)\text{ and }\tau^*(u^*)=\tau^*(v^*),\\1,&\text{otherwise}\end{cases}=\mathsf c^{-1}\mathsf w_z(\omega^{\mathrm{6V}}).
\end{equation*}
The factor $\mathsf c^{-1}$ is independent of the configuration. This identifies the vertex weights in \eqref{eq:six-vertex-weights}, as in \cite[(247)--(248)]{DCKLM}.

Finally, \cite[Lemma~18.7(iii), equation~(321)]{DCKLM}, together with the characterization by periodic limits following \cite[Theorem~2.2]{DCKLM}, identifies the arrow law obtained from the full-plane spin law $\mu_\delta$ by the increment rule (247) with $\nu_\delta^{\mathrm{6V}}$. By \textup{(\ref{item:state-pair})} and \eqref{eq:height-incidence-increment}, this is precisely the law of the arrows constructed from $2H_\delta$. Since \eqref{eq:six-vertex-height} recovers the height gradient from the arrows, the two height gradients have the same law. Summing increments along paths from $x_0$ proves \eqref{eq:anchored-height-law} jointly for every finite collection of faces, and hence for the full random vectors. Each finite periodic arrow law is invariant under the translations of the medial graph, whose translation vectors form $\delta\Z^{2,\tssquare}$. This invariance passes to its local weak limit $\nu_\delta^{\mathrm{6V}}$ and therefore to $\nabla H_\delta$. Together with \eqref{eq:height-incidence-increment}, this proves \textup{(\ref{item:state-six-vertex})}.

\bibliographystyle{abbrv}
% Mark the new entries in red without changing the BibTeX data.
\begingroup
% \let\originalbibitem\bibitem
% \def\rvbibtext#1\par{\rv{\ignorespaces#1}\par}
% \forcsvlist{\listadd\rvbibkeys}{BarberBaxter1973,Baxter1976,DAlimonte2026}
% \renewcommand{\bibitem}[1]{\originalbibitem{#1}\ifinlist{#1}{\rvbibkeys}{\rvbibtext}{}}
\bibliography{ref}
\endgroup
\end{document}